\pdfoutput=1
\documentclass{article}

\usepackage{amssymb,amsmath,amsthm,amsfonts,mathrsfs}
\usepackage[hmargin=3cm,vmargin=3.5cm]{geometry}
\usepackage{graphicx} 
\usepackage{hyperref}
\usepackage{amsfonts}
\usepackage{amssymb}
\usepackage{amsmath}
\usepackage{amsthm}
\usepackage{mathtools}
\usepackage{cleveref}
\usepackage{tikz}
\usepackage{tikz-cd}
\usepackage{subcaption}
\usepackage{todonotes} 
\usepackage{enumitem}
\usepackage{fancyvrb}
\usepackage{booktabs}
\usepackage{array}
\usepackage{siunitx}

\usepackage[
    backend=biber,
    style=alphabetic,
    sorting=nyt,
    doi=false,
    url=false,
    isbn=false,
    maxbibnames=10,
]{biblatex}

\hypersetup{
  colorlinks=true,
  linkcolor=blue,
  citecolor=blue,
  urlcolor=blue
}

\usetikzlibrary{tikzmark,arrows.meta,knots,decorations.pathmorphing,decorations.pathreplacing,decorations.markings,calc}

\theoremstyle{plain}
    \newtheorem{mainthm}{Theorem}
    \newtheorem{thm}{Theorem}[section]
    \newtheorem{prop}[thm]{Proposition}
    \newtheorem{cor}[thm]{Corollary}
    \newtheorem{lem}[thm]{Lemma}

\theoremstyle{definition}
    \newtheorem{defn}[thm]{Definition}
    \newtheorem{ex}[thm]{Example}
    \newtheorem{algo}[thm]{Algorithm}

\theoremstyle{remark}
	\newtheorem{rem}[thm]{Remark}%

\newtheoremstyle{stepstyle}
    {\medskipamount}
    {\medskipamount}
    {\normalfont}
    {}
    {\itshape}
    {.}
    { }
    {\thmnote{#3}}
\theoremstyle{stepstyle}
    \newtheorem*{claim}{}%

\crefname{mainthm}{Theorem}{Theorems}
\crefname{thm}{Theorem}{Theorems}
\crefname{prop}{Proposition}{Propositions}
\crefname{lem}{Lemma}{Lemmas}
\crefname{cor}{Corollary}{Corollaries}
\crefname{ex}{Example}{Examples}
\crefname{defn}{Definition}{Definitions}
\crefname{rem}{Remark}{Remarks}
\crefname{algo}{Algorithm}{Algorithms}
\crefname{question}{Question}{Questions}

\numberwithin{equation}{section}

\newcommand{\RR}{\mathbb R}
\newcommand{\QQ}{\mathbb Q}
\newcommand{\ZZ}{\mathbb Z}
 
\newcommand{\CC}{\mathbb C}
\newcommand{\FF}{\mathbb F}

\newcommand{\mf}{\mathfrak}
\renewcommand{\sf}{\mathsf}
\newcommand{\fra}{\mf{a}}
\newcommand{\frr}{\mf{r}}
\newcommand{\fri}{\mf{i}}
\newcommand{\frj}{\mf{j}}
\newcommand{\frq}{\mf{q}}
\newcommand{\trans}{\intercal}
\newcommand{\sib}{\vartriangleleft} 

\newcommand{\mcA}{{\mathcal A}}
\newcommand{\mcC}{{\mathcal C}}
\newcommand{\mcD}{{\mathcal D}}
\newcommand{\mcE}{{\mathcal E}}
\newcommand{\mcG}{{\mathcal G}}
\newcommand{\mcK}{{\mathcal K}}
\newcommand{\mcP}{{\mathcal P}}
\newcommand{\mcR}{{\mathcal R}}
\newcommand{\mcS}{{\mathcal S}}
\newcommand{\mcT}{{\mathcal T}}
\newcommand{\mcU}{{\mathcal U}}
\newcommand{\mcW}{{\mathcal W}}
\newcommand{\mcAb}{\overline{\mcA}{}}
\newcommand{\bnd}[2]{{}_{(#1)}#2} 

\newcommand{\mcF}{{\mathcal F}}
\newcommand{\mcH}{{\mathcal H}}

\newcommand{\mfS}{\mathfrak{S}}

\newcommand{\sfB}{\sf{B}}
\newcommand{\sfD}{\sf{D}}

\newcommand{\wt}{\widetilde}

\newcommand{\del}[1]{\partial_{#1}}
\newcommand{\ddel}[2]{\frac{\partial #1}{\partial #2}}

\newcommand{\CKh}{\mathit{CKh}}
\newcommand{\Kh}{\mathit{Kh}}
\newcommand{\rCKh}{\overline{\CKh}{}}
\newcommand{\rKh}{\overline{\Kh}{}}

\newcommand{\hchi}{\hat{\chi}}

\newcommand{\HHH}{\mathrm{HHH}}
\newcommand{\rHHH}{\overline{\HHH}{}}
\newcommand{\CHH}{\mathrm{CHH}}
\newcommand{\rCHH}{\overline{\CHH}{}}
\renewcommand{\sl}{\mathfrak{sl}}
\newcommand{\gl}{\mathfrak{gl}}
\newcommand{\sle}{\sf{e}}

\DeclareMathOperator{\Hom}{Hom}

\DeclareMathOperator{\End}{End}
\DeclareMathOperator{\ad}{ad}

\DeclareMathOperator{\Ima}{Im}
\DeclareMathOperator{\Ker}{Ker}
\DeclareMathOperator{\Kom}{Kom}

\DeclareMathOperator{\Ind}{Ind}
\DeclareMathOperator{\hAnn}{hAnn}

\DeclareMathOperator{\rank}{rank}

\DeclareMathOperator{\gr}{gr}
\DeclareMathOperator{\cl}{cl}

\newcommand{\id}{\mathsf{id}}
\DeclareMathOperator{\Mod}{Mod}
\DeclareMathOperator{\DGMod}{DGMod}
\newcommand{\hDGMod}{\mathrm{h}\DGMod}
\newcommand{\str}{\mathrm{str}}
\newcommand{\uHom}{\underline{\Hom}}
\newcommand{\uEnd}{\underline{\End}}

\newcommand{\isom}{\cong}
\newcommand{\htpy}{\simeq}
\newcommand{\htpyS}{\mathrel{\,\htpy_\mcS\,}}

\DeclareMathOperator{\Cob}{Cob}

\DeclareMathOperator{\Kob}{Kob}
\DeclareMathOperator{\Arc}{Arc}
\DeclareMathOperator{\Diag}{Diag}

\renewcommand{\epsilon}{\varepsilon}
\renewcommand{\emptyset}{\varnothing}

\newcommand{\bfc}{\mathbf{c}}
\newcommand{\bfw}{\mathbf{w}}
\newcommand{\bfx}{\mathbf{x}}
\newcommand{\bfy}{\mathbf{y}}
\newcommand{\bfz}{\mathbf{z}}

\newcommand{\Bn}{B_n}
\newcommand{\Bu}{\underline{B}}
\newcommand{\Wedge}{{\textstyle\bigwedge}}
\newcommand{\kd}[1]{{#1}{}^{!}}
\newcommand{\kos}{\kappa}
\newcommand{\bfL}{\mathbf{L}}
\newcommand{\kKob}{\kos\Kob}
\newcommand{\arc}{\mathrm{arc}}
\DeclareMathOperator{\Sym}{Sym}

\newcommand{\bbeta}{\bar{\beta}}

\AddToHook{env/prop/begin}{\crefalias{thm}{prop}} 
\AddToHook{env/lem/begin}{\crefalias{thm}{lem}}
\AddToHook{env/cor/begin}{\crefalias{thm}{cor}}
\AddToHook{env/defn/begin}{\crefalias{thm}{defn}}
\AddToHook{env/rem/begin}{\crefalias{thm}{rem}}
\AddToHook{env/ex/begin}{\crefalias{thm}{ex}}
\AddToHook{env/algo/begin}{\crefalias{thm}{algo}}
\AddToHook{env/question/begin}{\crefalias{thm}{question}}

\title{$y$-ified Khovanov homology, Koszul duality,\\and knot concordance}
\author{Taketo Sano}

\newcommand{\addresses}{{
  \bigskip
  \noindent
  Taketo Sano, \textsc{RIKEN iTHEMS, Wako, Saitama 351-0198, Japan }\par\nopagebreak
  \noindent
  \textit{E-mail address}: \url{taketo.sano@riken.jp}
}}

\begin{document}

\maketitle

\begin{abstract}%
    In \cite{Sano:26}, we gave a $y$-ification of Khovanov homology together with the $\mathsf{e}$-operator, analogous to the $y$-ification of HOMFLY--PT homology by Gorsky and Hogancamp \cite{GH:22} and the $F_2$-operator of Gorsky, Hogancamp and Mellit \cite{GHM:24}. Here, we reformulate them as a curved dg-module over the Koszul dual of the linear dga $\mathcal{A}^w_{n, l}$, with coefficients in any commutative ring $R$. Using this, we prove that the $\mathsf{e}$-operator is compatible with cobordism maps induced by knot concordances, and that for a smoothly slice knot $K$, the Khovanov homology of the unknot embeds in $\mathrm{Kh}(K)$ as a graded direct summand over $R[x, \mathsf{e}]$. This gives an algorithmically computable obstruction to sliceness. As an application, among the $11{,}383$ plausibly smoothly slice knots given by Dunfield and Gong \cite{DG:25}, we show by direct computation that $29$ of them are not smoothly slice. Of these, $26$ are topologically slice, and $25$ are Conway mutants of ribbon knots. These include the generalized Conway knots $C_{3,1}$, $C_{3,2}$, $C_{3,3}$ and $C_{4,1}$, which are mutants of the corresponding generalized Kinoshita--Terasaka knots. 

\end{abstract}


\section{Introduction}
\label{sec:intro}

Gorsky and Hogancamp \cite{GH:22} gave a \emph{$y$-ification} $y\HHH$ of HOMFLY--PT homology $\HHH$ by adjoining a formal parameter $y_c$ for each component $c$ of a link $L$, which makes $y\HHH$ a triply graded module over $\QQ[x_c, y_c]_{c \in \pi_0(L)}$. Building on this, Gorsky, Hogancamp and Mellit \cite{GHM:24} constructed a family of commuting endomorphisms $F_k$ on the $y$-ified homology, and showed that $F_2$ extends to an $\mathfrak{sl}_2$-action, which proves the $Q \leftrightarrow TQ^{-1}$ symmetry on $\HHH$ conjectured by Dunfield, Gukov and Rasmussen \cite{DGR:06}. For more related results, see \cite{CLS:20,CG:24,HRW:24,Con:24,KT:25,Bal+:25,GM:26}. 

In our previous paper \cite{Sano:26}, by following their construction in Bar-Natan's framework, we gave a $y$-ification $y\Kh$ of Khovanov homology $\Kh$ together with the $\sle$-operator, the analogue of $F_2$, and showed by direct computation that the additional $\QQ[\sle]$-module structure on Khovanov homology strictly strengthens it. In particular, we showed that it distinguishes the Conway knot and the Kinoshita--Terasaka knot, which form a Conway mutant pair and have identical reduced HOMFLY--PT homology and reduced Khovanov homology.

In this paper, we further show that the $\sle$-operator is compatible with knot concordances. Namely, the cobordism maps of Khovanov homology commute with $\sle$ when the cobordism is a knot concordance. To state this precisely, let $R$ be a commutative ring, and let $\Kh(K)$ denote the Khovanov homology of a knot $K$ with coefficients in $R$. It carries an action of $R[x, \sle]$, where $x$ is the dot operator at a point of $K$. We prove the following.

\begin{mainthm}[\Cref{thm:concordance-equivariant}]
\label{thm:intro-concordance}
    Let $C\colon K \to K'$ be a knot concordance. Then the cobordism map $\Kh(C)\colon \Kh(K) \to \Kh(K')$ is a graded $R[x, \sle]$-linear map.
\end{mainthm}

In particular, we obtain the following structural obstruction to sliceness.

\begin{mainthm}[\Cref{thm:slice}]
\label{thm:intro-slice}
    Let $K$ be a smoothly slice knot, and $U$ the unknot. Then $\Kh(K)$ contains $\Kh(U)$ as a graded direct summand over $R[x, \sle]$, on which $\sle$ vanishes.
\end{mainthm}

\begin{table}[t]
    \centering
    \small
    \begin{tabular}{@{}llrr@{}}
        \toprule
        smoothly slice & topologically slice & knots & new non-slice \\
        \midrule
        unknown & yes & $10{,}250$ & \textbf{26} \\
        unknown & unknown & $1{,}133$ & \textbf{3} \\
        \bottomrule
    \end{tabular}
    \caption{The knots of \cite{DG:25} whose smooth sliceness is unknown. The last column gives the number of those shown not to be smoothly slice in \Cref{thm:intro-non-slice}.}
    \label{tab:census}
\end{table}

We note that \Cref{thm:intro-concordance,thm:intro-slice} hold for the equivariant versions of Khovanov homology, given by the Frobenius algebra $R[X]/(X^2 - hX - t)$ over a graded ring $R$ with $\deg_q(h) = 2$ and $\deg_q(t) = 4$, including the universal $U(2)$-equivariant theory over $R = \ZZ[h, t]$ \cite{Kho:06b}. A similar obstruction, using the $\sl_2$-action on the $\gl_p$-homology in characteristic $p$, is given in \cite[Theorem 3.11]{Qi+:25}. We also give statements similar to \Cref{thm:intro-slice} for ribbon concordances (\Cref{thm:ribbon}) and for concordances from negative two-bridge torus knots (\Cref{thm:torus-concordance}), which extend the results of \cite{LZ:19,Imo+:25b}. 

Taking $R = F$ a field, we define an algorithmically computable integer-valued invariant $r(K) \geq 0$, such that the conclusion of \Cref{thm:intro-slice} is equivalent to $r(K) \geq 1$ (\Cref{prop:splitting-test}). Thus a knot $K$ with $r(K) = 0$ cannot be smoothly slice. We implemented the computation of $r(K)$ in \cite{Sano:YUI}, and computed $r(K)$ over $F = \QQ$ for the $11{,}383$ \emph{plausibly smoothly slice} knots of Dunfield and Gong \cite{DG:25} (see \Cref{tab:census}). These are the knots whose smooth slice status is unknown, and they pass the slice obstructions from Khovanov homology and knot Floer homology computed there. Our computation shows the following.

\begin{mainthm}[\Cref{prop:non-slice,prop:mutants}]
\label{thm:intro-non-slice}
    The following $29$ knots $K$ of \cite{DG:25} have $r(K) = 0$, and hence are not smoothly slice:
    \begin{center}
        \begin{tabular}{@{}lllll@{}}
            $K15n_{40402}$ & $17nh_{0383661}$ & $17nh_{1683447}$ & $17nh_{1683450}$ & $17nh_{1683451}$ \\
            $17nh_{1985682}$ & ${18nh_{02065345}}^{\dagger}$ & ${18nh_{02065347}}^{\dagger}$ & $18nh_{03451018}$ & $18nh_{11422076}$ \\
            $18nh_{11422077}$ & $18nh_{11422078}$ & $18nh_{16883657}$ & ${18nh_{18633098}}^{\dagger}$ & ${19nh_{000760139}}^{*}$ \\
            $19nh_{001148176}$ & $19nh_{001590432}$ & $19nh_{002042676}$ & ${19nh_{026425618}}^{*}$ & $19nh_{029924994}$ \\
            $19nh_{029924995}$ & $19nh_{029924998}$ & $19nh_{038022956}$ & $19nh_{046546205}$ & $19nh_{046546206}$ \\
            $19nh_{046546208}$ & $19nh_{079200647}$ & ${19nh_{151105455}}^{\dagger}$ & ${19nh_{199072022}}^{*}$ &
        \end{tabular}
    \end{center}
    With the exception of the three marked with a ``$*$'', they are topologically slice, and with the exception of the four marked with a ``\,$\dagger$'', they are Conway mutants of ribbon knots.\footnote{%
        We do not know whether any of the ones marked with a ``$*$'' are topologically slice, or whether any of the ones marked with a ``$\dagger$'' are Conway mutants of ribbon knots.
    }
\end{mainthm}

In particular, \Cref{thm:intro-non-slice} shows that $r(K)$ is \emph{not} invariant under Conway mutation. $K15n_{40402}$ appears in \cite[Table 1]{DG:25} as one of the $55$ knots with at most $15$ crossings whose smooth slice status was left open. Up to mirror image, we have $K15n_{40402} = C_{3,1}$, $17nh_{0383661} = C_{3,2}$, $19nh_{001590432} = C_{3,3}$ and $19nh_{002042676} = C_{4,1}$, where $C_{r,n}$ denotes the generalized Conway knot of \cite[Figure 2]{GP:26}. Their ribbon mutants in \Cref{tab:mutants} are the generalized Kinoshita--Terasaka knots $KT_{3,1}$, $KT_{3,2}$, $KT_{3,3}$ and $KT_{4,1}$ of the same figure, respectively. These knots are identified using SnapPy \cite{SnapPy}. Our result gives positive evidence for Golla and Pinz\'{o}n-Caicedo's conjecture \cite[Conjecture 1.4]{GP:26} that the knots $C_{r,n}$ have infinite order in the concordance group, as they prove for $r = 2$, including the Conway knot $11n_{34} = C_{2,1}$. We note that $r(K)$ fails to detect the non-sliceness of the Conway knot, which is not smoothly slice, as shown by Piccirillo \cite{Pic:20}, and has a ribbon mutant, the Kinoshita--Terasaka knot $11n_{42} = KT_{2,1}$ (see \Cref{rem:conway}). 

\bigskip

Now we explain how the above results are achieved. This paper starts by setting up a general framework of linear dgas and their Koszul duals, in order to replace the ad hoc constructions given in \cite{Sano:26} by ones that are more formal and flexible. \Cref{tab:correspondence} gives the correspondence. 

\begin{table}[t]
\centering
\renewcommand{\arraystretch}{1.2}
\begin{tabular}{@{}p{0.475\textwidth}p{0.475\textwidth}@{}}
    \toprule
    \cite{Sano:26} & this paper \\
    \midrule
    the dga $\mcA^w_n$ over $\Bn$ with generators $\xi_i$ and $u$
        & a linear dga $A$ over a base $B$ with generators $\alpha_i$\\
    the variables $y_i$ and $z$
        & the dual generators $\hat{\alpha}_i$ of the Koszul dual $\kd{A}$ \\
    an $\mcA^w_n$-module $C$
        & an $A$-module $C$ \\
    the associated $y$-ification $(y(C), D)$
        & the associated $\kos$-extension $(\kos(C), D)$\\
    the associated $\sle$-operator
        & the coefficients of $D$ \\
    the category $y\Kom_\sle(\mcC)$
        & the category $\DGMod^{\kos}_{\kd{A}}(\mcC)$ \\
    an $h\mcA^w_n$-morphism $(f_\alpha, \tilde{f}_\alpha)$
        & a morphism of $\DGMod^{\kos}_{\kd{A}}(\mcC)$ \\
    an $h\mcA^w_n$-homotopy $(h_\alpha, \tilde{h}_\alpha)$
        & a homotopy of $\DGMod^{\kos}_{\kd{A}}(\mcC)$ \\
    \bottomrule
\end{tabular}
\caption{The correspondence with \cite{Sano:26}.}
\label{tab:correspondence}
\end{table}

First, let $T$ be a tangle diagram with $n$ open strands and underlying permutation $w \in \mfS_n$, and for simplicity, with no closed components (see \Cref{subsec:kappa-kh} for the general case). Consider the ring 
\[
    B_n := R[\bfx] \otimes_{R[\bfx]^{\mfS_n}} R[\bfx'],
    \qquad
    \bfx = (x_1, \ldots, x_n),
    \quad
    \bfx' = (x'_1, \ldots, x'_n).
\]
The dga $\mcA^w_n$ introduced in \cite{GHM:24}, but considered over $R$ instead of $\CC$, is defined as 
\[
    \mcA^w_n := \Wedge(\xi_1, \ldots, \xi_n) \otimes \Bn[u_1, \ldots, u_n],
\]
where each $\xi_i$ is odd and each $u_k$ is even, with differential
\[
    d(\xi_i) = x_i - x'_{w(i)},\qquad
    d(u_k) = \sum_i h_{k - 1}(x_i, x'_{w(i)})\, \xi_i.
\]
Here, $h_m$ is the complete homogeneous symmetric polynomial of degree $m$. Then the formal Khovanov complex $[T]$ of \cite{Bar:05} admits an $\mcA^w_n$-module structure, whose action is given explicitly in terms of the dot operators $x_p$ and the dot-sliding homotopies $\chi_c$ (\Cref{prop:tangle-module}). 

Now, we consider the \emph{Koszul dual} $\kd{\mcA^w_n}$ of $\mcA^w_n$, which is a curved dga given by
\[
    \kd{\mcA^w_n} := \Bn[y_1, \ldots, y_n] \otimes \Wedge(z_1, \ldots, z_n)
\]
on the dual generators 
\[
    \xi_i\ (\text{odd}) \leftrightarrow y_i\ (\text{even}),\qquad
    u_k\ (\text{even})  \leftrightarrow z_k\ (\text{odd}),
\]
with differential $d^!$ and curvature $Z$ given by 
\[
    d^! = \sum_{i, k} h_{k - 1}(x_i, x'_{w(i)})\, z_k\, \ddel{}{y_i},\qquad
    Z = \sum_i (x_i - x'_{w(i)})\, y_i.
\]
Then the \emph{$\kos$-extended Khovanov complex} $\kos[T]$ is a curved dg-module over $\kd{\mcA^w_n}$, defined as
\[
    \kos[T] := [T] \otimes_{\Bn} \kd{\mcA^w_n},
    \qquad
    D := d + d^! + \sum_i \xi_i y_i + \sum_k u_k z_k .
\]
This is an \emph{extended $y$-ification} in the sense of \cite[Definition 6.8]{GHM:24}. We first prove its invariance, here stated only for tangles without closed components, as follows.

\begin{mainthm}[\Cref{thm:invariance-with-basepoints}]
\label{thm:intro-invariance}
    Let $T, T'$ be tangle diagrams with no closed components, related by a Reidemeister move. Then $\kos[T]$ and $\kos[T']$ are homotopy equivalent as curved dg-modules over $\kd{\mcA^w_n}$.
\end{mainthm}

Unlike the proof of \cite[Theorem 3.39]{Sano:26}, \Cref{thm:intro-invariance} is proved without any explicit computation on the Reidemeister moves. The homotopy equivalences of \cite{Bar:05} lift to $\kos[T]$ by the \emph{strong $\Kh$-simplicity} of the local diagrams (\Cref{def:strongly-kh-simple}), and are then extended globally by horizontal composition (\Cref{thm:composition-iso}). This is one of the benefits of the reformulation, since the higher homotopies for all the generators $u_k$ are obtained at once, without being written down. 

The previous construction may be recovered as follows. The $\kos$-extended Khovanov complex $\kos[T]$ can be written as
\[
    \kos[T] = y[T] \otimes \Wedge(z_1, \ldots, z_n),
    \qquad
    y[T] := [T] \otimes_{\Bn} \Bn[y_1, \ldots, y_n],
\]
and its differential $D$ as
\[
    D = D_y + \sum_k F_k\, z_k,
    \qquad
    D_y := d + \sum_i \xi_i y_i,
    \qquad
    F_k := u_k + \sum_i h_{k - 1}(x_i, x'_{w(i)})\, \ddel{}{y_i} .
\]
Here, $y[T]$ with differential $D_y$ is exactly the \emph{$y$-ified Khovanov complex} of \cite{Sano:26}, and the operators $F_k$ are commuting endomorphisms of it, with $F_2 = \sle$. \Cref{thm:intro-invariance} recovers the invariance of the $y$-ified Khovanov complex with the $\sle$-operator \cite[Theorem 3.39]{Sano:26}, now with all the operators $F_k$. For a knot diagram $K$, the same construction gives $y[K]$, which contains $[K]$ as a subcomplex, and the operators $F_k$ restrict to chain maps on $[K]$. Applying the Khovanov TQFT $\mcF$ and passing to homology gives the induced $F_k$-operators on Khovanov homology $\Kh(K)$. 

We generalize \cite[Theorem 4.8]{Sano:26} and show that our $F_k$ are compatible with those of \cite{GHM:24} under the $y$-ified spectral sequence of Chandler and Gorsky \cite{CG:24}, which extends Rasmussen's spectral sequence \cite{Ras:15}.

\begin{mainthm}[\Cref{thm:homfly-comparison}]
\label{thm:intro-homfly}
    Let $R = \QQ$, and $L$ a pointed link with mirror $L^*$. Then the $F_k$-operators on the reduced $y$-ified Khovanov homology $y\rKh(L^*)$ coincide with the operators induced by the $F_k$-operators on the reduced $y$-ified HOMFLY--PT homology $y\rHHH(L)$ under the $y$-ified spectral sequence. In particular, the same holds for $\rKh(K^*)$ and $\rHHH(K)$ of a knot $K$, under Rasmussen's spectral sequence.
\end{mainthm}

\begin{figure}[t]
    \centering
    \begin{tikzpicture}[
    x = 0.7cm,
    y = 0.6cm,
    every node/.style = {inner sep = 1pt},
    surf/.style = {line width = 0.6pt},
    back/.style = {densely dashed, line width = 0.4pt},
    levelcircle/.pic = {
        \draw[surf] (-0.4, 0) arc[start angle = 180, end angle = 360, x radius = 0.4, y radius = 0.15];
        \draw[back] (0.4, 0) arc[start angle = 0, end angle = 180, x radius = 0.4, y radius = 0.15];
    },
    vertex/.style = {circle, fill = red, inner sep = 1.2pt},
    tree/.style = {red, line width = 0.8pt, ->, >=stealth},
]
\draw[gray, dashed, line width = 0.5pt] (-1.0, 0) -- (3.6, 0);
\draw[gray, dashed, line width = 0.5pt] (-1.0, 1.4) -- (3.6, 1.4);
\draw[gray, dashed, line width = 0.5pt] (-1.0, 7.4) -- (3.6, 7.4);
\node[left] at (-1.0, 1.4) {$L_t$};
\pic at (1.6, 0) {levelcircle};
\pic at (2.8, 0) {levelcircle};
\draw[surf] (1.2, 0) -- (1.2, 1.8);
\draw[surf] (2.0, 0) -- (2.0, 1.8);
\draw[surf] (2.4, 0) -- (2.4, 3.4);
\draw[surf] (3.2, 0) -- (3.2, 3.4);
\draw[surf] (-0.4, 1.8) -- (-0.4, 1.0) arc[start angle = 180, end angle = 360, x radius = 0.4, y radius = 0.5] -- (0.4, 1.8);
\pic at (0, 1.4) {levelcircle};
\pic at (1.6, 1.4) {levelcircle};
\pic at (2.8, 1.4) {levelcircle};
\draw[surf] (-0.4, 1.8) .. controls (-0.4, 2.3) and (0.4, 2.3) .. (0.4, 2.8) -- (0.4, 3.4);
\draw[surf] (2.0, 1.8) .. controls (2.0, 2.3) and (1.2, 2.3) .. (1.2, 2.8) -- (1.2, 3.4);
\draw[surf] (0.4, 1.8) .. controls (0.4, 2.25) and (1.2, 2.25) .. (1.2, 1.8);
\pic at (0.8, 3.1) {levelcircle};
\pic at (2.8, 3.1) {levelcircle};
\draw[surf] (0.4, 3.4) .. controls (0.4, 3.9) and (1.4, 3.9) .. (1.4, 4.4) -- (1.4, 5.0);
\draw[surf] (3.2, 3.4) .. controls (3.2, 3.9) and (2.2, 3.9) .. (2.2, 4.4) -- (2.2, 5.0);
\draw[surf] (1.2, 3.4) .. controls (1.2, 3.85) and (2.4, 3.85) .. (2.4, 3.4);
\pic at (1.8, 4.7) {levelcircle};
\draw[surf] (1.4, 5.0) .. controls (1.4, 5.5) and (0.6, 5.5) .. (0.6, 6.0) -- (0.6, 7.4);
\draw[surf] (2.2, 5.0) .. controls (2.2, 5.5) and (3.0, 5.5) .. (3.0, 6.0);
\draw[surf] (1.4, 6.0) .. controls (1.4, 5.55) and (2.2, 5.55) .. (2.2, 6.0);
\draw[surf] (1.4, 6.0) -- (1.4, 7.4);
\pic at (1.0, 6.3) {levelcircle};
\draw[surf] (2.2, 6.0) -- (2.2, 6.6) arc[start angle = 180, end angle = 0, x radius = 0.4, y radius = 0.5] -- (3.0, 6.0);
\pic at (2.6, 6.3) {levelcircle};
\draw[surf] (1.0, 7.4) ellipse [x radius = 0.4, y radius = 0.15];
\node[vertex] (o) at (0, 1.25) {};
\node[vertex] (k1) at (1.6, 1.25) {};
\node[vertex] (k2) at (2.8, 1.25) {};
\draw[tree] (k1) .. controls (1.1, 0.85) and (0.5, 0.85) .. (o);
\draw[tree] (k1) .. controls (2.0, 0.85) and (2.4, 0.85) .. (k2);
\node[red] at (0.8, 0.55) {$\Gamma_t$};
\node[left] at (-1.0, 0) {$L$};
\node[left] at (-1.0, 7.4) {$L'$};
\node[right] at (3.7, 0.7) {\small cup};
\node[right] at (3.7, 2.25) {\small merge};
\node[right] at (3.7, 3.9) {\small merge};
\node[right] at (3.7, 5.5) {\small split};
\node[right] at (3.7, 6.85) {\small cap};
\end{tikzpicture}
    \caption{A connected link cobordism $S\colon L \to L'$ of genus $0$ in normal form. The ordered tree $\Gamma_t$ (red) on a regular level $L_t$ has its root on the middle component.}
    \label{fig:intro-normal-form}
\end{figure}
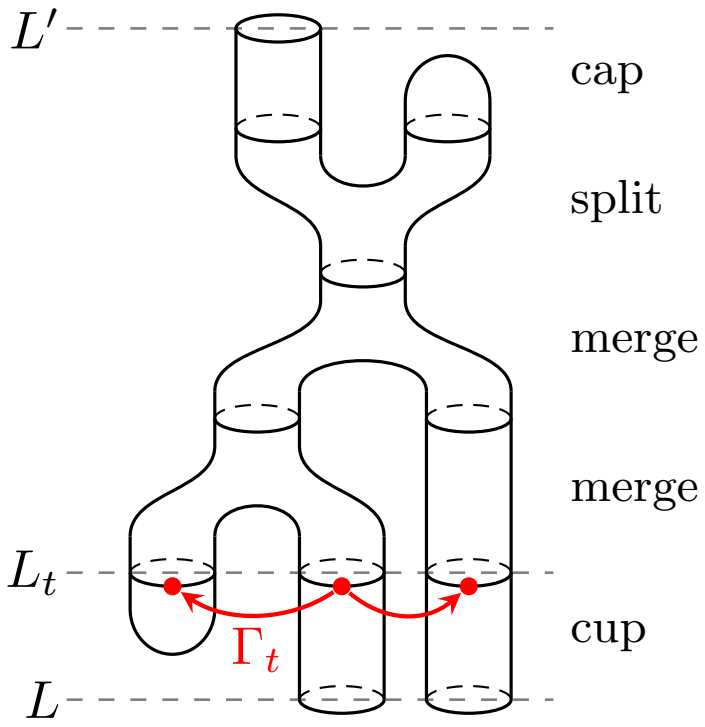

With this reformulation, \Cref{thm:intro-concordance} is derived from a more general statement on link cobordisms. Here, we restrict to connected link cobordisms $S\colon L \to L'$ of genus $0$ between nonempty links. The dga acting on $[L]$ depends on the number of components of $L$, which generally differs from that of $L'$. To deal with this, we consider the following auxiliary data associated to $S$. First, we isotope $S$ to one in \emph{normal form} (\Cref{def:normal-form-K}), whose critical points are cups, merges, splits and caps, in this order. Then each regular level $L_t$ of $S$ carries an \emph{ordered tree} $\Gamma_t$ on its components, whose edges record how the components are joined by the bands of the merges and splits. See \Cref{fig:intro-normal-form}. We take the trees $\Gamma := \Gamma_0$ on $L$ and $\Gamma' := \Gamma_1$ on $L'$, and define complexes $[L_\Gamma], [L'_{\Gamma'}]$ and their $\kos$-extensions $\kos[L_\Gamma], \kos[L'_{\Gamma'}]$ (\Cref{def:tree-link,def:tree-kappa}). Both are defined over the same curved dga $\kd{\mcAb_1}$ as $\kos[K]$ for a knot $K$, independent of the numbers of components, and they coincide with $\kos[K], \kos[K']$ when $L, L'$ are knots $K, K'$. We prove the following.

\begin{mainthm}[\Cref{prop:genus-zero,prop:concordance}]
\label{thm:intro-genus-zero}
    In this setting, we define a chain map $\Phi_S\colon \kos[L_\Gamma] \to \kos[L'_{\Gamma'}]$ that is compatible with the cobordism map $[S]\colon [L] \to [L']$ of \cite{Bar:05}. In particular, when $S$ is a concordance between knots $K$ and $K'$, this gives a chain map $\Phi_S\colon \kos[K] \to \kos[K']$.
\end{mainthm}

Although we obtain the $F_k$-operators for all $k \geq 1$, it turns out that for a knot $K$, we have $F_1 = 0$, $F_2 = \sle$, $F_3 = x \sle$ and $F_k = 0$ for $k \geq 4$ (\Cref{cor:knot-u-ht-zero}). Thus the additional structure we obtain on $\Kh(K)$ is only an $R[x, \sle]$-module structure, as stated in \Cref{thm:intro-concordance,thm:intro-slice}. However, we keep the construction general, with the aim of extending it to the \emph{$\mathfrak{sl}_N$-homologies} \cite{KR:08a}. We expect that statements analogous to \Cref{thm:intro-concordance,thm:intro-slice} hold there, with independent higher $F_k$-operators, which would give stronger slice obstructions. We leave this for future work.

\subsection*{Organization}

This paper is organized as follows. In \Cref{sec:koszul}, we introduce the general framework used throughout this paper: linear dgas, their Koszul duals and the category of $\kos$-extensions. In \Cref{sec:lift-transfer-induction}, we develop the three operations on $\kos$-extensions used in the rest of the paper: lifting, transfer and induction. In \Cref{sec:khovanov}, we construct the $\kos$-extended Khovanov complex and prove \Cref{thm:intro-invariance}. We also study horizontal composition, the $y$-ified Khovanov complex, the restriction to knots and the reduced versions. In \Cref{subsec:homfly}, we compare our $F_k$ with those of \cite{GHM:24} on the HOMFLY--PT side, and prove \Cref{thm:intro-homfly}. In \Cref{sec:slice}, we extend the cobordism maps to the $\kos$-extensions for treed links, and prove \Cref{thm:intro-concordance,thm:intro-slice,thm:intro-genus-zero}. In \Cref{sec:computations}, we give an algorithm that computes $x$ and $\sle$, define the invariant $r(K)$, and present the computational results, including \Cref{thm:intro-non-slice}. \Cref{sec:quadratic} gives the proof of \Cref{thm:induction}.

\subsection*{Use of generative AI}

In the preparation of this paper, generative AI (Claude Code with Opus 5.5 and Fable 5.1) was used as an assistive tool to discuss ideas, to search for references, to draft proofs and parts of the text, to generate figures, to improve the English writing, to run symbolic checks, and to extend and run the programs for the computations in \Cref{sec:computations}. The author directed the work, wrote and organized the text, and verified all statements, proofs and results, as well as the source code of \cite{Sano:YUI}. The author takes full responsibility for the content.

\subsection*{Acknowledgments}

The author thanks Mikhail Khovanov for the suggestion to study cobordism maps for $y$-ified Khovanov homology, and Hayato Imori, Kouki Sato and Masaki Taniguchi for helpful discussions. He also thanks the anonymous referee of the previous paper \cite{Sano:26}, whose detailed suggestions and comments made the author rethink the construction and led to the formalism of this paper. The author was supported by JSPS KAKENHI Grant Number 23K12982 and academist crowdfunding Project No.\ 121.

\section{Linear dgas and \texorpdfstring{$\kos$}{kappa}-extensions}
\label{sec:koszul}

This section sets up the algebraic framework of the paper. We work with a dga $A$ that is free graded-commutative over a base ring and whose differential is at most linear on the generators, as in \cite[Definition 2.27]{GHM:24}. To such a dga $A$ we associate its Koszul dual curved dga $\kd{A}$, and we show that a module over the first induces a curved module over the second. Out of these curved modules and their morphisms, we build the category $\DGMod^{\kos}_{\kd{A}}$ of \emph{$\kos$-extensions}, its relaxed version $\DGMod^{\kos}_{\kd{A}, \Lambda}$ and their homotopy categories, in which the Khovanov complexes of \Cref{sec:khovanov} live and their invariance holds.

Along the way, we explain in examples how the constructions of the previous paper \cite{Sano:26} are understood as special cases of the general framework built in this section. 

\subsection{Linear dgas and their Koszul duals}

Throughout this section, let $\Bu$ be a commutative ring graded by the \emph{quantum grading} $\gr_q$, and $\mcC$ a graded $\Bu$-linear additive category. We call $\Bu$ the \emph{base ring} of $\mcC$. Complexes in $\mcC$ are bigraded by the \emph{homological grading} $\gr_t$ and the quantum grading $\gr_q$ inherited from $\mcC$, with the differential $d$ of bidegree $(1, 0)$. For integers $a, b$, we write $t^a q^b C$ for the grading shift of $C$, given by $(t^a q^b C)^{p, q} := C^{p - a, q - b}$. A map $f\colon C \to C'$ is \emph{homogeneous of bidegree} $(a, b)$ if it is a collection of morphisms $C^{p, q} \to C'^{p + a, q + b}$. For such $f$, we write $\deg_t(f) := a$ and $\deg_q(f) := b$, and $\deg_{tq}(f) := (a, b)$. We also write $|f| := \deg_t(f)$, and call $f$ even or odd according to the parity of $|f|$. All maps below are homogeneous. The same notation is used for homogeneous elements of a bigraded ring. The \emph{super-commutator} is
\[
    [f, g] := f g - (-1)^{|f||g|} g f.
\]
We say that $f$ and $g$ \emph{(super)-commute} if $[f, g] = 0$.

\begin{defn}
\label{def:free-algebra}
    Let $B$ be a bigraded commutative $\Bu$-algebra. Given homogeneous generators $\alpha_1, \ldots, \alpha_m$, we write
    \begin{equation}
    \label{eqn:A-notation}
        A := B[\alpha_1, \ldots, \alpha_m]
    \end{equation}
    for the free strictly graded-commutative $B$-algebra generated by them, that is, the free $B$-algebra generated by $\alpha_1, \ldots, \alpha_m$ modulo the relations
    \[
        [\alpha_i, \alpha_j] = 0 \quad (\text{all } i, j),
        \qquad
        \alpha_i^2 = 0 \quad (\alpha_i \text{ odd}).
    \]
\end{defn}

Informally written, \eqref{eqn:A-notation} is
\[
    A = \Sym_B(\text{even generators}) \otimes_B \Wedge_B(\text{odd generators}).
\]
It is only when $2$ is invertible in $B$ that the relation $\alpha_i^2 = 0$ for odd $\alpha_i$ follows from $[\alpha_i, \alpha_i] = 2\alpha_i^2 = 0$. Hereafter, every free graded-commutative algebra is assumed to be strict in this sense. We call $B$ the \emph{base ring} of $A$. The reason why we keep the two base rings $\Bu$ and $B$ apart will be explained in \Cref{subsubsec:relaxed}.

A \emph{derivation} $d$ on a graded $B$-algebra $A$ is a $B$-linear map $d\colon A \to A$ satisfying the graded Leibniz rule $d(ab) = d(a)\, b + (-1)^{|d||a|} a\, d(b)$. It is even or odd according to the parity of $|d|$. Note that $[d, a] = d(a)$ follows from the graded Leibniz rule, where $a \in A$ acts on $A$ by left multiplication.

The following notion of a \emph{linear dga} follows \cite[Definition 2.27]{GHM:24}.

\begin{defn}
\label{def:linear-dga}
    A \emph{bigraded dga over $B$} is a bigraded $B$-algebra $A$ equipped with a $B$-linear derivation $d$ of bidegree $(1, 0)$ with $d^2 = 0$. Furthermore, $A$ is \emph{linear} if it is of the form \eqref{eqn:A-notation}, and
    \begin{equation}
    \label{eqn:linear-d}
        d(\alpha_i) = c_i + \sum_j b_{ij}\, \alpha_j
    \end{equation}
    for some $c_i, b_{ij} \in B$.
\end{defn}

Throughout the paper, we impose the following assumptions, which simplify the arguments and are sufficient for our applications:
\begin{gather}
    \text{The base ring $B$ of a dga $A$ is concentrated in $\gr_t = 0$.}
    \label{cond:base-degree}
    \\
    \text{Every generator $\alpha_i$ of a linear dga $A$ has $|\alpha_i| \leq -1$.}
    \label{cond:negative-generators}
\end{gather}
Under \eqref{cond:base-degree}, the coefficients in \eqref{eqn:linear-d} are constrained by their bidegrees:
\begin{equation}
\label{eqn:degree-constraint}
    c_i = 0 \text{ unless } |\alpha_i| = -1,
    \qquad
    b_{ij} = 0 \text{ unless } |\alpha_j| = |\alpha_i| + 1.
\end{equation}
Thus, in \eqref{eqn:linear-d} we may assume $|\alpha_j| = |\alpha_i| + 1$, and $d(\alpha_i)$ has a constant term only when $|\alpha_i| = -1$.

\begin{lem}
\label{lem:d-squared}
    Let $A$ be as in \eqref{eqn:A-notation}, and let $d$ be a $B$-linear derivation of $A$ of bidegree $(1, 0)$ satisfying \eqref{eqn:linear-d}. Then $d^2 = 0$ if and only if
    \begin{equation}
    \label{eqn:d-squared}
        \sum_j b_{ij}\, c_j = 0
        \qquad \text{and} \qquad
        \sum_j b_{ij}\, b_{jk} = 0
    \end{equation}
    for all $i$ and $k$. 
    Writing $b$ for the matrix $(b_{ij})$ and $c$ for the column vector $(c_i)$, \eqref{eqn:d-squared} read $b c = 0$ and $b^2 = 0$.
\end{lem}

\begin{proof}
    $d^2$ is a derivation, so it vanishes if and only if it vanishes on every generator. Since $d(B) = 0$,
    \[
        d^2(\alpha_i)
        = \sum_j b_{ij}\, d(\alpha_j)
        = \sum_j b_{ij}\, c_j + \sum_k \Big( \sum_j b_{ij}\, b_{jk} \Big) \alpha_k .
    \]
    The right-hand side lies in $B \oplus \bigoplus_k B \alpha_k$, which is free over $B$, so the two groups of coefficients vanish separately.
\end{proof}

\begin{ex}
\label{ex:A}
    The dga $\mcA = \mcA^w_n$ of \cite[Definition 2.1]{Sano:26} is an example of a linear dga. It is the dga $A^{w^{-1}}$ of \cite[Definitions 3.4 and 3.17]{GHM:24} (with the homological grading negated) with the generators $u_k$ for $k \neq 2$ dropped, so that $u = u_2$. Let $R$ be a commutative ring, $n \geq 1$, and write $\mathbf{x} = (x_1, \ldots, x_n)$ and $\mathbf{x}' = (x'_1, \ldots, x'_n)$ for two families of variables of bidegree $(0, 2)$. The base ring $\Bn$ is the quotient of $R[\mathbf{x}, \mathbf{x}']$ by the relations
    \[
        e_j(\mathbf{x}) = e_j(\mathbf{x}') \qquad (j = 1, \ldots, n),
    \] 
    where $e_j$ denotes the $j$-th elementary symmetric polynomial. Let $w \in \mathfrak{S}_n$ be a permutation. Define
    \[
        \mcA := \Wedge_{\Bn}(\xi_1, \ldots, \xi_n) \otimes_{\Bn} \Bn[u],
    \]
    with $\xi_i$ odd of bidegree $(-1, 2)$ and $u$ even of bidegree $(-2, 4)$, and the differential $d$ linear over $\Bn$ such that 
    \[
        d(\xi_i) = x_i - x'_{w(i)},\quad d(u) = \sum_i (x_i + x'_{w(i)})\, \xi_i.
    \]
    Thus, $\mcA$ is a linear dga over $B_n$ with coefficients $c_{\xi_i} = x_i - x'_{w(i)},\,b_{u, \xi_i} = x_i + x'_{w(i)}$. \Cref{eqn:d-squared} follows from
    \[
        \sum_i (x_i + x'_{w(i)})(x_i - x'_{w(i)}) = \sum_i (x_i^2 - x'^2_{w(i)}) = 0
    \]
    in $\Bn$.
\end{ex}

The following notion of a curved dga follows \cite[Section 3.1]{Pos:11}, where it is called a \emph{CDG-algebra}.

\begin{defn}
\label{def:curved-dga}
    A \emph{curved dga} is a graded algebra $\Lambda$ equipped with a derivation $d_\Lambda$ of bidegree $(1, 0)$ and an element $Z \in \Lambda$ of bidegree $(2, 0)$, the \emph{curvature}, such that
    \begin{equation}
    \label{eqn:curved-dga}
        d_\Lambda^2(\zeta) = [Z, \zeta] \quad (\zeta \in \Lambda),
        \qquad
        d_\Lambda(Z) = 0 .
    \end{equation}
\end{defn}

An ordinary dga is a curved dga with $Z = 0$, so every linear dga over $B$ is one. If $Z \in \Lambda$ is central, which holds in all of our cases, then the first condition of \eqref{eqn:curved-dga} is equivalent to $d_\Lambda^2 = 0$.

The following curved dga is the one in the Koszul duality for linear dgas of \cite[Theorem 2.32]{GHM:24}, with polynomials in place of power series.

\begin{defn}
\label{def:A-dual}
    Let $(A, d)$ be a linear dga of the form \eqref{eqn:A-notation}, with differential $d$ as in \eqref{eqn:linear-d}. The \emph{Koszul dual} of $(A, d)$ is the free graded-commutative $B$-algebra
    \[
        \kd{A} := B[\hat{\alpha}_1, \ldots, \hat{\alpha}_m]
    \]
    on dual generators $\hat{\alpha}_i$ with $\deg_{tq}(\hat{\alpha}_i) := (1, 0) - \deg_{tq}(\alpha_i)$, equipped with the $B$-linear derivation $d^!$ of bidegree $(1, 0)$ given by
    \begin{equation}
    \label{eqn:dual-d}
        d^!(\hat{\alpha}_i) := (-1)^{|\alpha_i| + 1} \sum_j b_{ji}\, \hat{\alpha}_j,
    \end{equation}
    and the curvature $Z \in \kd{A}$ of bidegree $(2, 0)$ given by 
    \[
        Z := \sum_i c_i\, \hat{\alpha}_i.
    \]
\end{defn}

Since $|\hat{\alpha}_i| = 1 - |\alpha_i|$, the two have opposite parity, so $\hat{\alpha}_i$ is odd exactly when $\alpha_i$ is even. By \eqref{cond:negative-generators}, every dual generator has $\deg_t(\hat{\alpha}_i) \geq 2$. Up to sign, the matrix defining $d^!$ is the transpose of the one defining $d$, and the constant part of $d$ becomes the curvature.

\begin{prop}
\label{prop:A-dual-curved}
    $(\kd{A}, d^!, Z)$ is a curved dga.
\end{prop}

\begin{proof}
    Since $\kd{A}$ is graded-commutative, the two conditions of \Cref{def:curved-dga} read $(d^!)^2 = 0$ and $d^!(Z) = 0$. Since $(d^!)^2$ is a derivation it suffices to evaluate it on generators. By \eqref{eqn:degree-constraint}, $b_{ji} \neq 0$ forces $|\alpha_j| = |\alpha_i| - 1$, so inside the sums below the sign $(-1)^{|\alpha_j| + 1}$ may be replaced by the constant $(-1)^{|\alpha_i|}$, and
    \[
        (d^!)^2(\hat{\alpha}_i)
        = (-1)^{|\alpha_i| + 1} \sum_j b_{ji}\, d^!(\hat{\alpha}_j)
        = (-1)^{2 |\alpha_i| + 1} \sum_k \Big( \sum_j b_{kj}\, b_{ji} \Big) \hat{\alpha}_k.
    \]
    Likewise, in the sum below $b_{ji} \neq 0$ forces $(-1)^{|\alpha_i| + 1} = (-1)^{|\alpha_j|}$, so
    \[
        d^!(Z)
        = \sum_i c_i\, d^!(\hat{\alpha}_i)
        = \sum_j (-1)^{|\alpha_j|} \Big( \sum_i b_{ji}\, c_i \Big) \hat{\alpha}_j .
    \]
    The two halves of \eqref{eqn:d-squared} hold by \Cref{lem:d-squared}, so both right-hand sides vanish.
\end{proof}

\begin{rem}
\label{rem:double-dual}
    More generally, the Koszul dual of a curved dga $(A, d, \sigma)$ is defined in the same way. Here $A$ and $d$ are as in \eqref{eqn:A-notation} and \eqref{eqn:linear-d}, and the curvature is a linear form $\sigma = \sum_i \sigma_i\, \alpha_i$ with $\sigma_i \in B$. The dual is $\kd{A} = B[\hat{\alpha}_1, \ldots, \hat{\alpha}_m]$ with $\deg_{tq}(\hat{\alpha}_i) = (1, 0) - \deg_{tq}(\alpha_i)$, equipped with
    \[
        d^!(\hat{\alpha}_i) := \sigma_i + (-1)^{|\alpha_i| + 1} \sum_j b_{ji}\, \hat{\alpha}_j,
        \qquad
        Z := \sum_i c_i\, \hat{\alpha}_i .
    \]
    The constant term of the differential and the curvature trade places, and \Cref{def:A-dual} is the case $\sigma = 0$. The two conditions of \Cref{def:curved-dga} now read $b c = 0$, $b^2 = 0$, $\sigma^\trans c = 0$ and $\sigma^\trans b = 0$, and passing to the dual permutes these four conditions, so the dual is again a curved dga of the same shape. Applying it twice returns $(A, d, \sigma)$ on the nose.
\end{rem}

In our applications, $d^!$ vanishes on the odd dual generators. In this case, $d^!$ can be written in terms of the partial derivatives with respect to the even dual generators, as in \Cref{prop:dd-coords} below.

For a multi-exponent $J = (J_1, \ldots, J_m) \in (\ZZ_{\geq 0})^m$, we write
\[
    \hat{\alpha}^J := \hat{\alpha}_1^{J_1} \cdots \hat{\alpha}_m^{J_m} \in \kd{A},
\]
with the factors in this order. We write $|J| := J_1 + \cdots + J_m$ and call it the \emph{polynomial degree} of $\hat{\alpha}^J$. We write $0$ for the zero multi-exponent, and $e_i$ for the multi-exponent whose $i$-th component is $1$ and all others are $0$. The monomials $\hat{\alpha}^J$ with $J_i \leq 1$ for every odd $\hat{\alpha}_i$ form a basis of $\kd{A}$ over $B$.

\begin{defn}
\label{def:partial}
    Let $\hat{\alpha}_i$ be an \emph{even} dual generator, and let $e_i$ denote the $i$-th unit multi-exponent. The \emph{formal partial derivative} $\del{i} := \ddel{}{\hat{\alpha}_i}$ is the $B$-linear map on $\kd{A}$ of bidegree $-\deg_{tq}(\hat{\alpha}_i)$ given by
    \[
        \del{i}(\hat{\alpha}^J) := J_i\, \hat{\alpha}^{J - e_i} .
    \]
\end{defn}

We identify an element $\zeta \in \kd{A}$ with the operator on $\kd{A}$ of left multiplication by $\zeta$.

\begin{lem}
\label{lem:partial}
    Let $\hat{\alpha}_i$ be an even dual generator. Then $\del{i}$ is a $B$-linear even derivation on $\kd{A}$, and $[\del{i}, \hat{\alpha}_j] = \delta_{ij}$.
\end{lem}

\begin{proof}
    The first claim is straightforward, and the second follows from $[\del{i}, \hat{\alpha}_j] = \del{i}(\hat{\alpha}_j)$.
\end{proof}

\begin{prop}
\label{prop:dd-coords}
    If $d^!$ vanishes on the odd dual generators, then
    \[
        d^! = \sum_i d^!(\hat{\alpha}_i)\, \del{i},
    \]
    the sum running over the even dual generators.
\end{prop}

\begin{proof}
    Both sides are odd derivations of $\kd{A}$. They agree on every generator from \Cref{lem:partial}, and since $d^!$ vanishes on the odd ones, they agree on $\kd{A}$.
\end{proof}

\begin{ex}
\label{ex:A2} 
    Continue \Cref{ex:A}. The Koszul dual of the linear dga $\mcA = \mcA^w_n$ is given by 
    \[
        \kd{\mcA} = \Bn[y_1, \ldots, y_n] \otimes_{\Bn} \Wedge_{\Bn}(z)
    \]
    with dual generators $y_i := \hat{\xi}_i$ and $z := \hat{u}$ of bidegrees
    \[
        \deg_{tq}(y_i) = (1 - (-1),\ -2) = (2, -2),
        \qquad
        \deg_{tq}(z) = (1 - (-2),\ -4) = (3, -4).
    \]
    Equation \eqref{eqn:dual-d} gives
    \[
        d^!(y_i) = (x_i + x'_{w(i)})\, z, \qquad d^!(z) = 0.
    \]
    The formal partial derivatives of \Cref{def:partial} are $\del{i} = \ddel{}{y_i}$, and \Cref{prop:dd-coords} gives
    \begin{equation}
    \label{eqn:dual-d-A}
        d^! = \sum_i (x_i + x'_{w(i)})\, z\, \del{i} = \Big( \sum_i (x_i + x'_{w(i)})\, \del{i} \Big) z .
    \end{equation}
    The curvature $Z \in \kd{\mcA}$ is given by
    \[
        Z = \sum_i (x_i - x'_{w(i)})\, y_i .
    \]
    Similarly, the Koszul dual of the central dga $\mcAb_l$ of \cite[Definition 2.26]{Sano:26} (denoted $\mcC\mcA_l$ there) is $B[\bar{y}_1, \ldots, \bar{y}_l, z]$, and that of the mixed dga $\mcA^w_{n, l}$ of \cite[Definition 3.29]{Sano:26} is $B[y_1, \ldots, y_n, \bar{y}_1, \ldots, \bar{y}_l, z]$, where $B$ is the respective base ring and $\bar{y}_k$ is dual to $\bar{\xi}_k$. Their differentials and curvatures are computed in the same way.
\end{ex}

The tensor product $A \otimes_B \kd{A}$ is again a free graded-commutative $B$-algebra, with the Koszul sign rule
\[
    (a \otimes \zeta)(a' \otimes \zeta') = (-1)^{|\zeta| |a'|}\, a a' \otimes \zeta \zeta' .
\]
It carries the total differential $d_\otimes := d \otimes 1 + 1 \otimes d^!$, where
\[
    (1 \otimes d^!)(a \otimes \zeta) = (-1)^{|a|}\, a \otimes d^!(\zeta) ,
\]
and this is a derivation of bidegree $(1, 0)$.

\begin{prop}
\label{prop:tensor-curved}
    $A \otimes_B \kd{A}$ is a curved dga with curvature $1 \otimes Z$.
\end{prop}

\begin{proof}
    Since $A \otimes_B \kd{A}$ is graded-commutative, it suffices to show $d_\otimes^2 = 0$ and $d_\otimes(1 \otimes Z) = 0$.
    The square is $d^2 \otimes 1 + 1 \otimes (d^!)^2$, the cross terms cancelling by the sign rule. Here $d^2 = 0$ by \Cref{def:linear-dga} and $(d^!)^2 = 0$ by \Cref{prop:A-dual-curved}. The second expression is $1 \otimes d^!(Z)$, which vanishes by the same proposition.
\end{proof}

The following element is a curved analogue of the twisting cochain of a Koszul algebra in \cite[Section 4.7]{Kel:06} (see \cite[Section 4.3]{Kel:06} and \cite[Section 6.2]{Pos:11} for twisting cochains in general).

\begin{defn}
\label{def:tau}
    The \emph{canonical twisting cochain} of $A$ is
    \[
        \tau := \sum_{i = 1}^m \alpha_i \otimes \hat{\alpha}_i \in A \otimes_B \kd{A} .
    \]
\end{defn}

Each summand has bidegree $\deg_{tq}(\alpha_i) + \deg_{tq}(\hat{\alpha}_i) = (1, 0)$, so $\tau$ is homogeneous of bidegree $(1, 0)$. Note that it is invariant under $B$-linear changes of the generators of $A$, with the generators of $\kd{A}$ changed contravariantly.

\begin{prop}
\label{prop:MC}
    $\tau$ satisfies
    \begin{equation}
    \label{eqn:MC}
        d_\otimes(\tau) + \tau^2 = 1 \otimes Z .
    \end{equation}
\end{prop}

\begin{proof}
    It suffices to show $\tau^2 = 0$ and $d_\otimes(\tau) = 1 \otimes Z$. First, $\tau^2 = 0$ since $\tau$ is odd and $A \otimes_B \kd{A}$ is free graded-commutative. For the second,
    \[
        \begin{aligned}
            (d \otimes 1)(\tau)
                &= \sum_i \Big( c_i + \sum_j b_{ij}\, \alpha_j \Big) \otimes \hat{\alpha}_i \\
                &= 1 \otimes \sum_i c_i \hat{\alpha}_i + \sum_j \alpha_j \otimes \sum_i b_{ij}\, \hat{\alpha}_i,
        \end{aligned}
        \qquad
        \begin{aligned}
            (1 \otimes d^!)(\tau)
                &= \sum_j (-1)^{|\alpha_j|}\, \alpha_j \otimes d^!(\hat{\alpha}_j) \\
                &= - \sum_j \alpha_j \otimes \sum_i b_{ij}\, \hat{\alpha}_i .
        \end{aligned}
    \]
    The sum gives $d_\otimes(\tau) = 1 \otimes \sum_i c_i \hat{\alpha}_i = 1 \otimes Z$.
\end{proof}

\begin{rem}
    The case $Z = 0$ is treated in \cite[Section 4.3]{Kel:06}, where the corresponding equation $d(\tau) + \tau^2 = 0$ is called the \emph{Maurer--Cartan equation} (\cite[Section 4.4]{Kel:06}).
\end{rem}


\begin{ex}
\label{ex:A3} 
    Continue \Cref{ex:A2}. The canonical twisting cochain $\tau \in \mcA \otimes_{\Bn} \kd{\mcA}$ is
    \[
        \tau = \sum_i \xi_i \otimes y_i + u \otimes z.
    \]
    One can directly check that
    \[
        d_\otimes(\tau) = \sum_i (x_i - x'_{w(i)}) \otimes y_i = 1 \otimes Z .
    \]
\end{ex}

\subsection{Curved dg-modules}

Hereafter, we consider curved dg-modules in the graded $\Bu$-linear category $\mcC$. Each curved dga below is a $\Bu$-algebra, and the action of $\Bu$ on a module is required to be the one given by the $\Bu$-linearity of $\mcC$. An object of $\mcC$ need not have an underlying set, so an \emph{element} $c \in C$ of an object $C$ is understood as a morphism $c\colon X \to C$ from some object $X$ of $\mcC$, and $f(c)$ as the composite $f \circ c$. Two morphisms out of $C$ that agree on all such $c$ are equal, as one sees by taking $c = \id_C$. So an identity written on elements is an identity of morphisms.

\begin{defn}
\label{def:curved-complex}
    A \emph{curved complex} in $\mcC$ is a sequence $C = (C^p)_{p \in \ZZ}$ of objects in $\mcC$ endowed with a map $D$ of bidegree $(1, 0)$, the \emph{curved differential}, and an even operator $Z$ on $C$ of bidegree $(2, 0)$, the \emph{curvature}, such that $D^2 = Z$.
\end{defn}

\begin{defn}
\label{def:curved-dgmod}
    Let $(\Lambda, d_\Lambda, Z)$ be a curved dga. A \emph{curved dg-module over $\Lambda$} is a curved complex $(C, D)$ in $\mcC$ endowed with an action of $\Lambda$ such that
    \begin{equation}
    \label{eqn:curved-dgmod}
        [D, \zeta] = d_\Lambda(\zeta) \quad (\zeta \in \Lambda),
        \qquad
        D^2 = Z .
    \end{equation}
    Here an element $\zeta \in \Lambda$ is identified with the operator it defines by left multiplication, and $[\,\cdot\,, \cdot\,]$ is the super-commutator.
\end{defn}

The first condition of \eqref{eqn:curved-dgmod} is the Leibniz rule, 
\[
    D(\zeta c) = d_\Lambda(\zeta)\, c + (-1)^{|\zeta|} \zeta\, D(c) .
\]
The second condition $D^2 = Z$ is analogous to the curvature $\Omega := \nabla^2$ of a connection $\nabla$ in differential geometry, and $[D, Z] = d_\Lambda(Z) = 0$ is analogous to the Bianchi identity $[\nabla, \Omega] = 0$.

Hereafter we simply call a curved dg-module over $\Lambda$ a \emph{curved $\Lambda$-module}. When $Z = 0$ and $\Lambda$ is an ordinary dga, we drop the word curved and speak of a \emph{$\Lambda$-module}, as in \cite[Section 2.1]{GHM:24}. 

For an operator $\Phi\colon C \to C'$ between curved $\Lambda$-modules, we extend the notation for the super-commutator to the case of two differentials and write
\begin{equation}
\label{eqn:partial}
    [D, \Phi] := D' \Phi - (-1)^{|\Phi|}\, \Phi D .
\end{equation}
More generally, for two corresponding operators $F$ on $C$ and $F'$ on $C'$ of the same bidegree, whose correspondence is obvious from the context, we write
\[
    [F, \Phi] := F' \Phi - (-1)^{|F||\Phi|}\, \Phi F .
\]
A map $\Phi\colon C \to C'$ of any bidegree with $[D, \Phi] = 0$ is called a \emph{curved chain map}, or simply a chain map.

\begin{defn}
\label{def:mod-category}
    We write $\DGMod_{\Lambda}(\mcC)$ for the \emph{category of curved $\Lambda$-modules} in $\mcC$. Its objects are the curved $\Lambda$-modules in $\mcC$, and its morphisms are the $\Lambda$-linear chain maps of bidegree $(0, 0)$. Two morphisms $\Phi, \Psi\colon C \to C'$ are \emph{homotopic} if $\Phi - \Psi = [D, H]$ for some $\Lambda$-linear map $H$ of bidegree $(-1, 0)$. This is an equivalence relation compatible with composition, and the \emph{homotopy category} $\hDGMod_{\Lambda}(\mcC)$ has the same objects and the homotopy classes of morphisms. We write $\DGMod^b_{\Lambda}(\mcC)$ for the full subcategory of the bounded curved $\Lambda$-modules, and $\hDGMod^b_{\Lambda}(\mcC)$ for its homotopy category. We omit $\mcC$ from the notation when it is clear from the context.
\end{defn}

Hereafter, every curved dga $\Lambda$ will satisfy the assumption of the following lemma, and the consequence will be used without mentioning it.

\begin{lem}
\label{lem:base-commute}
    Let $\Lambda$ be a curved dga that is a bigraded $B$-algebra with $B$-linear differential $d_\Lambda$. Then for any curved $\Lambda$-module $(C, D)$, $D$ commutes with every $b \in B$.
\end{lem}

\begin{proof}
    $[D, b] = d_\Lambda(b) = 0$, since $d_\Lambda$ is $B$-linear.
\end{proof}

We return to the linear dga $A$. By the assumption \eqref{cond:negative-generators}, every dual generator has positive homological degree. Together with the boundedness of $C$ this makes the direct sums below finite in each bidegree. The following notion of a \emph{formal tensor product} follows \cite[Definition 2.9]{GH:22}.

\begin{defn}
\label{def:formal-tensor}
    For a bounded sequence $C$ of objects in $\mcC$ with a $B$-action, the \emph{formal tensor product} of $C$ and $\kd{A}$, denoted $C \otimes_B \kd{A}$ or simply $C \kd{A}$, is
    \begin{equation}
    \label{eqn:formal-tensor}
        C \otimes_B \kd{A} := \bigoplus_J C\, \hat{\alpha}^J ,
    \end{equation}
    where $\hat{\alpha}^J$ runs over the monomial basis of $\kd{A}$ over $B$, and $C\, \hat{\alpha}^J$ denotes a copy of $C$ with bidegree shifted by $\deg_{tq}(\hat{\alpha}^J)$. Here $\kd{A}$ acts on $C \kd{A}$ from the \emph{right} by multiplying the coefficients,
    \[
        (c\, \hat{\alpha}^J)\, \hat{\alpha}^K := \epsilon_{J, K}\, c\, \hat{\alpha}^{J + K},
    \]
    where $\epsilon_{J, K} \in \{0, \pm 1\}$ is given by $\hat{\alpha}^J \hat{\alpha}^K = \epsilon_{J, K}\, \hat{\alpha}^{J + K}$ in $\kd{A}$. This yields a left action in the usual way,
    \begin{equation}
    \label{eqn:left-action}
        \zeta \cdot x := (-1)^{|x| |\zeta|}\, x\, \zeta
        \qquad (\zeta \in \kd{A},\ x \in C \kd{A}).
    \end{equation}
    Homogeneous $B$-linear maps $f$ on $C$ and $g$ on $\kd{A}$ give an operator
    \begin{equation}
    \label{eqn:koszul-rule}
        (f \otimes g)(c\, \hat{\alpha}^J) := (-1)^{|g| |c|}\, f(c)\, g(\hat{\alpha}^J)
    \end{equation}
    on $C \kd{A}$.
\end{defn}

\begin{prop}
\label{prop:strict-dual}
    Let $(A, d)$ be a linear dga over $B$, $\kd{A}$ its Koszul dual, and $\tau$ the canonical twisting cochain of \Cref{def:tau}. Let $(C, d_C)$ be a bounded $A$-module, and $C \kd{A}$ the formal tensor product of \Cref{def:formal-tensor}, on which $A$ acts on the first factor and $\kd{A}$ acts by \eqref{eqn:left-action}, so that $A \otimes_B \kd{A}$ acts on $C \kd{A}$ as
    \begin{equation}
    \label{eqn:tensor-action}
        (a \otimes \zeta) \cdot x := (-1)^{|x| |\zeta|}\, a\, x\, \zeta
        \qquad (x \in C \kd{A}) .
    \end{equation}
    Then $C \kd{A}$ equipped with differential
    \[
        D := d_C \otimes 1 + 1 \otimes d^! + \tau
    \]
    is a curved $A \otimes_B \kd{A}$-module with curvature $1 \otimes Z$.
\end{prop}

\begin{proof}
    That \eqref{eqn:tensor-action} is an action holds because $A$ acts only on the factor $C$ and $\kd{A}$ acts only on the factor $\kd{A}$, so the two actions commute. Write $D_0 := d_C \otimes 1 + 1 \otimes d^!$ for the operator on $C \kd{A}$, and note that
    \[
        [D_0, a] = d(a),
        \qquad
        [D_0, \zeta] = d^!(\zeta)
        \qquad (a \in A,\ \zeta \in \kd{A}) ,
    \]
    the first because $[d_C \otimes 1, a] = d(a)$ and $[1 \otimes d^!, a] = 0$, and similarly the second because $[d_C \otimes 1, \zeta] = 0$ and $[1 \otimes d^!, \zeta] = d^!(\zeta)$. Since $[D_0, -]$ is a derivation, we have $[D_0, x] = d_\otimes(x)$ for every $x \in A \otimes_B \kd{A}$ as actions on $C \kd{A}$. Since $A \otimes_B \kd{A}$ is graded-commutative, we have $[\tau, x] = 0$, and hence $[D, x] = d_\otimes(x)$. This is the first condition of \eqref{eqn:curved-dgmod} for the curved dga of \Cref{prop:tensor-curved}.

    For the second condition, expand
    \[
        D^2 = D_0^2 + [D_0, \tau] + \tau^2 .
    \]
    The first term vanishes as in \Cref{prop:tensor-curved}, and the other two give the action of $d_\otimes(\tau) + \tau^2 = 1 \otimes Z$ by \eqref{eqn:MC}.
\end{proof}

\begin{defn}
\label{def:kappa-C}
    For a bounded $A$-module $C$, we write $\kos(C) := (C \kd{A}, D)$, with $D$ as in \Cref{prop:strict-dual}, and call it the \emph{strict $\kos$-extension} of $C$.
\end{defn}

Hereafter, we drop the identity factors in $D$, writing $d$ for $d_C \otimes 1$ and $d^!$ for $1 \otimes d^!$. We also write $\del{i}$ for $1 \otimes \del{i}$, which is even and acts on $C \kd{A}$ as a derivation for the action of $\kd{A}$. \Cref{lem:partial,prop:dd-coords} hold on $C \kd{A}$.

\begin{cor}
\label{cor:strict-dual-functor}
    The mapping of \Cref{prop:strict-dual} gives a faithful functor
    \[
        \kos\colon \DGMod^b_{A} \longrightarrow \DGMod_{A \otimes_B \kd{A}},
        \qquad
        C \mapsto \kos(C),
        \qquad
        f \mapsto \kos(f),
    \]
    where $\kos(f) := f \otimes 1$.
\end{cor}

\begin{proof}
    Since $f$ is an $A$-linear chain map of bidegree $(0, 0)$, $f \otimes 1$ is $(A \otimes_B \kd{A})$-linear and commutes with each term of $D = d + d^! + \tau$. $\kos$ is faithful, since $f \otimes 1 = 0$ only if $f = 0$.
\end{proof}

\begin{ex}
\label{ex:kdC}
    Consider the linear dga $\mcA = \mcA^w_n$ and its Koszul dual $\kd{\mcA}$ from \Cref{ex:A,ex:A2,ex:A3}. Let $C$ be a bounded $\mcA$-module. The monomials of $\kd{\mcA}$ are $y^J$ and $y^J z$, so \Cref{def:formal-tensor} gives
    \[
        C \otimes_{\Bn} \kd{\mcA} = C[\bfy, z] = C[\bfy] \oplus C[\bfy]\, z
    \]
    where the second summand is a copy of $C[\bfy]$ with bidegree shifted by $(3, -4)$. The canonical twisting cochain is $\tau = \sum_i \xi_i \otimes y_i + u \otimes z$, which acts on $C[\bfy, z]$ as
    \[
        \tau = \sum_i \xi_i y_i + u z.
    \]
    Together with \eqref{eqn:dual-d-A}, the differential of \Cref{prop:strict-dual} is
    \[
        D = d + \sum_i \xi_i y_i + \Big( u + \sum_i (x_i + x'_{w(i)})\, \del{i} \Big) z = D_y + \sle\, z ,
    \]
    where
    \[
        D_y := d + \sum_i \xi_i y_i ,
        \qquad
        \sle := u + \sum_i (x_i + x'_{w(i)})\, \del{i} .
    \]
    By \Cref{prop:strict-dual}, $D^2 = Z$, and since $z^2 = 0$ and every operator occurring in $D_y$ and in $\sle$ commutes with $z$, we also have $D^2 = D_y^2 + [D_y, \sle]\, z$. Comparing the parts without and with $z$,
    \[
        D_y^2 = Z,
        \qquad
        [D_y, \sle] = 0.
    \]
    Thus, reducing $\kos(C) = (C[\bfy, z], D)$ modulo $z$ gives $y(C) := (C[\bfy], D_y)$, which is exactly the $y$-ification of \cite[Proposition 2.6]{Sano:26}, and $\sle$ is the associated \emph{$\sle$-operator} of \cite[Proposition 2.9]{Sano:26}. 
\end{ex}

\subsection{The category of \texorpdfstring{$\kos$}{kappa}-extensions}
\label{subsec:cat-kappa-ext}

Although $A$-modules can be extended to $(A \otimes_B \kd{A})$-modules by \Cref{cor:strict-dual-functor}, the target category is too rigid to allow the operations needed to prove the invariance of \Cref{thm:intro-invariance} and more generally of \Cref{thm:invariance-with-basepoints}. We therefore introduce $\DGMod^{\kos}_{\kd{A}}$, the \emph{category of $\kos$-extensions} over $\kd{A}$, which is a generalization of the \emph{category of $y$-ifications} in \cite[Definition 2.10]{GH:22}. In \Cref{subsubsec:relaxed}, we further introduce a relaxed category $\DGMod^{\kos}_{\kd{A}, \Lambda}$ whose morphisms are only required to be $\Lambda$-linear for a curved subalgebra $\Lambda \subset \kd{A}$. These categories are related by the following functors
\[
    \begin{tikzcd}
        \DGMod^b_{A} \arrow[r, "\kos"] & \DGMod^{\kos}_{\kd{A}} \arrow[r] \arrow[d, "\cap", phantom] & \DGMod^{\kos}_{\kd{A}, \Lambda} \arrow[d, "\cap", phantom] \\
        & \DGMod_{\kd{A}} \arrow[r] & \DGMod_{\Lambda} .
    \end{tikzcd}
\]

\subsubsection{\texorpdfstring{$\kos$}{kappa}-extensions}
\label{subsubsec:kappa-ext}

Let $C$ and $C'$ be bounded sequences of objects in $\mcC$ with a $B$-action, not necessarily $A$-modules, and consider their formal tensor products $C \kd{A}$ and $C' \kd{A}$ of \eqref{eqn:formal-tensor}. Each $\zeta \in \kd{A}$ acts on them from the left by \eqref{eqn:left-action}, and we denote this operator by the same letter $\zeta$.

A homogeneous $B$-linear map $\varphi\colon C \to C'$ extends to the operator $\varphi \otimes 1\colon C \kd{A} \to C' \kd{A}$ of the same bidegree, which we again denote by $\varphi$. It commutes with every $b \in B$, since $\varphi$ is $B$-linear, and with every $\zeta \in \kd{A}$, with $d^!$ and with every $\del{i}$, since these act on the other factor. We write $\varphi\, \hat{\alpha}^K := \varphi \circ \hat{\alpha}^K$ for the composite of an extended map and the action of a monomial, and more generally $\sum_J \varphi_J\, \hat{\alpha}^J$ for a sum of such composites.

\begin{defn}
\label{def:A-dual-linear}
    An operator $\Phi\colon C \kd{A} \to C' \kd{A}$ is \emph{$\kd{A}$-linear} if
    \[
        [\Phi, \zeta] = 0
        \qquad (\zeta \in \kd{A}).
    \]
\end{defn}

\begin{lem}
\label{lem:A-dual-linear-form}
    A homogeneous $B$-linear operator $\Phi\colon C \kd{A} \to C' \kd{A}$ is $\kd{A}$-linear if and only if $\Phi$ is written as
    \begin{equation}
    \label{eqn:Phi-form}
        \Phi = \sum_J \varphi_J\, \hat{\alpha}^J
    \end{equation}
    with $B$-linear maps $\varphi_J\colon C \to C'$ of bidegree $\deg_{tq}(\Phi) - \deg_{tq}(\hat{\alpha}^J)$. The family $(\varphi_J)$ is uniquely determined by $\Phi$, and all but finitely many $\varphi_J$ vanish.
\end{lem}

\begin{proof}
    An operator of the form \eqref{eqn:Phi-form} is clearly $\kd{A}$-linear. Conversely, an $\kd{A}$-linear $\Phi$ is determined by its restriction to the summand $C \hat{\alpha}^0$, because it super-commutes with multiplication by every monomial. That restriction has target in $\bigoplus_J C' \hat{\alpha}^J$, and its components determine the maps $\varphi_J$. The bidegrees follow from those of $\hat{\alpha}^J$. Finiteness holds because $C$ and $C'$ are bounded and every dual generator has positive homological degree.
\end{proof}

For an $\kd{A}$-linear $\Phi$ written as in \eqref{eqn:Phi-form}, we call $\varphi_0$ its \emph{constant term}, and say that $\Phi$ \emph{extends} a $B$-linear map $\varphi\colon C \to C'$ if $\varphi_0 = \varphi$. We say that $\Phi$ is \emph{constant over $\kd{A}$} if $\varphi_J = 0$ for every $J \neq 0$, that is if $\Phi$ is the extension $\varphi_0 \otimes 1$ of its constant term.
For two such $\kd{A}$-linear maps $\Phi = \sum_J \varphi_J\, \hat{\alpha}^J\colon C \kd{A} \to C' \kd{A}$ and $\Psi = \sum_K \psi_K\, \hat{\alpha}^K\colon C' \kd{A} \to C'' \kd{A}$, we have
\begin{equation}
\label{eqn:composition}
    \Psi \Phi = \sum_{J, K} (-1)^{|\hat{\alpha}^K| |\varphi_J|}\, \psi_K \varphi_J\, \hat{\alpha}^K \hat{\alpha}^J .
\end{equation}

Next, we impose $B$-linear differentials on $C, C'$, but still without assuming an $A$-action. Write $(\hat{\alpha}) := (\hat{\alpha}_1, \ldots, \hat{\alpha}_m)$ for the ideal of $\kd{A}$ generated by the dual generators. The following generalize the \emph{$y$-ifications} of \cite[Definition 2.10]{GH:22} and the \emph{extended $y$-ifications} of \cite[Definition 6.8]{GHM:24}. 

\begin{defn}
\label{def:kappa-extension}
    Let $(C, d)$ be a bounded complex in $\mcC$ with a $B$-action and $B$-linear differential $d$. A \emph{$\kos$-extension} of $(C, d)$ over $\kd{A}$ is a pair $(C \kd{A}, D)$ with $D$ an operator of bidegree $(1, 0)$ on $C \kd{A}$ making it a curved $\kd{A}$-module with curvature $D^2 = Z$, and satisfying
    \begin{equation}
    \label{eqn:reduces-to-d}
        D \equiv d \pmod{(\hat{\alpha})} .
    \end{equation}
    Its \emph{structure maps} are the $B$-linear maps $m_J\colon C \to C$ of bidegree $(1, 0) - \deg_{tq}(\hat{\alpha}^J)$ obtained by writing
    \begin{equation}
    \label{eqn:structure-maps}
        D = d^! + M, \qquad M = \sum_J m_J\, \hat{\alpha}^J .
    \end{equation}
    The extension is \emph{strict} if $m_J = 0$ whenever $|J| \geq 2$. In this case, we also say that $D$ is strict.
\end{defn}

The decomposition \eqref{eqn:structure-maps} is uniquely determined. Indeed $[d^!, \zeta] = d^!(\zeta)$ for $\zeta \in \kd{A}$, so the first condition of \eqref{eqn:curved-dgmod} says exactly that $M := D - d^!$ is $\kd{A}$-linear, and \Cref{lem:A-dual-linear-form} then gives $m_J$ uniquely. Since $d^!$ vanishes on $C \hat{\alpha}^0$ and every $m_J \hat{\alpha}^J$ with $J \neq 0$ maps $C \kd{A}$ into $(\hat{\alpha})\, C \kd{A}$, the operator $D$ induces $m_0$ on the quotient $C \kd{A}/(\hat{\alpha}) = C$. So \eqref{eqn:reduces-to-d} says exactly that $m_0 = d$. Putting $\delta := \sum_{J \neq 0} m_J\, \hat{\alpha}^J$, \eqref{eqn:structure-maps} becomes
\begin{equation}
\label{eqn:delta}
    D = d + d^! + \delta.
\end{equation}

For an $A$-module $C$, the curved $(A \otimes_B \kd{A})$-module $\kos(C)$, regarded as a curved $\kd{A}$-module, is a strict $\kos$-extension of $(C, d)$, with $m_0 = d$, $m_{e_i} = \alpha_i$ and other $m_J = 0$, giving $\delta = \sum_i \alpha_i \hat{\alpha}_i = \tau$. In \Cref{prop:strict-is-module}, we further show that this correspondence is bijective. 

\begin{prop}
\label{prop:structure-relations}
    Let $M$ be an $\kd{A}$-linear operator on $C \kd{A}$ of bidegree $(1, 0)$, with components $m_J$ as in \Cref{lem:A-dual-linear-form}. Then $D := d^! + M$ gives a $\kos$-extension of $(C, d)$ with curvature $Z$ if and only if $m_0 = d$ and
    \begin{equation}
    \label{eqn:master}
        \sum_J (-1)^{|m_J|}\, m_J\, d^!(\hat{\alpha}^J)
        \; + \;
        \sum_{J, K} (-1)^{|\hat{\alpha}^K| |m_J|}\, m_K m_J\, \hat{\alpha}^K \hat{\alpha}^J
        \; = \; Z .
    \end{equation}
    Written componentwise, \eqref{eqn:master} is equivalent to the following relations.
    \begin{enumerate}
        \item $m_0^2 = 0$.
        \item $[m_0, m_{e_i}] = c_i + \sum_j b_{ij}\, m_{e_j}$ for every $i$.
        \item For every $L$ with $|L| \geq 2$ and $\hat{\alpha}^L \neq 0$,
        \[
            \sum_J (-1)^{|m_J|}\, b^!_{J, L}\, m_J
            + \sum_{J + K = L} (-1)^{|\hat{\alpha}^K| |m_J|}\, \epsilon_{K, J}\, m_K m_J = 0 ,
        \]
        where $b^!_{J, L} \in B$ is given by $d^!(\hat{\alpha}^J) = \sum_L b^!_{J, L}\, \hat{\alpha}^L$.
    \end{enumerate}
\end{prop}

\begin{proof}
    By the paragraph after \Cref{def:kappa-extension}, $D$ gives a $\kos$-extension of $(C, d)$ if and only if $m_0 = d$ and $D^2 = Z$. So it suffices to show that $D^2$ equals the left-hand side of \eqref{eqn:master}. Expand $D^2 = (d^!)^2 + [d^!, M] + M^2$. Here $(d^!)^2 = 0$. The term $[d^!, M]$ is the first sum of \eqref{eqn:master}, since $[d^!, m_J\, \hat{\alpha}^J] = (-1)^{|m_J|} m_J\, d^!(\hat{\alpha}^J)$, and $M^2$ is the second sum by \eqref{eqn:composition}.

    For the latter claim, by the uniqueness in \Cref{lem:A-dual-linear-form}, \eqref{eqn:master} amounts to one relation for each monomial $\hat{\alpha}^L$. Since $d^!$ preserves the polynomial degree and $Z$ has polynomial degree $1$, the cases $|L| = 0$ and $|L| = 1$ give (1) and (2), using \eqref{eqn:dual-d} for the first sum.
\end{proof}

\begin{defn}
\label{def:kappa-category}
    We write $\DGMod^{\kos}_{\kd{A}}(\mcC)$ for the \emph{category of $\kos$-extensions over $\kd{A}$} in $\mcC$, the full subcategory of $\DGMod_{\kd{A}}(\mcC)$ spanned by the $\kos$-extensions $C \kd{A}$ over $\kd{A}$. The \emph{homotopy category} $\hDGMod^{\kos}_{\kd{A}}(\mcC)$ has the same objects and the homotopy classes of morphisms. As in \Cref{def:mod-category}, we omit $\mcC$ from the notation when it is clear from the context.
\end{defn}

That the homotopy category $\hDGMod^{\kos}_{\kd{A}}(\mcC)$ is well-defined is justified by the following. 

\begin{defn}
\label{def:hom-complex}
    For $\kos$-extensions $(C \kd{A}, D)$, $(C' \kd{A}, D')$ over $\kd{A}$, the \emph{Hom-complex} 
    \[
        \uHom_{\kd{A}}(C \kd{A}, C' \kd{A})
    \]
    is the bigraded $B$-module of the homogeneous $\kd{A}$-linear operators $\Phi\colon C \kd{A} \to C' \kd{A}$, graded by $\deg_{tq}(\Phi)$, equipped with the operator $\ad_D(\Phi) := [D, \Phi]$ of \eqref{eqn:partial}.
\end{defn}

\begin{prop}
\label{prop:hom-complex}
    $\uHom_{\kd{A}}(C \kd{A}, C' \kd{A})$ is indeed a complex with differential $\ad_D$ of bidegree $(1, 0)$.
\end{prop}

\begin{proof}
    We show that, for homogeneous $\kd{A}$-linear $\Phi$, the operator $\ad_D(\Phi)$ is again $\kd{A}$-linear, and that $\ad_D^2 = 0$. Since $[\Phi, \zeta] = 0$ for every $\zeta \in \kd{A}$, the graded Jacobi identity gives
    \[
        [[D, \Phi], \zeta] = \pm [\Phi, [D, \zeta]] = \pm [\Phi, d^!(\zeta)] = 0 ,
    \]
    using the first condition of \eqref{eqn:curved-dgmod}, so $\ad_D(\Phi)$ is again $\kd{A}$-linear. Moreover,
    \begin{align*}
        \ad_D^2(\Phi)
        &= D'(D' \Phi - (-1)^{|\Phi|} \Phi D) \\
        &\quad - (-1)^{|\Phi| + 1} (D' \Phi - (-1)^{|\Phi|} \Phi D) D \\
        &= D'^2 \Phi - \Phi D^2 \\
        &= Z \Phi - \Phi Z ,
    \end{align*}
    which vanishes because $Z$ is even and $\Phi$ is $\kd{A}$-linear.
\end{proof}

By \Cref{prop:hom-complex}, a morphism of $\DGMod^{\kos}_{\kd{A}}$ is a cycle of $\uHom_{\kd{A}}(C \kd{A}, C' \kd{A})$ in bidegree $(0, 0)$, and two morphisms are homotopic when their difference is a boundary. So the morphism set of $\hDGMod^{\kos}_{\kd{A}}$ from $C \kd{A}$ to $C' \kd{A}$ is the bidegree $(0, 0)$ part of the homology of $\uHom_{\kd{A}}(C \kd{A}, C' \kd{A})$.

\subsubsection{Strict \texorpdfstring{$\kos$}{kappa}-extensions}
\label{subsubsec:strict-kappa}

Consider the composite
\begin{equation}
\label{eqn:kappa-composite}
    \DGMod^b_{A} \xrightarrow{\ \kos\ } \DGMod_{A \otimes_B \kd{A}} \longrightarrow \DGMod_{\kd{A}},
\end{equation}
where the first is the functor of \Cref{cor:strict-dual-functor} and the second forgets the $A$-action.

\begin{prop}
\label{prop:strict-is-module}
    The composite \eqref{eqn:kappa-composite} gives a bijection from $A$-modules $(C, d)$ to the strict $\kos$-extensions $(C \kd{A}, D)$. Under this bijection, each $\alpha_i$ acts on $C$ as the structure map $m_{e_i}$.
\end{prop}

\begin{proof}
    It suffices to give an inverse of \eqref{eqn:kappa-composite} corestricted to the strict $\kos$-extensions. Let $D = d^! + M$ be the differential of a strict $\kos$-extension of $(C, d)$, so that $m_0 = d$ and $M = d + \sum_i m_{e_i}\, \hat{\alpha}_i$. We show that $\alpha_i \mapsto m_{e_i}$ defines an $A$-module structure on $(C, d)$.

    \Cref{prop:structure-relations}~(2) is exactly the formula \eqref{eqn:linear-d} for $d(\alpha_i)$, with $d$ replaced by $m_0$ and $\alpha_i, \alpha_j$ by $m_{e_i}$, $m_{e_j}$. Therefore, $d(\alpha_i)$ acts as $[d, \alpha_i]$. It remains to show that $m_{e_i}$ super-commute, and that $m_{e_i}^2 = 0$ for odd $\alpha_i$. Since $M$ is strict, the first sum of \eqref{eqn:master} runs only over $J = 0$ and $J = e_j$. So the first sum does not contribute to \Cref{prop:structure-relations}~(3) for $|L| = 2$. Taking $L = e_i + e_j$ and $L = 2 e_i$ there gives
    \[
        [m_{e_i}, m_{e_j}] = 0 \quad (i < j),
        \qquad
        m_{e_i}^2 = 0 \quad (\hat{\alpha}_i \text{ even}) .
    \]
    These are the relations of $A$, since $\hat{\alpha}_i$ is even exactly when $\alpha_i$ is odd.
\end{proof}

\begin{defn}
\label{def:kappa-str}
    We write $\DGMod^{\kos, \str}_{\kd{A}}$ for the full subcategory of $\DGMod^{\kos}_{\kd{A}}$ spanned by the strict $\kos$-extensions, and $\hDGMod^{\kos, \str}_{\kd{A}}$ for its homotopy category. We denote the composite \eqref{eqn:kappa-composite}, corestricted to $\DGMod^{\kos, \str}_{\kd{A}}$, again by $\kos\colon \DGMod^b_{A} \to \DGMod^{\kos, \str}_{\kd{A}}$.
\end{defn}

\begin{prop}
\label{prop:kappa-functor}
    The functor $\kos\colon \DGMod^b_{A} \to \DGMod^{\kos, \str}_{\kd{A}}$ is faithful and bijective on objects. Furthermore, it takes $A$-linear homotopies to $\kd{A}$-linear homotopies.
\end{prop}

\begin{proof}
    By \Cref{prop:strict-is-module}, $\kos$ is bijective on objects, and it is faithful since both functors of \eqref{eqn:kappa-composite} are. For an $A$-linear homotopy $h$, $[D, h \otimes 1] = [d, h] \otimes 1$ as in the proof of \Cref{cor:strict-dual-functor}.
\end{proof}

\begin{ex}
\label{ex:kdC-map}
    Retain notation from \Cref{ex:kdC}, and let $C, C'$ be $\mcA$-modules with the strict $\kos$-extensions $D = D_y + \sle\, z$ and $D' = D'_y + \sle'\, z$. By \Cref{lem:A-dual-linear-form}, a homogeneous $\kd{A}$-linear operator $\Phi\colon \kos(C) \to \kos(C')$ is written
    \[
        \Phi = F + \tilde{F} z, \qquad
        F = \sum_J f_J\, y^J, \qquad
        \tilde{F} = \sum_J \tilde{f}_J\, y^J,
    \]
    with $\Bn$-linear $f_J, \tilde{f}_J\colon C \to C'$. Expanding \eqref{eqn:partial}, the terms with $z^2$ vanish and
    \[
        [D, \Phi] = [D_y, F] + \big( [D_y, \tilde{F}] + (-1)^{|\Phi|} [\sle, F] \big) z ,
        \qquad [\sle, F] := \sle' F - F \sle .
    \]
    A morphism $\Phi$ has $|\Phi| = 0$, so $[D, \Phi] = 0$ reads
    \[
        [D_y, F] = 0, \qquad [D_y, \tilde{F}] + [\sle, F] = 0.
    \]
    A homotopy $H + \tilde{H} z$ has $|H| = |\tilde{H} z| = -1$, so $\Phi - \Psi = [D, H + \tilde{H} z]$ reads
    \[
        F - G = [D_y, H], \qquad \tilde{F} - \tilde{G} = [D_y, \tilde{H}] - [\sle, H]
    \]
    for $\Psi = G + \tilde{G} z$. These are exactly the conditions of \cite[Definitions 2.14 and 2.18]{Sano:26}, with $F = y(\{f_J\})$, $\tilde{F} = y(\{\tilde{f}_J\})$ and similarly for $H, \tilde{H}$. Therefore, the \emph{homotopy coherent $\mcA^w_n$-morphisms and homotopies} there are exactly the morphisms and homotopies between the strict $\kos$-extensions obtained from the $\mcA$-modules. 
\end{ex}

As \Cref{ex:kdC-map} shows for $A = \mcA$, instead of considering morphisms and homotopies between $A$-modules that are $A$-linear only up to coherent homotopies, here the functor $\kos$ extends $A$-modules to the Koszul dual side, so that morphisms and homotopies in the target category can carry the higher coherence data. This idea is suggested in \cite[Theorem 2.32 and Remark 2.15]{GHM:24}. 

\subsubsection{Relaxed morphisms}
\label{subsubsec:relaxed}

To motivate the definitions below, we first give an example from the previous paper.

\begin{ex}
\label{ex:base-rings}
    Consider a braid closure $\bbeta$ with $l$ components. The corresponding base ring $B$ and the central dga $\mcAb_l$ given in \cite[Definition 2.26]{Sano:26} are
    \[
        B = R_l := R[\bar{x}_1, \ldots, \bar{x}_l],
        \qquad
        \mcAb_l = R_l[\bar{\xi}_1, \ldots, \bar{\xi}_l, u].
    \]
    Its Koszul dual is
    \[
        \kd{\mcAb_l} = R_l[\bar{y}_1, \ldots, \bar{y}_l, z],
        \qquad
        Z = 0.
    \]
    The dot operators $\bar{x}_j$ on $[\bbeta]$ depend on the choice of the basepoints, and indeed they are invariant under the Markov move I only up to homotopy \cite[Proposition 3.27]{Sano:26}. Therefore, in order to state the invariance, we must consider morphisms that are linear only over the subalgebra
    \[
        \Lambda = R[z] \subset \kd{\mcAb_l},
    \]
    that is, chain maps of bidegree $(0, 0)$ that commute with $z$, but not necessarily with $\bar{x}_j$ and $\bar{y}_j$. The invariance of $y[\bbeta]$ in \cite[Theorem 3.21]{Sano:26} is stated in such a category. 
\end{ex}

We will encounter a similar situation when considering the invariance for tangles with closed components in \Cref{subsubsec:basepoints}. Here, we give the abstract setting to deal with such situations.

\begin{defn}
\label{def:curved-subalgebra}
    A \emph{curved subalgebra} of $\kd{A}$ is a graded $B$-subalgebra $\Lambda \subset \kd{A}$ such that
    \begin{equation}
    \label{eqn:curved-subalgebra}
        d^!(\Lambda) \subset \Lambda,
        \qquad
        Z \in \Lambda .
    \end{equation}
\end{defn}

In our setting, $\kd{A}$ is also a $\Bu$-algebra through the structure map $\Bu \to B$. A graded $\Bu$-subalgebra of $\kd{A}$ satisfying \eqref{eqn:curved-subalgebra} is called a \emph{curved subalgebra of $\kd{A}$ over $\Bu$}. Such a $\Lambda$ is itself a curved dga in the sense of \Cref{def:curved-dga}, with the restriction of $d^!$ and the same curvature. For instance, $\Lambda = R[z]$ in \Cref{ex:base-rings} is a curved subalgebra of $\kd{\mcAb_l}$ over $R$, since $d^!(z) = 0$ and $Z = 0$. The curved subalgebras of $\kd{A}$ over $\Bu$ have a largest member, $\kd{A}$ itself, and a smallest one, the $\Bu$-subalgebra $\Bu[Z]$ generated by the curvature $Z$. 

Hereafter, we fix a curved subalgebra $\Lambda$ of $\kd{A}$ over $\Bu$ and extend the definitions of \Cref{subsubsec:kappa-ext} in the obvious ways. An operator $\Phi\colon C \kd{A} \to C' \kd{A}$ is \emph{$\Lambda$-linear} if $[\Phi, \zeta] = 0$ for every $\zeta \in \Lambda$. The \emph{Hom-complex over $\Lambda$}, denoted $\uHom_{\Lambda}(C \kd{A}, C' \kd{A})$, is the bigraded $\Bu$-module of $\Lambda$-linear operators, with the differential $\ad_D$. As in the proof of \Cref{prop:hom-complex}, $\ad_D$ preserves $\Lambda$-linearity because $d^!(\Lambda) \subset \Lambda$, and $\ad_D^2 = 0$ because $Z \in \Lambda$. We see that $\uHom_{\kd{A}}(C \kd{A}, C' \kd{A})$ is a subcomplex of $\uHom_{\Lambda}(C \kd{A}, C' \kd{A})$.

\begin{defn}
\label{def:kappa-category-relaxed}
    We write $\DGMod^{\kos}_{\kd{A}, \Lambda}(\mcC)$ for the full subcategory of $\DGMod_{\Lambda}(\mcC)$ spanned by the $\kos$-extensions over $\kd{A}$, regarded as curved $\Lambda$-modules by restricting the action, and $\hDGMod^{\kos}_{\kd{A}, \Lambda}(\mcC)$ for its homotopy category.
\end{defn}

Thus $\DGMod^{\kos}_{\kd{A}, \Lambda}$ has the same objects as $\DGMod^{\kos}_{\kd{A}}$, and its morphisms are those of $\DGMod_{\Lambda}$, that is, the $\Lambda$-linear chain maps of bidegree $(0, 0)$. We call its morphisms \emph{relaxed over $\Lambda$}. Since every $\kd{A}$-linear operator is $\Lambda$-linear, the identity on objects gives a functor $\DGMod^{\kos}_{\kd{A}} \to \DGMod^{\kos}_{\kd{A}, \Lambda}$. Together with \Cref{prop:kappa-functor}, the categories of this subsection fit into the sequence of faithful functors
\[
    \begin{tikzcd}[column sep=small]
        \DGMod^b_{A} \arrow[r, "\kos"] & \DGMod^{\kos, \str}_{\kd{A}} \arrow[r, hook] & \DGMod^{\kos}_{\kd{A}} \arrow[r] & \DGMod^{\kos}_{\kd{A}, \Lambda} \arrow[r, hook] & \DGMod_{\Lambda}
    \end{tikzcd}
\]
and they descend to their homotopy categories. The homotopy category $\hDGMod^{\kos}_{\kd{A}, \Lambda}$ is where the invariance of the $\kos$-extended Khovanov complex is stated (\Cref{thm:invariance-with-basepoints}). 
\section{Lifting, transfer and induction}
\label{sec:lift-transfer-induction}

This section collects the three operations on $\DGMod^{\kos}_{\kd{A}}$ that are applied to Khovanov complexes in \Cref{sec:khovanov}. (1) \emph{Lifting} extends a chain map between the underlying complexes to a morphism of $\kos$-extensions, when the underlying complexes are \emph{$\End$-simple}. (2) \emph{Transfer} gives a $\kos$-extension of a strong deformation retract of the underlying complex, which is again a strong deformation retract. (3) \emph{Induction} gives $\kos$-extensions and morphisms between them from a morphism of dgas.

\subsection{Lifting along an \texorpdfstring{$\End$}{End}-simple object}
\label{subsec:end-simple}

For complexes $C, C'$ of $B$-modules write $\uHom_B(C, C')$ for the complex of all $B$-linear maps, not required to commute with the differentials, with the differential $\ad_d(f) := [d, f] = d' f - (-1)^{|f|} f d$. It is the quotient of the Hom-complex $\uHom_{\kd{A}}(C \kd{A}, C' \kd{A})$ modulo $(\hat{\alpha})$. We call $\uEnd_B(C) := \uHom_B(C, C)$ the \emph{$\End$-complex} of $C$. Its cohomology $H^*(\uEnd_B(C))$ is a graded ring under composition. Put
\[
    \hAnn_B(C) := \{ b \in B \mid b \cdot \id_C \htpy 0 \},
\]
an ideal of $B$, which we call the \emph{homotopy annihilator} of $C$. Then $b \mapsto b \cdot \id_C$ induces an injective ring map 
\[
    \iota_C\colon B / \hAnn_B(C) \hookrightarrow H^0(\uEnd_B(C)).
\]
Hereafter, we drop the subscripts and simply write $\hAnn(C)$ and $\iota$.

\begin{defn}
\label{def:end-simple}
    Let $C$ be a complex of $B$-modules. We say that $H^*(\uEnd_B(C))$ is \emph{concentrated in nonnegative degrees} if
    \begin{equation}
    \label{eqn:end-simple-vanishing}
        H^m(\uEnd_B(C)) = 0 \quad (m < 0).
    \end{equation}
    We say that it is \emph{concentrated in degree $0$} if the same condition holds for $m \neq 0$. If it is concentrated in degree $0$ and
    \begin{equation}
    \label{eqn:end-simple-H0}
        H^0(\uEnd_B(C)) \isom B / \hAnn(C)
    \end{equation}
    via $\iota$, then we say $C$ is \emph{$\End$-simple}.\footnote{%
        In \cite[Section 2]{Bon:90}, when $B$ is a field and $C$ is not null-homotopic, the condition that $C$ is $\End$-simple is called \emph{exceptional}.
    }
\end{defn}

The vanishing conditions of \eqref{eqn:end-simple-vanishing} say that every self chain map of $C$ of negative, respectively nonzero, degree is null-homotopic, and the condition \eqref{eqn:end-simple-H0} says that every self chain map of $C$ of degree $0$ is homotopic to $b \cdot \id_C$ for some $b \in B$.\footnote{%
    In \cite[Definition 2.23]{Sano:26}, the condition on $H^0$ asks instead that every self homotopy equivalence of degree $0$ be homotopic to $a \cdot \id$ for a unit $a \in B$, as a generalization of \cite[Definition 8.5]{Bar:05}. Neither condition implies the other in general, but if $R$ has no negative degrees, then \Cref{def:end-simple} implies that of \cite{Sano:26} for Khovanov complexes, as in \Cref{rem:local-invariance-unique}. We use the present form, since it describes the ring $H^0(\uEnd_B(C))$ itself, and holds over any $R$ for the diagrams in \Cref{cor:pairing-crossings-end-simple}.
}

\begin{prop}
\label{prop:end-simple-homotopy}
    Let $C$ and $C'$ be homotopy equivalent complexes of $B$-modules. Then $\hAnn(C) = \hAnn(C')$, and $\uEnd_B(C)$, $\uHom_B(C, C')$ and $\uEnd_B(C')$ are quasi-isomorphic. In particular, the conditions of \Cref{def:end-simple} depend only on the homotopy type of $C$.
\end{prop}

\begin{proof}
    Let $f\colon C \to C'$ be a homotopy equivalence with homotopy inverse $g$. Composing with $f$ and $g$ gives chain maps
    \[
    \begin{tikzcd}
        \uEnd_B(C)
            \arrow[r, "f_*", shift left]
        & \uHom_B(C, C')
            \arrow[l, "g_*", shift left]
            \arrow[r, "g^*", shift left]
        & \uEnd_B(C') ,
            \arrow[l, "f^*", shift left]
    \end{tikzcd}
    \]
    where $f_*(z) := f z$ and $f^*(z') := z' f$, and similarly for $g_*$, $g^*$. Each of them induces an isomorphism on cohomology. The composite $g^* f_*$ is $z \mapsto f z g$. It induces a ring isomorphism on cohomology, and sends $b \cdot \id_C$ to $f b g = b f g \htpy b \cdot \id_{C'}$ for $b \in B$, since $f$ is $B$-linear. Hence $\hAnn(C) = \hAnn(C')$, and the homomorphism $B / \hAnn(C) \to H^0(\uEnd_B(C))$ is an isomorphism if and only if so is the one for $C'$.
\end{proof}

To extend a $B$-linear chain map $f\colon C \to C'$ to a morphism $F = \sum_L f_L\, \hat{\alpha}^L$ of $\kos$-extensions, we construct the components $f_L$ inductively on $\deg_t(\hat{\alpha}^L)$ by an obstruction-theoretic argument, analogous to the one in \cite[Section 2.10]{GH:22} for $y$-ifications. 

For multi-exponents $J$ and $L$, we write $J \prec L$ if $\deg_t(\hat{\alpha}^J) < \deg_t(\hat{\alpha}^L)$. Let $(C \kd{A}, D)$ and $(C' \kd{A}, D')$ be $\kos$-extensions over $\kd{A}$. For an $\kd{A}$-linear operator $F = \sum_L f_L\, \hat{\alpha}^L$ from $C \kd{A}$ to $C' \kd{A}$, both $[D, F]$ and $[d, F]$ are $\kd{A}$-linear. We define $B$-linear operators $\vartheta_L(F)$ by
\[
    [D - d, F] = \sum_L \vartheta_L(F)\, \hat{\alpha}^L ,
\]
so that
\[
    [D, F] = \sum_L \big( [d, f_L] + \vartheta_L(F) \big)\, \hat{\alpha}^L .
\]
Clearly, $\vartheta_L(F)$ depends linearly on $F$.

\begin{lem}
\label{lem:lift-components}
    $\vartheta_L(F)$ depends only on the components $f_J$ with $J \prec L$.
\end{lem}

\begin{proof}
    Write $D = d + d^! + \delta$ and $D' = d' + d^! + \delta'$ as in \eqref{eqn:delta}. Then the Leibniz rule gives
    \[
        [D - d, F]
        = \sum_J (-1)^{|f_J|} f_J\, d^!(\hat{\alpha}^J)
        + [\delta, F] .
    \]
    The first term contributes to $\hat{\alpha}^L$ only if
    \[
        \deg_t(\hat{\alpha}^J) + 1 = \deg_t(\hat{\alpha}^L) ,
    \]
    since $d^!$ raises the $\deg_t$ of every monomial by one. By the composition formula \eqref{eqn:composition}, the last term is a sum of $\pm m'_K f_J\, \hat{\alpha}^K \hat{\alpha}^J$ and of $\pm f_J m_K\, \hat{\alpha}^J \hat{\alpha}^K$ with $K \neq 0$, which contribute to $\hat{\alpha}^L$ only if
    \[
        \deg_t(\hat{\alpha}^K) + \deg_t(\hat{\alpha}^J) = \deg_t(\hat{\alpha}^L) .
    \]
    Since $\deg_t(\hat{\alpha}^K) \geq 2$ for $K \neq 0$, in both cases $J \prec L$. Thus $\vartheta_L(F)$ depends only on the components $f_J$ with $J \prec L$.
\end{proof}

\begin{lem}
\label{lem:lift-cycle}
    If $[D, F] = 0$ and $f_J = 0$ for every $J \prec L$, then $[d, f_L] = 0$.
\end{lem}

\begin{proof}
    The component of $[D, F] = 0$ at $\hat{\alpha}^L$ gives $[d, f_L] = -\vartheta_L(F)$, and $\vartheta_L(F) = \vartheta_L(0) = 0$ by \Cref{lem:lift-components}.
\end{proof}

\begin{prop}
\label{prop:lift-end-simple}
    Let $C$ and $C'$ be $A$-modules whose underlying complexes are homotopy equivalent over $B$, and suppose that $H^*(\uEnd_B(C))$ is concentrated in nonnegative degrees. Then, for any $B$-linear chain map $f\colon C \to C'$, the following holds:
    \begin{enumerate}
        \item There is an extension $F\colon C \kd{A} \to C' \kd{A}$ of $f$ in $\DGMod^{\kos}_{\kd{A}}$, and it is unique up to homotopy.
        \item If $f$ and $f'$ are homotopic, then their extensions are homotopic.
        \item If $f$ is a homotopy equivalence, then $F$ is a homotopy equivalence.
    \end{enumerate}
\end{prop}

\begin{proof}
    An $\kd{A}$-linear operator $F = \sum_L f_L\, \hat{\alpha}^L$ satisfies $[D, F] = 0$ if and only if $[d, f_L] + \vartheta_L(F) = 0$ for every $L$. We construct such components $f_L$ with $f_0 = f$, by induction on $\deg_t(\hat{\alpha}^L)$. 
    
    Suppose that $f_J$ has been constructed for every $J \prec L$ and satisfies $[d, f_J] + \vartheta_J(F) = 0$. By \Cref{lem:lift-components}, these components determine $\vartheta_L(F)$. Put $F_{\prec L} := \sum_{J \prec L} f_J\, \hat{\alpha}^J$. Again by \Cref{lem:lift-components}, $\vartheta_J(F_{\prec L}) = \vartheta_J(F)$ for $J \prec L$ and for $J = L$. So the components of $[D, F_{\prec L}]$ at $\hat{\alpha}^J$ with $J \prec L$ vanish by the induction hypothesis, and its component at $\hat{\alpha}^L$ is $\vartheta_L(F)$, since there is no $\hat{\alpha}^L$ term in $F_{\prec L}$. We apply \Cref{lem:lift-cycle} to $[D, F_{\prec L}]$ in place of $F$, which is valid since $[D, [D, F_{\prec L}]] = 0$ by \Cref{prop:hom-complex}, and get $[d, \vartheta_L(F)] = 0$. Thus $\vartheta_L(F)$ is a cycle in $\uHom_B(C, C')$ of $\deg_t = 1 - \deg_t(\hat{\alpha}^L) \leq -1$. Hence it is a boundary by the assumption on $C$, and there is an $f_L$ with $[d, f_L] = -\vartheta_L(F)$. Since $C$ and $C'$ are bounded and $\deg_t(f_L) = -\deg_t(\hat{\alpha}^L)$, the induction stops after finitely many steps, and $F$ is a finite sum. This proves the existence of the extension $F$ in (1). 

    For (2), let $F$ and $F'$ be extensions of $f$ and $f'$, and let $h$ be a homotopy with $f - f' = [d, h]$. Then $\Phi := F - F' = \sum_L \varphi_L\, \hat{\alpha}^L$ is a cycle with $\varphi_0 = f - f'$, and the same induction, starting from $h_0 = h$, constructs a homotopy $H = \sum_L h_L\, \hat{\alpha}^L$ with $\Phi = [D, H]$. Indeed, if $[d, h_J] + \vartheta_J(H) = \varphi_J$ for every $J \prec L$, then with $H_{\prec L} := \sum_{J \prec L} h_J\, \hat{\alpha}^J$, the cycle $\Phi - [D, H_{\prec L}]$ has vanishing components at $\hat{\alpha}^J$ with $J \prec L$, and its component at $\hat{\alpha}^L$ is $\varphi_L - \vartheta_L(H)$. This is a cycle by \Cref{lem:lift-cycle}. Since $H$ has $\deg_t = -1$, it has $\deg_t = -\deg_t(\hat{\alpha}^L) \leq -2$, so the assumption applies again. The uniqueness in (1) is the case $f = f'$ of (2).

    For (3), extend a homotopy inverse $g$ of $f$ to $G$. Then $G F$ and the identity both extend $gf \htpy \id$, so they are homotopic by (2), and likewise for $F G$.
\end{proof}

In terms of cohomology, \Cref{prop:lift-end-simple} gives the following.

\begin{prop}
\label{prop:lift-cohomology}
    In the setting of \Cref{prop:lift-end-simple}, $H^*(\uHom_{\kd{A}}(C \kd{A}, C' \kd{A}))$ is concentrated in nonnegative degrees, and there is an isomorphism of graded $B$-modules
    \[
        H^0(\uHom_B(C, C')) \isom H^0(\uHom_{\kd{A}}(C \kd{A}, C' \kd{A}))
    \]
    given by $[f] \mapsto [F]$, where $F$ is an extension of $f$. Its inverse is induced by the reduction modulo $(\hat{\alpha})$. For $C = C'$, it is a graded ring isomorphism.
\end{prop}

\begin{proof}
    A cycle of negative degree is a boundary by the same induction as in the proof of (2) of \Cref{prop:lift-end-simple}, since the cycles to be killed then all have negative degree. The isomorphism restates (1) and (2) of \Cref{prop:lift-end-simple}, whose proofs work for maps of any quantum degree. The claim for $C = C'$ holds since the reduction preserves composition.
\end{proof}

\begin{cor}
\label{cor:lift-end-simple}
    In the setting of \Cref{prop:lift-end-simple}, suppose moreover that $C$ is $\End$-simple and $f$ is a homotopy equivalence, and let $F$ be an extension of $f$. Then $b \mapsto [b F]$ gives an isomorphism of graded $B$-modules
    \[
        B / \hAnn(C) \isom H^0(\uHom_{\kd{A}}(C \kd{A}, C' \kd{A})) .
    \]
    For $C = C'$ and $F = \id$, it is a graded ring isomorphism.
\end{cor}

\begin{proof}
    The map is the composite of $\iota$, the composition with $f$ (\Cref{prop:end-simple-homotopy}), and the isomorphism of \Cref{prop:lift-cohomology}. For $C = C'$ and $F = \id$, all three are ring isomorphisms.
\end{proof}

\begin{rem}
\label{rem:end-positive}
    Even if $C$ is $\End$-simple, $H^*(\uEnd_{\kd{A}}(C \kd{A}))$ may have nonzero components in positive degrees.
\end{rem}

\subsection{Transfer of \texorpdfstring{$\kos$}{kappa}-extensions}
\label{subsec:transfer}

Next, we consider transferring $\kos$-extensions along strong deformation retractions. First, let us recall the definition. 

\begin{defn}
\label{def:sdr}
    Let $(C, d)$ and $(E, d_E)$ be complexes in an additive category. We say that $E$ is a \emph{strong deformation retract} of $C$ with maps $(i, p, h)$ if $i\colon E \to C$ (the \emph{inclusion}) and $p\colon C \to E$ (the \emph{retraction}) are chain maps of degree $0$ and $h\colon C \to C$ is a homotopy of degree $-1$, such that
    \begin{equation}
    \label{eqn:sdr}
        p\, i = 1_E, \qquad i\, p - 1_C = [d, h],
    \end{equation}
    together with the \emph{side conditions}
    \begin{equation}
    \label{eqn:side}
        h^2 = 0, \qquad h\, i = 0, \qquad p\, h = 0 .
    \end{equation}
\end{defn}

Strong deformation retracts of curved complexes (\Cref{def:curved-complex}) are defined in the same way, and those of curved $\Lambda$-modules by requiring further that $i$, $p$ and $h$ are $\Lambda$-linear. We shall describe the maps of \Cref{def:sdr} as the following diagram:
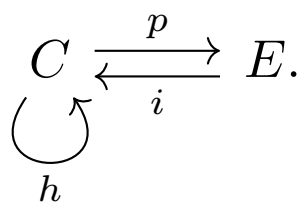
\[
    \begin{tikzcd}
    C
        \arrow[r, "p", shift left]
        \arrow["h"', loop, distance=2em, in=305, out=235] &
    E.
        \arrow[l, "i", shift left]
    \end{tikzcd}
\]

\subsubsection{The perturbation lemma}

First, we prove a curved version of the \emph{Perturbation Lemma} \cite[Section 2.4]{Cra:04}.\footnote{
    In \cite{Cra:04} the data $(i, p, h)$ is called a \emph{special deformation retract}.
}
The following argument holds over any graded additive category. 

\begin{defn}
\label{def:locally-nilpotent}
    An operator $\nu$ of degree $0$ on a graded object $C$ is \emph{locally nilpotent} if for every degree there is an $N \geq 0$ with $\nu^N = 0$ on the corresponding summand of $C$.
\end{defn}

\begin{lem}
\label{lem:nilpotent-inverse}
    Let $\nu$ be a locally nilpotent operator on $C$. Then $\sum_{k \geq 0} \nu^k$ is a finite sum on each summand of $C$, and it is a two-sided inverse of $1 - \nu$.
\end{lem}

\begin{proof}
    On a summand where $\nu^N = 0$ the series restricts to $\sum_{k < N} \nu^k$, and multiplying it by $1 - \nu$ on either side leaves the identity, the remaining terms cancelling in pairs.
\end{proof}

\begin{prop}
\label{prop:curved-pl}
    Let $E$ be a strong deformation retract of $C$ with maps $(i, p, h)$. Let $\delta$ be a map on $C$ of degree $1$ such that $\delta h$ is locally nilpotent, and suppose
    \begin{equation}
    \label{eqn:curved-perturbation}
        (d + \delta)^2 = Z
    \end{equation}
    for an even operator $Z$, defined on $C$ and on $E$, commuting with $d$, $\delta$, $h$, $i$ and $p$. Put
    \[
        \Delta := (1 - \delta h)^{-1} \delta,
    \]
    \[
        d^\delta_E := d_E + p \Delta i, \qquad
        i^\delta := i + h \Delta i, \qquad
        p^\delta := p + p \Delta h, \qquad
        h^\delta := h + h \Delta h .
    \]
    Then
    \[
        (d^\delta_E)^2 = Z ,
    \]
    and $(E, d^\delta_E)$ is a strong deformation retract of $(C, d + \delta)$ as curved complexes, with maps $(i^\delta, p^\delta, h^\delta)$.
\end{prop}

\begin{proof}
    We follow the argument of \cite[Section 2.4]{Cra:04} and indicate only what changes. There, $d$ is denoted $b$ and $\Delta$ is denoted $A$. Note that $h \delta$ is also locally nilpotent. The equations (3), (4) proved there:
    \begin{equation}
    \label{eqn:crainic-3}
        \delta h \Delta = \Delta h \delta = \Delta - \delta,
        \qquad
        (1 - \delta h)^{-1} = 1 + \Delta h,
        \qquad
        (1 - h \delta)^{-1} = 1 + h \Delta
    \end{equation}
    follow from the definition of $\Delta$ alone and do not use \eqref{eqn:curved-perturbation}. For equation (5), we have instead
    \begin{equation}
    \label{eqn:crainic-5}
    \begin{aligned}
        \Delta\, i p\, \Delta + d \Delta + \Delta d
        &= (1 - \delta h)^{-1} \big[ \delta^2 + \delta d + d \delta \big] (1 - h \delta)^{-1} \\
        &= (1 + \Delta h)\, Z\, (1 + h \Delta) \\
        &= (1 + \Delta h + h \Delta)\, Z .
    \end{aligned}
    \end{equation}
    Here, the second equality uses $\delta^2 + \delta d + d\delta = (d + \delta)^2 = Z$ together with \eqref{eqn:crainic-3}, and the third uses that $Z$ commutes with $h$ and $\Delta$, and $h^2 = 0$. In \cite{Cra:04} the right-hand side is $0$.

    In the proof of the Main Perturbation Lemma there are four verifications: (i) $(d^\delta_E)^2 = 0$, (ii) $i^\delta$ is a chain map, (iii) $p^\delta$ is a chain map, and (iv) $i^\delta p^\delta - 1 = [d + \delta, h^\delta]$, each of which substitutes $-(d \Delta + \Delta d)$ for $\Delta\, i p\, \Delta$ by equation (5). Here, by \eqref{eqn:crainic-5}, each substitution acquires one extra term coming from $(1 + \Delta h + h \Delta)\, Z$. In the order (i)--(iv), these terms are
    \begin{alignat*}{2}
        p\, (1 + \Delta h + h \Delta)\, i \cdot Z &= Z, &\qquad h\, (1 + \Delta h + h \Delta)\, i \cdot Z &= 0, \\
        p\, (1 + \Delta h + h \Delta)\, h \cdot Z &= 0, &\qquad h\, (1 + \Delta h + h \Delta)\, h \cdot Z &= 0
    \end{alignat*}
    by the side conditions \eqref{eqn:side}.
    Thus we have (i) $(d^\delta_E)^2 = Z$, (ii) $i^\delta$ is a chain map, (iii) $p^\delta$ is a chain map and (iv) $i^\delta p^\delta - 1 = [d + \delta, h^\delta]$.

    It remains to check $p^\delta i^\delta = 1$ and the side conditions for $(i^\delta, p^\delta, h^\delta)$. We have $p^\delta i^\delta = 1$ from the side conditions. For the side conditions, writing $h^\delta = h(1 + \Delta h) = (1 + h \Delta)h$ and using $(1 + \Delta h)h = h(1 + h \Delta) = h$, we get
    \[
        (h^\delta)^2 = h \cdot h (1 + \Delta h) = 0,
        \qquad
        h^\delta i^\delta = (1 + h \Delta) h i = 0,
        \qquad
        p^\delta h^\delta = p h (1 + \Delta h) = 0.
        \qedhere
    \]
\end{proof}

\subsubsection{Transfer along strong deformation retractions}

Now we return to the category $\mcC$, and fix a linear dga $A$ over $B$. We assume that $(C, d)$ is a bounded complex in $\mcC$ with a $B$-action and $B$-linear differential, as in \Cref{def:kappa-extension}, and is not assumed to be an $A$-module.
Let $A^!_0$ denote the dga obtained from $\kd{A}$ by setting the curvature to zero. It is indeed a dga, since $(d^!)^2 = [Z, \cdot\,] = 0$ in the graded-commutative algebra $\kd{A}$. Then $(C \kd{A}, d + d^!)$ is an $A^!_0$-module, since $(d + d^!)^2 = 0$ as in the proof of \Cref{prop:tensor-curved}. 

\begin{lem}
\label{lem:sdr-extends}
    Let $(E, d_E)$ be a strong deformation retract of $(C, d)$ in $\mcC$ with $B$-linear maps $(i, p, h)$. Extending these maps by the identity on $\kd{A}$ makes $(E \kd{A}, d_E + d^!)$ a strong deformation retract of $(C \kd{A}, d + d^!)$ as $A^!_0$-modules.
\end{lem}

\begin{proof}
    One sees from $(d_E + d^!)^2 = 0$ that $(E \kd{A}, d_E + d^!)$ is an $A^!_0$-module. The extension of $B$-linear maps is compatible with composition, so the identities \eqref{eqn:sdr} and \eqref{eqn:side} continue to hold once every map is extended. It remains to prove that these conditions hold after replacing $d$ by $d + d^!$. The operator $d^!$ super-commutes with every extended map, so $i$ and $p$ still commute with the differential and
    \[
        [d + d^!, h] = [d, h] = i p - 1 . \qedhere
    \]
\end{proof}

\begin{prop}
\label{prop:transfer}
    Let $(C \kd{A}, D)$ be a $\kos$-extension of $(C, d)$ with structure maps $m_J$, written as $D = d + d^! + \delta$ as in \eqref{eqn:delta}, and let $(E, d_E)$ be a strong deformation retract of $(C, d)$ with $B$-linear maps $(i, p, h)$. Put
    \[
        \Delta := (1 - \delta h)^{-1} \delta = \delta + \delta h \delta + \delta h \delta h \delta + \cdots .
    \]
    Then
    \[
        D_E := d_E + d^! + p \Delta i
    \]
    gives a $\kos$-extension of $(E, d_E)$, and $(E \kd{A}, D_E)$ is a strong deformation retract of $(C \kd{A}, D)$ with the $\kd{A}$-linear maps $(i^\delta, p^\delta, h^\delta)$ of \Cref{prop:curved-pl}.
\end{prop}

\begin{proof}
    We apply \Cref{prop:curved-pl} to the retract of \Cref{lem:sdr-extends} and the perturbation $\delta$, as in the diagram
    
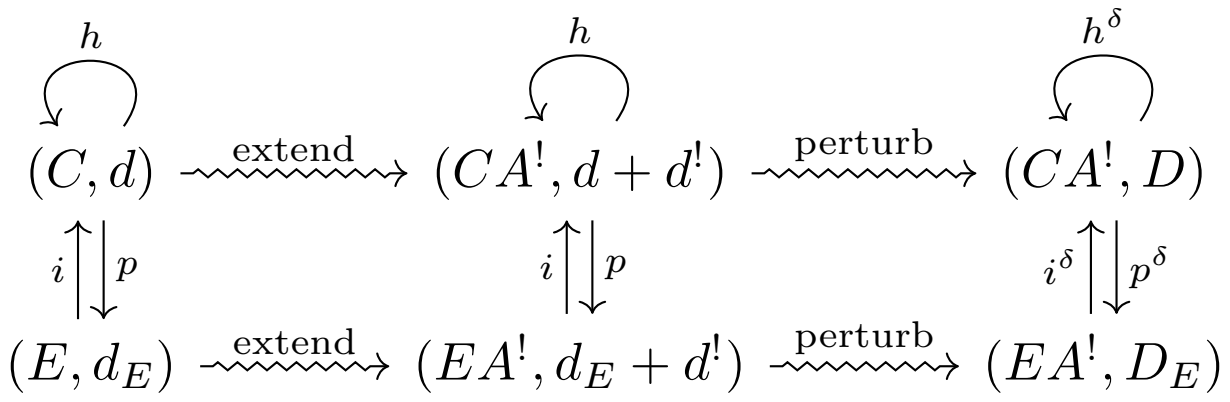
\[
        \begin{tikzcd}[column sep=large]
            (C, d) \arrow[r, rightsquigarrow, "\text{extend}"] \arrow[d, shift left, "p"] \arrow["h"', loop, distance=2em, in=125, out=55]
            & (C \kd{A}, d + d^!) \arrow[r, rightsquigarrow, "\text{perturb}"] \arrow[d, shift left, "p"] \arrow["h"', loop, distance=2em, in=125, out=55]
            & (C \kd{A}, D) \arrow[d, shift left, "p^\delta"] \arrow["h^\delta"', loop, distance=2em, in=125, out=55]
            \\
            (E, d_E) \arrow[r, rightsquigarrow, "\text{extend}"] \arrow[u, shift left, "i"]
            & (E \kd{A}, d_E + d^!) \arrow[r, rightsquigarrow, "\text{perturb}"] \arrow[u, shift left, "i"]
            & (E \kd{A}, D_E) \arrow[u, shift left, "i^\delta"]
        \end{tikzcd}
    \]
    where the columns are strong deformation retracts over $B$, over $A^!_0$ and over $\kd{A}$, respectively. 
    
    First, we show that the perturbation $\delta$ on $(C \kd{A}, d + d^!)$ satisfies the conditions of \Cref{prop:curved-pl}. The operator $\delta$ is $\kd{A}$-linear by \Cref{lem:A-dual-linear-form}. It raises the polynomial degree strictly while $h$ preserves it, so the operator $\delta h$ of bidegree $(0, 0)$ is locally nilpotent, since $C$ is bounded and every dual generator has positive $\deg_t$. By \eqref{eqn:delta}, we have $(d + d^! + \delta)^2 = D^2 = Z$. Finally $Z$ is multiplication by an even central element of $\kd{A}$, and $i$, $p$, $h$ and $\delta$ are all $\kd{A}$-linear, so $Z$ commutes with each of them. It also commutes with $d + d^!$, since $[d + d^!, Z] = d^!(Z) = 0$ by \Cref{prop:A-dual-curved}.

    So \Cref{prop:curved-pl} applies and gives $(D_E)^2 = Z$ together with the retract. That $D_E$ gives a $\kos$-extension also needs $D_E - d^! = d_E + p \Delta i$ to be $\kd{A}$-linear, which holds because $d_E$, $i$, $p$ are $\kd{A}$-linear, and $\Delta$ is built from $\delta$ and $h$ which are also $\kd{A}$-linear. The same argument shows that $i^\delta$, $p^\delta$ and $h^\delta$ are $\kd{A}$-linear. The structure map of $D_E$ at $\hat{\alpha}^0$ is $d_E$, since every term of $\Delta$ raises the polynomial degree. Hence $D_E \equiv d_E \pmod{(\hat{\alpha})}$, and $(E \kd{A}, D_E)$ is a $\kos$-extension of $(E, d_E)$.
\end{proof}

Following the notation of \cite[Section 2.6]{Sano:26}, given a strong deformation retract $E$ of $C$ with $B$-linear maps $(i, p, h)$, we write 
\[
    \varsigma(\varphi) := p\, \varphi\, i
\]
for any endomorphism $\varphi$ on $C$ and call it the \emph{transferred endomorphism} of $\varphi$ on $E$. As stated in \cite[Lemma 2.40]{Sano:26}, the transferred endomorphism is not multiplicative. Indeed, since $i p = 1 + [d, h]$, we have
\begin{equation}
\label{eqn:transfer-nonmult}
    \varsigma(\varphi)\, \varsigma(\psi) = \varsigma(\varphi \psi) + \varsigma(\varphi\, [d, h]\, \psi)
\end{equation}
for endomorphisms $\varphi, \psi$ of $C$. If further $\varphi$ and $\psi$ are chain maps, then the second term can be written as $(-1)^{|\varphi|} [d_E, \varsigma(\varphi h \psi)]$, so the two sides become homotopic.

The following proposition describes the structure maps of the transferred $\kos$-extension of \Cref{prop:transfer}. 

\begin{prop}
\label{prop:transferred-maps}
    Retain notation from \Cref{prop:transfer}. For $L \neq 0$, the structure map of $D_E$ at $\hat{\alpha}^L$ is
    \begin{equation}
    \label{eqn:transferred-maps}
        m'_L = \sum_{k \geq 1} \ \sum_{J_1 + \cdots + J_k = L} \epsilon_{J_1, \ldots, J_k}\, \varsigma\left( m_{J_k}\, h\, m_{J_{k - 1}} \cdots h\, m_{J_1} \right) ,
    \end{equation}
    the inner sum running over ordered decompositions of $L$ into nonzero multi-exponents, and $\epsilon_{J_1, \ldots, J_k} \in \{0, \pm 1\}$ is given by $\hat{\alpha}^{J_1} \cdots \hat{\alpha}^{J_k} = \epsilon_{J_1, \ldots, J_k}\, \hat{\alpha}^L$ in $\kd{A}$. In particular, the structure maps of polynomial degree $1$ and $2$ are
    \begin{equation}
    \label{eqn:transfer-low-order}
    \begin{alignedat}{2}
        m'_{e_i} &= \varsigma(m_{e_i}), \\
        m'_{e_i + e_j} &= \varsigma(m_{e_i + e_j}) + \varsigma(m_{e_j} h\, m_{e_i}) + (-1)^{|\hat{\alpha}_i| |\hat{\alpha}_j|}\, \varsigma(m_{e_i} h\, m_{e_j}) &\qquad& (i < j), \\
        m'_{2 e_i} &= \varsigma(m_{2 e_i}) + \varsigma(m_{e_i} h\, m_{e_i}) &\qquad& (\text{$\hat{\alpha}_i$ even}).
    \end{alignedat}
    \end{equation}
\end{prop}

\begin{proof}
    Expand $\Delta = \sum_{k \geq 1} (\delta h)^{k - 1} \delta$. Substituting $\delta = \sum_{J \neq 0} m_J\, \hat{\alpha}^J$ in the $k$-th summand turns $p\, (\delta h)^{k - 1} \delta\, i$ into the sum of
    \[
        p\big( m_{J_k} \hat{\alpha}^{J_k}\, h\, m_{J_{k - 1}} \hat{\alpha}^{J_{k - 1}} \cdots h\, m_{J_1} \hat{\alpha}^{J_1}\big) i
    \]
    over all $k$-tuples of nonzero multi-exponents. Moving $\hat{\alpha}^{J_r}$ to the right past $h\, m_{J_{r - 1}} \cdots h\, m_{J_1}\, i$ gives the sign $(-1)^{|\hat{\alpha}^{J_r}| (|\hat{\alpha}^{J_1}| + \cdots + |\hat{\alpha}^{J_{r - 1}}|)}$, since $|h| + |m_{J_s}| = -|\hat{\alpha}^{J_s}|$. The product of these signs over $r$ is the sign of reversing $\hat{\alpha}^{J_k} \cdots \hat{\alpha}^{J_1}$ into $\hat{\alpha}^{J_1} \cdots \hat{\alpha}^{J_k}$, so that
    \[
        p \Delta i = \sum_{k \geq 1} \ \sum_{J_1, \ldots, J_k \neq 0} \varsigma\left( m_{J_k}\, h\, m_{J_{k - 1}} \cdots h\, m_{J_1} \right) \hat{\alpha}^{J_1} \hat{\alpha}^{J_2} \cdots \hat{\alpha}^{J_k} .
    \]
    Since $D_E = d^! + d_E + p \Delta i$, taking the coefficient of $\hat{\alpha}^L$ gives \eqref{eqn:transferred-maps}. For the last claim, the only decomposition of $e_i$ is $(e_i)$. For $i < j$, the decompositions of $e_i + e_j$ are $(e_i + e_j)$, $(e_i, e_j)$ and $(e_j, e_i)$, with $\epsilon_{e_i, e_j} = 1$ and $\epsilon_{e_j, e_i} = (-1)^{|\hat{\alpha}_i| |\hat{\alpha}_j|}$. For even $\hat{\alpha}_i$, the decompositions of $2 e_i$ are $(2 e_i)$ and $(e_i, e_i)$, with $\epsilon_{e_i, e_i} = 1$. Thus the three identities of \eqref{eqn:transfer-low-order} hold.
\end{proof}

\begin{cor}
\label{cor:transfer-low-order}
    In the situation of \Cref{prop:transferred-maps}, suppose that $D$ is strict. Then for $L \neq 0$,
    \[
        m'_L = \sum_{e_{a_1} + \cdots + e_{a_k} = L} \epsilon_{e_{a_1}, \ldots, e_{a_k}}\, \varsigma\left( \alpha_{a_k}\, h\, \alpha_{a_{k - 1}} \cdots h\, \alpha_{a_1} \right),
    \]
    the sum running over the sequences $(a_1, \ldots, a_k)$ of indices with $e_{a_1} + \cdots + e_{a_k} = L$. In particular,
    \[
    \begin{alignedat}{2}
        m'_{e_i} &= \varsigma(\alpha_i), \\
        m'_{e_i + e_j} &= \varsigma(\alpha_j h\, \alpha_i) + (-1)^{|\hat{\alpha}_i| |\hat{\alpha}_j|}\, \varsigma(\alpha_i h\, \alpha_j) &\qquad& (i < j), \\
        m'_{2 e_i} &= \varsigma(\alpha_i h\, \alpha_i) &\qquad& (\text{$\hat{\alpha}_i$ even}).
    \end{alignedat}
    \]
\end{cor}

\begin{proof}
    Since $D$ is strict, $m_{e_a} = \alpha_a$ and $m_J = 0$ for $|J| \geq 2$, so only the decompositions of $L$ into parts $e_a$ contribute to \eqref{eqn:transferred-maps}. The last claim is \eqref{eqn:transfer-low-order} with these values.
\end{proof}

\begin{cor}
\label{cor:transfer-strict}
    Suppose $D$ is strict and $h$ commutes with every action of $A$. Then $(i^\delta, p^\delta, h^\delta) = (i, p, h)$, and $D_E$ is strict with $m'_{e_i} = \varsigma(\alpha_i)$. So $E$ is an $A$-module, and $(E \kd{A}, D_E)$ is a strong deformation retract of $(C \kd{A}, D)$ with $\kd{A}$-linear maps $(i, p, h)$.
\end{cor}

\begin{proof}
    Since $\delta = \sum_i \alpha_i \hat{\alpha}_i$ and $h$ is $\kd{A}$-linear, the hypothesis gives $[\delta, h] = 0$. Therefore, $(\delta h)^2 = 0$, $(1 - \delta h)^{-1} = 1 + \delta h$ and
    \[
        \Delta = (1 + \delta h)\, \delta = \delta + \delta h \delta = \delta - \delta^2 h .
    \]
    Moving each $h$ through $\delta$, every term of $p \Delta i$, $h \Delta i$, $p \Delta h$ and $h \Delta h$ other than $p \delta i$ contains $h i$, $p h$ or $h^2$, so it vanishes by the side conditions \eqref{eqn:side}. Thus $i^\delta = i$, $p^\delta = p$, $h^\delta = h$ and $D_E = d^! + d_E + p \delta i$, where $p \delta i = \sum_i \varsigma(\alpha_i)\, \hat{\alpha}_i$. Strictness makes $E$ an $A$-module by \Cref{prop:strict-is-module}.
\end{proof}

\begin{ex}
\label{ex:six-maps}
    In \cite[Section 2.6]{Sano:26}, we considered transferring an $\mcA$-action along a strong deformation retract of the underlying complex, by allowing the extended strong deformation retract to be homotopy coherently $\mcA$-linear. Let us review the construction within the current framework. 
    
    Take $A = \mcA$ of \Cref{ex:kdC} and the strict extension $\kos(C)$ of an $\mcA$-module $C$, so that $\delta = \sum_i \xi_i y_i + u z$. Let $(E, d_E)$ be a strong deformation retract of $(C, d)$ with $\Bn$-linear maps $(f, g, h)$, where $f$ is the inclusion and $g$ the retraction, following the notation of \cite{Sano:26}. If $h$ commutes with $\xi_i$ and $u$, then from \Cref{cor:transfer-strict}, $\varsigma(\xi_i)$ and $\varsigma(u)$ give a strict extension of $E$, which is a strong deformation retract of that of $C$ with $\kd{A}$-linear maps $(f, g, h)$, hence recovering \cite[Propositions 2.41 and 2.42]{Sano:26}.

    Suppose that this does not hold. Let $f^\delta, g^\delta, h^\delta$ be the perturbed maps of $f, g, h$ given in \Cref{prop:curved-pl}. Every term of $\Delta = \sum_{k \geq 0} (\delta h)^k \delta$ other than $\delta$ itself has polynomial degree at least two, so
    \[
        f^\delta = f + h \delta f + \cdots, \qquad g^\delta = g + g \delta h + \cdots, \qquad h^\delta = h + h \delta h + \cdots ,
    \]
    where $(\cdots)$ denotes the terms of polynomial degree at least two. Moving the dual variables to the right gives the components at $y_i$ and $z$. We have
    \[
        f^\delta = f + \sum_i (h \xi_i f)\, y_i + (h u f)\, z + \cdots,
        \qquad
        g^\delta = g +\sum_i (g \xi_i h)\, y_i - (g u h)\, z + \cdots,
    \]
    \[
        h^\delta = h + \sum_i (h \xi_i h)\, y_i - (h u h)\, z + \cdots .
    \]
    Reading off the components of $y_i$ and $z$, we obtain the six maps $f_i, f_u, g_i, g_u, h_i, h_u$ of \cite[Proposition 2.42]{Sano:26}. The relations of \cite[Proposition 2.41]{Sano:26} also follow from \Cref{prop:structure-relations} applied to the structure maps of \Cref{cor:transfer-low-order}.
\end{ex}

Three consequences are worth recording. (i) As \Cref{cor:transfer-low-order} shows, the extension $(E \kd{A}, D_E)$ is in general not strict even when the original one is, and the failure starts at polynomial degree $2$. (ii) Unlike \cite[Proposition 2.43]{Sano:26}, \Cref{prop:transfer} needs no assumption on the strong deformation retract for it to extend to a strong deformation retract of the $\kos$-extensions, since we allow $E \kd{A}$ to be non-strict. (iii) Since a strong deformation retract is a homotopy equivalence, so is its extension in \Cref{prop:transfer}.

\subsection{Induction}
\label{subsec:induction}

Finally, we consider how a morphism of dgas induces $\kos$-extensions and morphisms between them.

\subsubsection{Restriction of \texorpdfstring{$A$}{A}-modules}

Fix graded rings $B$, $\bar{B}$ and a map of graded rings $\fri\colon \bar{B} \to B$. For a $B$-module $A$, write $\fri^* A$ for $A$ regarded as a $\bar{B}$-module by $\bar{b} \cdot x := \fri(\bar{b})\, x$. Usually, $\fri$ is an inclusion, and $\fri^*$ is the restriction of scalars, so we omit $\fri^*$ from the notation when there is no risk of confusion.

Fix linear dgas $A = B[\alpha_1, \ldots, \alpha_m]$ over $B$ and $\bar{A} = \bar{B}[\bar{\alpha}_1, \ldots, \bar{\alpha}_{\bar{m}}]$ over $\bar{B}$. Write $d$ and $\bar{d}$ for the differentials of $A$ and $\bar{A}$, and $c_i, b_{ij}$ and $\bar{c}_i, \bar{b}_{ij}$ for their data as in \eqref{eqn:linear-d}. A \emph{morphism of dgas $\fra\colon \bar{A} \to A$ over $\fri$} is an algebra map of bidegree $(0, 0)$ commuting with the differentials, with $\fra(\bar{b} \cdot \bar{a}) = \fri(\bar{b})\, \fra(\bar{a})$ for $\bar{b} \in \bar{B}$ and $\bar{a} \in \bar{A}$. For an $A$-module $C$, write $\fra^* C$ for $C$ regarded as an $\bar{A}$-module by $\bar{a} \cdot x := \fra(\bar{a})\, x$. This gives a functor, called the \emph{restriction} along $\fra$,
\[
    \fra^*\colon \DGMod_{A} \longrightarrow \DGMod_{\bar{A}}
\]
contravariant in $\fra$. For $\bar{a} \in \bar{A}$, we write $\fra_*(\bar{a})$ for the action of $\fra(\bar{a})$ on $C$, that is, the action of $\bar{a}$ on $\fra^* C$, to distinguish it from the element $\fra(\bar{a}) \in A$. We write $\bar{\alpha}^\wedge_i$ for the dual generators of $\bar{A}^!$, and let $\bar{\tau} := \sum_i \bar{\alpha}_i \otimes \bar{\alpha}^\wedge_i \in \bar{A} \otimes_{\bar{B}} \kd{\bar{A}}$ for the canonical twisting cochain of $\bar{A}$.

\begin{prop}
\label{prop:restriction-dual}
    For a bounded $A$-module $C$, the strict $\kos$-extension of the $\bar{A}$-module $\fra^* C$ is
    \[
        \kos(\fra^* C) = (C \otimes_{\bar{B}} \kd{\bar{A}}, D_\fra),
        \qquad
        D_\fra = d + \bar{d}^{!} + \fra_*(\bar{\tau}).
    \]
\end{prop}

\begin{proof}
    By \Cref{prop:strict-dual} the differential is $d + \bar{d}^{!} + \bar{\tau}$, where $\bar{\tau}$ acts through the $(\bar{A} \otimes \bar{A}^!)$-action. Each $\bar{\alpha}_i$ acts as $\fra_*(\bar{\alpha}_i)$ on $\fra^* C$, so $\bar{\tau}$ acts as $\fra_*(\bar{\tau})$.
\end{proof}

We write $\kos_\fra(C) := \kos(\fra^* C)$ and call it the \emph{strict $\kos$-extension of $C$ along $\fra$}. From \Cref{prop:restriction-dual}, we have the $\kos$-extensions $\kos(C)$ of $C$ and $\kos_\fra(C)$ of $\fra^* C$. One may ask whether there is a functor that relates the two extensions, that is, a functor $\Ind_\fra$ making the square
\[
    \begin{tikzcd}[row sep=large, column sep=large]
        \DGMod^b_{A} \arrow[r, "\kos"] \arrow[d, "\fra^*"'] & \DGMod^{\kos, \str}_{\kd{A}} \arrow[d, dashed, "\Ind_\fra"] \\
        \DGMod^b_{\bar{A}} \arrow[r, "\kos"] & \DGMod^{\kos, \str}_{\kd{\bar{A}}}
    \end{tikzcd}
\]
commute. On objects, $\Ind_\fra$ is given by
\[
    \begin{tikzcd}
        (C \kd{A}, D) \arrow[r, mapsto, "\kos^{-1}"] & (C, d) \arrow[r, mapsto, "\kos_\fra"] & (C \kd{\bar{A}}, D_\fra),
    \end{tikzcd}
\]
where $C$ is regarded as an $A$-module by \Cref{prop:strict-is-module}, and $D_\fra$ is as in \Cref{prop:restriction-dual}. Thus the question is how to define $\Ind_\fra$ on morphisms.

We answer this below in two cases. (1) If $\fra$ is linear, the answer is yes, and $\Ind_\fra$ is even defined on $\kos$-extensions that are not strict (\Cref{prop:induction-functor}). (2) If every generator of $A$ and of $\bar{A}$ has homological degree $-1$ or $-2$, the answer is yes, but after passing to the homotopy categories (\Cref{thm:induction}).

\subsubsection{Induction along linear morphisms}

\begin{defn}
\label{def:linear-map}
    A morphism of dgas $\fra\colon \bar{A} \to A$ is \emph{linear} if
    \begin{equation}
    \label{eqn:fra-linear}
        \fra(\bar{\alpha}_i) = \sum_j p_{ij}\, \alpha_j
    \end{equation}
    for every $i$ with $p_{ij} \in B$. 
\end{defn}

The coefficient $p_{ij}$ has bidegree $\deg_{tq}(\bar{\alpha}_i) - \deg_{tq}(\alpha_j)$, so $p_{ij} = 0$ unless $|\bar{\alpha}_i| = |\alpha_j|$. Comparing the constant and the linear parts of $\fra(\bar{d}(\bar{\alpha}_i)) = d(\fra(\bar{\alpha}_i))$ gives
\begin{equation}
\label{eqn:fra-chain}
    \fri(\bar{c}) = p\, c, \qquad \fri(\bar{b})\, p = p\, b .
\end{equation}

\begin{defn}
\label{def:curved-morphism}
    A \emph{morphism of curved dgas} $(\Lambda, d_\Lambda, Z) \to (\Lambda', d_{\Lambda'}, Z')$ is an algebra map of bidegree $(0, 0)$ that commutes with the differentials and carries $Z$ to $Z'$.
\end{defn}

\begin{prop}
\label{prop:transpose}
    For a linear morphism $\fra$ of \Cref{def:linear-map}, consider the map of graded $B$-algebras
    \begin{equation}
    \label{eqn:fra-transpose}
        \fra^\trans\colon \kd{A} \to B \otimes_{\bar{B}} \kd{\bar{A}},
        \qquad
        \fra^\trans(\hat{\alpha}_j) := \sum_i p_{ij} \otimes \bar{\alpha}^\wedge_i .
    \end{equation}
    Then $\fra^\trans$ is a linear morphism of curved dgas. Here, $B \otimes_{\bar{B}} \kd{\bar{A}}$ is regarded as a curved dga with differential $\bar{d}^{!} = 1 \otimes \bar{d}^{!}$ and curvature $\bar{Z} = 1 \otimes \bar{Z}$.
\end{prop}

\begin{proof}
    First, the map $\fra^\trans$ is well defined. Indeed, $p_{ij} \neq 0$ forces $|\bar{\alpha}_i| = |\alpha_j|$, so the image of each $\hat{\alpha}_j$ is a combination of dual generators of the same parity as $\hat{\alpha}_j$, and the relations of $\kd{A}$ are preserved. It preserves bidegrees, since $\deg_{tq}(p_{ij}) + \deg_{tq}(\bar{\alpha}^\wedge_i) = \deg_{tq}(\hat{\alpha}_j)$. For the curvature,
    \[
        \fra^\trans(Z)
        = \sum_j c_j\, \fra^\trans(\hat{\alpha}_j)
        = \sum_i \Big( \sum_j p_{ij}\, c_j \Big) \otimes \bar{\alpha}^\wedge_i
        = \sum_i \fri(\bar{c}_i) \otimes \bar{\alpha}^\wedge_i
        = \bar{Z} ,
    \]
    the third equality being the first half of \eqref{eqn:fra-chain}.
    
    For the differentials, using the definition \eqref{eqn:dual-d} of $d^!$, \eqref{eqn:fra-transpose} and $|\bar{\alpha}_i| = |\alpha_j|$ whenever $p_{ij} \neq 0$,
    \[
        \begin{aligned}
            \bar{d}^{!}\big( \fra^\trans(\hat{\alpha}_j) \big)
                &= \sum_i p_{ij} \otimes \bar{d}^{!}(\bar{\alpha}^\wedge_i) \\
                &= \sum_{i, l} (-1)^{|\bar{\alpha}_i| + 1}\, p_{ij} \otimes \bar{b}_{li}\, \bar{\alpha}^\wedge_l \\
                &= (-1)^{|\alpha_j| + 1} \sum_l \big( \fri(\bar{b})\, p \big)_{lj} \otimes \bar{\alpha}^\wedge_l,
        \end{aligned}
        \qquad
        \begin{aligned}
            \fra^\trans\big( d^!(\hat{\alpha}_j) \big)
                &= (-1)^{|\alpha_j| + 1} \sum_k b_{kj}\, \fra^\trans(\hat{\alpha}_k) \\
                &= (-1)^{|\alpha_j| + 1} \sum_{k, l} b_{kj} (\, p_{lk} \otimes \bar{\alpha}^\wedge_l \,) \\
                &= (-1)^{|\alpha_j| + 1} \sum_l ( p\, b )_{lj} \otimes \bar{\alpha}^\wedge_l,
        \end{aligned}
    \]
    and the two agree by the second half of \eqref{eqn:fra-chain}. Both $\bar{d}^{!}\fra^\trans$ and $\fra^\trans d^!$ satisfy the same Leibniz rule relative to $\fra^\trans$ and vanish on $B$, so agreeing on the generators they agree on all of $\kd{A}$.
\end{proof}

The morphism $\fra^\trans$ of \Cref{prop:transpose} is called the \emph{transpose} of $\fra$. 

\begin{lem}
\label{lem:tau-dual}
    For a linear morphism $\fra$ of dgas, $\fra(\bar{\tau}) = \fra^\trans(\tau)$.
\end{lem}

\begin{proof}
    We have
    \[
        \fra^\trans(\tau)
        = \sum_{i, j} \alpha_j\, p_{ij} \otimes \bar{\alpha}^\wedge_i
        = \sum_i \Big( \sum_j p_{ij}\, \alpha_j \Big) \otimes \bar{\alpha}^\wedge_i
        = \fra(\bar{\tau}) ,
    \]
    the last equality being \eqref{eqn:fra-linear}.
\end{proof}

For a $B$-module $C$, $\fra^\trans$ induces
\[
    \fra^\trans_* \colon C \kd{A} \to C \kd{\bar{A}},
    \qquad
    \sum_J x_J\, \hat{\alpha}^J \mapsto \sum_J x_J\, \fra^\trans(\hat{\alpha}^J) ,
\]
using the identification $C \otimes_B (B \otimes_{\bar{B}} \kd{\bar{A}}) \cong C \otimes_{\bar{B}} \kd{\bar{A}}$, $c \otimes (b \otimes \zeta) \mapsto c b \otimes \zeta$. In particular, for $C = \uHom_B(C_1, C_2)$, we have $C \kd{A} \isom \uHom_{\kd{A}}(C_1 \kd{A}, C_2 \kd{A})$ by \Cref{lem:A-dual-linear-form}, and $\fra^\trans_*$ is the map
\[
    \fra^\trans_*\colon \uHom_{\kd{A}}(C_1 \kd{A}, C_2 \kd{A}) \to \uHom_{\kd{\bar{A}}}(C_1 \kd{\bar{A}}, C_2 \kd{\bar{A}}),
    \qquad
    \Phi = \sum_J \varphi_J\, \hat{\alpha}^J \mapsto \sum_J \varphi_J\, \fra^\trans(\hat{\alpha}^J) .
\]

\begin{prop}
\label{prop:induction-linear}
    Let $\fra\colon \bar{A} \to A$ be a linear morphism of dgas, and let $(C \kd{A}, D)$ be any $\kos$-extension of $(C, d)$ over $\kd{A}$, not necessarily strict, written as $D = d + d^! + \delta$ as in \eqref{eqn:delta}. Then
    \[
        C \kd{\bar{A}} := C \otimes_{\bar{B}} \kd{\bar{A}},\quad 
        D_\fra := d + \bar{d}^{!} + \fra^\trans_*(\delta)
    \]
    gives a $\kos$-extension $(C \kd{\bar{A}}, D_\fra)$ of $(C, d)$ over $\kd{\bar{A}}$. For strict $D$ it agrees with \Cref{prop:restriction-dual}.
\end{prop}

\begin{proof}
    Apply $\fra^\trans$ to the dual part of every term of \eqref{eqn:master}. It is an algebra map, so it respects the products $\hat{\alpha}^K \hat{\alpha}^J$. It commutes with the differentials and carries $Z$ to $\bar{Z}$ by \Cref{prop:transpose}. It preserves bidegrees, so every sign is unchanged. So the image of \eqref{eqn:master} is $D_\fra^2 = \bar{Z}$, and the constant term of $D_\fra$ is still $m_0 = d$. For a strict $D$, we have $\delta = \tau$, so $\fra^\trans_*(\delta) = \fra_*(\bar{\tau})$ by \Cref{lem:tau-dual}.
\end{proof}

\begin{prop}
\label{prop:transpose-chain}
    Let $\fra$ be linear, and let $(C_1 \kd{A}, D)$ and $(C_2 \kd{A}, D')$ be $\kos$-extensions over $\kd{A}$, with $D_\fra$ and $D'_\fra$ as in \Cref{prop:induction-linear}. Then $\fra^\trans_*$ is a chain map between the Hom-complexes, that is,
    \[
        [D_\fra, \fra^\trans_*(\Phi)] = \fra^\trans_*\big( [D, \Phi] \big)
    \]
    for every $\Phi \in \uHom_{\kd{A}}(C_1 \kd{A}, C_2 \kd{A})$, where the brackets are as in \eqref{eqn:partial}.
\end{prop}

\begin{proof}
    Apply $\fra^\trans$ to the dual part of every term of $[D, \Phi]$, written in components, as in the proof of \Cref{prop:induction-linear}. It respects the products \eqref{eqn:composition}, commutes with the differentials by \Cref{prop:transpose}, and preserves bidegrees, so the image of $[D, \Phi]$ is $[D_\fra, \fra^\trans_*(\Phi)]$.
\end{proof}

\begin{prop}
\label{prop:induction-functor}
    If $\fra$ is linear, then there is a functor
    \[
        \Ind_\fra\colon \DGMod^{\kos}_{\kd{A}} \longrightarrow \DGMod^{\kos}_{\kd{\bar{A}}}
    \]
    given by
    \[
        \Ind_\fra(C \kd{A}, D) := (C \kd{\bar{A}}, D_\fra),
        \qquad
        \Ind_\fra \Phi := \fra^\trans_*(\Phi),
    \]
    with $D_\fra$ as in \Cref{prop:induction-linear} and $\Phi$ an $\kd{A}$-linear operator. It carries homotopies to homotopies, hence descends to the homotopy categories. Moreover the diagram
    \[
        \begin{tikzcd}[row sep=large, column sep=large]
            \DGMod^b_{A} \arrow[r, "\kos"] \arrow[d, "\fra^*"']
            & \DGMod^{\kos, \str}_{\kd{A}} \arrow[r, hook] \arrow[d, "\Ind_\fra"]
            & \DGMod^{\kos}_{\kd{A}} \arrow[d, "\Ind_\fra"] \\
            \DGMod^b_{\bar{A}} \arrow[r, "\kos"]
            & \DGMod^{\kos, \str}_{\kd{\bar{A}}} \arrow[r, hook]
            & \DGMod^{\kos}_{\kd{\bar{A}}}
        \end{tikzcd}
    \]
    commutes. Here the arrows $\kos$ are those of \Cref{prop:kappa-functor}, the hooked arrows are the inclusions, the left vertical arrow is the restriction along $\fra$, and the middle one is the restriction of $\Ind_\fra$ to strict extensions.
\end{prop}

\begin{proof}
    By \Cref{prop:transpose-chain}, $\Ind_\fra$ carries chain maps to chain maps, and homotopies to homotopies. Functoriality is immediate from $\fra^\trans$ being an algebra map. By \Cref{prop:induction-linear}, $\Ind_\fra$ carries $\kos(C)$ to the strict extension $\kos_\fra(C) = \kos(\fra^* C)$, and the extension of an $A$-linear chain map to the extension of the same map, so the diagram commutes.
\end{proof}

\begin{ex}
\label{ex:induction-E}
    Dropping $u$ from the dga $\mcA$ of \Cref{ex:A} leaves the sub-dga
    \[
        \mcE(\mcA) := \Bn \otimes \Wedge(\xi_1, \ldots, \xi_n) ,
    \]
    with the same base and the same differential. It is a linear dga over $\Bn$ with $c_{\xi_i} = x_i - x'_{w(i)}$ and no linear coefficients, so $\kd{\mcE(\mcA)} = \Bn[\bfy]$ with vanishing differential and curvature $\sum_i (x_i - x'_{w(i)})\, y_i$.

    The inclusion $\fra\colon \mcE(\mcA) \hookrightarrow \mcA$ is linear over $\fri = \id$, its matrix $p$ being the identity on the $\xi_i$ and zero at $u$. So $\fra^\trans$ fixes each $y_i$ and sends $z$ to $0$, and hence $\Ind_\fra = (-) \bmod (z)$. For an $\mcA$-module $C$ it takes the differential $D = D_y + \sle\, z$ of \Cref{ex:kdC} to $D_\fra = D_y$. So induction along $\mcE(\mcA) \hookrightarrow \mcA$ passes from the extended $y$-ification $C \kd{\mcA}$ of $C$ to its $y$-ification $C[\bfy]$, forgetting the $\sle$-operator.
\end{ex}

\subsubsection{Induction along non-linear morphisms}
\label{subsubsec:induction-nonlinear}

Next, we consider induction along non-linear morphisms $\fra\colon \bar{A} \to A$, assuming that both $A$ and $\bar{A}$ satisfy the following \emph{strong degree condition}:
\begin{equation}
\label{cond:degrees}
    \text{Every generator has homological degree $-1$ or $-2$.}
\end{equation}
This condition forces $\fra$ to be at most quadratic in the generators. We state only the main result here. The construction and the proof are given in \Cref{sec:quadratic}.

\begin{thm}
\label{thm:induction}
    Let $\fra\colon \bar{A} \to A$ be a morphism of dgas over $\fri$, not necessarily linear, where $A$ and $\bar{A}$ satisfy \eqref{cond:degrees}. For bounded $A$-modules $C_1, C_2$, there is a map
    \[
        \Ind_\fra\colon \uHom_{\kd{A}}(\kos(C_1), \kos(C_2)) \longrightarrow \uHom_{\kd{\bar{A}}}(\kos_\fra(C_1), \kos_\fra(C_2)),
    \]
    with the following properties. Here, $D$ and $D_\fra$ denote the differentials of $\kos(C_a)$ and $\kos_\fra(C_a)$, $a = 1, 2$.
    \begin{enumerate}
        \item $\Ind_\fra$ is a chain map of bidegree $(0, 0)$ between the Hom-complexes, that is
        \[
            [D_\fra, \Ind_\fra \Phi] = \Ind_\fra\big( [D, \Phi] \big) ,
        \]
        and $\Ind_\fra \id = \id$. Moreover, $\Ind_\fra$ preserves constant terms. When $\fra$ is linear, $\Ind_\fra$ agrees with that of \Cref{prop:induction-functor}.

        \item For another $A$-module $C_3$ and chain maps $\Phi\colon \kos(C_1) \to \kos(C_2)$ and $\Psi\colon \kos(C_2) \to \kos(C_3)$, the difference $\Ind_\fra(\Psi \Phi) - (\Ind_\fra \Psi)(\Ind_\fra \Phi)$ is null-homotopic.

        \item The assignment $\kos(C) \mapsto \kos_\fra(C)$, $\Phi \mapsto \Ind_\fra \Phi$ induces a functor
        \[
            \Ind_\fra\colon \hDGMod^{\kos, \str}_{\kd{A}} \longrightarrow \hDGMod^{\kos, \str}_{\kd{\bar{A}}} ,
        \]
        and the square
        \[
            \begin{tikzcd}[row sep=large, column sep=large]
                \DGMod^b_{A} \arrow[r, "\kos"] \arrow[d, "\fra^*"'] & \hDGMod^{\kos, \str}_{\kd{A}} \arrow[d, "\Ind_\fra"] \\
                \DGMod^b_{\bar{A}} \arrow[r, "\kos"] & \hDGMod^{\kos, \str}_{\kd{\bar{A}}}
            \end{tikzcd}
        \]
        commutes, the horizontal arrows being $\kos$ followed by the quotient functors. For linear $\fra$, this functor is induced by that of \Cref{prop:induction-functor}.
    \end{enumerate}
\end{thm}

\begin{ex}
\label{ex:reduce-dga-digest}
    In \cite[Section 2.4]{Sano:26}, we defined the \emph{reduction functor} for central $\mcA$-modules by the restriction along a non-linear morphism of dgas, as an algebraic counterpart of the braid closure operation. It will be revisited in \Cref{ex:closure,ex:closure-kappa}, and the results of \cite[Proposition 2.37]{Sano:26} will be recovered in \Cref{ex:reduce-dga}. 
\end{ex}
\section{The \texorpdfstring{$\kos$}{kappa}-extended Khovanov complex}
\label{sec:khovanov}

\subsection{Setup}
\label{subsec:setup}

We assume that the reader is familiar with the construction of Khovanov homology and its equivariant versions for links and tangles, see \cite{Kho:00,Lee:05,Bar:05,Kho:06b,KR:22}. A detailed exposition along the lines of this paper is given in \cite[Section 2]{KS:25}. First, we briefly review the basic concepts, while enhancing them so that they are applicable to the general framework built in \Cref{sec:koszul}. 

The following assumptions hold for the remainder of this paper. Let $R$ be a commutative ring, graded by $\gr_q$ and concentrated in $\gr_t = 0$, together with a graded ring map $\ZZ[h, t] \to R$ where $\deg_q(h) = 2$ and $\deg_q(t) = 4$. We write $h$ and $t$ again for their images in $R$, and put 
\[
    \varpi(X) := X^2 - hX - t \in R[X].
\]
Let $A_\varpi := R[X]/(\varpi(X))$, where $\deg_q(X) = 2$. It is a Frobenius algebra over $R$ with the counit $\epsilon\colon A_\varpi \to R$ given by $\epsilon(1) = 0$ and $\epsilon(X) = 1$. The reader may take $R = \ZZ[h, t]$ itself, the base of the $U(2)$-equivariant theory of \cite{Kho:06b}. Most of the results remain valid without the degree assumptions on $h$ and $t$, for example for Lee's theory $(h, t) = (0, 1)$ \cite{Lee:05}. Then the bigrading collapses to the single grading $\gr_t$, possibly with a filtration induced by $\gr_q$.

Fix $n \geq 0$, and write $\bfx = (x_1, \ldots, x_n)$, $\bfx' = (x'_1, \ldots, x'_n)$ for two families of variables of bidegree $(0, 2)$. Put
\[
    R^e_n := R[\bfx, \bfx'],
    \qquad
    \Bn := R[\bfx] \otimes_{R[\bfx]^{\mfS_n}} R[\bfx'],
\]
where the symmetric group $\mfS_n$ acts by permuting the variables and the two factors are identified over the symmetric polynomials. Alternatively, $\Bn$ is the quotient of $R^e_n$ by the ideal generated by
\[
    e_j(\bfx) - e_j(\bfx'),\quad (j = 1, \ldots, n)
\]
where $e_j$ denotes the $j$-th elementary symmetric polynomial.

To distinguish objects and morphisms in different categories, we use the sans-serif letters $\sf{T}, \sf{S}$ for those in $\Cob(\sfB)$, and italic letters $T, S$ for those in $\Diag(\sfB)$. Following \cite{Bar:05}, we write $I_{\sf{T}}$ or $I_T$ for the identity cobordisms, or simply $I$ without the subscript.

\subsubsection{The category of boundary-colored dotted cobordisms}

We give an enrichment of the category of dotted cobordisms $\Cob(\sfB)$ introduced in \cite{Bar:05}, so that it becomes graded $\Bn$-linear.\footnote{%
    In \cite{Sano:26}, we only assumed that $\Cob(\sfB)$ is $\ZZ$-linear, which is standard in the literature. The actions of $x_i, x'_i$ on the formal Khovanov complex $[T]$ are given by the action of the dga $\mcA^w_{n, l}$, which has $x_i, x'_i$ among its generators over $R$. 
}
This requires an auxiliary datum on the boundary points $\sfB$.

\begin{defn}
\label{def:checkerboard}
    Let $\sfB \subset \partial D^2$ be a finite set of signed points, with negative points $P_1, \ldots, P_n$ and positive points $P'_1, \ldots, P'_n$. A \emph{checkerboard coloring} of $\partial D^2 \setminus \sfB$ assigns black or white to each of its connected components, so that the two components meeting at a point of $\sfB$ have opposite colors. Orient $\partial D^2$ counterclockwise, and for $p \in \sfB$ write $I^+(p)$ and $I^-(p)$ for the components lying ahead of and behind $p$, and $s(p) \in \{+, -\}$ for its sign. The \emph{associated $ab$-coloring} of $\sfB$ is the map $\theta\colon \sfB \to \{a, b\}$ given by
    \[
        \theta(p) := \begin{cases}
            a & \text{$I^{s(p)}(p)$ black,} \\
            b & \text{$I^{s(p)}(p)$ white.}
        \end{cases}
    \]
\end{defn}

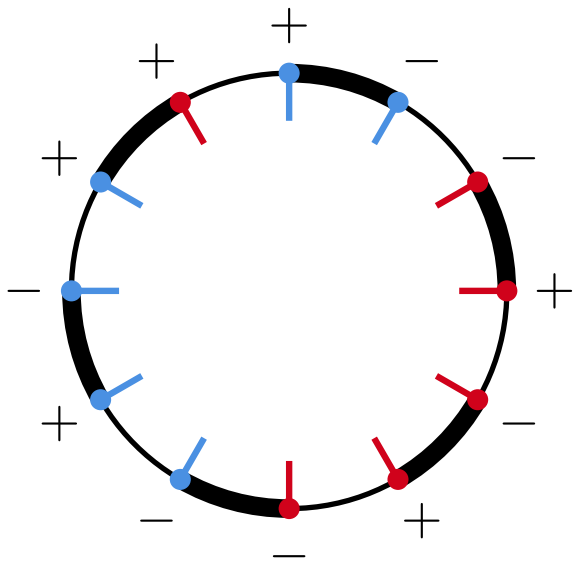
\begin{figure}[t]
    \centering
    \begin{tikzpicture}[scale=0.9]
    \def\R{1.6}
    \draw[line width=1pt] (0,0) circle (\R);
    \foreach \k in {0,2,...,10} {
        \draw[line width=3.5pt] ({30*\k}:\R) arc ({30*\k}:{30*\k+30}:\R);
    }
    \definecolor{cola}{RGB}{208,2,27}
    \definecolor{colb}{RGB}{74,144,226}
    \foreach \k/\c in {0/cola,1/cola,2/colb,3/colb,4/cola,5/colb,6/colb,7/colb,8/colb,9/cola,10/cola,11/cola} {
        \draw[\c, line width=1.2pt] ({30*\k}:\R) -- ({30*\k}:{\R-0.35});
        \fill[\c] ({30*\k}:\R) circle (2.2pt);
    }
    \foreach \k/\s in {0/+,1/-,2/-,3/+,4/+,5/+,6/-,7/+,8/-,9/-,10/+,11/-} {
        \node at ({30*\k}:{\R+0.35}) {$\s$};
    }
\end{tikzpicture}
    \caption{Signed points $\sfB$ for $n = 6$ with a checkerboard coloring of $\partial D^2 \setminus \sfB$. The black components are drawn thick. The associated $ab$-coloring $\theta$ is indicated by the colors of the points and the short segments pointing into the disk: red for $\theta(p) = a$ and blue for $\theta(p) = b$.}
    \label{fig:checkerboard}
\end{figure}

See \Cref{fig:checkerboard} for an example. For each $\sfB$, there are exactly two checkerboard colorings of $\partial D^2 \setminus \sfB$, including the case $\sfB = \emptyset$, each obtained from the other by exchanging black and white. Hereafter we fix $\sfB$ together with a checkerboard coloring of $\partial D^2 \setminus \sfB$, and the associated $ab$-coloring of $\sfB$. 

Let $\Cob(\sfB)$ denote the category of dotted cobordisms over $R$, whose objects are the crossingless unoriented tangle diagrams $\sf{T}$ in $D^2$ with $\partial \sf{T} = \sfB$, the signs on $\sfB$ being ignored, and whose morphisms are the $R$-linear combinations of dotted cobordisms $\sf{S} \colon \sf{T} \to \sf{T}'$ in $D^2 \times I$, with boundary $\partial \sf{S} = \sf{T} \times \{0\} \cup \sfB \times I \cup \sf{T}' \times \{1\}$, modulo boundary-fixing isotopy and the local relations (see \cite[Section 3.1.1]{Sano:26}). We additionally impose\footnote{%
    The Khovanov TQFT $\mcF_\varpi$ (see \Cref{subsubsec:bracket}) maps these dotted surfaces to $h, t \in R$, and hence we impose the relation in advance. Over $R = \ZZ[h, t]$, this does not lose any information, since $\mcF_\varpi = \Hom_{\Cob(\emptyset)}(\emptyset, -)$ is the tautological functor, and $\mcF_\varpi(\emptyset) = \End_{\Cob(\emptyset)}(\emptyset)$ is freely generated by the two dotted surfaces and is isomorphic to $R$ as graded rings. 
}
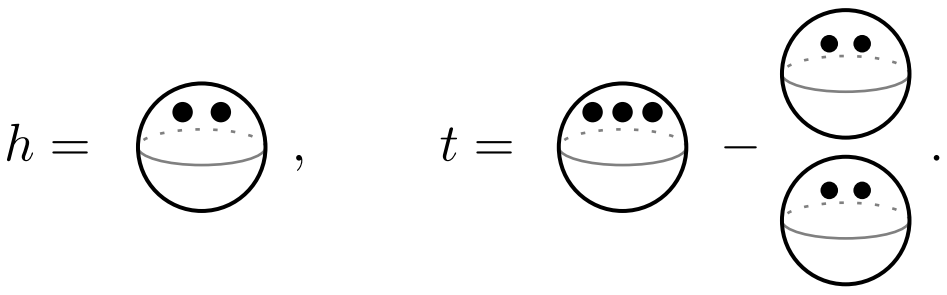
\begin{center}
    \begin{tikzpicture}[x=12pt, y=12pt, line width=0.75pt,
        sphere/.pic={
            \draw[black!50, line width=0.5pt] (-1, 0) arc[start angle=180, end angle=360, x radius=1, y radius=0.28];
            \draw[black!50, line width=0.5pt, dash pattern=on 0.84pt off 2.51pt] (1, 0) arc[start angle=0, end angle=180, x radius=1, y radius=0.28];
            \draw (0, 0) circle (1);
        }]
    \node[anchor=base east] at (-1.2, -0.21) {$h = {}$};
    \pic at (0, 0) {sphere};
    \foreach \x in {-0.3, 0.3} {
        \fill (\x, 0.55) circle (0.16);
    }
    \node[anchor=base west] at (1.1, -0.21) {$,$};
    \node[anchor=base east] at (5.45, -0.21) {$t = {}$};
    \begin{scope}[shift={(6.6, 0)}]
        \pic {sphere};
        \foreach \x in {-0.47, 0, 0.47} {
            \fill (\x, 0.55) circle (0.16);
        }
    \end{scope}
    \node[anchor=base] at (8.45, -0.21) {$-$};
    \foreach \y in {1.15, -1.15} {
        \begin{scope}[shift={(10.1, \y)}, scale=0.86]
            \pic {sphere};
            \foreach \x in {-0.3, 0.3} {
                \fill (\x, 0.55) circle (0.16);
            }
        \end{scope}
    }
    \node[anchor=base west] at (11.1, -0.21) {$.$};
\end{tikzpicture}
\end{center}
Then a dot, represented by $X$, has $\deg_q = 2$ and satisfies $\varpi(X) = 0$ by the neck-cutting relation. Hereafter, we extend $\Cob(\sfB)$ by taking its additive closure, and denote it by the same symbol. 

For $\sf{T} \in \Cob(\sfB)$ and a point $p \in \sf{T}$, let $X_p \in \End(\sf{T})$ denote the cobordism made of the identity cobordism $I_\sf{T} = \sf{T} \times I$ with a dot placed on the component that contains $p$. For a dotted cobordism $\sf{S}\colon \sf{T} \to \sf{T'}$ and points $p \in \sf{T}$ and $p' \in \sf{T}'$, we write $\sf{S} X_p := \sf{S} \circ X_p$ and $X_{p'} \sf{S} := X_{p'} \circ \sf{S}$. For $p \in \sfB$, we have $\sf{S} X_p = X_p \sf{S}$, since the dot can be slid along the side $\{p\} \times I \subset \partial \sf{S}$. Using the $ab$-coloring $\theta$ on $\sfB$, for each $p \in \sfB$, define the \emph{dot operator} at $p$ by
\begin{equation}
\label{eqn:x-p}
    x_p := \begin{cases}
        X_p & \theta(p) = a, \\
        h - X_p & \theta(p) = b
    \end{cases}
\end{equation}
which has bidegree $(0, 2)$ and satisfies $\sf{S} x_p = x_p \sf{S}$. Note that $\varpi(x_p) = 0$ holds, independently of $\theta(p)$. Writing $x_i := x_{P_i}$ and $x'_i := x_{P'_i}$, this gives every $\Hom$-set of $\Cob(\sfB)$ an $R^e_n$-action, which is compatible with the composition. Thus $\Cob(\sfB)$ becomes graded $R^e_n$-linear. 

\begin{prop}
\label{prop:cob-Bn-linear}
    $e_j(\bfx) = e_j(\bfx')$ holds on every morphism of $\Cob(\sfB)$ for $j = 1, \ldots, n$. So the $R^e_n$-action factors through $\Bn$, and $\Cob(\sfB)$ is graded $\Bn$-linear.
\end{prop}

\begin{proof}
    The case $\sfB = \emptyset$ is trivial, so we assume $\sfB \neq \emptyset$ and hence $n > 0$. It suffices to prove that the identity holds on $\End(\sf{T})$ of an object $\sf{T}$. The proof is essentially the same as the proofs of \cite[Proposition 3.7, Lemma 3.8]{Sano:26}. Let $\sf{T}$ be an object of $\Cob(\sfB)$ and $\gamma$ an arc of it, with endpoints $p, q$. Since $\sf{T}$ is crossingless, the points of $\sfB$ are joined by disjoint arcs, so those lying strictly between $p$ and $q$ on either side are paired among themselves and are even in number. The components of $\partial D^2 \setminus \sfB$ alternate in color, so $I^+(p)$ and $I^+(q)$ have opposite colors, and likewise $I^-(p)$ and $I^-(q)$. By \Cref{def:checkerboard} this says that $p$ and $q$ have (i) the same color when their signs differ, and (ii) opposite colors when their signs agree. 
    
    This is the conclusion of \cite[Lemma 3.8]{Sano:26}, and the proof of \cite[Proposition 3.7]{Sano:26} uses nothing else. Therefore, the proof applies verbatim, showing that 
    \[
        \prod_{i = 1}^n (Z - x_i) = \prod_{i = 1}^n (Z - x'_i)
    \]
    holds in $\End(\sf{T})[Z]$. Expanding this gives the desired identities. 
\end{proof}

Thus $\Cob(\sfB)$ is a graded $B_n$-linear category with the action described above. The general framework of \Cref{sec:koszul} will be applied with $\Bu = B_n$ and $\mcC = \Cob(\sfB)$ as the graded $\Bu$-linear category.

\subsubsection{The category of colored tangle diagrams}

\begin{figure}[t]
    \centering
    \begin{subfigure}[t]{.3\textwidth}
        \centering
        \begin{tikzpicture}[x=16pt, y=16pt, line width=1.5pt, >={Stealth[length=5pt, width=5pt, inset=1.5pt]}]
    \draw[->] (-1, -1) -- (1, 1);
    \draw[->] (1, -1) -- (-1, 1);
    \node[anchor=north east, inner sep=1pt] at (-1, -1) {$p_1(c)$};
    \node[anchor=north west, inner sep=1pt] at (1, -1) {$p_2(c)$};
    \node[anchor=south east, inner sep=1pt] at (-1, 1) {$p'_1(c)$};
    \node[anchor=south west, inner sep=1pt] at (1, 1) {$p'_2(c)$};
\end{tikzpicture}
        \caption{}
        \label{fig:crossing-endpoints}
    \end{subfigure}
    \begin{subfigure}[t]{.3\textwidth}
        \centering
        \begin{tikzpicture}[x=16pt, y=16pt, line width=1.5pt, >={Stealth[length=5pt, width=5pt, inset=1.5pt]}]
    \definecolor{cola}{RGB}{208,2,27}
    \definecolor{colb}{RGB}{74,144,226}
    \draw[->, cola] (-1, -1) -- (0, 0) -- (-1, 1);
    \draw[->, colb] (1, -1) -- (0, 0) -- (1, 1);
    \node[anchor=north east, inner sep=1pt] at (-1, -1) {$p_1(c)$};
    \node[anchor=north west, inner sep=1pt] at (1, -1) {$p_2(c)$};
    \node[anchor=south east, inner sep=1pt] at (-1, 1) {$p'_1(c)$};
    \node[anchor=south west, inner sep=1pt] at (1, 1) {$p'_2(c)$};
\end{tikzpicture}
        \caption{}
        \label{fig:crossing-admissible}
    \end{subfigure}
    \caption{Endpoints of a crossing $c$ and an admissible coloring.}
\end{figure}
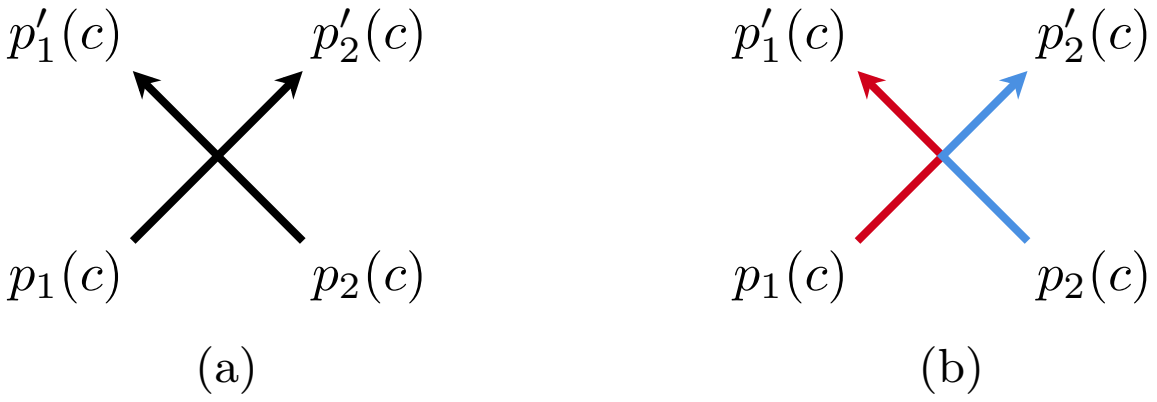

Let $\Diag(\sfB)$ denote the \emph{category of oriented tangle diagrams}. Its objects are oriented tangle diagrams $T$ in $D^2$ with $\partial T = \sfB$, respecting the signs of $\sfB$, so that each open strand of $T$ runs from a negative point to a positive point. Its morphisms are oriented movies fixing $\sfB$, that is, finite sequences of planar isotopies, Reidemeister moves and orientation-preserving Morse moves. Hereafter, all tangle diagrams and movies are assumed to be oriented, and hence we omit the adjective. 

Let $T \in \Diag(\sfB)$. For each crossing $c$ of $T$, let $p_1(c), p_2(c)$ denote the two incoming points around $c$, and $p'_1(c), p'_2(c)$ the two outgoing ones, as in \Cref{fig:crossing-endpoints}. Recall from \cite[Section 3.2]{Sano:26} that an \emph{$ab$-coloring} $\theta$ of $T$ assigns $a$ or $b$ to each edge of the underlying $4$-valent graph of $T$. For a regular point $p$ of $T$, we write $\theta(p)$ for the color of the edge containing $p$. The coloring is \emph{admissible} if
\[
    \theta(p_1(c)) = \theta(p'_1(c)) \neq \theta(p_2(c)) = \theta(p'_2(c))
\]
at every crossing $c$, as in \Cref{fig:crossing-admissible}. An admissible coloring of $T$ always exists by the argument of \cite[Section 3.2]{Sano:26}, which we recall here. Let $T_0$ denote the orientation-preserving resolution of $T$. A \emph{checkerboard coloring} of $D^2 \setminus T_0$ assigns black or white to each of its connected components, so that the two components meeting along an arc (open or closed) of $T_0$ have opposite colors. Given such a checkerboard coloring, a component of $T_0$ is colored $a$ if the region to its left is black, and $b$ otherwise. Identifying the edges of $T$ with parts of the components of $T_0$, this gives an admissible coloring of $T$. We call this the \emph{admissible coloring induced from the checkerboard coloring}. 

\begin{figure}[t]
    \centering
    \begin{subfigure}[t]{.3\textwidth}
        \centering
        \begin{tikzpicture}[scale=0.9, >=Stealth]
    \definecolor{cola}{RGB}{208,2,27}
    \fill[black!25] (0,0) rectangle (1.3,1.4);
    \draw[line width=1pt] (-1.3,0) -- (1.3,0);
    \draw[line width=3.5pt] (0,0) -- (1.3,0);
    \draw[->, line width=1.5pt, cola] (0,1.4) -- (0,0);
    \node[below] at (0,-0.1) {$+$};
\end{tikzpicture}
        \caption{}
        \label{fig:theta-positive}
    \end{subfigure}
    \begin{subfigure}[t]{.3\textwidth}
        \centering
        \begin{tikzpicture}[scale=0.9, >=Stealth]
    \definecolor{colb}{RGB}{74,144,226}
    \fill[black!25] (0,0) rectangle (1.3,1.4);
    \draw[line width=1pt] (-1.3,0) -- (1.3,0);
    \draw[line width=3.5pt] (0,0) -- (1.3,0);
    \draw[->, line width=1.5pt, colb] (0,0) -- (0,1.4);
    \node[below] at (0,-0.1) {$-$};
\end{tikzpicture}
        \caption{}
        \label{fig:theta-negative}
    \end{subfigure}
    \caption{The strand of $T_0$ at a positive point (a) and at a negative point (b), with $\partial D^2$ running to the right, $D^2$ above it, and $I^+(p)$ black in both. The shading is the region of $D^2 \setminus T_0$ over $I^+(p)$, black by the extended coloring. It lies to the left of the strand in (a) and to its right in (b), so $\theta(p) = a$ in (a) and $\theta(p) = b$ in (b).}
    \label{fig:theta}
\end{figure}
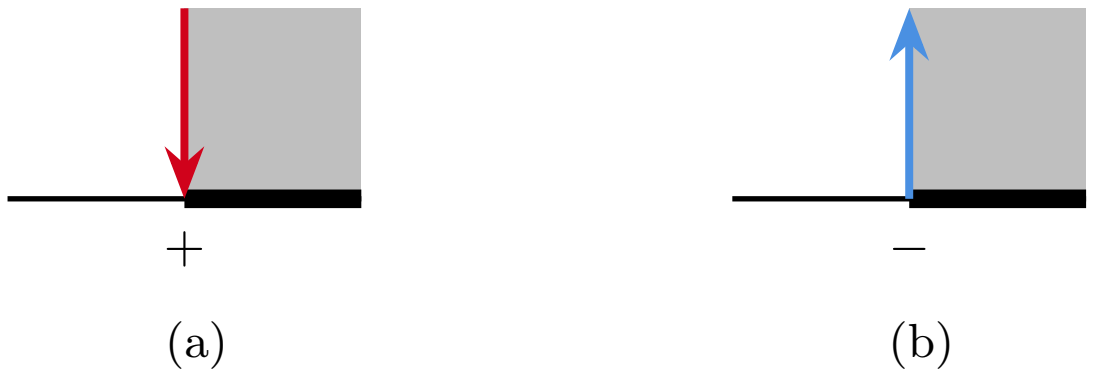

\begin{lem}
\label{lem:coloring-exists}
    For a tangle diagram $T$, the checkerboard coloring of $\partial D^2 \setminus \sfB$ extends uniquely to a checkerboard coloring of $D^2 \setminus T_0$, and the induced $ab$-coloring of $T$ restricts to the associated $ab$-coloring on $\sfB$.
\end{lem}

\begin{proof}
    There are exactly two checkerboard colorings of $D^2 \setminus T_0$, each obtained from the other by exchanging black and white. Restricting a checkerboard coloring of $D^2 \setminus T_0$ to $\partial D^2 \setminus \sfB$ gives a checkerboard coloring there, so there is exactly one that extends the given one on $\partial D^2 \setminus \sfB$. For $p \in \sfB$, the strand of $T_0$ at $p$ is outgoing when $p$ is positive and incoming when $p$ is negative, so in both cases the region to its left is the one containing $I^{s(p)}(p)$, as in \Cref{fig:theta}. Thus the rule agrees with \Cref{def:checkerboard}.
\end{proof}

By \Cref{lem:coloring-exists}, the checkerboard coloring of $\partial D^2 \setminus \sfB$ gives each $T \in \Diag(\sfB)$ an admissible $ab$-coloring, the one induced by the unique extension, which restricts to the associated $ab$-coloring on $\sfB$. We call it the \emph{associated $ab$-coloring} on $T$. Hereafter every $T \in \Diag(\sfB)$ is assumed to carry it, denoted again by $\theta$. 

\subsubsection{Enriching the formal Khovanov bracket functor}
\label{subsubsec:bracket}

Let $\Kob(\sfB) := \Kom^b(\Cob(\sfB))$ denote the category of bounded complexes in $\Cob(\sfB)$. For a tangle diagram $T \in \Diag(\sfB)$, the \emph{formal Khovanov bracket} $[T]$ is obtained by the standard construction of the Khovanov complex via the cube of resolutions, but in the category $\Kob(\sfB)$. This further extends to a functor $[\cdot]\colon \Diag(\sfB) \to \Kob(\sfB)$. \cite[Theorem 1]{Bar:05} states that the chain homotopy type of $[T]$ is an invariant of the tangle, and \cite[Theorems 4 and 5]{Bar:05} state that for a movie $S\colon T \to T'$, the induced map $[S]\colon [T] \to [T']$ is invariant up to sign and homotopy under the movie moves of Carter and Saito \cite{CS:93}. Thus $[\cdot]$ gives an invariant of tangles and of tangle cobordisms. 

When $\sfB = \emptyset$, the category $\Cob(\emptyset)$ is symmetric monoidal under disjoint union $\sqcup$ and unit $\emptyset$. We consider the \emph{Khovanov TQFT}
\[
    \mcF_\varpi\colon (\Cob(\emptyset), \sqcup) \to (\Mod_{R}, \otimes_R)
\]
associated to the Frobenius algebra $A_\varpi$, that is, the $R$-linear symmetric monoidal functor given by
\[
    \mcF_\varpi(\emptyset) = R,\qquad
    \mcF_\varpi(\bigcirc) = q^{-1} A_\varpi,
\]
and the correspondence on the morphisms given by the operations of $A_\varpi$. Applying $\mcF_\varpi$ termwise extends it to a functor 
\[
    \mcF_\varpi \colon \Kob(\emptyset) \to \Kom(\Mod_{R})
\]
and the composition of functors
\[
\begin{tikzcd}
    \Diag(\sfB) \arrow[r, "{[\cdot]}"] & \Kob(\sfB) \arrow[r, "\mcF_\varpi", "\text{when $\sfB = \emptyset$}"', dotted] &[4em] \Kom(\Mod_{R}) \arrow[r, "H"] & {\Mod_{R}}
\end{tikzcd}
\]
recovers the construction of ordinary Khovanov homology. For $L \in \Diag(\emptyset)$, we denote $\CKh_\varpi(L; R) := \mcF_\varpi([L])$ and $\Kh_\varpi(L; R) := H(\CKh_\varpi(L; R))$. When $h = t = 0$, we write $\CKh(L; R)$ and $\Kh(L; R)$ instead. The same convention applies to the variants below, and we omit $R$ when it is clear from the context. From the above decomposition, the invariance and functoriality of Khovanov homology are established before applying the TQFT $\mcF_\varpi$.

Now, we enrich the formal bracket functor $[\cdot]$. Morphisms of $\Kob(\sfB)$ are matrices with entries in $\Cob(\sfB)$, and hence admit a $B_n$-action compatible with the composition by applying the action entry-wise. This makes $\Kob(\sfB)$ graded $B_n$-linear. For any regular point $p \in T$, a chain endomorphism $X_p$ is defined on the formal Khovanov complex $[T] \in \Kob(\sfB)$, by applying $X_p$ vertex-wise. Using the associated $ab$-coloring of $T$, the \emph{dot operator} $x_p$ is an endomorphism of $[T]$ of bidegree $(0, 2)$ defined by the same formula as \eqref{eqn:x-p},
\begin{equation}
\label{eqn:x-p-tangle}
    x_p := \begin{cases}
        X_p & \theta(p) = a, \\
        h - X_p & \theta(p) = b.
    \end{cases}
\end{equation}
For $p \in \sfB$ it is the action of $x_p \in B_n$, since the associated coloring restricts to $\theta$ on $\sfB$ by \Cref{lem:coloring-exists}. Hereafter, we regard $[\cdot]$ as a functor to the graded $B_n$-linear category $\Kob(\sfB)$. 

\subsubsection{Horizontal composition of colored tangle diagrams}
\label{subsubsec:horizontal}

Let $\sfD$ be a $2$-input planar arc diagram supported on $D^2$, with outer boundary points $\sfB$. Its input disks are $D_1, D_2 \subset D^2$, and it consists of arcs in $E := D^2 \setminus \operatorname{Int}(D_1 \cup D_2)$, open or closed, oriented so that they respect the signs of the boundary. See \Cref{fig:planar-diagram} for an example. Let $\Arc(\sfD)$ denote the set of arcs of $\sfD$. For $a = 1, 2$, write $\sfB_a \subset \partial D_a$ for the inner boundaries, with $|\sfB_a| = 2 n_a$. A \emph{checkerboard coloring} of $E \setminus \sfD$ is defined similarly.

\begin{figure}[t]
    \centering
    \begin{tikzpicture}[x=7pt, y=7pt, line width=0.75pt, >={Stealth[length=5pt, width=4pt, inset=1.2pt]},
        mid arrow/.style={postaction={decorate}, decoration={markings, mark=at position 0.5 with {\arrow{>}}}},
        sign/.style={font=\tiny, scale=0.75, text=black!55, inner sep=0pt}]
    \draw[dash pattern=on 4.5pt off 4.5pt, fill=black!6] (0, 0) circle (6);
    \draw[dash pattern=on 4.5pt off 4.5pt, fill=white] (-2.7, 0) circle (1.75);
    \draw[dash pattern=on 4.5pt off 4.5pt, fill=white] (2.5, 0) circle (1.4);
    \node[font=\scriptsize] at (-2.7, 0) {$D_1$};
    \node[font=\scriptsize] at (2.62, 0) {$D_2$};
    \foreach \n/\a/\s in {o1/110/+, o2/70/+, o3/0/-, o4/-50/-, o5/-130/+, o6/180/-} {
        \coordinate (\n) at (\a:6);
        \node[sign] at (\a:6.75) {$\s$};
    }
    \foreach \n/\a/\s in {p1/130/+, p2/50/+, p3/-50/-, p4/-130/-} {
        \coordinate (\n) at ([shift={(-2.7, 0)}] \a:1.75);
        \node[sign] at ([shift={(-2.7, 0)}] \a:1.1) {$\s$};
    }
    \foreach \n/\a/\s in {q1/120/-, q2/-120/+} {
        \coordinate (\n) at ([shift={(2.5, 0)}] \a:1.4);
        \node[sign] at ([shift={(2.5, 0)}] \a:0.85) {$\s$};
    }
    \draw[mid arrow] (p2) to[out=50, in=120] (q1);
    \draw[mid arrow] (q2) to[out=-120, in=-50] (p3);
    \draw[mid arrow] (p1) to[out=130, in=-70] (o1);
    \draw[mid arrow] (o3) to[out=130, in=-65] (o2);
    \draw[mid arrow] (o4) to[out=140, in=40, looseness=0.7] (o5);
    \draw[mid arrow] (o6) to[out=0, in=-130] (p4);
    \draw (0.3, 4.1) circle (0.85);
    \path[decorate, decoration={markings, mark=at position 0.5 with {\arrow[xshift=2.5pt]{>}}}] (1.3, 4.95) -- (-0.7, 4.95);
    \foreach \p in {o1, o2, o3, o4, o5, o6, p1, p2, p3, p4, q1, q2} {
        \fill (\p) circle (1.8pt);
    }
\end{tikzpicture}
    \caption{A $2$-input planar arc diagram $\sfD$.}
    \label{fig:planar-diagram}
    \vspace{2em}
    \begin{tikzpicture}[line width=0.75pt,
    every node/.style = {inner sep = 1pt},
    dot/.style = {circle, fill, inner sep = 1.3pt},
]
\fill[black!12]
    (-1.2, 0)
    arc[start angle = 0,   end angle =  70, radius = 1.2]
    -- (1.990, 1.128)
    arc[start angle = 110, end angle = 180, radius = 1.2]
    -- cycle;

\draw[line width=1.6pt] (-1.2, 0) arc[start angle = 0, end angle =  70, radius = 1.2];
\draw             (-1.2, 0) arc[start angle = 0, end angle = -70, radius = 1.2];
\draw[->]         (-1.272, 0.410) arc[start angle = 20, end angle = 42, radius = 1.2];

\draw[line width=1.6pt] (1.2, 0) arc[start angle = 180, end angle = 110, radius = 1.2];
\draw             (1.2, 0) arc[start angle = 180, end angle = 250, radius = 1.2];
\draw[->]         (1.218, -0.208) arc[start angle = 190, end angle = 214, radius = 1.2];

\draw[->] (-1.2, 0) -- (0.15, 0);
\draw     (-1.2, 0) -- (1.2, 0);

\node[dot] at (-1.2, 0) {};
\node[dot] at ( 1.2, 0) {};
\node at (-1.05, -0.32) {$p$};
\node at ( 1.05, -0.32) {$q$};

\node at (-1.75, 0) {$D_1$};
\node at ( 1.75, 0) {$D_2$};
\end{tikzpicture}
    \caption{An arc of $\sfD$ running from a positive point $p$ of $\sfB_1$ to a negative point $q$ of $\sfB_2$, with the black region above it. The parts of $\partial D_1$ and $\partial D_2$ bordering that region are drawn thick. At $p$ the black side lies ahead and at $q$ it lies behind, and the signs are $+$ and $-$, so $\theta(p) = \theta(q) = a$.}
    \label{fig:arc-color}
\end{figure}

\begin{lem}
\label{lem:checkerboard-planar}
    The checkerboard coloring of $\partial D^2 \setminus \sfB$ extends uniquely to a checkerboard coloring of $E \setminus \sfD$, and then restricts to a checkerboard coloring of $\partial D_a \setminus \sfB_a$, for $a = 1, 2$. This gives an $ab$-coloring on $\Arc(\sfD)$ that restricts to the associated $ab$-colorings on $\sfB$, $\sfB_1$ and $\sfB_2$.
\end{lem}

\begin{proof}
    A checkerboard coloring of $E \setminus \sfD$ exists if and only if every loop in $E$ in general position meets $\sfD$ in an even number of points. Sending a loop to that parity gives a homomorphism $e\colon \pi_1(E) \to \FF_2$, since under a homotopy intersection points are created and destroyed in pairs, and the number is additive under concatenation of loops. $\pi_1(E)$ is free on the loops around the two input disks, and each of them meets $\sfD$ in the $2 n_a$ points of $\sfB_a$. Thus $e$ is trivial, so $E \setminus \sfD$ has exactly two checkerboard colorings, and exactly one of them extends that of $\partial D^2 \setminus \sfB$. It is obvious that this restricts to a checkerboard coloring of $\partial D_a \setminus \sfB_a$. 
    
    Next, we show that this gives the claimed $ab$-coloring on the arcs of $\sfD$. It suffices to show that $\theta(p) = \theta(q)$ holds for the two endpoints $p, q$ of every open arc of $\sfD$. Assume that the arc is oriented from $p$ to $q$. Suppose first that both endpoints lie on input disks, so that $p$ has sign $+$ and $q$ has $-$. The arc has one component of $E \setminus \sfD$ on its left and one on its right, and at an endpoint the intervals ahead and behind border one each. As in \Cref{fig:arc-color}, we see that $I^{s(p)}(p)$ and $I^{s(q)}(q)$ both border the left one, so they have the same color, $\theta(p) = \theta(q)$. Replacing an input disk by $\partial D^2$ reverses the sign of the endpoint and the side on which $E$ lies, so the conclusion is unchanged.
\end{proof}

\begin{rem}
    That each input disk has an even number of boundary points is essential in the proof. If $\sfD$ consists of a single arc running from $D_1$ to $D_2$, then $E \setminus \sfD$ is not checkerboard colorable.
\end{rem}

Hereafter we equip $\sfD$ with the $ab$-coloring on $\Arc(\sfD)$ given by \Cref{lem:checkerboard-planar}, which we call the \emph{associated $ab$-coloring}, again denoted $\theta$. The restricted colorings on the inner boundaries $\sfB_1, \sfB_2$ make $\Cob(\sfB_1)$ and $\Cob(\sfB_2)$ graded linear over $B_{n_1}$ and $B_{n_2}$.

\begin{lem}
\label{lem:coloring-composition}
    Under the setting of \Cref{lem:checkerboard-planar}, let $T = \sfD(T_1, T_2) \in \Diag(\sfB)$ for $T_a \in \Diag(\sfB_a)$, $a = 1, 2$. Then the associated $ab$-coloring on $T$ restricted to $T_a$ agrees with the associated $ab$-coloring on $T_a$ induced from that on $\sfB_a$ given by \Cref{lem:checkerboard-planar}. 
\end{lem}

\begin{proof}
    The unique checkerboard coloring of $D^2 \setminus T_0$ that extends that of $\partial D^2 \setminus \sfB$ restricts to a checkerboard coloring of $E \setminus \sfD$, hence to the one of \Cref{lem:checkerboard-planar}, and further to a checkerboard coloring of $D_a \setminus (T_a)_0$ that extends the restricted coloring of $\partial D_a \setminus \sfB_a$, hence to the one of \Cref{lem:coloring-exists} for $T_a$. The induced $ab$-colorings agree accordingly.
\end{proof}

Horizontal composition by $\sfD$ is also defined on $\Kob(\sfB_1) \times \Kob(\sfB_2) \to \Kob(\sfB)$, and $[\sfD(T_1, T_2)] = \sfD([T_1], [T_2])$ by \cite[Theorem 2]{Bar:05}.

\begin{cor}
\label{cor:x-composition}
    Let $\Omega_a$ be objects of $\Kob(\sfB_a)$ for $a = 1, 2$, and let $p, q$ be the two endpoints of an arc of $\sfD$. Then $x_p = x_q$ on $\sfD(\Omega_1, \Omega_2)$. In particular, if $T = \sfD(T_1, T_2)$ with $p \in \sfB_1$ and $q \in \sfB_2$, then the action $x_p = x_q$ on $[T]$ coincides with the endomorphism $\sfD(x_p, \id) = \sfD(\id, x_q)$ of $\sfD([T_1], [T_2])$.
\end{cor}

\begin{proof}
    A dot placed at $p$ slides along the arc to $q$, so $X_p = X_q$ on $\sfD(\Omega_1, \Omega_2)$, and $x_p = x_q$ follows since $\theta(p) = \theta(q)$ by \Cref{lem:checkerboard-planar}. The latter claim is obvious from \Cref{lem:coloring-composition}.
\end{proof}

This is the compatibility assumed in \cite[Section 3.6]{Sano:26}, which here comes for free from the coloring of $\sfB$.

The above lemmas hold for planar arc diagrams $\sfD$ with any number $m \geq 1$ of input disks. This is because a planar arc diagram with one input disk may be regarded as one with two by adding an input disk with no boundary points, to be filled with the empty diagram, and one with more input disks is an iterated horizontal composition of those with two.

The associated $ab$-colorings are local in the following sense.

\begin{lem}
\label{lem:coloring-local}
    Let $T, T' \in \Diag(\sfB)$ be tangle diagrams that agree outside a disk $U \subset \operatorname{Int} D^2$ whose boundary meets $T$ transversely. Then the associated $ab$-colorings of $T$ and $T'$ agree outside $U$.
\end{lem}

\begin{proof}
    Let $T_0, T'_0$ be the orientation-preserving resolutions of $T, T'$. Put $E := D^2 \setminus \operatorname{Int} U$ and $\sfD := T_0 \cap E = T'_0 \cap E$, a planar arc diagram with the single input disk $U$. As in the proof of \Cref{lem:coloring-composition}, the checkerboard colorings of $D^2 \setminus T_0$ and $D^2 \setminus T'_0$ both restrict to the unique checkerboard coloring of $E \setminus \sfD$ extending that of $\partial D^2 \setminus \sfB$, so the induced $ab$-colorings agree on the edges outside $U$.
\end{proof}

As a summary, the only auxiliary datum assumed so far is a checkerboard coloring of $\partial D^2 \setminus \sfB$. It gives the $ab$-coloring of $\sfB$, and hence the $B_n$-action on $\Cob(\sfB)$ and on $\Kob(\sfB)$. It gives every $T \in \Diag(\sfB)$ the associated $ab$-coloring, and hence the dot operator $x_p$ on $[T]$ for every regular point $p \in T$, which is compatible with the $B_n$-action at the boundary points. These constructions are compatible with horizontal compositions of tangle diagrams, and the associated $ab$-colorings are local.

\subsubsection{The category of multi-based tangle diagrams}
\label{subsubsec:multi-based}

We further add auxiliary data on the objects of $\Diag(\sfB)$, so that the Khovanov complex $[T]$ admits not only the actions corresponding to the boundary points, but also those corresponding to basepoints on the closed components of $T$.

The \emph{category of multi-based tangle diagrams} $\Diag_*(\sfB)$ has as objects the objects of $\Diag(\sfB)$ equipped with basepoints $\bar{P}_1, \ldots, \bar{P}_l$, one regular point on each closed component. Its morphisms are \emph{based movies}, that is, finite sequences of planar isotopies, Reidemeister moves, Morse moves and basepoint moves fixing $\sfB$, subject to the following rules:
\begin{itemize}
    \item Planar isotopies move the basepoints with the diagram.
    \item Reidemeister moves take place in disks containing no basepoint.
    \item Morse moves consist of the following three moves, and are subject to:
    \begin{itemize}
        \item a cup puts a basepoint on the new circle,
        \item a cap removes the basepoint of the capped circle, and
        \item a saddle puts a basepoint on each closed component that it produces.
    \end{itemize}
    In all three cases, the basepoints of the closed components not involved in the move are kept.
    \item A \emph{basepoint move} moves one basepoint along its component.
\end{itemize}
This may be regarded as a combinatorial counterpart of \emph{decorated link cobordisms}, as in \cite{Juh:16,Zem:19}.

For $l \geq 0$, let $\bar{\bfx} = (\bar{x}_1, \ldots, \bar{x}_l)$ be $l$ variables of bidegree $(0, 2)$, and put
\[
    R_l := R[\bar{\bfx}], \qquad
    B_{n, l} := \Bn \otimes_R R_l = \Bn[\bar{\bfx}].
\]
In particular $B_{0, l} = R_l$. For $T \in \Diag_*(\sfB)$ with $l$ closed components, the complex $[T]$ admits a $B_{n, l}$-action extending the $B_n$-action, where $\bar{x}_k$ acts by $x_{\bar{P}_k}$. Note that the additional action depends on the object, as $l$ does, while the category $\Kob(\sfB)$ remains $B_n$-linear. When $\sfB = \emptyset$, we have $n = 0$, and the $R_l$-action induces one on the complex $\CKh_\varpi(T; R)$ and on the homology $\Kh_\varpi(T; R)$, again for each object. The invariance of this action is discussed in \Cref{subsubsec:basepoints,subsec:knots}. Based movies will be used in \Cref{sec:slice} to construct cobordism maps.

\subsubsection{On signing conventions}

The Koszul sign rule \eqref{eqn:koszul-rule} is used throughout \Cref{sec:koszul}. Horizontal composition of complexes in $\Kob(\sfB)$ by a planar arc diagram $\sfD$ also involves a sign, which \cite[Section 5]{Bar:05} and \cite[Section 3.1.3]{Sano:26} write out explicitly on the maps. Here we show the two agree.

Let $\Omega_a$ be an object of $\Kob(\sfB_a)$ for $a = 1, 2$. Horizontal composition by $\sfD$ is defined formally like the tensor product: the $r$-th term of $\sfD(\Omega_1, \Omega_2)$ is $\bigoplus_{r = r_1 + r_2} \sfD(\Omega_1^{r_1}, \Omega_2^{r_2})$. For homogeneous maps $f$ on $\Omega_1$ and $g$ on $\Omega_2$, the Koszul rule prescribes the induced maps
\[
    \sfD(f, \id) \big|_{\sfD(\Omega_1^{r_1}, \Omega_2^{r_2})} := \sfD(f^{r_1}, \id),
    \qquad
    \sfD(\id, g) \big|_{\sfD(\Omega_1^{r_1}, \Omega_2^{r_2})} := (-1)^{r_1 |g|}\, \sfD(\id, g^{r_2}) ,
\]
the sign on the second being the one that \eqref{eqn:koszul-rule} attaches to a map acting past a factor of degree $r_1$. The differential of the composite is then the plain sum
\begin{equation}
\label{eqn:d-composite}
    d = \sfD(d_1, \id) + \sfD(\id, d_2) .
\end{equation}
With this convention we always have
\begin{equation}
\label{eqn:horizontal-commute}
    \big[ \sfD(f, \id),\ \sfD(\id, g) \big] = 0
\end{equation}
for homogeneous $f$ and $g$. Furthermore, if $f - f' = [d_1, h]$ then
\[
    \sfD(f, \id) - \sfD(f', \id) = \big[ d,\ \sfD(h, \id) \big] ,
\]
and likewise in the second slot. So homotopies are compatible with horizontal composition. Hereafter we simply write $f, g$ for $\sfD(f, \id), \sfD(\id, g)$ when there is no risk of confusion.

\subsubsection{Identities of symmetric polynomials}

We write $h_m$ for the complete homogeneous symmetric polynomial of degree $m$ in as many variables as it is given, with $h_m := 0$ for $m < 0$. The following two identities will be used several times in the coming sections.

\begin{lem}
\label{lem:h-two-term}
    For any finite list $\bfc = (c_1, c_2, \ldots, c_\ell)$ of variables, any variables $b, b'$ and any $m$,
    \begin{equation}
    \label{eqn:h-two-term}
        h_m(\bfc, b') - h_m(\bfc, b) = (b' - b)\, h_{m - 1}(\bfc, b, b') .
    \end{equation}
\end{lem}

\begin{proof}
    Let $C(t) := \prod_{c \in \bfc} (1 - ct)^{-1}$ be the generating function of $h_m(\bfc)$. We then have $\sum_m h_m(\bfc, b)\, t^m = C(t) (1 - bt)^{-1}$ and $\sum_m h_m(\bfc, b, b')\, t^m = C(t) (1 - bt)^{-1} (1 - b't)^{-1}$. Hence
    \[
        \frac{C(t)}{1 - b't} - \frac{C(t)}{1 - bt}
        = \frac{(b' - b)\, t\, C(t)}{(1 - bt)(1 - b't)} ,
    \]
    and comparing the coefficients of $t^m$ gives the assertion.
\end{proof}

\begin{lem}
\label{lem:h-rotation}
    For every $m$ and all variables $a, b$,
    \[
        h_m(a, b, a) + h_m(b, a, b) = (m + 2)\, h_m(a, b) .
    \]
\end{lem}

\begin{proof}
    Both sides vanish for $m < 0$. For $m \geq 0$ we compare generating functions. The two terms on the left have generating functions $(1 - at)^{-2}(1 - bt)^{-1}$ and $(1 - at)^{-1}(1 - bt)^{-2}$, so their sum is
    \[
        \frac{(1 - bt) + (1 - at)}{(1 - at)^2 (1 - bt)^2}
        = \frac{2 - (a + b)t}{(1 - at)^2 (1 - bt)^2} .
    \]
    For the right-hand side, put $H(t) := \sum_m h_m(a, b)\, t^m = (1 - at)^{-1}(1 - bt)^{-1}$. Then its generating function is $t H'(t) + 2 H(t)$, and
    \[
        H'(t) = \frac{a(1 - bt) + b(1 - at)}{(1 - at)^2 (1 - bt)^2}
              = \frac{a + b - 2abt}{(1 - at)^2 (1 - bt)^2} ,
    \]
    so
    \[
        t H'(t) + 2 H(t)
        = \frac{(a + b)t - 2abt^2 + 2(1 - (a + b)t + abt^2)}{(1 - at)^2 (1 - bt)^2}
        = \frac{2 - (a + b)t}{(1 - at)^2 (1 - bt)^2} .
    \]
    Thus the two sides agree.
\end{proof}

\subsection{Basic construction}
\label{subsec:kappa-kh}

Here, we define the dga $\mcA^w_{n, l}$, its action on the Khovanov complex $[T]$ of a multi-based tangle diagram, and the $\kos$-extended Khovanov complex $\kos[T]$.

\subsubsection{The dga \texorpdfstring{$\mcA^w_{n, l}$}{A}}

Fix $n, l \geq 0$ and a permutation $w \in \mfS_n$, and recall the rings $\Bn \subset B_{n, l}$ of \Cref{subsec:setup}. Fix an integer $M \geq 0$, which bounds the index $k$ of the generators $u_k$ introduced below. We use the indices $1 \leq i \leq n$, $1 \leq j \leq l$ and $1 \leq k \leq M$.

\begin{defn}
\label{def:A-tangle}
    The dga $\mcA^w_{n, l}$ is the free graded-commutative $B_{n, l}$-algebra
    \[
        \mcA^w_{n, l} := \Wedge(\xi_1, \ldots, \xi_n,\ \bar{\xi}_1, \ldots, \bar{\xi}_l) \otimes B_{n, l}[u_1, \ldots, u_M]
    \]
    on odd generators $\xi_i, \bar{\xi}_j$ of bidegree $(-1, 2)$ and even generators $u_k$ of bidegree $(-2, 2k)$, with differential
    \begin{equation}
    \label{eqn:d-Anl}
        d(\xi_i) = x_i - x'_{w(i)},
        \qquad
        d(\bar{\xi}_j) = 0,
        \qquad
        d(u_k) = \sum_i h_{k - 1}(x_i, x'_{w(i)})\, \xi_i + \sum_j k\, \bar{x}_j^{\,k - 1}\, \bar{\xi}_j .
    \end{equation}
    In particular, we write $\mcA^w_n := \mcA^w_{n, 0}$ and $\mcAb_l := \mcA_{0, l}$.
\end{defn}

As in \Cref{def:free-algebra}, free graded-commutative algebras are strict, so $\xi_i^2 = \bar{\xi}_j^2 = 0$, and the generators $\xi_i$, $\bar{\xi}_j$, $u_k$ commute with every element of $B_{n, l}$. This will be used throughout without mentioning it. 

The dga $\mcA^w_{n, l}$ can be obtained from $\mcA^w_n$ as follows. Let $J$ be the ideal generated by $x_{n + j} - x'_{n + j}$ $(j = 1, \ldots, l)$. Then $B_{n, l} = B_{n + l} / J$ and $\mcA^w_{n, l} = \mcA^{w \times \id_l}_{n + l} / J$, where $w \times \id_l \in \mfS_{n + l}$ is $w$ on $1, \ldots, n$ and the identity on $n + 1, \ldots, n + l$, and $\bar{x}_j, \bar{\xi}_j$ are the images of $x_{n + j}, \xi_{n + j}$.

The dga $\mcA^w_n$ is the one of \cite[Definitions 3.4 and 3.17]{GHM:24}, here defined over $R$,\footnote{%
    To be precise, our $\mcA^w_n$ is the dga $\mcA^{w^{-1}}$ of \cite{GHM:24}, in which $d(\xi_i) = x_i - x'_{w^{-1}(i)}$.
}
and of \cite[Definitions 2.1, 3.29]{Sano:26} with the generators $u_k$ dropped except for $u = u_2$. The dga $\mcAb_l$ is the dga $\mcC\mcA_{c, n}$ of \cite[Theorem 1.7]{GHM:24}, and $\mcC\mcA_l$ of \cite[Definition 2.26]{Sano:26}.\footnote{%
    Here we write $\mcAb_l$ instead of $\mcC\mcA_l$, so that the abbreviation $C \kd{\mcAb_l} = C \otimes \kd{\mcAb_l}$ in \Cref{def:formal-tensor} reads more clearly.
}

\begin{prop}
\label{prop:mixed-is-linear}
    $\mcA^w_{n, l}$ is a linear dga over $B_{n, l}$ in the sense of \Cref{def:linear-dga}, satisfying the strong degree condition \eqref{cond:degrees}, with coefficients
    \[
        c_{\xi_i} = x_i - x'_{w(i)},
        \qquad
        b_{u_k, \xi_i} = h_{k - 1}(x_i, x'_{w(i)}),
        \qquad
        b_{u_k, \bar{\xi}_j} = k\, \bar{x}_j^{\,k - 1},
    \]
    all others being zero.
\end{prop}

\begin{proof}
    That $d^2 = 0$ is immediate for generators other than $u_k$. For $u_k$, the terms carrying $\bar{\xi}_j$ drop out since $d(\bar{\xi}_j) = 0$, so
    \[
        d^2(u_k) = \sum_i h_{k - 1}(x_i, x'_{w(i)})\, \big( x_i - x'_{w(i)} \big)
        = \sum_i \big( x_i^k - x'^k_{w(i)} \big)
        = p_k(\bfx) - p_k(\bfx') ,
    \]
    where $p_k$ denotes the $k$-th power sum. This vanishes in $\Bn$. That $\mcA^w_{n, l}$ is linear and satisfies the strong degree condition \eqref{cond:degrees} is obvious from the definition.
\end{proof}

Next we describe the Koszul dual of $\mcA^w_{n, l}$, in the sense of \Cref{def:A-dual}.

\begin{defn}
\label{def:A-dual-tangle}
    The Koszul dual of the linear dga $\mcA^w_{n, l}$ is the curved dga $\kd{\mcA^w_{n, l}}$ over $B_{n, l}$ on the dual generators $y_i, \bar{y}_j, z_k$ of $\xi_i, \bar{\xi}_j, u_k$. Writing $\bfy = (y_1, \ldots, y_n)$, $\bar{\bfy} = (\bar{y}_1, \ldots, \bar{y}_l)$ and $\bfz = (z_1, \ldots, z_M)$, it is given by
    \begin{equation}
    \label{eqn:dual-tangle}
        \kd{\mcA^w_{n, l}} = B_{n, l}[\bfy, \bar{\bfy}] \otimes \Wedge(\bfz),
        \qquad
        Z = \sum_i \big( x_i - x'_{w(i)} \big)\, y_i ,
    \end{equation}
    with curvature $Z$ and the differential
    \begin{equation}
    \label{eqn:dual-d-tangle}
        d^!(y_i) = \sum_k h_{k - 1}(x_i, x'_{w(i)})\, z_k,
        \qquad
        d^!(\bar{y}_j) = \sum_k k\, \bar{x}_j^{\,k - 1}\, z_k,
        \qquad
        d^!(z_k) = 0 .
    \end{equation}
    The generators $y_i, \bar{y}_j$ have bidegree $(2, -2)$ and are even, and the generators $z_k$ have bidegree $(3, -2k)$ and are odd.
\end{defn}

These formulas are easily verified from \Cref{def:A-dual}, with the coefficients of \Cref{prop:mixed-is-linear}. In particular $\kd{\mcAb_l}$ has zero curvature, there being no $\xi_i$ when $n = 0$. The formal derivatives of \Cref{def:partial} on $\kd{\mcA^w_{n, l}}$ are $\del{y_i}$ and $\del{\bar{y}_j}$, and none for $z_k$.

\begin{prop}
\label{prop:dd-coords-tangle}
    The differential $d^!$ of $\kd{\mcA^w_{n, l}}$ is given by
    \begin{equation}
    \label{eqn:dd-coords-tangle}
    \begin{split}
        d^! &= \sum_{i, k} h_{k - 1}(x_i, x'_{w(i)})\, z_k\, \del{y_i}
            + \sum_{j, k} k\, \bar{x}_j^{\,k - 1}\, z_k\, \del{\bar{y}_j} \\
            &= \sum_k \Big( \sum_i h_{k - 1}(x_i, x'_{w(i)})\, \del{y_i}
            + \sum_j k\, \bar{x}_j^{\,k - 1}\, \del{\bar{y}_j} \Big) z_k .
    \end{split}
    \end{equation}
\end{prop}

\begin{proof}
    Since $d^!(z_k) = 0$, this follows from \Cref{prop:dd-coords} and \eqref{eqn:dual-d-tangle}.
\end{proof}

\subsubsection{The \texorpdfstring{$\mcA^w_{n, l}$}{A}-action on the Khovanov complex}

Fix $T \in \Diag_*(\sfB)$ with $n$ open strands and $l$ closed components, with boundary points $P_i, P'_i$ and basepoints $\bar{P}_j$ on the closed components. Let $w \in \mfS_n$ be the permutation with $P_i \sim P'_{w(i)}$ (that is, $P_i$ and $P'_{w(i)}$ are the two endpoints of the same strand). $T$ is equipped with the admissible coloring $\theta$, induced from the coloring of $\sfB$. For a regular point $p$ of $T$, put
\[
    \epsilon_p := \begin{cases}
        +1 & \theta(p) = a, \\
        -1 & \theta(p) = b.
    \end{cases}
\]

\begin{figure}[t]
    \centering
    \begin{tikzpicture}[x=6.75pt, y=6.75pt, line width=0.75pt, >={Stealth[length=5pt, width=4pt, inset=1.2pt]},
        disk/.style={dash pattern=on 4.5pt off 4.5pt},
        strand/.style={line width=1.5pt}]
    \draw[disk] (0, 0) circle (3.6);
    \draw[strand] (-2.5, 2.5) -- (-0.42, 0.42);
    \draw[strand] (0.42, -0.42) -- (2.5, -2.5);
    \draw[strand] (-2.5, -2.5) -- (2.5, 2.5);
    \fill (-1.8, -1.8) circle (1.7pt);
    \fill (1.8, 1.8) circle (1.7pt);
    \node at (-1.6, 0) {$c$};
    \node at (-0.6, -2.1) {$p$};
    \node at (2.1, 0.75) {$q$};
    \node[anchor=north] at (0, -3.6) {$T$};
    \node at (6.6, 0) {$=$};
    \draw[decorate, decoration={brace, amplitude=5pt}] (9.3, -3) -- (9.3, 3);
    \begin{scope}[shift={(15.4, 0)}]
        \draw[disk] (0, 0) circle (3.6);
        \draw[strand] (-2.5, -2.5) .. controls (-1, -1.2) and (-1, 1.2) .. (-2.5, 2.5);
        \draw[strand] (2.5, -2.5) .. controls (1, -1.2) and (1, 1.2) .. (2.5, 2.5);
        \node[anchor=north] at (0, -3.6) {$T_0$};
    \end{scope}
    \draw[->] (20, 0.8) -- (30.7, 0.8) node[midway, above] {$d$};
    \draw[->, dash pattern=on 4.5pt off 4.5pt] (30.7, -0.8) -- (20, -0.8) node[midway, below] {$\chi_c$};
    \begin{scope}[shift={(35.3, 0)}]
        \draw[disk] (0, 0) circle (3.6);
        \draw[strand] (-2.5, 2.5) .. controls (-1.2, 1) and (1.2, 1) .. (2.5, 2.5);
        \draw[strand] (-2.5, -2.5) .. controls (-1.2, -1) and (1.2, -1) .. (2.5, -2.5);
        \node[anchor=north] at (0, -3.6) {$T_1$};
    \end{scope}
    \draw[decorate, decoration={brace, amplitude=5pt}] (41.6, 3) -- (41.6, -3);
\end{tikzpicture}
    \caption{The two resolutions of a crossing $c$, the edge map $d$ and its reversal $\chi_c$.}
    \label{fig:T01}
\end{figure}
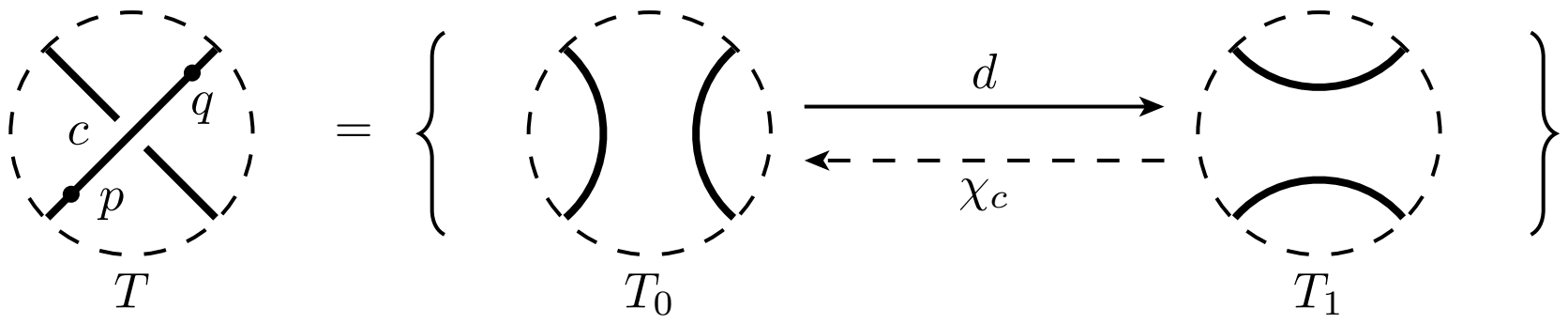

Recall from \Cref{subsec:setup} that every regular point $p$ of $T$ gives a chain endomorphism $x_p$ of the formal Khovanov bracket $[T] \in \Kob(\sfB)$ by \eqref{eqn:x-p-tangle}, and that $[T]$ carries the $B_{n, l}$-action with
\[
    x_i := x_{P_i}, \qquad x'_i := x_{P'_i}, \qquad \bar{x}_j := x_{\bar{P}_j}.
\]
Recall from \cite[Section 3.2]{Sano:26} that, for each crossing $c$ of $T$, the \emph{dot-sliding homotopy} $\chi_c$ at $c$ is given by the reversal of the edge map of $[T]$ at $c$, which has bidegree $(-1, 2)$, as in \Cref{fig:T01}. We say that two regular points $p, q$ of $T$ are \emph{separated by} $c$ if they lie on the two edges that meet at $c$ along the same strand. By \cite[Proposition 3.1]{Sano:26}, for regular points $p, q$ separated by $c$,
\[
    X_p + X_q - h = [d, \chi_c]
\]
and hence by \eqref{eqn:x-p-tangle},
\begin{equation}
\label{eqn:d-chi}
    x_p - x_q = \big[ d,\ \epsilon_p \chi_c \big].
\end{equation}
Note that $\epsilon_p = -\epsilon_q$ by admissibility, and hence \eqref{eqn:d-chi} holds when $p, q$ are swapped. 
Furthermore, by \cite[Proposition 3.2]{Sano:26},
\begin{equation}
\label{eqn:chi-commute}
    [x_p, \chi_c] = 0,
    \qquad
    \chi_c^2 = 0,
    \qquad
    [\chi_c, \chi_{c'}] = 0
\end{equation}
for every regular point $p$ and all crossings $c, c'$.

The dot operators around a crossing interact with $\chi_c$ as follows.

\begin{lem}
\label{lem:saddle}
    Let $c$ be a crossing of $T$, and let $p, q$ be regular points on two of the four edges at $c$. Then
    \[
        X_p \chi_c = X_q \chi_c = \chi_c X_p = \chi_c X_q .
    \]
\end{lem}

\begin{proof}
    Each component of $\chi_c$ is, up to sign, the saddle cobordism at $c$ extended by the identity, and the saddle joins the four edges at $c$ into one connected component of the cobordism, where a dot can be moved freely.
\end{proof}

\begin{defn}
\label{def:S-T}
    Let $\mcS(T) \subset \uEnd_{\Bn}([T])$ be the graded-commutative sub-dga generated by the operators $x_p$ and $\chi_c$ for all regular points $p$ and crossings $c$ of $T$. For operators $\varphi$, $\psi$ on $[T]$, we say that $\varphi$ and $\psi$ are \emph{$\mcS$-homotopic}, written $\varphi \htpyS \psi$, if $\varphi - \psi = [d, W]$ for some $W \in \mcS(T)$, called an \emph{$\mcS$-homotopy} between $\varphi$ and $\psi$.
\end{defn}

$\mcS(T)$ is indeed strictly graded-commutative by \eqref{eqn:chi-commute}, and closed under $[d, -]$ by \eqref{eqn:d-chi}.

A \emph{path} $\gamma$ between regular points $P$ and $P'$ of $T$, denoted $\gamma\colon P \to P'$, is a sequence
\begin{equation}
\label{eqn:path}
    \gamma\colon P = p_0 \xrightarrow{c_0} p_1 \xrightarrow{c_1} \cdots \xrightarrow{c_{r - 1}} p_r = P'
\end{equation}
of regular points lying on the same component, in which consecutive ones are separated by a single crossing. We call $r$ the \emph{length} of $\gamma$. For paths $\gamma\colon P \to P'$ and $\gamma'\colon P' \to P''$ we write $\gamma * \gamma'\colon P \to P''$ for their concatenation.

For a path $\gamma$ as in \eqref{eqn:path} we put $\eta_s := \epsilon_{p_s} \chi_{c_s}$, and define the \emph{linear path operator} along $\gamma$ by
\begin{equation}
\label{eqn:xi-gamma}
    \xi(\gamma) := \sum_{0 \leq s < r} \eta_s .
\end{equation}
Obviously, $\xi(\gamma) \in \mcS(T)$. We also abbreviate $\xi_\gamma := \xi(\gamma)$. The following recovers \cite[Proposition 3.3]{Sano:26}.

\begin{prop}
\label{prop:d-eta}
    For a path $\gamma$ as in \eqref{eqn:path},
    \begin{equation}
    \label{eqn:d-eta}
        [d, \eta_s] = x_{p_s} - x_{p_{s + 1}},
        \qquad
        [d, \xi_\gamma] = x_{p_0} - x_{p_r} .
    \end{equation}
    Moreover, for a concatenation $\gamma = \alpha * \beta$ of paths, $\xi_\gamma = \xi_\alpha + \xi_\beta$.
\end{prop}

\begin{proof}
    The first identity is \eqref{eqn:d-chi}, and the second follows by telescoping. The last claim is clear from \eqref{eqn:xi-gamma}.
\end{proof}

\begin{figure}[t]
    \centering
    \begin{tikzpicture}[scale=1.5]
    \definecolor{cola}{RGB}{208,2,27}
    \definecolor{colb}{RGB}{74,144,226}
    \foreach \s in {0,...,4} {
        \coordinate (p\s) at (\s, 0);
    }
    \draw (p0) -- (p4);
    \draw[line width=2.5pt] (p0) -- (p2);
    \draw[cola, line width=2.5pt] (p2) -- (p3);
    \foreach \s in {0,...,4} {
        \fill (p\s) circle (1.6pt);
        \node[below=2pt] at (p\s) {$p_{\s}$};
    }
    \foreach \s/\t in {0/1,1/2,2/3,3/4} {
        \node[above=1pt] at ($(p\s)!0.5!(p\t)$) {$\eta_{\s}$};
    }
    \foreach \s in {0,2,3} {
        \draw[colb, line width=1pt] (p\s) circle (4pt);
    }
    \draw[decorate, decoration={brace, mirror, amplitude=5pt}]
        ($(p0) + (0, -0.5)$) -- ($(p2) + (0, -0.5)$)
        node[midway, below=6pt] {$\gamma|_2$};
\end{tikzpicture}
    \caption{The term $s = 2$ of \eqref{eqn:u-k-gamma} for a path of length $4$. The initial subpath $\gamma|_2$, contributing $\xi(\gamma|_2) = \eta_0 + \eta_1$, is drawn thick in black, the step $\eta_2$ thick in red, and the circled points are those entering $h_{k - 2}$.}
    \label{fig:u-k-gamma}
\end{figure}
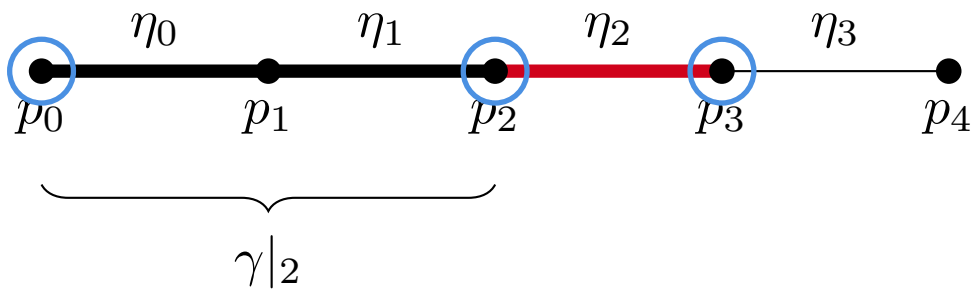

Next, for $1 \leq s \leq r$, let $\gamma|_s\colon p_0 \to p_s$ denote the initial subpath of $\gamma$ consisting of the steps $\eta_0, \ldots, \eta_{s - 1}$. Thus $\gamma|_r = \gamma$. Then $\xi(\gamma|_s) = \eta_0 + \cdots + \eta_{s - 1}$. Define the \emph{$k$-th quadratic path operator} along $\gamma$ by
\begin{equation}
\label{eqn:u-k-gamma}
    U_k(\gamma) := \sum_{1 \leq s < r} h_{k - 2}(p_0, p_s, p_{s + 1})\, \xi(\gamma|_s)\, \eta_s .
\end{equation}
Here, $h_{k - 2}(p, p', p'')$ is an abbreviation for $h_{k - 2}(x_{p}, x_{p'}, x_{p''})$. Hereafter we use this abbreviation for regular points. Again, $U_k(\gamma) \in \mcS(T)$ from the above definition. See \Cref{fig:u-k-gamma} for the case $r = 4$. Note that $U_1(\gamma) = 0$, since $h_{-1} = 0$. 

Expanding each $\xi(\gamma|_s)$, we have
\begin{equation}
\label{eqn:u-k-gamma-expanded}
    U_k(\gamma) = \sum_{0 \leq s' < s < r} h_{k - 2}(p_0, p_s, p_{s + 1})\, \eta_{s'} \eta_s .
\end{equation}
For $k = 2$, we have $h_0 = 1$ and this is the homotopy of \cite[(3.3)]{Sano:26} denoted $u_\gamma$ there. The origin of the formula \eqref{eqn:u-k-gamma} will be made clear in \Cref{prop:left-bracketed}, where $U_k(\gamma)$ is described by a recursive formula. 

The next lemma generalizes \cite[Lemma 3.4]{Sano:26}.

\begin{lem}
\label{lem:u-k-gamma}
    For every path $\gamma$ as in \eqref{eqn:path} and every $k \geq 1$,
    \begin{equation}
    \label{eqn:d-u-k-gamma}
        [d, U_k(\gamma)]
        = h_{k - 1}(p_0, p_r)\, \xi_\gamma
        - \sum_{0 \leq s < r} h_{k - 1}(p_s, p_{s + 1})\, \eta_s .
    \end{equation}
\end{lem}

\begin{proof}
    We argue by induction on $r$. For $r \leq 1$ both sides of \eqref{eqn:d-u-k-gamma} vanish, the right-hand side because $\xi_\gamma = \eta_0$ when $r = 1$. Let $r \geq 2$ and decompose $\gamma = \alpha * \beta$ with $\alpha$ the path $p_0 \to \cdots \to p_{r - 1}$ and $\beta$ the single crossing $p_{r - 1} \to p_r$. Put $P = p_0$, $P' = p_{r - 1}$ and $P'' = p_r$. Then \eqref{eqn:u-k-gamma} reads
    \begin{equation}
    \label{eqn:decompose-last}
        U_k(\gamma) = U_k(\alpha) + U_k(\beta) + h_{k - 2}(P, P', P'')\, \xi_\alpha \xi_\beta ,
    \end{equation}
    since the terms with $s < r - 1$ form $U_k(\alpha)$, $U_k(\beta) = 0$, $\xi(\gamma|_{r - 1}) = \xi_\alpha$ and $\eta_{r - 1} = \xi_\beta$. The steps $\eta_s$ are odd, so \eqref{eqn:d-eta} gives
    \[
        [d, \xi_\alpha \xi_\beta] = (x_P - x_{P'})\, \xi_\beta - (x_{P'} - x_{P''})\, \xi_\alpha .
    \]
    Hence
    \begin{align*}
        [d, U_k(\gamma)]
        &= [d, U_k(\alpha)] + h_{k - 2}(P, P', P'')\, [d, \xi_\alpha \xi_\beta] \\
        &= h_{k - 1}(P, P')\, \xi_\alpha - \sum_{s < r - 1} h_{k - 1}(p_s, p_{s + 1})\, \eta_s\\
        &+ h_{k - 2}(P, P', P'') \big( (x_P - x_{P'})\, \xi_\beta - (x_{P'} - x_{P''})\, \xi_\alpha \big) ,
    \end{align*}
    the first equality by \eqref{eqn:decompose-last} and $U_k(\beta) = 0$, the coefficient commuting with $d$, and the second by the inductive hypothesis for $\alpha$ and the computation above. By \eqref{eqn:h-two-term}, with $\bfc = (x_P)$ and with $\bfc = (x_{P''})$ respectively, the coefficients of $\xi_\alpha$ and $\xi_\beta$ above are
    \begin{align*}
        h_{k - 1}(P, P') - (x_{P'} - x_{P''})\, h_{k - 2}(P, P', P'') &= h_{k - 1}(P, P'') , \\
        (x_P - x_{P'})\, h_{k - 2}(P, P', P'') &= h_{k - 1}(P, P'') - h_{k - 1}(P', P'') .
    \end{align*}
    With $P' = p_{r - 1}$, $P'' = p_r$ and $\xi_\beta = \eta_{r - 1}$, and since $\xi_\alpha + \xi_\beta = \xi_\gamma$, the three parts add up to the right-hand side of \eqref{eqn:d-u-k-gamma}.
\end{proof}

Let $\gamma_i$ be the path along the $i$-th open strand from $P_i$ to $P'_{w(i)}$, and $\bar{\gamma}_j$ the path that starts at $\bar{P}_j$, runs once around the $j$-th closed component along its orientation, and returns to $\bar{P}_j$. Define endomorphisms of $[T]$ by
\begin{equation}
\label{eqn:xi-u-for-tangle}
    \xi_i := \xi(\gamma_i),
    \qquad
    \bar{\xi}_j := \xi(\bar{\gamma}_j),
    \qquad
    u_k := \sum_i U_k(\gamma_i) + \sum_j U_k(\bar{\gamma}_j) .
\end{equation}
Since $U_1(\gamma) = 0$ for every path $\gamma$, we have $u_1 = 0$.

\begin{prop}
\label{prop:tangle-module}
    The operators \eqref{eqn:xi-u-for-tangle}, together with the $R_l$-action given by $\bar{x}_j = x_{\bar{P}_j}$, make $[T]$ an $\mcA^w_{n, l}$-module in the graded $B_n$-linear category $\Cob(\sfB)$. The action is given by a morphism of dgas $\mcA^w_{n, l} \to \mcS(T)$.
\end{prop}

\begin{proof}
    Three things must be checked. First, a $B_{n, l}$-action, which is the one of \Cref{prop:cob-Bn-linear} together with the operators $\bar{x}_j$. Second, the relations of $\mcA^w_{n, l}$ as a free graded-commutative algebra over $B_{n, l}$. These hold since the elements of $B_{n, l}$ and the operators $\xi_i, \bar{\xi}_j, u_k$ all act by elements of $\mcS(T)$, which is strictly graded-commutative. Third, that $d(a)$ acts as $[d, a]$ on each generator $a$. For $\xi_i$ and $\bar{\xi}_j$ this is $[d, \xi_i] = x_i - x'_{w(i)}$ and $[d, \bar{\xi}_j] = 0$, both from \eqref{eqn:d-eta}, the latter because $\bar{\gamma}_j$ is closed.
    It remains to compute $[d, u_k]$. Summing \eqref{eqn:d-u-k-gamma} over the paths $\gamma_i$ and $\bar{\gamma}_j$, the leading terms give
    \[
        \sum_i h_{k - 1}(x_i, x'_{w(i)})\, \xi_i + \sum_j h_{k - 1}(\bar{x}_j, \bar{x}_j)\, \bar{\xi}_j
        = \sum_i h_{k - 1}(x_i, x'_{w(i)})\, \xi_i + \sum_j k\, \bar{x}_j^{\,k - 1}\, \bar{\xi}_j ,
    \]
    which is the right-hand side of \eqref{eqn:d-Anl}. We show that the remaining terms cancel. Every crossing $c$ of $T$ is traversed exactly twice by the paths above, once entering at $p_1(c)$, and once entering at $p_2(c)$. Using $\epsilon_{p_1(c)} = - \epsilon_{p_2(c)}$ by the admissibility of $\theta$, the two contributions to $\sum_s h_{k - 1}(p_s, p_{s + 1})\, \eta_s$ add up to
    \begin{equation}
    \label{eqn:crossing-contribution}
        \epsilon_{p_1(c)} \Big( h_{k - 1}\big( p_1(c), p'_2(c) \big) - h_{k - 1}\big( p_2(c), p'_1(c) \big) \Big) \chi_c .
    \end{equation}
    By \Cref{lem:saddle} and the admissibility,
    \[
        \big( x_{p_1(c)} - x_{p'_1(c)} \big) \chi_c = \big( x_{p_2(c)} - x_{p'_2(c)} \big) \chi_c = 0.
    \]
    Since $\mcS(T)$ is graded-commutative, the bracket in \eqref{eqn:crossing-contribution} becomes $h_{k - 1}(p_1(c), p_2(c)) - h_{k - 1}(p_2(c), p_1(c))$ after composing with $\chi_c$, which vanishes because $h_{k - 1}$ is symmetric.
\end{proof}

Thus, in the general framework of \Cref{sec:koszul}, we take the dga $A = \mcA^w_{n, l}$ over the base ring $B = B_{n, l}$, with $\Bu = B_n$ and $\mcC = \Cob(\sfB)$, and the $A$-module $C = [T]$.

\subsubsection{The \texorpdfstring{$\kos$}{kappa}-extended Khovanov complex}

Since $\mcA^w_{n, l}$ is linear by \Cref{prop:mixed-is-linear} and $[T]$ is bounded, \Cref{prop:kappa-functor} gives the following definition.

\begin{defn}
\label{def:kappa-khovanov}
    The \emph{$\kos$-extended Khovanov complex} of $T \in \Diag_*(\sfB)$ is defined by
    \[
        \kos[T] := \kos([T]) ,
    \]
    that is, the strict $\kos$-extension of the $\mcA^w_{n, l}$-module $[T]$ over $\kd{\mcA^w_{n, l}}$.
\end{defn}

Let us describe the $\kos$-extended Khovanov complex $(\kos [T], D)$ explicitly, in the notation of \eqref{eqn:dual-tangle} and \eqref{eqn:dual-d-tangle}. By \Cref{def:formal-tensor} the underlying object is
\[
    \kos [T] = [T] \otimes B_{n, l}[\bfy, \bar{\bfy}] \otimes \Wedge(\bfz).
\]
The twisting cochain of \Cref{def:tau} is
\begin{equation}
\label{eqn:tau-tangle}
    \tau = \sum_i \xi_i y_i + \sum_j \bar{\xi}_j \bar{y}_j + \sum_k u_k z_k.
\end{equation}
Then \Cref{prop:strict-dual} and \Cref{prop:dd-coords-tangle} give
\begin{equation}
\label{eqn:D-tangle}
    D = d + d^! + \tau = D_y + \sum_k F_k\, z_k,
\end{equation}
where
\begin{equation}
\label{eqn:Dy-F-tangle}
    D_y := d + \sum_i \xi_i y_i + \sum_j \bar{\xi}_j \bar{y}_j,
    \qquad
    F_k := u_k + \sum_i h_{k - 1}(x_i, x'_{w(i)})\, \del{y_i} + \sum_j k\, \bar{x}_j^{\,k - 1}\, \del{\bar{y}_j} .
\end{equation}
Here $D_y$ is identical to the differential of the $y$-ification $y[T]$, and $F_2$ to the $\sle$-operator of \cite[Definition 2.5, Proposition 2.9]{Sano:26}.  Observe that $y[T]$ is obtained from $\kos [T]$ by modding out the ideal $(\bfz)$,
\[
    y[T] = \kos[T] / (\bfz) = [T] \otimes B_{n, l}[\bfy, \bar{\bfy}] ,
\]
and this ideal is preserved by $D_y$ and by each $F_k$, so $D$ induces the differential $D_y$ on $y[T]$, and each $F_k$ induces an operator on $y[T]$, denoted by the same symbol. 

The following generalizes \Cref{ex:kdC} to all the generators $u_k$, and is the Khovanov analogue of \cite[Theorem 1.9]{GHM:24}.

\begin{prop}
\label{prop:F-chain}
    On $y[T]$ we have
    \begin{equation}
    \label{eqn:F-relations}
        D_y^2 = Z,
        \qquad
        [D_y, F_k] = 0,
        \qquad
        [F_k, F_m] = 0 .
    \end{equation}
    Moreover $D_y$ and each $F_k$ commute with every element of $B_{n, l}$, and
    \[
        [F_k, y_i] = h_{k - 1}(x_i, x'_{w(i)}),
        \qquad
        [F_k, \bar{y}_j] = k\, \bar{x}_j^{\,k - 1} .
    \]
    So the $F_k$ are commuting endomorphisms of the $y$-ified Khovanov complex $(y[T], D_y)$.
\end{prop}

\begin{proof}
    Since the $z_k$ commute with every operator occurring in $D_y$ and $F_k$, \eqref{eqn:D-tangle} gives
    \[
        D^2 = D_y^2 + \sum_k [D_y, F_k]\, z_k + \sum_{k < m} [F_k, F_m]\, z_k z_m .
    \]
    By \Cref{prop:strict-dual} this equals $Z$, which involves no $z_k$, so comparing coefficients gives \eqref{eqn:F-relations}. These are identities between operators on $\kos[T] = y[T] \otimes \Wedge(\bfz)$ that do not involve the $z_k$, hence identities on $y[T]$. The last two identities follow from $[\del{y_i}, y_i] = 1$ and $[\del{\bar{y}_j}, \bar{y}_j] = 1$, every other term of $F_k$ commuting with $y_i$ and with $\bar{y}_j$.
\end{proof}

Since $Z = \sum_i (x_i - x'_{w(i)})\, y_i$, the operator $D_y$ squares to zero exactly when the $x_i$ and $x'_{w(i)}$ agree on $[T]$, which in particular happens for $n = 0$. In that case $y[T]$ is a (non-curved) complex and the $F_k$ are chain endomorphisms of it.

\begin{rem}
\label{rem:F-not-y-linear}
    The operators $F_k$ are \emph{not} linear over the $y$-variables, since they contain the formal derivatives $\del{y_i}$ and $\del{\bar{y}_j}$. For this reason, in \cite[Definition 2.5]{Sano:26} the morphisms in the category $y\Kom(\mcC)$ of $y$-ifications were required to be linear only over $R^e_n$, so that $\sle = F_2$ is a morphism in that category. No such compromise is needed here: the $F_k$ are part of the $B_{n, l}$-linear differential $D = D_y + \sum_k F_k z_k$, and morphisms are $\kd{\mcA^w_{n, l}}$-linear, in particular linear over the $y$-variables.
\end{rem}

\begin{rem}
\label{rem:F-k-paths}
    Recall from \eqref{eqn:xi-u-for-tangle} that $u_k$ is the sum of the path operators $U_k(\gamma_i)$ and $U_k(\bar{\gamma}_j)$. The $F_k$-operators \eqref{eqn:Dy-F-tangle} also decompose into the sum of path operators. For a path $\gamma$ among $\gamma_i$ and $\bar{\gamma}_j$, written in the form of \eqref{eqn:path}, let $y_\gamma$ denote $y_i$ or $\bar{y}_j$ respectively, and define
    \begin{equation}
    \label{eqn:F-k-gamma}
        F_k(\gamma) := U_k(\gamma) + h_{k - 1}(p_0, p_r)\, \del{y_\gamma} .
    \end{equation}
    Then, since $h_{k - 1}(\bar{x}_j, \bar{x}_j) = k\, \bar{x}_j^{\,k - 1}$, we have
    \begin{equation}
    \label{eqn:F-k-paths}
        F_k = \sum_i F_k(\gamma_i) + \sum_j F_k(\bar{\gamma}_j) .
    \end{equation}
\end{rem}

We summarize the above construction by introducing the following categories.

\begin{defn}
\label{def:kob}
    For a linear dga $A$ satisfying the strong degree condition \eqref{cond:degrees} whose base ring is a graded $\Bn$-algebra, we write
    \[
        \Kob_A(\sfB) := \DGMod^b_A(\Cob(\sfB)) ,
        \qquad
        \kKob_{\kd{A}}(\sfB) := \DGMod^{\kos}_{\kd{A}}(\Cob(\sfB)).
    \]
    Categories $\kKob^{\str}_{\kd{A}}(\sfB)$, $\kKob_{\kd{A}, \Lambda}(\sfB)$ and their homotopy categories are defined similarly.
\end{defn}

For $T \in \Diag_*(\sfB)$, put $A := \mcA^w_{n, l}$. Then \Cref{prop:tangle-module} and \Cref{def:kappa-khovanov} give $T \mapsto [T] \mapsto \kos[T]$, and the reduction modulo $(\bfz)$ gives $\kos[T] \mapsto y[T]$. As in \cite[Proposition 2.6]{Sano:26}, we write $y$ for the composite $[T] \mapsto y[T]$. Together with the Khovanov TQFT $\mcF_\varpi$, these form the diagram
\[
\begin{tikzcd}[column sep=large]
    \Diag_*(\sfB) \arrow[r, "{[\cdot]}", dashed] & \Kob_A(\sfB) \arrow[r, "\kos"] \arrow[dr, "y"'] & \kKob^{\str}_{\kd{A}}(\sfB) \arrow[r, "\mcF_\varpi", dotted] \arrow[d, "/(\bfz)"] & \kos\Kom^{\str}_{\kd{A}} \arrow[d, "/(\bfz)"] \arrow[r, "H"] & \Mod_R \\
    & & y\Kob^{\str}_{\kd{A}}(\sfB) \arrow[r, "\mcF_\varpi", dotted] & y\Kom^{\str}_{\kd{A}} \arrow[r, "H"] & \Mod_R
\end{tikzcd}
\]
where $\kos$ is the functor of \Cref{prop:kappa-functor}, and $y\Kob^{\str}_{\kd{A}}(\sfB) := \DGMod^{\kos, \str}_{\kd{A} / (\bfz)}(\Cob(\sfB))$. Similarly, $\kos\Kom^{\str}_{\kd{A}}$ and $y\Kom^{\str}_{\kd{A}}$ are abbreviations of $\DGMod^{\kos, \str}_{\kd{A}}$ and $\DGMod^{\kos, \str}_{\kd{A} / (\bfz)}$ considered over $\Mod_R$. The first dashed arrow is defined only on objects, and the dotted arrows only when $\sfB = \emptyset$. 

For a link diagram $L \in \Diag_*(\emptyset)$, we write
\[
    \kos\CKh_\varpi(L) := \mcF_\varpi(\kos[L]),
    \qquad
    y\CKh_\varpi(L) := \mcF_\varpi(y[L]),
\]
and
\[
    \kos\Kh_\varpi(L) := H(\kos\CKh_\varpi(L)),
    \qquad
    y\Kh_\varpi(L) := H(y\CKh_\varpi(L)),
\]
called the \emph{$\kos$-extended Khovanov homology} and the \emph{$y$-ified Khovanov homology} of $L$, with respect to the chosen $R$ and $h, t \in R$. Their invariance is proved in \Cref{subsec:invariance}.

\subsubsection{\texorpdfstring{$\kos$}{kappa}-extensions and \texorpdfstring{$y$}{y}-ifications}
\label{subsubsec:mod-z}

We close this subsection with general lemmas. \Cref{lem:mod-z} describes how a morphism of $\kos$-extensions descends to their $y$-ifications, and \Cref{lem:product-lift}, conversely, constructs a morphism of strict $\kos$-extensions from a chain map between the $y$-ifications. In the following, let $A$ be a linear dga over $B$ satisfying the strong degree condition \eqref{cond:degrees}, with degree $-1$ generators $\xi_i$ and degree $-2$ generators $u_k$, and with duals $y_i$ and $z_k$. In this case, $d^!(z_k) = 0$ by \eqref{eqn:dual-d}, so the differential $D$ of a $\kos$-extension over $\kd{A}$ commutes with every $z_k$, and is written as a polynomial in $\bfz$ as in \Cref{lem:A-dual-linear-form}. We also fix a curved subalgebra $\Lambda \subset \kd{A}$ containing every $z_k$.

\begin{lem}
\label{lem:z-decomposition}
    Let $(C \kd{A}, D)$ be a $\kos$-extension over $\kd{A}$, and write
    \[
        D = D_y + \sum_k F_k z_k + \cdots
    \]
    for its decomposition by $z$-degree, where $\cdots$ denotes terms of $z$-degree at least $2$. The operators $D_y$ and $F_k$ induce operators on the $y$-ification $C_y := C \kd{A} / (\bfz)$, which we denote by the same symbols. Then $D_y^2 = Z$ and $[D_y, F_k] = 0$.
\end{lem}

\begin{proof}
    This follows from $D^2 = Z$, as in the proof of \Cref{prop:F-chain}.
\end{proof}

\begin{lem}
\label{lem:mod-z}
    Let $(C \kd{A}, D)$ and $(C' \kd{A}, D')$ be $\kos$-extensions over $\kd{A}$, with $C_y, D_y, F_k$ and $C'_y, D'_y, F'_k$ as in \Cref{lem:z-decomposition}. Let $\Phi\colon C \kd{A} \to C' \kd{A}$ be a $\Lambda$-linear operator, written as $\Phi = \sum_J \varphi_J\, \bfz^J$ with operators $\varphi_J\colon C_y \to C'_y$ as in \Cref{lem:A-dual-linear-form}. Write $\varphi_0$ for the coefficient of $1$, and $\varphi_k$ for the coefficient of $z_k$. Then the coefficient of $1$ in $[D, \Phi]$ is $[D_y, \varphi_0]$, and the coefficient of $z_k$ is
    \[
        [D_y, \varphi_k] + (-1)^{|\Phi|} \big( F'_k \varphi_0 - \varphi_0 F_k \big) .
    \]
    Furthermore, the following holds.
    \begin{enumerate}
        \item If $\Phi$ is a chain map, then $\varphi_0$ is a chain map $(C_y, D_y) \to (C'_y, D'_y)$, which commutes with each $F_k$ up to the homotopy $-(-1)^{|\Phi|} \varphi_k$.
        \item If $\Phi$ is a homotopy equivalence over $\Lambda$, then $\varphi_0$ is a homotopy equivalence.
    \end{enumerate}
\end{lem}

\begin{proof}
    Put $\epsilon := (-1)^{|\Phi|}$. We have $F'_k z_k \varphi_0 = \epsilon\, F'_k \varphi_0 z_k$ and $\varphi_k z_k D_y = - \varphi_k D_y z_k$. The terms of $z$-degree at least $2$ in $D$ and $D'$ do not contribute to the coefficients of $1$ and $z_k$. Hence, in $[D, \Phi] = D' \Phi - \epsilon\, \Phi D$, the coefficients of $1$ and $z_k$ are $D'_y \varphi_0 - \epsilon\, \varphi_0 D_y = [D_y, \varphi_0]$ and
    \[
        D'_y \varphi_k + \epsilon\, \varphi_k D_y + \epsilon\, \big( F'_k \varphi_0 - \varphi_0 F_k \big)
        = [D_y, \varphi_k] + \epsilon\, \big( F'_k \varphi_0 - \varphi_0 F_k \big),
    \]
    where we used $|\varphi_k| = |\Phi| - 3$.

    Item (1) is immediate. For (2), let $\Psi$ be a homotopy inverse of $\Phi$, and let $H$ and $H'$ be $\Lambda$-linear operators with $\Psi \Phi - \id = [D, H]$ and $\Phi \Psi - \id = [D', H']$. Write $\psi_0$, $h_0$ and $h'_0$ for the coefficients of $1$ in $\Psi$, $H$ and $H'$. The coefficient of $1$ in a composite of $\Lambda$-linear operators is the composite of their coefficients of $1$. Hence, by the above, $\psi_0$ is a chain map with $\psi_0 \varphi_0 - \id = [D_y, h_0]$ and $\varphi_0 \psi_0 - \id = [D'_y, h'_0]$.
\end{proof}

\begin{lem}
\label{lem:product-lift}
    Let $(C \kd{A}, D)$ and $(C' \kd{A}, D')$ be strict $\kos$-extensions over $\kd{A}$, with $C_y, D_y, F_k$ and $C'_y, D'_y, F'_k$ as in \Cref{lem:z-decomposition}. Let $\mcS \subset \uEnd_B(C_y)$ be a graded-commutative subalgebra containing every $F_k$ and closed under $[D_y, -]$, and $\mcS' \subset \uEnd_B(C'_y)$ a similar one for $F'_k$ and $D'_y$. Let $\varphi\colon C_y \to C'_y$ be an operator of arbitrary degree satisfying $[D_y, \varphi] = 0$, but not necessarily $[F_k, \varphi] = 0$. Suppose there are degree $-3$ operators $\mcW_k \in \mcS$ and $\mcW'_k \in \mcS'$ such that for each $k$, 
    \begin{equation}
    \label{eqn:product-lift}
        \big( F'_k + [D'_y, \mcW'_k] \big)\, \varphi = \varphi\, \big( F_k + [D_y, \mcW_k] \big),
    \end{equation}
    as operators $C_y \to C'_y$. Put
    \[
        g := \prod_k \big( 1 + \mcW_k z_k \big) ,
        \qquad
        g' := \prod_k \big( 1 + \mcW'_k z_k \big) .
    \]
    Then the operator $\Phi := g' \varphi g^{-1}$ satisfies $[D, \Phi] = 0$ and $\Phi \equiv \varphi$ modulo $(\bfz)$. Furthermore, the following holds.
    \begin{enumerate}
        \item If $\varphi$ is invertible, then so is $\Phi$.
        \item If $\varphi$, $\mcW_k$ and $\mcW'_k$ are $\Lambda$-linear, then so is $\Phi$.
    \end{enumerate}
\end{lem}

\begin{proof}
    Since $D$ is strict and $d^! = \sum_i d^!(y_i)\, \del{y_i}$ has $z$-degree at most $1$, we have $D = D_y + \sum_k F_k z_k$, and likewise $D' = D'_y + \sum_k F'_k z_k$.

    The operators $\mcW_k z_k$ are even and commute with one another, since $\mcS$ is graded-commutative and every $z_k$ commutes with every operator on $C_y$. Moreover $(\mcW_k z_k)^2 = - \mcW_k^2 z_k^2 = 0$. So $g$ is invertible with inverse $g^{-1} = \prod_k (1 - \mcW_k z_k)$, and likewise $g'$. Put $\omega_k := [D_y, \mcW_k]$ and $\omega'_k := [D'_y, \mcW'_k]$.

    Since $g$ and $g'$ are even, the Leibniz rule gives
    \[
        [D, \Phi] = [D', g']\, \varphi g^{-1} + g' [D, \varphi]\, g^{-1} + (-1)^{|\varphi|} g' \varphi\, [D, g^{-1}].
    \]
    Since $D$ commutes with every $z_k$, and each $F_m z_m$ commutes with $\mcW_k$, we have $[D, \mcW_k z_k] = [D_y, \mcW_k]\, z_k = \omega_k z_k$. Since $\omega_k \in \mcS$ from the assumption, $\omega_k z_k$ commutes with every $\mcW_m z_m$. Moreover $(\omega_k z_k) (\mcW_k z_k) = 0$ by $z_k^2 = 0$. Hence
    \begin{align*}
        [D, g]
        &= \sum_k \prod_{m < k} (1 + \mcW_m z_m)\, [D, \mcW_k z_k] \prod_{m > k} (1 + \mcW_m z_m) \\
        &= \sum_k \omega_k z_k \prod_{m \neq k} (1 + \mcW_m z_m) \\
        &= \sum_k \omega_k z_k\, g,
    \end{align*}
    and hence $[D, g^{-1}] = - g^{-1} [D, g]\, g^{-1} = - \sum_k \omega_k z_k\, g^{-1}$. Likewise $[D', g'] = g' \, \sum_k \omega'_k z_k$.
    Since $[D_y, \varphi] = 0$ and $[z_k, \varphi] = 0$, we also have
    \[
        [D, \varphi] = \sum_k [F_k z_k, \varphi] = (-1)^{|\varphi|} \sum_k [F_k, \varphi]\, z_k .
    \]
    Substituting these and moving each $z_k$ past $\varphi$, we get
    \[
        [D, \Phi] = (-1)^{|\varphi|} g' \Big( \sum_k \big( [F_k, \varphi] + \omega'_k \varphi - \varphi \omega_k \big)\, z_k \Big) g^{-1} ,
    \]
    which vanishes by \eqref{eqn:product-lift}. The factors $g^{-1}$ and $g'$ are $1$ modulo $(\bfz)$, so $\Phi \equiv \varphi$, and $\Phi^{-1} = g \varphi^{-1} g'^{-1}$ if $\varphi$ is invertible. Finally, multiplication by $z_k$ is $\Lambda$-linear, since $z_k \in \Lambda$, so $g$ and $g'$ are $\Lambda$-linear if $\mcW_k$ and $\mcW'_k$ are.
\end{proof}

\begin{rem}
\label{rem:product-lift}
    Equation \eqref{eqn:product-lift} says that $\varphi$ commutes with the operators $F_k + [D_y, \mcW_k]$ and $F'_k + [D'_y, \mcW'_k]$, which are obtained from $F_k$ and $F'_k$ by adding the boundaries of the given homotopies $\mcW_k$ and $\mcW'_k$. The operators $g$ and $g'$ carry out this modification on the differentials. Indeed, from $[D, g] = \sum_k [D_y, \mcW_k]\, z_k\, g$ in the proof, we get
    \[
        g^{-1} D g = D_y + \sum_k \big( F_k + [D_y, \mcW_k] \big)\, z_k ,
    \]
    and similarly for $g'^{-1} D' g'$. Hence $\varphi$ commutes with the modified differentials, in the sense that $(g'^{-1} D' g')\, \varphi = (-1)^{|\varphi|}\, \varphi\, (g^{-1} D g)$. Then $\Phi = g' \varphi g^{-1}$ is obtained from $\varphi$ by conjugating back to $D$ and $D'$.
\end{rem}

\begin{rem}
\label{rem:product-lift-mod-z}
    \Cref{lem:mod-z} applied to $\Phi = g' \varphi g^{-1}$ of \Cref{lem:product-lift} recovers $\varphi$. Indeed, with $\epsilon := (-1)^{|\varphi|}$, the coefficients of $1$ and $z_k$ in $\Phi$ are $\varphi_0 = \varphi$ and $\varphi_k = \epsilon\, \mcW'_k \varphi - \varphi \mcW_k$. The homotopy $-\epsilon\, \varphi_k = \epsilon\, \varphi \mcW_k - \mcW'_k \varphi$ of \Cref{lem:mod-z}~(1) is the one given by \eqref{eqn:product-lift}, which can be rewritten as
    \[
        F'_k \varphi - \varphi F_k = [D_y, \epsilon\, \varphi \mcW_k - \mcW'_k \varphi] .
    \]
\end{rem}

\subsection{Dependence of the \texorpdfstring{$F_k$}{F\_k}-operators}
\label{subsec:F-dependence}

Although $u_1, \ldots, u_M$ are free generators of $\mcA^w_{n, l}$, they are far from independent as operators on $[T]$. We show that on $[T]$ every $u_k$ is an $R$-linear combination of $u_2$ and $u_3$ (\Cref{prop:tangle-u}), and that on $y[T]$ every $F_k$ is an $R$-linear combination of $F_1$, $F_2$ and $F_3$ (\Cref{prop:tangle-F}). 

\subsubsection{The \texorpdfstring{$u_k$}{u\_k}-operators on \texorpdfstring{$[T]$}{[T]}}

For $m \geq 0$, let $f_m \in \ZZ[e_1, e_2]$ be $h_m(Y, Y')$ written as a polynomial in $e_1 = Y + Y'$ and $e_2 = Y Y'$. From $h_m(Y, Y') = (Y + Y')\, h_{m - 1}(Y, Y') - Y Y'\, h_{m - 2}(Y, Y')$ we get
\[
    f_0 = 1, \qquad f_1 = e_1, \qquad f_m = e_1 f_{m - 1} - e_2 f_{m - 2} \quad (m \geq 2).
\]
Let $P_m(X) \in \ZZ[e_1, e_2][X]$ be $h_m(X, Y, Y')$ written as a polynomial in $e_1$, $e_2$ and $X$. Explicitly, $h_m(X, Y, Y') = \sum_{j = 0}^{m} X^j\, h_{m - j}(Y, Y')$ gives
\[
    P_m(X) = \sum_{j = 0}^{m} f_{m - j}\, X^j ,
\]
so for instance $P_0 = 1$, $P_1 = X + e_1$. Also put $P_{-1} := 0$. 
Hereafter we regard $f_m$ and $P_m(X)$ as elements of $R$ and $R[X]$ through $e_1 \mapsto h$ and $e_2 \mapsto -t$. As for $h_m$, we write $P_m(p) := P_m(x_p)$ for a regular point $p$.

\begin{lem}
\label{lem:roots}
    Let $p, q$ be regular points separated by a crossing $c$, and let $a$ be any regular point. Then for every $m \geq 0$,
    \[
        h_m(p, q)\, \chi_c = f_m\, \chi_c,
        \qquad
        h_m(a, p, q)\, \chi_c = P_m(a)\, \chi_c .
    \]
\end{lem}

\begin{proof}
    Put $x'_p := h - x_p$. Then $x_p + x'_p = h$, and $x_p x'_p = -t$ by $\varpi(x_p) = 0$. By admissibility, $\theta(p) \neq \theta(q)$, so \eqref{eqn:x-p-tangle} gives $x_p + x_q = h + \epsilon_p (X_p - X_q)$, and \Cref{lem:saddle} gives $x_q\, \chi_c = x'_p\, \chi_c$. Since $x_q$ commutes with $x_a$, $x_p$ and $\chi_c$ by \eqref{eqn:chi-commute}, we may replace $x_q$ by $x'_p$ in any polynomial in $x_a, x_p, x_q$ composed with $\chi_c$. So the claims follow from the definition of $f_m$ and $P_m$, since substituting $x_p, x'_p$ for $Y, Y'$ sends $e_1, e_2$ to $h, -t$.
\end{proof}

\begin{lem}
\label{lem:path-u}
    For every path $\gamma$ as in \eqref{eqn:path} and every $k \geq 1$,
    \[
        U_k(\gamma) = P_{k - 2}(p_0)\, U_2(\gamma) .
    \]
\end{lem}

\begin{proof}
    For $k = 1$ both sides vanish. Let $k \geq 2$ and fix $1 \leq s < r$. The points $p_s$ and $p_{s + 1}$ are separated by $c_s$, so \Cref{lem:roots} gives
    \[
        h_{k - 2}(p_0, p_s, p_{s + 1})\, \eta_s = P_{k - 2}(p_0)\, \eta_s .
    \]
    Composing with $\xi(\gamma|_s)$ from the left, which commutes with the coefficients, and summing over $s$ gives the claim by \eqref{eqn:u-k-gamma}.
\end{proof}

Next we reduce $P_m$ modulo $\varpi$. Since $\varpi(X)$ is monic of degree $2$, for every $m \geq -1$ there are unique $A_m, B_m \in R$ with
\begin{equation}
\label{eqn:A-B}
    P_m(X) \equiv A_m + B_m X \mod{\varpi(X)} .
\end{equation}
The recursion $P_m(X) = X P_{m - 1}(X) + f_m$ and $X^2 \equiv hX + t$ give
\[
    A_{-1} = B_{-1} = 0,
    \qquad
    A_m = t B_{m - 1} + f_m,
    \qquad
    B_m = A_{m - 1} + h B_{m - 1}
    \quad (m \geq 0) ,
\]
so in particular $(A_0, B_0) = (1, 0)$ and $(A_1, B_1) = (h, 1)$. 

\begin{prop}
\label{prop:tangle-u}
    On $[T]$,
    \[
        u_k = A_{k - 2}\, u_2 + B_{k - 2}\, v_2
    \]
    for every $k \geq 1$, where
    \[
        v_2 := \sum_i x_i\, U_2(\gamma_i) + \sum_j \bar{x}_j\, U_2(\bar{\gamma}_j) .
    \]
    In particular, $u_3 = h u_2 + v_2$, and every $u_k$ is an $R$-linear combination of $u_2$ and $u_3$.
\end{prop}

\begin{proof}
    For every path $\gamma$ as in \eqref{eqn:path}, \Cref{lem:path-u} and \eqref{eqn:A-B} give
    \[
        U_k(\gamma) = A_{k - 2}\, U_2(\gamma) + B_{k - 2}\, x_{p_0} U_2(\gamma) ,
    \]
    since $\varpi(x_{p_0}) = 0$. Summing over the paths $\gamma_i$ and $\bar{\gamma}_j$ gives the claim.
\end{proof}

\begin{prop}
\label{prop:u-unbounded}
    The operators $u_k$ on $[T]$ extend to every $k \geq 1$ by the right-hand side of \Cref{prop:tangle-u}, independently of $M \geq 3$.
\end{prop}

\begin{proof}
    By \Cref{prop:tangle-u} with any $M \geq k$, the right-hand side coincides with the operator given by \eqref{eqn:xi-u-for-tangle}, which does not involve $M$.
\end{proof}

\begin{rem}
    For an open braid $\beta$, \cite[Remark 3.10]{Sano:26} defines operators $u_k := A'_{k - 2}\, u_2 + B'_{k - 2}\, v'_2$ on $[\beta]$, with $v'_2 := \sum_i x_i\, U_2(\gamma_i)$. Here $A'_m, B'_m, C'_m \in R$ are the coefficients of the expansion
    \[
        h_{m + 1}(a, b) = A'_m\, (a + b) + B'_m\, ab + C'_m
    \]
    obtained from the recurrence of $h_{m + 1}$, for commuting $a, b$ with $\varpi(a) = \varpi(b) = 0$ (symbols are altered accordingly). Comparing with \eqref{eqn:h-two-root} of \Cref{lem:h-two-root} below for $x = b$, where $P_m(a) = A_m + B_m a$ and $(a + b - h)\, a = ab + t$, gives $A'_m = A_m$, $B'_m = B_m$. Moreover $v'_2 = v_2$, since an open braid has no closed components. Hence \Cref{prop:tangle-u} shows that the choice of \cite{Sano:26} coincides with the operators of \eqref{eqn:xi-u-for-tangle} on $[\beta]$.
\end{rem}

\subsubsection{The \texorpdfstring{$F_k$}{F\_k}-operators on \texorpdfstring{$y[T]$}{y[T]}}

We now pass from $u_k$ to $F_k$. First, we need the following identity.

\begin{lem}
\label{lem:h-two-root}
    Let $a, x$ be commuting elements of an $R$-algebra with $\varpi(x) = 0$. Then for every $m \geq -1$,
    \begin{equation}
    \label{eqn:h-two-root}
        h_{m + 1}(a, x) = f_{m + 1} + (a + x - h)\, P_m(a) .
    \end{equation}
\end{lem}

\begin{proof}
    Put $x' := h - x$. Then $x + x' = h$ and $x x' = -t$, so $h_{m + 1}(x, x') = f_{m + 1}$ and $h_m(x, x', a) = P_m(a)$ by the definitions of $f_{m + 1}$ and $P_m$. Hence, by \eqref{eqn:h-two-term},
    \[
        h_{m + 1}(a, x) - f_{m + 1} = h_{m + 1}(x, a) - h_{m + 1}(x, x') = (a - x')\, h_m(x, x', a) = (a + x - h)\, P_m(a) .
        \qedhere
    \]
\end{proof}

The following lemma shows that the path operator $F_k(\gamma)$ of \eqref{eqn:F-k-gamma} is a linear combination of $F_1(\gamma)$ and $F_2(\gamma)$ with coefficients polynomials in $x_{p_0}$, and of $F_1(\gamma)$, $F_2(\gamma)$ and $F_3(\gamma)$ with coefficients in $R$.

\begin{lem}
\label{lem:path-F}
    For every path $\gamma$ among $\gamma_i$ and $\bar{\gamma}_j$, written as in \eqref{eqn:path}, and every $k \geq 1$,
    \begin{equation}
    \label{eqn:path-F}
        F_k(\gamma) = \big( f_{k - 1} - h P_{k - 2}(p_0) \big)\, F_1(\gamma) + P_{k - 2}(p_0)\, F_2(\gamma) .
    \end{equation}
    Using the constants $A_m, B_m \in R$,
    \begin{equation}
    \label{eqn:path-F-R}
        F_k(\gamma) = (f_{k - 1} - h A_{k - 2} - t B_{k - 2})\, F_1(\gamma) + (A_{k - 2} - h B_{k - 2})\, F_2(\gamma) + B_{k - 2}\, F_3(\gamma) .
    \end{equation}
\end{lem}

\begin{proof}
    By \Cref{lem:path-u}, and \Cref{lem:h-two-root} with $a = x_{p_0}$, $x = x_{p_r}$ and $m = k - 2$, we have
    \begin{align*}
        F_k(\gamma)
        &= U_k(\gamma) + h_{k - 1}(p_0, p_r)\, \del{y_\gamma} \\
        &= P_{k - 2}(p_0)\, U_2(\gamma) + \big( f_{k - 1} + (x_{p_0} + x_{p_r} - h)\, P_{k - 2}(p_0) \big)\, \del{y_\gamma} \\
        &= \big( f_{k - 1} - h P_{k - 2}(p_0) \big)\, \del{y_\gamma} + P_{k - 2}(p_0) \big( U_2(\gamma) + (x_{p_0} + x_{p_r})\, \del{y_\gamma} \big) \\
        &= \big( f_{k - 1} - h P_{k - 2}(p_0) \big)\, F_1(\gamma) + P_{k - 2}(p_0)\, F_2(\gamma) .
    \end{align*}
    The last equality holds since $F_1(\gamma) = \del{y_\gamma}$ and $F_2(\gamma) = U_2(\gamma) + (x_{p_0} + x_{p_r})\, \del{y_\gamma}$, by $U_1(\gamma) = 0$ and $h_0 = 1$. This proves \eqref{eqn:path-F}.

    For \eqref{eqn:path-F-R}, since $\varpi(x_{p_0}) = 0$, we have $P_{k - 2}(p_0) = A_{k - 2} + B_{k - 2}\, x_{p_0}$ by \eqref{eqn:A-B}, so \eqref{eqn:path-F} becomes
    \[
        F_k(\gamma) = (f_{k - 1} - h A_{k - 2})\, F_1(\gamma) + A_{k - 2}\, F_2(\gamma) + B_{k - 2}\, x_{p_0} \big( F_2(\gamma) - h F_1(\gamma) \big) .
    \]
    For $k = 3$, we have $f_2 = h^2 + t$ and $(A_1, B_1) = (h, 1)$, so this reads $F_3(\gamma) = t F_1(\gamma) + h F_2(\gamma) + x_{p_0} (F_2(\gamma) - h F_1(\gamma))$. Substituting $x_{p_0} (F_2(\gamma) - h F_1(\gamma)) = F_3(\gamma) - h F_2(\gamma) - t F_1(\gamma)$ gives \eqref{eqn:path-F-R}.
\end{proof}

\begin{prop}
\label{prop:tangle-F}
    On $y[T]$, for every $k \geq 1$,
    \begin{equation}
    \label{eqn:tangle-F}
        F_k = (f_{k - 1} - h A_{k - 2} - t B_{k - 2})\, F_1 + (A_{k - 2} - h B_{k - 2})\, F_2 + B_{k - 2}\, F_3.
    \end{equation}
\end{prop}

\begin{proof}
    Sum \eqref{eqn:path-F-R} over the paths $\gamma_i$ and $\bar{\gamma}_j$, and use \eqref{eqn:F-k-paths}.
\end{proof}

\begin{prop}
\label{prop:F-unbounded}
    The operators $F_k$ on $y[T]$ extend to every $k \geq 1$ by the right-hand side of \eqref{eqn:tangle-F}, independently of $M \geq 3$. Moreover, on $y[T]$, we have $[D_y, F_k] = 0$ and $[F_k, F_m] = 0$ for all $k, m \geq 1$.
\end{prop}

\begin{proof}
    As in the proof of \Cref{prop:u-unbounded}, the first claim follows from \Cref{prop:tangle-F} and \eqref{eqn:Dy-F-tangle}. For $k, m \leq 3$ the relations are \Cref{prop:F-chain}, and the general case follows from \Cref{prop:tangle-F}.
\end{proof}

Thus, taking $M = 3$ would suffice to generate all the $u_k$-operators on $[T]$ and all the $F_k$-operators on $y[T]$. Nevertheless, we keep $M$ arbitrary, for the reason explained in \Cref{sec:intro}.

\subsubsection{\texorpdfstring{$u_k$}{u\_k}-operators on \texorpdfstring{$[K]$}{[K]}}
\label{subsubsec:knot-u}

Let $K$ be a knot diagram with basepoint $P$, regarded as an object of $\Diag_*(\emptyset)$, which has $n = 0$ and $l = 1$. The base ring is $R_1 = R[x]$ with $x$ acting as $x_P$, and $u_k = U_k(\gamma_K)$, where $\gamma_K$ is the loop of \eqref{eqn:path} traversing $K$ once from $P$. In this case, the higher $u_k$ become even simpler: they are linear polynomial multiples of $u_2$.

\begin{prop}
\label{prop:knot-u}
    On $[K]$, for every $k \geq 1$,
    \[
        u_k = (A_{k - 2} + B_{k - 2}\, x)\, u_2 ,
    \]
    where $A_{k - 2}, B_{k - 2}$ are given in \eqref{eqn:A-B}.
\end{prop}

\begin{proof}
    This is \Cref{prop:tangle-u} for $T = K$, since $v_2 = x\, U_2(\gamma_K) = x\, u_2$.
\end{proof}

\begin{cor}
\label{cor:knot-u-ht-zero}
    If $h = t = 0$, then on $[K]$, $u_3 = x u_2$ and $u_k = 0$ for $k \geq 4$.
\end{cor}

\begin{proof}
    By \Cref{prop:knot-u}, it suffices to show $(A_1, B_1) = (0, 1)$ and $A_m = B_m = 0$ for $m \geq 2$. Indeed, the recursion $f_m = h f_{m - 1} + t f_{m - 2}$ gives $f_m = 0$ for $m \geq 1$, and then the recursion for $A_m, B_m$ gives these values.
\end{proof}

\begin{rem}
\label{rem:char-two}
    If $2 = 0$ in $R$, we have $u_2 = 0$ and hence $u_k = 0$ for all $k$. Indeed, for any pair of crossings $c \neq c'$, the term $\chi_c \chi_{c'}$ appears exactly four times in $U_2(\gamma_K)$ with coefficient $h_0 = 1$. The terms with $c_{s'} = c_s$ vanish since $\chi_c^2 = 0$.
\end{rem}

Later in \Cref{cor:knot-y-complex}, we prove that $[K]$ is a subcomplex of $y[K]$, and that $F_k$ on $y[K]$ restricts to $u_k$. Thus, all of \Cref{prop:knot-u,cor:knot-u-ht-zero,rem:char-two} hold after replacing $u_k$ with $F_k$. Compare \Cref{prop:knot-u} with \Cref{prop:tangle-F}, where $F_k$ is written as an $R$-linear combination of $F_1, F_2, F_3$. Substituting $F_1 = 0$ and $F_3 = (x + h)\, F_2$ on $[K]$ recovers \Cref{prop:knot-u}. Note that this need not hold on $y[K]$.

\subsection{Paths in dgas}
\label{subsec:paths}

As a preparation for the next \Cref{subsec:composition}, we generalize the notion of a path in a tangle diagram $T$ \eqref{eqn:path} to one in a general dga, and study how the corresponding operators behave under concatenation. 

\subsubsection{Paths and path operators}

A \emph{path} $\gamma$ in a dga $A$ from $P$ to $P'$, denoted $\gamma\colon P \to P'$, is a sequence
\begin{equation}
\label{eqn:abstract-path}
    \gamma\colon P = p_0 \xrightarrow{\ \eta_0\ } p_1 \xrightarrow{\ \eta_1\ } \cdots \xrightarrow{\ \eta_{r - 1}\ } p_r = P',
\end{equation}
in which the $p_s$ are formal symbols, called the \emph{points} of $\gamma$, each carrying a degree $0$ element $x_{p_s}$ of $A$ with $d(x_{p_s}) = 0$, and each $\eta_s$ is a degree $-1$ element of $A$, called a \emph{step} of $\gamma$, satisfying
\begin{equation}
\label{eqn:abstract-d-eta}
    d(\eta_s) = x_{p_s} - x_{p_{s + 1}} ,
\end{equation}
and in which the elements $x_{p_s}$ and $\eta_s$ all commute with one another strictly, that is, $\eta_s^2 = 0$ as well. We call $r$ the \emph{length} of $\gamma$. We allow $r = 0$, in which case $\gamma$ consists of the single point $P = P'$. The \emph{concatenation} $\gamma * \gamma'\colon P \to P''$ of $\gamma\colon P \to P'$ and $\gamma'\colon P' \to P''$ is defined in the obvious way, provided that the points and steps of $\gamma$ commute with those of $\gamma'$.

The \emph{linear} and \emph{quadratic path operators} are defined by the same formulas as \eqref{eqn:xi-gamma} and \eqref{eqn:u-k-gamma},
\begin{equation}
\label{eqn:abstract-xi-u}
    \xi(\gamma) := \sum_{0 \leq s < r} \eta_s,
    \qquad
    U_k(\gamma) := \sum_{1 \leq s < r} h_{k - 2} ( p_0, p_s, p_{s + 1} )\, \xi(\gamma|_s)\, \eta_s ,
\end{equation}
where $\gamma|_s$ is as before, and $h_m(p, q, \ldots)$ stands for $h_m(x_p, x_q, \ldots)$. We have 
\[
    d(\xi_\gamma) = x_{p_0} - x_{p_r}
\]
by telescoping, and for every $k \geq 1$ we have
\begin{equation}
\label{eqn:abstract-d-u}
    d(U_k(\gamma))
    = h_{k - 1}(p_0, p_r)\, \xi_\gamma
    - \sum_{0 \leq s < r} h_{k - 1}(p_s, p_{s + 1})\, \eta_s .
\end{equation}
Indeed, the recursive formula \eqref{eqn:decompose-last} for $U_k$ holds for a path $\gamma = \alpha * \beta$ with $\beta$ of length $1$, and the proof of \Cref{lem:u-k-gamma} works verbatim.

A path of crossings of \eqref{eqn:path} is a path in this sense, taken in the dga $\mcS(T)$ with $\eta_s = \epsilon_{p_s} \chi_{c_s}$. The commutativity required above holds automatically, since $\mcS(T)$ is strictly graded-commutative.

\subsubsection{Concatenation of paths}

Next, we study how $\xi(\gamma)$ and $U_k(\gamma)$ behave under concatenation of paths. For paths $\alpha\colon P \to P'$ and $\beta\colon P' \to P''$, \eqref{eqn:abstract-xi-u} gives
\[
    \xi(\alpha * \beta) = \xi(\alpha) + \xi(\beta) .
\]
To describe $U_k(\alpha * \beta)$, we introduce the following notion. A \emph{valued path} in a dga $A$ is a pair $(\alpha, v_\alpha)$ of a path $\alpha$ in $A$ and an even element $v_\alpha$ of $A$. For two valued paths $(\alpha, v_\alpha)$, $(\beta, v_\beta)$ with $\alpha\colon P \to P'$ and $\beta\colon P' \to P''$, define a binary operation,
\begin{equation}
\label{eqn:circledast}
    (\alpha, v_\alpha) \circledast_k (\beta, v_\beta)
    := \big( \alpha * \beta,\ v_\alpha + v_\beta + h_{k - 2}(P, P', P'')\, \xi_\alpha \xi_\beta \big).
\end{equation}
When $k$ is fixed and the values associated to the paths are clear from the context, we abbreviate $(\alpha, v_\alpha) \circledast_k (\beta, v_\beta)$ by $\alpha \circledast \beta$. Moreover, for even elements $v, w$ of $A$ we define $(\alpha, v) + (\alpha, w) := (\alpha, v + w)$, and also abbreviate this as $(\alpha, v) + w$. 

In \Cref{prop:decompose}, we show that the value of $\alpha \circledast \beta$, with $\alpha$ and $\beta$ carrying $U_k(\alpha)$ and $U_k(\beta)$, coincides with $U_k(\alpha * \beta)$ up to an explicit boundary. To this end, let
\[
    P_0 \xrightarrow{\ \alpha\ } P_1 \xrightarrow{\ \beta\ } P_2 \xrightarrow{\ \gamma\ } P_3
\]
be three consecutive paths, each carrying an arbitrary even element. The valued paths $(\alpha \circledast \beta) \circledast \gamma$ and $\alpha \circledast (\beta \circledast \gamma)$ have the same path component, but in general different values. We call the difference of their values the \emph{$k$-th associator} of the triple.

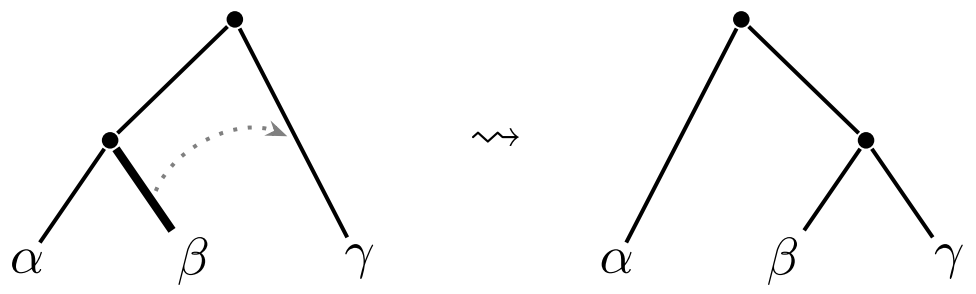
\begin{figure}[t]
    \centering
    \begin{tikzpicture}[line width=0.75pt,
    every node/.style = {inner sep = 1pt},
    dot/.style = {circle, fill, inner sep = 1.1pt},
]
\begin{scope}
    \node (l1) at (0.00, 0) {$\alpha$};
    \node (l2) at (1.10, 0) {$\beta$};
    \node (l3) at (2.20, 0) {$\gamma$};
    \node[dot] (la) at (0.550, 0.8) {};
    \node[dot] (lr) at (1.375, 1.6) {};
    \draw (la) -- (l1);  \draw[line width=1.6pt] (la) -- (l2);
    \draw (lr) -- (la);  \draw (lr) -- (l3);
    \draw[black!50, dotted, -{Stealth[length=4pt]}, bend left = 45, shorten <= 2pt, shorten >= 2pt]
        ($(la)!0.5!(l2)$) to ($(lr)!0.5!(l3)$);
\end{scope}

\node at (3.10, 0.8) {$\rightsquigarrow$};

\begin{scope}[xshift = 3.9cm]
    \node (r1) at (0.00, 0) {$\alpha$};
    \node (r2) at (1.10, 0) {$\beta$};
    \node (r3) at (2.20, 0) {$\gamma$};
    \node[dot] (rb) at (1.650, 0.8) {};
    \node[dot] (rr) at (0.825, 1.6) {};
    \draw (rb) -- (r2);  \draw (rb) -- (r3);
    \draw (rr) -- (r1);  \draw (rr) -- (rb);
\end{scope}
\end{tikzpicture}
    \caption{The two bracketings in the associator. The lower node slides from the left pair to the right pair, modulo the boundary $d(\nu(\alpha, \beta, \gamma))$.}
    \label{fig:associator-trees}
\end{figure}

\begin{prop}
\label{prop:associator}
    The $k$-th associator is the boundary of
    \begin{equation}
    \label{eqn:nu}
        \nu_k(\alpha, \beta, \gamma)
        := h_{k - 3}(P_0, P_1, P_2, P_3)\, \xi_\alpha \xi_\beta \xi_\gamma ,
    \end{equation}
    that is,
    \[
        (\alpha \circledast_k \beta) \circledast_k \gamma
        - \alpha \circledast_k (\beta \circledast_k \gamma)
        = \big( \alpha * \beta * \gamma,\ d(\nu_k(\alpha, \beta, \gamma)) \big) .
    \]
    In particular, the associator is strictly zero for $k = 1, 2$.
\end{prop}

See \Cref{fig:associator-trees} for a graphical interpretation of \Cref{prop:associator}.

\begin{proof}
    Let $v_\alpha, v_\beta, v_\gamma$ be the elements carried by $\alpha, \beta, \gamma$. By \eqref{eqn:circledast}, the values of $(\alpha \circledast \beta) \circledast \gamma$ and $\alpha \circledast (\beta \circledast \gamma)$ are
    \begin{align*}
        &v_\alpha + v_\beta + v_\gamma + h_{k - 2}(P_0, P_1, P_2)\, \xi_\alpha \xi_\beta + h_{k - 2}(P_0, P_2, P_3)\, (\xi_\alpha + \xi_\beta) \xi_\gamma , \\
        &v_\alpha + v_\beta + v_\gamma + h_{k - 2}(P_1, P_2, P_3)\, \xi_\beta \xi_\gamma + h_{k - 2}(P_0, P_1, P_3)\, \xi_\alpha (\xi_\beta + \xi_\gamma) ,
    \end{align*}
    respectively. Put $H := h_{k - 3}(P_0, P_1, P_2, P_3)$. By \eqref{eqn:h-two-term} and \eqref{eqn:abstract-d-eta}, the coefficients of $\xi_\alpha \xi_\beta$, $\xi_\alpha \xi_\gamma$ and $\xi_\beta \xi_\gamma$ in the associator are
    \begin{alignat*}{2}
        h_{k - 2}(P_0, P_1, P_2) - h_{k - 2}(P_0, P_1, P_3) &= (x_{P_2} - x_{P_3})\, H &&= \phantom{-} d(\xi_\gamma)\, H , \\
        h_{k - 2}(P_0, P_2, P_3) - h_{k - 2}(P_0, P_1, P_3) &= (x_{P_2} - x_{P_1})\, H &&= - d(\xi_\beta)\, H , \\
        h_{k - 2}(P_0, P_2, P_3) - h_{k - 2}(P_1, P_2, P_3) &= (x_{P_0} - x_{P_1})\, H &&= \phantom{-} d(\xi_\alpha)\, H .
    \end{alignat*}
    Hence the associator is
    \[
        d(\xi_\gamma)\, H\, \xi_\alpha \xi_\beta - d(\xi_\beta)\, H\, \xi_\alpha \xi_\gamma + d(\xi_\alpha)\, H\, \xi_\beta \xi_\gamma
        = d(H\, \xi_\alpha \xi_\beta \xi_\gamma)
        = d(\nu(\alpha, \beta, \gamma)) ,
    \]
    by the Leibniz rule and super-commutativity, and since $H$ is even and killed by $d$.
\end{proof}

\begin{rem}
\label{rem:composition-bracketing}
    The rule \eqref{eqn:circledast} is modeled on the comultiplication $\Delta$ of \cite[Definition 3.7]{GHM:24}, for which
    \[
        \Delta(u_k) = u_k \otimes 1 + 1 \otimes u_k + \sum_i h_{k - 2}\big( x_i, x'_i, x''_i \big)\, \xi_i \otimes \xi_i .
    \]
    Its three terms match those of \eqref{eqn:circledast}, with $x_i, x'_i, x''_i$ the three points $P, P', P''$ of the concatenation and $\xi_i \otimes \xi_i$ our $\xi_\alpha \xi_\beta$. \Cref{prop:associator} is analogous to the failure of that comultiplication to be strictly coassociative, and \eqref{eqn:nu} to the homotopy
    \[
        \delta^{(3)}(u_k) = \sum_i h_{k - 3}(x_i, x'_i, x''_i, x'''_i)\, \xi_i \otimes \xi_i \otimes \xi_i
    \]
    of \cite[Appendix A]{GHM:24}, whose four variables are the four points of a three-fold concatenation. Furthermore, their \cite[Remark A.3]{GHM:24} states that all the higher coproducts vanish on $u_2$, similar to our $\nu$ being identically zero for $k = 2$. 
\end{rem}

The following proposition describes the operator $U_k(\gamma)$ of \eqref{eqn:abstract-xi-u} by iterating $\circledast$ along $\gamma$.

\begin{prop}
\label{prop:left-bracketed}
    Let $\gamma$ be a path of \eqref{eqn:abstract-path} of length $r \geq 2$. Then
    \begin{equation}
    \label{eqn:left-bracketed}
        \big( \gamma, U_k(\gamma) \big)
        = \big( \cdots \big( (\eta_0 \circledast \eta_1) \circledast \eta_2 \big) \circledast \cdots \big) \circledast \eta_{r - 1} .
    \end{equation}
    Here, each step $\eta_s$ is regarded as a valued path of length $1$ carrying the value $U_k(\eta_s) = 0$. 
\end{prop}

\begin{proof}
    Regard the initial subpath $\gamma|_s$ as a valued path carrying $U_k(\gamma|_s)$. Note that $\gamma|_1 = \eta_0$ and $\gamma|_r = \gamma$. The decomposition $\gamma|_{s + 1} = \gamma|_s * \eta_s$ has its second factor of length $1$, so \eqref{eqn:decompose-last} gives
    \[
        \big( \gamma|_{s + 1}, U_k(\gamma|_{s + 1}) \big) = \gamma|_s \circledast \eta_s
        \qquad (1 \leq s < r) ,
    \]
    and induction on $s$ gives \eqref{eqn:left-bracketed}.
\end{proof}

Let $\gamma$ be a path of length $r$ as in \eqref{eqn:abstract-path}, decomposed as $\gamma\colon P \xrightarrow{\ \alpha\ } P' \xrightarrow{\ \beta\ } P''$ with $\beta$ of length $m$. Rewrite the steps of $\beta$ as $\eta'_s = \eta_{r - m + s}$ $(s = 0, \ldots, m - 1)$. For $1 \leq s \leq m$, let $\beta|_s$ be the initial subpath of $\beta$ with the steps $\eta'_0, \ldots, \eta'_{s - 1}$, so that $\beta|_1 = \eta'_0$ and $\beta|_m = \beta$. Put
\begin{equation}
\label{eqn:V-alpha-beta}
    V_k(\alpha, \beta) := \sum_{1 \leq s < m} \nu\big( \alpha, \beta|_s, \eta'_s \big) .
\end{equation}
By \eqref{eqn:nu}, $V_k(\alpha, \beta)$ is a polynomial in $x_{p_0}, \ldots, x_{p_r}$ and $\eta_0, \ldots, \eta_{r - 1}$ of degree $-3$, and $V_k(\alpha, \beta) = 0$ for $k \leq 2$.

\begin{prop}
\label{prop:decompose}
    Let $k \geq 1$, and let $\alpha$ and $\beta$ be as above, carrying $U_k(\alpha)$ and $U_k(\beta)$. Then
    \[
        \big( \alpha * \beta,\ U_k(\alpha * \beta) \big) = \alpha \circledast \beta + d(V_k(\alpha, \beta)) ,
    \]
    namely,
    \begin{equation}
    \label{eqn:decompose}
        U_k(\alpha * \beta) = U_k(\alpha) + U_k(\beta) + h_{k - 2}(P, P', P'')\, \xi_\alpha \xi_\beta + d(V_k(\alpha, \beta)) .
    \end{equation}
\end{prop}

\begin{figure}[t]
    \centering
    \begin{tikzpicture}[line width=0.75pt,
    every node/.style = {inner sep = 1pt},
    dot/.style = {circle, fill, inner sep = 1.1pt},
]
\begin{scope}
    \node (a1) at (0.0, 0) {$\eta_0$};
    \node (a2) at (0.6, 0) {$\eta_1$};
    \node (a3) at (1.2, 0) {$\eta_2$};
    \node (a4) at (1.8, 0) {$\eta_3$};
    \node (a5) at (2.4, 0) {$\eta_4$};
    \node[dot] (ap) at (0.300, 0.7) {};
    \node[dot] (aq) at (0.750, 1.4) {};
    \node[dot] (ar) at (1.275, 2.1) {};
    \node[dot, label = {above:$\gamma$}] (as) at (1.840, 2.8) {};
    \draw (ap) -- (a1);  \draw (ap) -- (a2);
    \draw (aq) -- (ap);  \draw[line width=1.6pt] (aq) -- (a3);
    \draw (ar) -- (aq);  \draw (ar) -- (a4);
    \draw (as) -- (ar);  \draw (as) -- (a5);
    \draw[black!50, dotted, -{Stealth[length=4pt]}, bend left = 45, shorten <= 2pt, shorten >= 2pt]
        ($(aq)!0.5!(a3)$) to ($(ar)!0.5!(a4)$);
\end{scope}

\node at (3.10, 1.4) {$\rightsquigarrow$};

\begin{scope}[xshift = 3.9cm]
    \node (b1) at (0.0, 0) {$\eta_0$};
    \node (b2) at (0.6, 0) {$\eta_1$};
    \node (b3) at (1.2, 0) {$\eta_2$};
    \node (b4) at (1.8, 0) {$\eta_3$};
    \node (b5) at (2.4, 0) {$\eta_4$};
    \node[dot] (bp) at (0.300, 0.7) {};
    \node[dot] (bq) at (1.500, 0.7) {};
    \node[dot] (br) at (0.900, 1.4) {};
    \node[dot] (bs) at (1.650, 2.1) {};
    \draw (bp) -- (b1);  \draw (bp) -- (b2);
    \draw (bq) -- (b3);  \draw (bq) -- (b4);
    \draw (br) -- (bp);  \draw[line width=1.6pt] (br) -- (bq);
    \draw (bs) -- (br);  \draw (bs) -- (b5);
    \draw[black!50, dotted, -{Stealth[length=4pt]}, bend left = 45, shorten <= 2pt, shorten >= 2pt]
        ($(br)!0.5!(bq)$) to ($(bs)!0.5!(b5)$);
\end{scope}

\node at (7.00, 1.4) {$\rightsquigarrow$};

\begin{scope}[xshift = 7.8cm]
    \node (c1) at (0.0, 0) {$\eta_0$};
    \node (c2) at (0.6, 0) {$\eta_1$};
    \node (c3) at (1.2, 0) {$\eta_2$};
    \node (c4) at (1.8, 0) {$\eta_3$};
    \node (c5) at (2.4, 0) {$\eta_4$};
    \node[dot, label = {left:$\alpha$}] (cp) at (0.300, 0.7) {};
    \node[dot] (cq) at (1.500, 0.7) {};
    \node[dot, label = {right:$\beta$}] (cr) at (1.950, 1.4) {};
    \node[dot] (cs) at (1.125, 2.1) {};
    \draw (cp) -- (c1);  \draw (cp) -- (c2);
    \draw (cq) -- (c3);  \draw (cq) -- (c4);
    \draw (cr) -- (cq);  \draw (cr) -- (c5);
    \draw (cs) -- (cp);  \draw (cs) -- (cr);
\end{scope}
\end{tikzpicture}
    \caption{The two sides of \eqref{eqn:decompose} for $\alpha = \eta_0 * \eta_1$ and $\beta = \eta_2 * \eta_3 * \eta_4$, each tree standing for an iterate of \eqref{eqn:circledast} over the steps of $\gamma$. Each arrow $\rightsquigarrow$ is \Cref{prop:associator} at one node, and the thick leg is the one passed through that node, as indicated by the red arrow.}
    \label{fig:decompose-trees}
\end{figure}
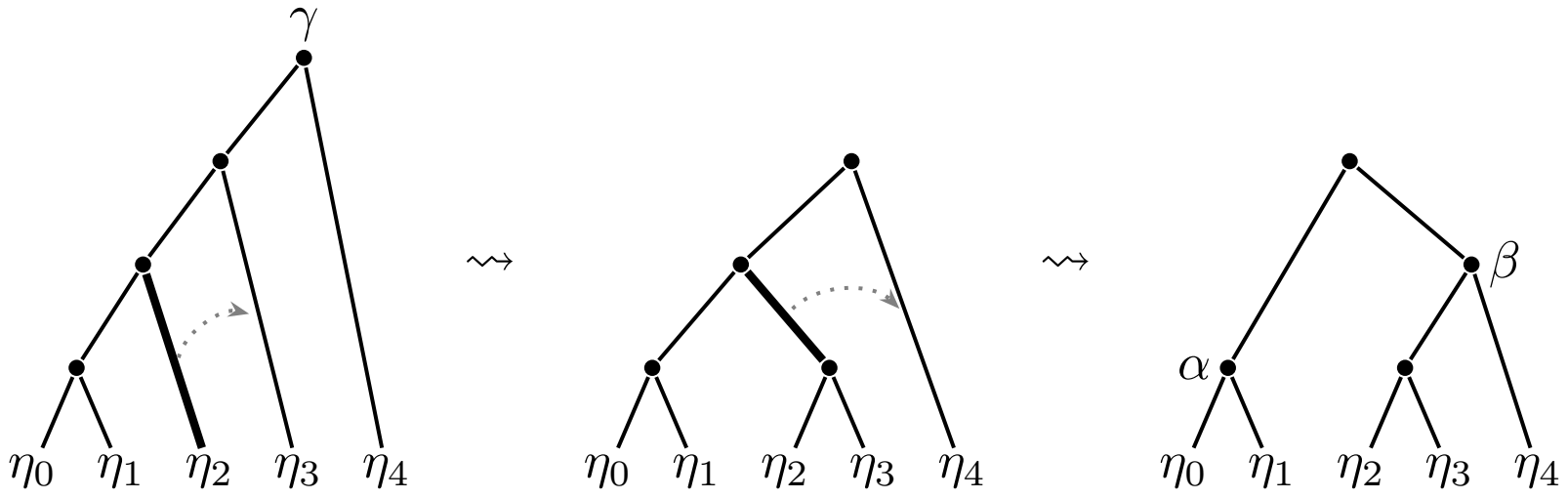

\begin{proof}
    Here, we denote any valued path by its path, assuming that it carries the value $U_k$ of \eqref{eqn:abstract-xi-u}. Applying \eqref{eqn:left-bracketed} to $\gamma = \alpha * \beta$, and then to $\alpha$, we get
    \[
        \gamma
        = \big( \cdots \big( (\alpha \circledast \eta'_0) \circledast \eta'_1 \big) \circledast \cdots \big) \circledast \eta'_{m - 1} .
    \]
    For $1 \leq s < m$, \Cref{prop:associator} applied to the consecutive paths $\alpha$, $\beta|_s$ and $\eta'_s$ gives
    \begin{align*}
        (\alpha \circledast \beta|_s) \circledast \eta'_s
        &= \alpha \circledast (\beta|_s \circledast \eta'_s) + d(\nu(\alpha, \beta|_s, \eta'_s)) \\
        &= \alpha \circledast \beta|_{s + 1} + d(\nu(\alpha, \beta|_s, \eta'_s)) ,
    \end{align*}
    the second equality by \eqref{eqn:decompose-last} for $\beta|_{s + 1}$. Since $(\gamma' + a) \circledast \gamma'' = \gamma' \circledast \gamma'' + a$ for any consecutive valued paths $\gamma', \gamma''$ and any even element $a$ of $A$ by \eqref{eqn:circledast}, applying this for $s = 1, \ldots, m - 1$ in turn gives
    \[
        \gamma
        = \alpha \circledast \beta + d(V_k(\alpha, \beta))
    \]
    by \eqref{eqn:V-alpha-beta}. 
\end{proof}

\Cref{fig:decompose-trees} illustrates the proof: each red arrow passes $\beta|_s$ through the node of $\eta'_s$, and yields $\nu(\alpha, \beta|_s, \eta'_s)$.

We generalize \Cref{prop:decompose} to decompositions into any number of subpaths. A \emph{decomposition} of a path $\gamma$ is a sequence $\wt{\gamma} = (\wt{\gamma}_0, \ldots, \wt{\gamma}_{N - 1})$ of consecutive subpaths $\wt{\gamma}_s\colon P_s \to P_{s + 1}$ with $\gamma = \wt{\gamma}_0 * \cdots * \wt{\gamma}_{N - 1}$. The \emph{coarse path} obtained from the decomposition $\wt{\gamma}$ is
\[
    c(\wt{\gamma})\colon P_0 \xrightarrow{\ \xi(\wt{\gamma}_0)\ } P_1 \xrightarrow{\ \xi(\wt{\gamma}_1)\ } \cdots \xrightarrow{\ \xi(\wt{\gamma}_{N - 1})\ } P_N ,
\]
with one step for each piece. Its steps are odd, commute with one another and with the $x_{P_s}$, and satisfy $d(\xi(\wt{\gamma}_s)) = x_{P_s} - x_{P_{s + 1}}$ by telescoping, so $c(\wt{\gamma})$ is a path in $A$. The operator $U_k(c(\wt{\gamma}))$ serves as a correction term for $U_k$ when decomposing $\gamma$ into subpaths.

\begin{prop}
\label{prop:decompose-iterated}
    Let $k \geq 1$, and let $\wt{\gamma} = (\wt{\gamma}_0, \ldots, \wt{\gamma}_{N - 1})$ be a decomposition of a path $\gamma$. Put
    \[
        W_k(\wt{\gamma}) := \sum_{1 \leq s < N} V_k\big( c(\wt{\gamma})|_s, \wt{\gamma}_s \big) ,
    \]
    with $V_k$ as in \eqref{eqn:V-alpha-beta} and $c(\wt{\gamma})|_s$ the initial subpath of $c(\wt{\gamma})$ of length $s$. Then
    \begin{equation}
    \label{eqn:decompose-iterated}
        U_k(\gamma)
        = \sum_{0 \leq s < N} U_k(\wt{\gamma}_s)
          + U_k(c(\wt{\gamma}))
          + d(W_k(\wt{\gamma})) .
    \end{equation}
\end{prop}

\begin{proof}
    By \eqref{eqn:abstract-xi-u} for the coarse path,
    \[
        U_k(c(\wt{\gamma})) = \sum_{1 \leq s < N} h_{k - 2}\big( P_0, P_s, P_{s + 1} \big)\, \xi(c(\wt{\gamma})|_s)\, \xi(\wt{\gamma}_s) .
    \]
    We show \eqref{eqn:decompose-iterated} in this form by induction on $N$, the case $N \leq 1$ being trivial. For $N = 2$ this is \eqref{eqn:decompose}. For $N > 2$, put $\alpha := \wt{\gamma}_0 * \cdots * \wt{\gamma}_{N - 2}$, so that $\gamma = \alpha * \wt{\gamma}_{N - 1}$. Apply \Cref{prop:decompose} to this decomposition, and the inductive hypothesis to $\alpha$ with the decomposition $(\wt{\gamma}_0, \ldots, \wt{\gamma}_{N - 2})$. By \eqref{eqn:nu}, $V_k(\alpha, \beta)$ depends on $\alpha$ only through its end points and $\xi_\alpha$, and $\xi_\alpha = \xi(c(\wt{\gamma})|_{N - 1})$. So the two remaining terms of \eqref{eqn:decompose} are those with $s = N - 1$ in the sum above and in $W_k(\wt{\gamma})$.
\end{proof}

A path may contain a \emph{backtracking}, a step immediately followed by its negative reversal. Such a backtracking can be removed without changing $\xi$ and $U_k$. This will be used in the proof of \Cref{lem:tree-basepoint-operators}. 

\begin{lem}
\label{lem:path-insertion}
    Let $\alpha\colon P \to P'$ and $\beta\colon P' \to P''$ be paths in a dga. Let $\zeta$ be an odd element with $d(\zeta) = x_{P'} - x_Q$ for a further point $Q$, such that
    \[
        \gamma' := \alpha * \Big(
        \begin{tikzcd}
            P' \arrow[r, "\zeta"] & Q \arrow[r, "-\zeta"] & P'
        \end{tikzcd}
        \Big) * \beta
    \]
    is a path. Then $\gamma := \alpha * \beta$ is also a path, and $\xi(\gamma') = \xi(\gamma)$, $U_k(\gamma') = U_k(\gamma)$.
\end{lem}

\begin{proof}
    The points and steps of $\gamma$ are among those of $\gamma'$, so $\gamma$ is a path. The two new steps add $\zeta - \zeta = 0$ to the sum of the steps, so $\xi(\gamma') = \xi(\gamma)$. In \eqref{eqn:abstract-xi-u} for $\gamma'$, the terms whose step $\eta_s$ lies in $\alpha$ are those of $\gamma$. The terms of the two new steps contribute
    \[
        h_{k - 2}(P, P', Q)\, \xi_\alpha \zeta + h_{k - 2}(P, Q, P')\, (\xi_\alpha + \zeta)(-\zeta) = 0 ,
    \]
    since $h_{k - 2}$ is symmetric and $\zeta^2 = 0$. For a step in $\beta$, the two new steps add $\zeta - \zeta = 0$ to the sum of the steps before it, and its coefficient is unchanged.
\end{proof}

\subsection{Horizontal compositions}
\label{subsec:composition}

Next, we describe how the $\mcA^w_{n, l}$-actions and the $\kos$-extensions behave under horizontal composition of tangle diagrams by planar arc diagrams.

\subsubsection{Horizontal composition of dgas}
\label{subsubsec:composition-dga}

Let $\sfD$ be a $2$-input planar arc diagram with outer boundary points $\sfB$ and inner boundary points $\sfB_a$ for $a = 1, 2$. For $a = 1, 2$, fix a permutation $w_a \in \mfS_{n_a}$ and an integer $l_a \geq 0$, and put $A_{(a)} := \mcA^{w_a}_{n_a, l_a}$ and $B_{(a)} := B_{n_a, l_a}$. Write $P^a_1, \ldots, P^a_{n_a}$ and $P'^a_1, \ldots, P'^a_{n_a}$ for the negative and positive points of $\sfB_a$, and $x^a_i, x'^a_i, \bar{x}^a_j$ for the variables of $B_{(a)}$ and $\xi^a_i, \bar{\xi}^a_j, u^a_k$ for the generators of $A_{(a)}$, so that $x^a_i = x_{P^a_i}$ and $x'^a_i = x_{P'^a_i}$. We construct a dga $A_{(12)}$ from $A_{(1)}$ and $A_{(2)}$ and a morphism of dgas $\mcA^w_{n, l} \to A_{(12)}$, for a permutation $w$ and an integer $l$ determined below.

Let $\bfx_{\arc} = \{ x_\delta \}_{\delta \in \Arc(\sfD)}$ be a family of variables of bidegree $(0, 2)$, one for each arc of $\sfD$. For each $p \in \sfB \cup \sfB_1 \cup \sfB_2$, let $\delta(p) \in \Arc(\sfD)$ denote the unique arc having $p$ as an endpoint. Hereafter, we call $x^a_i, x'^a_i \in B_{(a)}$ the \emph{boundary variables}, $\bar{x}^a_j \in B_{(a)}$ the \emph{internal variables}, and $x_\delta \in R_{\arc} := R[\bfx_{\arc}]$ the \emph{arc variables}.

\begin{defn}
\label{def:A-12}
    Put
    \begin{equation}
    \label{eqn:A-12}
    \begin{aligned}
        B_{(12)} &:= \big( B_{(1)} \otimes_R B_{(2)} \otimes_R R_{\arc} \big) / (x_p - x_{\delta(p)}), \\
        A_{(12)} &:= \big( A_{(1)} \otimes_R A_{(2)} \otimes_R R_{\arc} \big) / (x_p - x_{\delta(p)}),
    \end{aligned}
    \end{equation}
    where $p$ runs over $\sfB_1 \cup \sfB_2$, with $x_p \in B_{(a)}$ the boundary variable at $p \in \sfB_a$.
\end{defn}

\begin{lem}
\label{lem:A-12-linear}
    $B_{(12)}$ is generated by the arc variables $x_\delta$ and the internal variables $\bar{x}^a_j$ over $R$, subject to the relations of $B_{(1)}$ and $B_{(2)}$. $A_{(12)}$ is the free graded-commutative $B_{(12)}$-algebra on the generators $\xi^a_i, \bar{\xi}^a_j, u^a_k$ of $A_{(1)}$ and $A_{(2)}$, and with the differential induced from $A_{(1)}$ and $A_{(2)}$ it is a linear dga over $B_{(12)}$ satisfying the strong degree condition \eqref{cond:degrees}.
\end{lem}

\begin{proof}
    The elements $x_p - x_{\delta(p)}$ have degree $0$. Dividing by them identifies each $x^a_i$ or $x'^a_i$ with $x_{\delta(p)}$ for the corresponding point $p$ of $\sfB_a$, and leaves the internal variables and the relations $e_j(x^a_1, \ldots, x^a_{n_a}) = e_j(x'^a_1, \ldots, x'^a_{n_a})$ of $B_{(a)}$ unchanged. This gives the description of $B_{(12)}$. By \Cref{def:A-tangle}, $A_{(a)}$ is the free graded-commutative $B_{(a)}$-algebra on $\xi^a_i, \bar{\xi}^a_j, u^a_k$, so $A_{(1)} \otimes_R A_{(2)} \otimes_R R_{\arc}$ is the free graded-commutative $B_{(1)} \otimes_R B_{(2)} \otimes_R R_{\arc}$-algebra on all of these, and dividing both by the ideal generated by the elements $x_p - x_{\delta(p)}$ shows that $A_{(12)}$ is the free graded-commutative $B_{(12)}$-algebra on the same generators. The differential of $A_{(12)}$ is induced by $d_1 \otimes 1 \otimes 1 + 1 \otimes d_2 \otimes 1$, which kills $x_p - x_{\delta(p)}$ since it vanishes on $B_{(1)}$, $B_{(2)}$ and $R_{\arc}$. On the generators it takes the values of $d_1$ and $d_2$, which are of the form \eqref{eqn:linear-d} with coefficients in $B_{(a)}$ by \Cref{prop:mixed-is-linear}. The generators have degree $-1$ or $-2$, so \eqref{cond:degrees} holds.
\end{proof}

For $p \in \sfB$, let $x_p := x_{\delta(p)}$. Then for any $\delta \in \Arc(\sfD)$ with endpoints $p$ and $q$, we have $x_p = x_\delta = x_q$ in $B_{(12)}$. In particular, put $x_i := x_{P_i}$ and $x'_i := x_{P'_i}$, and write $\bfx = (x_1, \ldots, x_n)$ and $\bfx' = (x'_1, \ldots, x'_n)$. Write $\bfx^a = (x^a_1, \ldots, x^a_{n_a})$ and $\bfx'^a = (x'^a_1, \ldots, x'^a_{n_a})$ for the variables of $B_{(a)}$, regarded in $B_{(12)}$. The following is the analogue of \Cref{prop:cob-Bn-linear}.

\begin{lem}
\label{lem:composition-base}
    $e_j(\bfx) = e_j(\bfx')$ holds in $B_{(12)}$ for $j = 1, \ldots, n$.
\end{lem}

\begin{proof}
    Since the open arcs of $\sfD$ are oriented and respect the signs of the boundary points, their tails are exactly the \emph{negative} points of $\sfB$ together with the \emph{positive} points of $\sfB_1$ and of $\sfB_2$, and their heads are exactly the \emph{positive} points of $\sfB$ together with the \emph{negative} points of $\sfB_1$ and of $\sfB_2$. So the tail and the head give bijections
    \begin{equation}
    \label{eqn:arcs-two-ways}
        \bfx \sqcup \bfx'^1 \sqcup \bfx'^2
        \ \xleftarrow{\ \text{tail}\ } \
        \{ \text{open arcs of } \sfD \}
        \ \xrightarrow{\ \text{head}\ } \
        \bfx' \sqcup \bfx^1 \sqcup \bfx^2 ,
    \end{equation}
    and the two variables corresponding to an arc $\delta$ are both equal to $x_\delta$ in $B_{(12)}$.

    For a finite family $S$ of variables of $B_{(12)}$ put $E(S) := \prod_{x \in S} (1 + s x) \in B_{(12)}[s]$, whose coefficients are the $e_j(S)$. It is multiplicative with respect to disjoint union of index sets,
    \[
        E(S \sqcup T) = E(S)\, E(T) .
    \]
    Since corresponding variables in \eqref{eqn:arcs-two-ways} are equal, $E$ takes the same value on the two sides, so
    \[
        E(\bfx)\, E(\bfx'^1)\, E(\bfx'^2)
        = E(\bfx')\, E(\bfx^1)\, E(\bfx^2) ,
    \]
    and $E(\bfx^a) = E(\bfx'^a)$ holds in $B_{(a)}$. So both sides carry the factor $E(\bfx^1)\, E(\bfx^2)$, which has constant term $1$ and is a non-zero-divisor. Thus $E(\bfx) = E(\bfx')$.
\end{proof}

\begin{cor}
\label{cor:composition-base}
    The graded ring map
    \[
        \fri\colon \Bn \to B_{(12)},\qquad
        x_i \mapsto x_{\delta(P_i)},\quad
        x'_i \mapsto x_{\delta(P'_i)}
    \]
    is well-defined.
\end{cor}

\begin{figure}[t]
    \centering
    \begin{tikzpicture}[x=7pt, y=7pt, line width=0.75pt, >={Stealth[length=5pt, width=4pt, inset=1.2pt]}]
    \definecolor{colb}{RGB}{74,144,226}
    \draw[dash pattern=on 4.5pt off 4.5pt, fill=black!6] (0, 0) circle (6);
    \draw[dash pattern=on 4.5pt off 4.5pt, fill=white] (-2.7, 0) circle (1.75);
    \draw[dash pattern=on 4.5pt off 4.5pt, fill=white] (2.5, 0) circle (1.4);
    \foreach \n/\a in {o1/110, o2/70, o3/0, o4/-50, o5/-130, o6/180} {
        \coordinate (\n) at (\a:6);
    }
    \foreach \n/\a in {p1/130, p2/50, p3/-50, p4/-130} {
        \coordinate (\n) at ([shift={(-2.7, 0)}] \a:1.75);
    }
    \foreach \n/\a in {q1/120, q2/-120} {
        \coordinate (\n) at ([shift={(2.5, 0)}] \a:1.4);
    }
    \draw (p2) to[out=50, in=120] (q1);
    \draw (q2) to[out=-120, in=-50] (p3);
    \draw (p1) to[out=130, in=-70] (o1);
    \draw (o3) to[out=130, in=-65] (o2);
    \draw (o4) to[out=140, in=40, looseness=0.7] (o5);
    \draw (o6) to[out=0, in=-130] (p4);
    \draw (0.3, 4.1) circle (0.85);
    \draw[->, colb] (p4) -- (p2);
    \draw[->, colb] (q1) -- (q2);
    \draw[->, colb] (p3) -- (p1);
    \foreach \p in {o1, o2, o3, o4, o5, o6, p1, p2, p3, p4, q1, q2} {
        \fill (\p) circle (1.8pt);
    }
\end{tikzpicture}
    \caption{An external virtual strand consisting of three internal virtual strands, drawn in blue. The two other external virtual strands of $\sfD$ have length $0$.}
    \label{fig:virtual-path}
\end{figure}
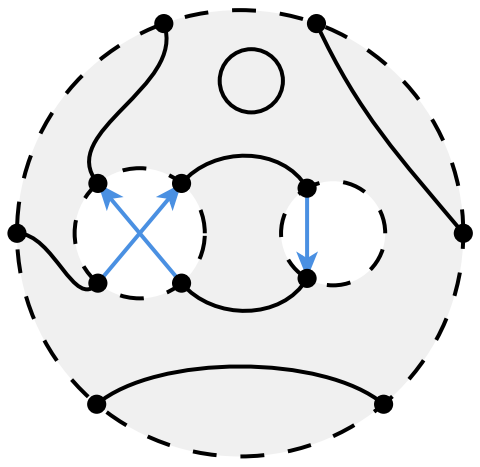

The paths we need in $A_{(12)}$ are the ones described in \cite[Section 3.6]{Sano:26}, which we now review. We regard each $\xi^a_i \in A_{(a)}$ as an \emph{internal virtual strand} joining $P^a_i$ to $P'^a_{w_a(i)}$ inside $D_a$, and each $\bar{\xi}^a_j \in A_{(a)}$ as an \emph{internal virtual loop} in $D_a$. A \emph{virtual path} is either one of the following two. (1) A path in $A_{(12)}$ of the form
\begin{equation}
\label{eqn:virtual-path}
    \gamma\colon p_0 \xrightarrow{\ \zeta_0\ } p_1 \xrightarrow{\ \zeta_1\ } \cdots \xrightarrow{\ \zeta_{r - 1}\ } p_r ,
\end{equation}
in which each $p_s$ is a point on an arc $\delta_s$ of $\sfD$, carrying $x_{p_s} := x_{\delta_s} \in B_{(12)}$, and each $\zeta_s$ is an internal virtual strand $\xi^a_i$ such that $p_s$ and $p_{s + 1}$ lie on the arcs $\delta(P^a_i)$ and $\delta(P'^a_{w_a(i)})$, respectively, so that the step condition \eqref{eqn:abstract-d-eta} follows from \eqref{eqn:d-Anl} and \eqref{eqn:A-12}. (2) An internal virtual loop $\bar{\xi}^a_j$, regarded as a path in $A_{(12)}$ of length $1$ whose two points both carry $\bar{x}^a_j$. In both cases, the commutations required of a path hold because $A_{(12)}$ is graded-commutative. See \Cref{fig:virtual-path} for an example of a virtual path.

An \emph{external virtual strand} is a virtual path from a negative point to a positive point of $\sfB$. We allow an external virtual strand of length $0$, which corresponds to an open arc of $\sfD$ that does not intersect the input disks. An \emph{external virtual loop} is either a virtual path of length $r \geq 1$ whose points $p_0, \ldots, p_{r - 1}$ lie on distinct arcs of $\sfD$ and $p_r = p_0$, or a closed arc of $\sfD$, regarded as a path of length $0$ with one point on it. The external and the internal virtual loops together are called the \emph{virtual loops}. The arcs of $\sfD$ are partitioned into those that form the external virtual strands and those that form the external virtual loops, respecting the orientations of the arcs. For each set of arcs forming an external virtual loop, we choose one arc for the basepoint, and take the external virtual loop starting from it. Let $\gamma_1, \ldots, \gamma_n$ be the external virtual strands, with $\gamma_i$ running from $P_i$ to $P'_{w(i)}$ for the permutation $w \in \mfS_n$ that they define, and let $\bar{\gamma}_1, \ldots, \bar{\gamma}_l$ be the internal virtual loops together with the chosen external virtual loops, where $l := l_1 + l_2 + l'$ and $l'$ is the number of the latter. 

By \Cref{cor:composition-base}, the map $\fri\colon \Bn \to B_{(12)}$ satisfies $\fri(x_i) = x_{P_i}$ and $\fri(x'_{w(i)}) = x_{P'_{w(i)}}$, where $P_i$ and $P'_{w(i)}$ are the first and last points of the external virtual strand $\gamma_i$. Furthermore, since $B_{n, l} = \Bn \otimes_R R_l$, it extends to a graded ring map
\[
    \fri\colon B_{n, l} \longrightarrow B_{(12)}
\]
as follows. For each $1 \leq j \leq l$, if $\bar{\gamma}_j$ is an internal virtual loop $\bar{\xi}^a_{j'}$ for a unique pair $(a, j')$, we put $\fri(\bar{x}_j) := \bar{x}^a_{j'}$. If $\bar{\gamma}_j$ is an external virtual loop with basepoint arc $\delta_j$, we put $\fri(\bar{x}_j) := x_{\delta_j}$.
The operators $\xi(\gamma)$ and $U_k(\gamma)$ of a path are those of \eqref{eqn:abstract-xi-u}, read in $A_{(12)}$.

The following generalizes \cite[Proposition 3.33]{Sano:26}.

\begin{prop}
\label{prop:composition-map}
    There is a morphism of dgas
    \[
        \fra\colon \mcA^w_{n, l} \to A_{(12)}
    \]
    over $\fri$, given on the generators by
    \begin{equation}
    \label{eqn:fra-composition}
        \fra(\xi_i) = \xi(\gamma_i),
        \qquad
        \fra(\bar{\xi}_j) = \xi(\bar{\gamma}_j),
        \qquad
        \fra(u_k) = u^1_k + u^2_k + \sum_\gamma U_k(\gamma) ,
    \end{equation}
    where $\gamma$ runs over the external virtual strands and the external virtual loops.
\end{prop}

\begin{proof}
    The generators of $\mcA^w_{n, l}$ are free over $B_{n, l}$, so \eqref{eqn:fra-composition} determines a unique algebra map $\fra$ over $\fri$, and it preserves bidegrees since $\xi(\gamma)$ has bidegree $(-1, 2)$ and $U_k(\gamma)$ has bidegree $(-2, 2k)$. It remains to check that $\fra$ commutes with the differentials on each generator.

    For $\xi_i$, telescoping \eqref{eqn:abstract-d-eta} along $\gamma_i$ gives $d(\xi_{\gamma_i}) = x_{p_0} - x_{p_r} = \fri(x_i - x'_{w(i)})$. For $\bar{\xi}_j$ the same telescoping around an external virtual loop gives $0$, while $d(\bar{\xi}^a_j) = 0$ for an internal one.

    For $u_k$, we compute
    \[
        d\big( \fra(u_k) \big) = d(u^1_k + u^2_k) + d\Big( \sum_\gamma U_k(\gamma) \Big)
    \]
    and prove that this equals $\fra(d(u_k))$. Apply \eqref{eqn:abstract-d-u} to each $\gamma$ and sum to get
    \begin{equation}
    \label{eqn:d-sum-U}
        d\Big( \sum_\gamma U_k(\gamma) \Big)
        = \sum_\gamma h_{k - 1}\big( p_0, p_r \big)\, \xi_\gamma
          - \sum_\gamma \sum_s h_{k - 1}\big( p_s, p_{s + 1} \big)\, \zeta_s.
    \end{equation}
    In the first sum, each external virtual strand $\gamma_i$ contributes $h_{k - 1}(x_i, x'_{w(i)})\, \xi(\gamma_i)$, and each external virtual loop $\bar{\gamma}_j$ contributes $k\, x_{\delta_j}^{k - 1}\, \xi(\bar{\gamma}_j)$, where $\delta_j$ is its basepoint arc. In the second sum, the steps $\zeta_s$ of all the $\gamma$ are exactly the internal virtual strands $\xi^a_i$, each occurring once, and the two points adjacent to $\xi^a_i$ are $P^a_i$ and $P'^a_{w_a(i)}$. So the second sum of \eqref{eqn:d-sum-U} is $\sum_a \sum_i h_{k - 1}(x^a_i, x'^a_{w_a(i)})\, \xi^a_i$ and cancels against the corresponding part of $d(u^1_k + u^2_k)$ by \eqref{eqn:d-Anl}. What remains of $d(u^1_k + u^2_k)$ is $\sum_a \sum_j k\, (\bar{x}^a_j)^{k - 1}\, \bar{\xi}^a_j$ over the internal virtual loops $\bar{\gamma}_j$. Altogether
    \begin{align*}
        d\big( \fra(u_k) \big)
        &= \sum_i h_{k - 1}(x_i, x'_{w(i)})\, \xi(\gamma_i)
          + \sum_{\bar{\gamma}_j \text{ external}} k\, x_{\delta_j}^{k - 1}\, \xi(\bar{\gamma}_j)
          + \sum_a \sum_j k\, (\bar{x}^a_j)^{k - 1}\, \bar{\xi}^a_j \\
        &= \sum_i \fri\big( h_{k - 1}(x_i, x'_{w(i)}) \big)\, \fra(\xi_i)
          + \sum_j \fri( k\, \bar{x}_j^{k - 1} )\, \fra(\bar{\xi}_j) \\
        &= \fra\big( d(u_k) \big) . \qedhere
    \end{align*}
\end{proof}

The above construction works for a planar arc diagram $\sfD$ with $m \geq 1$ inputs, by the same proofs, with $B_{(1 \cdots m)}$ and $A_{(1 \cdots m)}$ defined as in \eqref{eqn:A-12} over all $m$ inputs. In \Cref{lem:composition-base}, the bijection \eqref{eqn:arcs-two-ways} runs over all $m$ inputs. Thus we have the following.

\begin{prop}
\label{prop:composition-map-multi}
    Let $\sfD$ be a planar arc diagram with $m \geq 1$ inputs. There is a morphism of dgas
    \[
        \fra\colon \mcA^w_{n, l} \to A_{(1 \cdots m)}
    \]
    over $\fri\colon B_{n, l} \to B_{(1 \cdots m)}$, given on the generators by
    \[
        \fra(\xi_i) = \xi(\gamma_i),
        \qquad
        \fra(\bar{\xi}_j) = \xi(\bar{\gamma}_j),
        \qquad
        \fra(u_k) = \sum_a u^a_k + \sum_\gamma U_k(\gamma) ,
    \]
    where $\gamma$ runs over the external virtual strands and the external virtual loops.
\end{prop}

\subsubsection{Horizontal composition of \texorpdfstring{$\mcA$}{A}-modules}
\label{subsubsec:composition-A-action}

Again, let $\sfD$ be a $2$-input planar arc diagram as in \Cref{subsubsec:composition-dga}. For $a = 1, 2$ let $\Omega_a$ be an object of $\Kob(\sfB_a)$ equipped with an $A_{(a)}$-action. In the following, we give $\sfD(\Omega_1, \Omega_2)$ the structure of an $\mcA^w_{n, l}$-module, by first giving it an $A_{(12)}$-action, and then restricting along $\fra$ of \Cref{prop:composition-map}.

Put $\Omega_{(12)} := \sfD(\Omega_1, \Omega_2)$. Recall from \Cref{cor:x-composition} that $x_p = x_q$ on $\Omega_{(12)}$ for the two endpoints $p, q$ of an open arc of $\sfD$. Thus for an open arc $\delta$, we let $x_\delta$ act on $\Omega_{(12)}$ as the operator $x_p$ for an endpoint $p$ of $\delta$. If $\delta$ is closed, we let $x_\delta$ act as the operator $x_p$ defined by the same formula as \eqref{eqn:x-p} for a point $p$ on $\delta$, with $\theta(p) := \theta(\delta)$ the color of $\delta$ given by \Cref{lem:checkerboard-planar}.

\begin{lem}
\label{lem:composed-module}
    The operators $\sfD(b_1, \id)$ for $b_1 \in B_{(1)}$, $\sfD(\id, b_2)$ for $b_2 \in B_{(2)}$ and $x_\delta$ for $\delta \in \Arc(\sfD)$ make $\Omega_{(12)}$ a $B_{(12)}$-module, whose restriction along $\fri\colon \Bn \to B_{(12)}$ is the $\Bn$-action of $\Cob(\sfB)$, and together with $\sfD(a_1, \id)$ for $a_1 \in A_{(1)}$ and $\sfD(\id, a_2)$ for $a_2 \in A_{(2)}$ they make $\Omega_{(12)}$ an $A_{(12)}$-module.
\end{lem}

\begin{proof}
    The relations $x_p = x_{\delta(p)}$ of $B_{(12)}$ hold on $\Omega_{(12)}$ by \Cref{cor:x-composition}, and $\fri(x_i) = x_{\delta(P_i)}$ and $\fri(x'_i) = x_{\delta(P'_i)}$ act as $x_{P_i}$ and $x_{P'_i}$ by the definition of the action of $x_\delta$. For a closed $\delta$, $x_\delta$ commutes with $\sfD(f_1, f_2)$ for all morphisms $f_1, f_2$, since $\delta$ lies away from the input disks. The other claims follow directly from \eqref{eqn:horizontal-commute} and \eqref{eqn:d-composite}.
\end{proof}

\begin{cor}
\label{cor:composed-functor}
    $\sfD$ extends to a functor
    \[
        \sfD\colon \Kob_{A_{(1)}}(\sfB_1) \times \Kob_{A_{(2)}}(\sfB_2) \to \Kob_{A_{(12)}}(\sfB) .
    \]
\end{cor}

\begin{proof}
    For $A_{(a)}$-linear chain maps $f_a$, the map $\sfD(f_1, f_2)$ is $A_{(12)}$-linear by \eqref{eqn:horizontal-commute}, and horizontal composition preserves composition and identities.
\end{proof}

Likewise, \Cref{lem:composed-module} and \Cref{cor:composed-functor} hold for $m$ inputs, with $\Omega_{(1 \cdots m)} := \sfD(\Omega_1, \ldots, \Omega_m)$ and the functor into $\Kob_{A_{(1 \cdots m)}}(\sfB)$.

\begin{prop}
\label{prop:composed-action}
    Let $\sfD$ be a planar arc diagram with $m \geq 1$ inputs, and $\fra$ the morphism of \Cref{prop:composition-map-multi}. Then the composite functor
    \[
        \Kob_{A_{(1)}}(\sfB_1) \times \cdots \times \Kob_{A_{(m)}}(\sfB_m)
        \xrightarrow{\ \sfD\ }
        \Kob_{A_{(1 \cdots m)}}(\sfB)
        \xrightarrow{\ \fra^*\ }
        \Kob_{\mcA^w_{n, l}}(\sfB) ,
    \]
    sends $(\Omega_1, \ldots, \Omega_m)$ to $\Omega^\sfD := \fra^* \Omega_{(1 \cdots m)}$, on which $\mcA^w_{n, l}$ acts by
    \begin{equation}
    \label{eqn:composed-action}
        \xi_i \mapsto \xi(\gamma_i),
        \qquad
        \bar{\xi}_j \mapsto \xi(\bar{\gamma}_j),
        \qquad
        u_k \mapsto \sum_a u^a_k + \sum_\gamma U_k(\gamma) ,
    \end{equation}
    where $\gamma$ runs over the external virtual strands and the external virtual loops of $\sfD$.
\end{prop}

\begin{proof}
    The first functor is that of \Cref{cor:composed-functor} for $m$ inputs, and the values of $\fra$ on the generators give \eqref{eqn:composed-action}.
\end{proof}

We call this functor the \emph{horizontal composition} of $\mcA$-modules, and the resulting $\mcA^w_{n, l}$-action on $\Omega^\sfD$ the \emph{composed action}. We write $\xi^\sfD_i, \bar{\xi}^\sfD_j, u^\sfD_k$ for its operators. Hereafter, we always assume that the horizontal composition of $\mcA$-modules is equipped with this composed action.

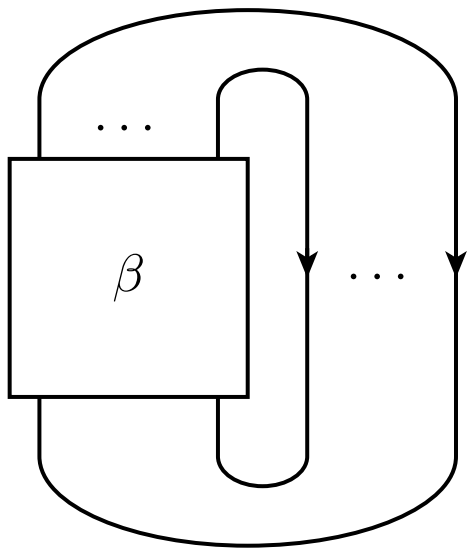
\begin{figure}[t]
    \centering
    \begin{tikzpicture}[x=5.6pt, y=5.6pt, line width=0.75pt, >={Stealth[length=5pt, width=4pt, inset=1.2pt]}]
    \draw (0, 0) rectangle (8, 8);
    \node at (4, 4) {$\beta$};
    \draw (1, 8) -- (1, 10) arc[start angle=180, end angle=0, x radius=7, y radius=3]
        -- (15, -2) arc[start angle=0, end angle=-180, x radius=7, y radius=3] -- (1, 0);
    \draw (7, 8) -- (7, 10) arc[start angle=180, end angle=0, x radius=1.5, y radius=1]
        -- (10, -2) arc[start angle=0, end angle=-180, x radius=1.5, y radius=1] -- (7, 0);
    \draw[->] (15, 5) -- (15, 4);
    \draw[->] (10, 5) -- (10, 4);
    \node at (4, 9) {$\cdots$};
    \node at (12.5, 4) {$\cdots$};
\end{tikzpicture}
    \caption{The closure $\bbeta$ of a braid diagram $\beta$.}
    \label{fig:braid-closure}
\end{figure}

\begin{ex}
\label{ex:closure}
    Let $\sfD$ be the $1$-input planar arc diagram of the closure of $n$-strand braids, with input boundary $\sfB_1$ and output boundary $\sfB = \emptyset$ (see \Cref{fig:braid-closure}). For an $n$-strand braid diagram $\beta$, its closure is given by $\sfD(\beta)$. Each arc of $\sfD$ connects $P_i$ and $P'_i$, so the quotient in \eqref{eqn:A-12} identifies $x'_i$ with $x_i$. The resulting dga is $\mcAb^w_n := \mcA^w_n/(x_i - x'_i)$, which is central in the sense of \cite[Definition 2.25]{Sano:26}. For an object $\Omega$ of $\Kob(\sfB_1)$ with an $\mcA^w_n$-action, $\sfD(\Omega)$ has no open strands and one virtual loop for each cycle of $w$. Let $w = w_1 \cdots w_l$ be the decomposition of $w$ into disjoint cycles, including those of length $1$, and write $i \in w_j$ if $i$ appears in $w_j$. Write $\bar{\gamma}_j$ for the virtual loop corresponding to $w_j$, and choose the basepoint of $\bar{\gamma}_j$ on the arc of $\sfD$ connecting $P_{i_j}$ and $P'_{i_j}$, where $i_j$ is the first index of $w_j$. Then the composed action makes $\sfD(\Omega)$ an $\mcAb_l$-module, restricted along the morphism $\fra\colon \mcAb_l \to \mcAb^w_n$ of \Cref{prop:composition-map-multi}, giving
    \[
        \fri(\bar{x}_j) = x_{i_j},
        \qquad
        \fra(\bar{\xi}_j) = \sum_{i \in w_j} \xi_i,
        \qquad
        \fra(\bar{u}_k) = u_k + \sum_j U_k(\bar{\gamma}_j) .
    \]
    This is exactly the dga morphism $\bar{\mathfrak{c}}$ given in \cite[Proposition 2.27]{Sano:26}, but now with all generators $\bar{u}_k$ included. It is formally identical to the map of \cite[Proposition 5.13]{GHM:24} denoted by $\beta$ there, up to the choice of the correction term. Hereafter, we write $\cl(-)$ for this $\sfD(-)$, so that $\bbeta = \cl(\beta)$ and $[\bbeta] = \cl([\beta])$, and write $[\bbeta]^{\cl}$ for $[\bbeta]$ equipped with the induced operators $\bar{\xi}^{\cl}_j, u^{\cl}_k$.
\end{ex}

Now, let $T \in \Diag_*(\sfB)$, and let $T = \sfD(T_1, \ldots, T_m)$ be a decomposition by a planar arc diagram $\sfD$ with $m \geq 1$ inputs and $T_a \in \Diag_*(\sfB_a)$. There are two ways to give $[T]$ an $\mcA^w_{n, l}$-module structure: one by \Cref{prop:tangle-module}, and another by the composed action of \Cref{prop:composed-action} on $[T] = \sfD([T_1], \ldots, [T_m])$. In order to compare the two actions, we put the following assumption on the basepoints: for each closed component of $T$ contained in one of $T_a$, its basepoint is the same as that in $T_a$, and for a closed component of $T$ not contained in any of $T_a$, its basepoint lies on an arc of $\sfD$. For the composed action, we choose the basepoint arc of each external virtual loop to be the arc containing the basepoint of the corresponding component of $T$. The following proposition assures that the two actions agree up to $\mcS$-homotopy.

\begin{prop}
\label{prop:composition-tangle}
    With the setting above, the action of \Cref{prop:tangle-module} and the composed action of \Cref{prop:composed-action} satisfy $\xi_i = \xi^\sfD_i$ and $\bar{\xi}_j = \bar{\xi}^\sfD_j$, and $u_k \htpyS u^\sfD_k$ for every $k$ by an $\mcS$-homotopy $W^\sfD_k$ such that $W^\sfD_1 = W^\sfD_2 = 0$.
\end{prop}

\begin{proof}
    The crossings of $T$ are those of $T_1, \ldots, T_m$, their dot-sliding homotopies $\chi_c$ are those of the inputs composed with the identity on the other inputs, and the coloring signs agree by \Cref{lem:coloring-composition}. So the path of crossings along a component $\gamma$ of $T$ has the decomposition $\wt{\gamma} = (\wt{\gamma}_0, \ldots, \wt{\gamma}_{N - 1})$, where $\wt{\gamma}_0, \ldots, \wt{\gamma}_{N - 1}$ are the paths along the components of $T_1, \ldots, T_m$ that $\gamma$ traverses, in this order. The coarse path $c(\wt{\gamma})$ obtained from this decomposition is the external virtual strand or virtual loop \eqref{eqn:virtual-path} with $\zeta_s = \xi(\wt{\gamma}_s)$. By \eqref{eqn:composed-action} and \eqref{eqn:abstract-xi-u} we have
    \[
        \xi^\sfD_i = \xi(c(\wt{\gamma})) = \sum_s \xi(\wt{\gamma}_s) = \xi(\gamma) .
    \]
    This is the $\xi_i$ of \eqref{eqn:xi-u-for-tangle}, and the same holds for $\bar{\xi}^\sfD_j$.

    For $u_k$, apply \eqref{eqn:decompose-iterated} to the decomposition $\wt{\gamma}$ of each component $\gamma$ of $T$. Summing over the components, the left-hand sides give $u_k$ by \eqref{eqn:xi-u-for-tangle}, the first two terms of the right-hand sides together give $\sum_a u^a_k + \sum_\gamma U_k(c(\wt{\gamma}))$, which is $u^\sfD_k$ by \eqref{eqn:composed-action}, and the third terms of the right-hand sides give $[d, W^\sfD_k]$ with
    \[
        W^\sfD_k := \sum_\gamma W_k(\wt{\gamma}) ,
    \]
    where $W_k(\wt{\gamma})$ is as in \Cref{prop:decompose-iterated}. Since the paths of crossings are paths in $\mcS(T)$, each $W_k(\wt{\gamma})$ lies in $\mcS(T)$, and hence so does $W^\sfD_k$. For $k \leq 2$ we have $h_{k - 3} = 0$, hence $W^\sfD_k = 0$.
\end{proof}

In the situation of \Cref{prop:composition-tangle}, we write $[T]^\sfD$ for the complex $[T]$ equipped with the composed action of \Cref{prop:composed-action}. By \Cref{prop:composition-tangle}, the composed action on $[T]^\sfD$ is also given by a morphism of dgas $\mcA^w_{n, l} \to \mcS(T)$.

\begin{rem}
\label{rem:u2-strict}
    By \Cref{prop:composition-tangle}, $u_1$ and $u_2$ act identically in the two actions. Over the dga of \cite{Sano:26}, whose only even generator is $u = u_2$, we thus have $[T] = [T]^\sfD$ as $\mcA$-modules, which is \cite[Proposition 3.34]{Sano:26}.
\end{rem}

\begin{rem}
\label{rem:tangle-as-composition}
    For $T \in \Diag_*(\sfB)$ decomposed as $T = \sfD(T_1, \ldots, T_m)$ into single crossings, we have $[T] = [T]^\sfD$ as $\mcA^w_{n, l}$-modules. Indeed, take pairwise disjoint small disks around the crossings of $T$, avoiding the basepoints. Then each $\wt{\gamma}_s$ in the proof of \Cref{prop:composition-tangle} has length at most $1$, so the sum \eqref{eqn:V-alpha-beta} is empty, and the operator $W^\sfD_k$ there vanishes. Hence $u_k = u^\sfD_k$ for every $k$. This gives a constructive redefinition of the action \eqref{eqn:xi-u-for-tangle}.
\end{rem}

\subsubsection{Horizontal composition of \texorpdfstring{$\kos$}{kappa}-extensions}

Now we carry the horizontal composition of \Cref{prop:composed-action} over to $\kos$-extensions, and then compare the composed action with the action of \Cref{prop:tangle-module} on the $\kos$-extended Khovanov complex.

First, applying \Cref{prop:restriction-dual} to the morphism $\fra$ of \Cref{prop:composition-map-multi}, we obtain the following.

\begin{prop}
\label{prop:composition-dual}
    Let $\Omega^\sfD$ be as in \Cref{prop:composed-action}. Then the strict $\kos$-extension of $\Omega^\sfD$ over $\kd{\mcA^w_{n, l}}$ is
    \[
        \kos(\Omega^\sfD) = \Omega^\sfD \otimes_{B_{n, l}} \kd{\mcA^w_{n, l}}
    \]
    with
    \[
        D = d + d^! + \fra_*(\tau),
        \qquad
        \fra_*(\tau) = \sum_i \xi^\sfD_i\, y_i + \sum_j \bar{\xi}^\sfD_j\, \bar{y}_j + \sum_k u^\sfD_k\, z_k ,
    \]
    where $d$ is the differential of $\Omega^\sfD$ and $\tau$ is the canonical twisting cochain of $\mcA^w_{n, l}$.
\end{prop}

Next, we extend \Cref{prop:composition-dual} to morphisms. Again, for simplicity, we consider the case where $\sfD$ is a 2-input planar arc diagram and retain the notation of \Cref{subsubsec:composition-A-action}. For $a = 1, 2$ let $d_a$, $d^!_a$ and $\tau_a$ be the differential of $\Omega_a$, the differential of $\kd{A_{(a)}}$ and the twisting cochain of \Cref{def:tau} for $A_{(a)}$, and put $D_a := d_a + d^!_a + \tau_a$ for the differential of $\kos(\Omega_a)$. Recall the intermediate dga $A_{(12)}$ over $B_{(12)}$ of \eqref{eqn:A-12}, and the $A_{(12)}$-module $\Omega_{(12)} = \sfD(\Omega_1, \Omega_2)$ with $\Omega^\sfD = \fra^* \Omega_{(12)}$.

\begin{lem}
\label{lem:composed-dual}
    $\kd{A_{(12)}} = \kd{A_{(1)}} \otimes_{B_{(12)}} \kd{A_{(2)}}$, and the strict $\kos$-extension of the $A_{(12)}$-module $\Omega_{(12)}$
    \[
        \kos(\Omega_{(12)}) = \Omega_{(12)} \otimes_{B_{(12)}} \kd{A_{(12)}}
    \]
    has the differential $D_{12} = D_1 + D_2$. Here, the scalars $B_{(a)}$ of $\kd{A_{(a)}}$ are extended to $B_{(12)}$, and $D_a$ acts on the $a$-th input of $\sfD$ and on the dual generators of $A_{(a)}$.
\end{lem}

\begin{proof}
    By \Cref{lem:A-12-linear}, $A_{(12)}$ is free graded-commutative over $B_{(12)}$ on the union of the generators of $A_{(1)}$ and $A_{(2)}$, so its Koszul dual factors as $\kd{A_{(12)}} = \kd{A_{(1)}} \otimes_{B_{(12)}} \kd{A_{(2)}}$, with $d^!_{12} = d^!_1 + d^!_2$. The differential of $\Omega_{(12)}$ is $\sfD(d_1, \id) + \sfD(\id, d_2)$ by \eqref{eqn:d-composite}, and the twisting cochain is $\tau_{12} = \tau_1 + \tau_2$, so \Cref{prop:strict-dual} gives $D_{12} = D_1 + D_2$.
\end{proof}

For an $\kd{A_{(1)}}$-linear operator $\Phi\colon \kos(\Omega_1) \to \kos(\Omega'_1)$ between strict extensions, written $\Phi = \sum_J \varphi_J\, \hat{\alpha}^J$ as in \Cref{lem:A-dual-linear-form}, we extend $\sfD$ coefficientwise:
\[
    \sfD(\Phi, \id) := \sum_J \sfD(\varphi_J, \id)\, \hat{\alpha}^J
    \colon \kos(\sfD(\Omega_1, \Omega_2)) \to \kos(\sfD(\Omega'_1, \Omega_2)),
\]
and likewise $\sfD(\id, \Psi)$ for an $\kd{A_{(2)}}$-linear operator $\Psi$. We put
\[
    \sfD(\Phi, \Psi) := \sfD(\Phi, \id)\, \sfD(\id, \Psi)
    \colon \kos(\sfD(\Omega_1, \Omega_2)) \to \kos(\sfD(\Omega'_1, \Omega_2')),
\]
which is also equal to $(-1)^{|\Phi| |\Psi|}\, \sfD(\id, \Psi)\, \sfD(\Phi, \id)$ by \eqref{eqn:horizontal-commute}.

\begin{lem}
\label{lem:composed-kappa}
    $\sfD$ gives rise to a functor
    \[
        \widehat{\sfD}\colon \kKob^{\str}_{\kd{A_{(1)}}}(\sfB_1) \times \kKob^{\str}_{\kd{A_{(2)}}}(\sfB_2) \longrightarrow \kKob^{\str}_{\kd{A_{(12)}}}(\sfB)
    \]
    by $(\kos(\Omega_1), \kos(\Omega_2)) \mapsto \kos(\Omega_{(12)})$ and $(\Phi, \Psi) \mapsto \sfD(\Phi, \Psi)$, and it preserves homotopies.
\end{lem}

\begin{proof}
    For an $\kd{A_{(1)}}$-linear operator $\Phi$, the operator $\sfD(\Phi, \id)$ is $\kd{A_{(12)}}$-linear, and $[D_{12}, \sfD(\Phi, \id)] = \sfD([D_1, \Phi], \id)$ by \Cref{lem:composed-dual} and \eqref{eqn:horizontal-commute}. The same holds in the second slot. Hence $\sfD(-, \id)$ and $\sfD(\id, -)$ preserve morphisms, composition and homotopies. For morphisms $\Phi$ and $\Psi$, the operators $\sfD(\Phi, \id)$ and $\sfD(\id, \Psi)$ are even and commute by \eqref{eqn:horizontal-commute}, and the claims for $\sfD(\Phi, \Psi)$ follow.
\end{proof}

\begin{prop}
\label{prop:planar-morphism}
    There is a functor
    \[
        \mathrm{h}(\kKob^{\str}_{\kd{A_{(1)}}}(\sfB_1)) \times \mathrm{h}(\kKob^{\str}_{\kd{A_{(2)}}}(\sfB_2)) \longrightarrow \mathrm{h}(\kKob^{\str}_{\kd{\mcA^w_{n, l}}}(\sfB))
    \]
    given by $(\kos(\Omega_1), \kos(\Omega_2)) \mapsto \kos(\Omega^\sfD)$ and $(\Phi, \Psi) \mapsto \Ind_\fra \sfD(\Phi, \Psi)$, and the following diagram commutes:
    \[
    \begin{tikzcd}
        \Kob_{A_{(1)}}(\sfB_1) \times \Kob_{A_{(2)}}(\sfB_2) \arrow[r, "\sfD"] \arrow[d, "\kos \times \kos"'] & \Kob_{A_{(12)}}(\sfB) \arrow[r, "\fra^*"] \arrow[d, "\kos"] & \Kob_{\mcA^w_{n, l}}(\sfB) \arrow[d, "\kos"] \\
        \mathrm{h}(\kKob^{\str}_{\kd{A_{(1)}}}(\sfB_1)) \times \mathrm{h}(\kKob^{\str}_{\kd{A_{(2)}}}(\sfB_2)) \arrow[r, "\widehat{\sfD}"] & \mathrm{h}(\kKob^{\str}_{\kd{A_{(12)}}}(\sfB)) \arrow[r, "\Ind_\fra"] & \mathrm{h}(\kKob^{\str}_{\kd{\mcA^w_{n, l}}}(\sfB))
    \end{tikzcd}
    \]
    The same holds verbatim for a planar arc diagram with $m \geq 1$ inputs, with $A_{(1 \cdots m)}$ in place of $A_{(12)}$.
\end{prop}

\begin{proof}
    By \Cref{lem:composed-kappa}, the functor $\widehat{\sfD}$ preserves homotopies, so it descends to the homotopy categories. By \Cref{prop:mixed-is-linear} and \Cref{lem:A-12-linear}, $\mcA^w_{n, l}$ and $A_{(12)}$ satisfy the strong degree condition \eqref{cond:degrees}, so $\Ind_\fra$ is a functor on the homotopy categories by \Cref{thm:induction}~(3), and it sends $\kos(\Omega_{(12)})$ to $\kos(\fra^* \Omega_{(12)}) = \kos(\Omega^\sfD)$. The composite is the functor of the statement. The left square commutes since $\kos(f) = f \otimes 1$ for a morphism $f$ of modules, so that $\sfD(\kos(f_1), \kos(f_2)) = \kos(\sfD(f_1, f_2))$, and the right square is the one of \Cref{thm:induction}~(3).
\end{proof}

Thus, for $T = \sfD(T_1, \ldots, T_m)$ as in \Cref{prop:composition-tangle}, we have
\[
    \Ind_\fra \widehat{\sfD}(\kos[T_1], \ldots, \kos[T_m]) = \kos([T]^\sfD).
\]
However, it is not automatic that this is isomorphic to $\kos[T]$, because the identity map $[T] \to [T]^\sfD$ is not $\mcA^w_{n, l}$-linear: by \Cref{prop:composition-tangle}, the two actions of $u_k$ are only $\mcS$-homotopic. Thus we use \Cref{lem:product-lift}, and the comparison of \Cref{prop:composition-tangle} upgrades to an isomorphism of $\kos$-extensions.

\begin{thm}
\label{thm:composition-iso}
    Let $T$ and $\sfD$ be as in \Cref{prop:composition-tangle}. Then the $\kos$-extended Khovanov complex $\kos [T]$ and the $\kos$-extension $\kos([T]^\sfD)$ of \Cref{prop:composition-dual} are isomorphic in $\kKob_{\kd{\mcA^w_{n, l}}}(\sfB)$, by an isomorphism that is the identity modulo $(\bfz)$.
\end{thm}

\begin{proof}
    Write $D$ and $D'$ for the differentials of $\kos [T]$ and $\kos([T]^\sfD)$. By \eqref{eqn:D-tangle} and \Cref{prop:composition-dual}, they decompose as
    \[
        D = D_y + \sum_k F_k z_k,
        \qquad
        D' = D_y + \sum_k F'_k z_k ,
    \]
    with the same $D_y$ of \eqref{eqn:Dy-F-tangle}, since the two actions have the same $\xi_i$ and $\bar{\xi}_j$ by \Cref{prop:composition-tangle}. We claim that \Cref{lem:product-lift} applies with $A = \mcA^w_{n, l}$, $\varphi = \id$, $\mcW'_k = 0$, $\mcW_k = - W^\sfD_k$ and $\Lambda = \kd{A} = \kd{\mcA^w_{n, l}}$, where $W^\sfD_k \in \mcS(T)$ is such that $u_k - u^\sfD_k = [d, W^\sfD_k]$ from \Cref{prop:composition-tangle}.
    
    We obviously have $[D_y, \id] = 0$. Let $\mcS = \mcS'$ be the subalgebra of $\uEnd_{B_{n, l}}(y[T])$ generated by $\mcS(T)$ and the operators $\del{y_i}$ and $\del{\bar{y}_j}$. It is graded-commutative by the Koszul rule, and closed under $[D_y, -]$. Indeed, $[D_y, s] = [d, s]$ for $s \in \mcS(T)$, and
    \[
        [D_y, \del{y_i}] = \sum_{i'} \xi_{i'}\, [y_{i'}, \del{y_i}] = - \xi_i
    \]
    by \eqref{eqn:Dy-F-tangle}, as $\del{y_i}$ commutes with $d$ and with every $\xi_{i'}$, $\bar{\xi}_j$ and $\bar{y}_j$, and similarly $[D_y, \del{\bar{y}_j}] = - \bar{\xi}_j$. Both actions take values in $\mcS(T)$, by \Cref{prop:tangle-module} and the definition of $[T]^\sfD$. So $\mcS$ contains every $F_k$ and $F'_k$ by \eqref{eqn:Dy-F-tangle}. The coefficients of $\del{y_i}$ and $\del{\bar{y}_j}$ in $F_k$ and in $F'_k$ are equal, so
    \begin{equation}
    \label{eqn:composition-F-difference}
        F'_k - F_k = u^\sfD_k - u_k = -[d, W^\sfD_k] = -[D_y, W^\sfD_k] ,
    \end{equation}
    which is the required condition \eqref{eqn:product-lift}. Moreover, $W^\sfD_k$ is $\kd{\mcA^w_{n, l}}$-linear, being an operator on $[T]$ that commutes with $B_{n, l}$. Hence \Cref{lem:product-lift} gives the operator $\Phi = \prod_k (1 + W^\sfD_k z_k)$, which is an isomorphism and the identity modulo $(\bfz)$.
\end{proof}

\begin{cor}
\label{cor:composition-y}
    In the setting of \Cref{thm:composition-iso}, the $y$-ifications of $[T]$ and $[T]^\sfD$ coincide. Moreover, their $F_k$-operators are homotopic for every $k$, and equal for $k \leq 2$.
\end{cor}

\begin{proof}
    We retain the notation of the proof of \Cref{thm:composition-iso}. As we have seen there, $D$ and $D'$ have the same $D_y$, so the $y$-ifications $y[T] = \kos[T]/(\bfz)$ and $\kos([T]^\sfD)/(\bfz)$ coincide. Moreover, $F'_k - F_k = -[D_y, W^\sfD_k]$ by \eqref{eqn:composition-F-difference}. The last claim follows from \Cref{prop:composition-tangle}, since $u_k = u^\sfD_k$ for $k \leq 2$.
\end{proof}

\begin{ex}
\label{ex:closure-kappa}
    We continue \Cref{ex:closure}. Since $n = 0$ here, the extension $\kos(\cl(\Omega))$ has vanishing curvature by \eqref{eqn:dual-tangle}, and hence $D^2 = 0$ and $\kos(\cl(\Omega))$ is an honest complex. When $\Omega = [\beta]$ for a braid diagram $\beta$, \Cref{thm:composition-iso} shows that $\kos([\bbeta]^{\cl})$ is isomorphic to $\kos[\bbeta]$ in $\kKob_{\kd{\mcAb_l}}(\emptyset)$. Moreover, by \Cref{cor:composition-y}, their reductions modulo $(\bfz)$ coincide, and so do their operators $F_2$. Thus $y[\bbeta]$, together with $\sle = F_2$, is precisely the $y$-ified Khovanov complex of $\bbeta$ defined in \cite[Definition 3.20]{Sano:26}. We further show in \Cref{ex:reduce-dga} that the results of \cite[Proposition 2.37]{Sano:26} are recovered by the current framework. 
\end{ex}

Finally, we note the following for the $y$-ifications, which will be used in the later sections. For each of the dgas $A$ above, let $\mcE(A) \subset A$ be the sub-dga obtained by dropping the generators $u_k$, that is, the sub-dga generated by the degree $-1$ generators. Its Koszul dual is $\kd{\mcE(A)} = \kd{A} / (\bfz)$, so the $y$-ifications are the $\kos$-extensions over $\kd{\mcE(A)}$. The morphism $\fra\colon \mcA^w_{n, l} \to A_{(1 \cdots m)}$ of \Cref{prop:composition-map-multi} sends the degree $-1$ generators to linear combinations of degree $-1$ generators. Hence, it restricts to a \emph{linear} morphism of dgas
\[
    \mcE(\fra)\colon \mcE(\mcA^w_{n, l}) \to \mcE(A_{(1 \cdots m)}) .
\]
Note that $\fra$ itself is not linear. 

\begin{prop}
\label{prop:composition-y-functor}
    There is a functor
    \[
        \Ind_{\mcE(\fra)} \widehat{\sfD}\colon
        y\Kob^{\str}_{\kd{A_{(1)}}}(\sfB_1) \times \cdots \times y\Kob^{\str}_{\kd{A_{(m)}}}(\sfB_m)
        \longrightarrow y\Kob^{\str}_{\kd{\mcA^w_{n, l}}}(\sfB)
    \]
    given by $(y(\Omega_1), \ldots, y(\Omega_m)) \mapsto y(\Omega^\sfD)$ and $(\Phi_1, \ldots, \Phi_m) \mapsto \Ind_{\mcE(\fra)} \sfD(\Phi_1, \ldots, \Phi_m)$, and it carries homotopies to homotopies.
\end{prop}

\begin{proof}
    This follows from \Cref{lem:composed-kappa} for the dgas $\mcE(A_{(a)})$ and \Cref{prop:induction-functor} for the linear morphism $\mcE(\fra)$.
\end{proof}

\subsection{Invariance}
\label{subsec:invariance}

Now, we prove that the $\kos$-extended Khovanov complex $\kos [T]$ of a tangle diagram $T$ is invariant under the Reidemeister moves, and is independent of the choice of the basepoints.

\subsubsection{Strongly \texorpdfstring{$\Kh$}{Kh}-simple diagrams}

Recall from \cite[Definition 8.5]{Bar:05} that $T$ is \emph{$\Kh$-simple}\footnote{%
    To be precise, Bar-Natan \cite[Definition 8.5]{Bar:05} defines $\Kh$-simplicity in the undotted category.
}
if every automorphism of $[T]$ of bidegree $(0, 0)$, considered over $R = \ZZ[h, t]$, is homotopic to $\pm \id$. We strengthen this condition as follows.

\begin{defn}
\label{def:strongly-kh-simple}
    A tangle diagram $T$ is \emph{strongly $\Kh$-simple} if $[T]$ is $\End$-simple over $\Bn$ for any choice of $R$ and $h, t \in R$ as in \Cref{subsec:setup}.
\end{defn}

See \Cref{def:end-simple} for the definition of $\End$-simplicity. Strong $\Kh$-simplicity does not depend on the $ab$-coloring of $\sfB$, since changing it replaces every $x_p$ by $h - x_p$, which induces an automorphism of $\Bn$. We upgrade \cite[Lemmas 8.6--8.9]{Bar:05} from $\Kh$-simplicity to strong $\Kh$-simplicity.

Recall that a \emph{pairing} is a tangle diagram with no crossings and no closed components.

\begin{prop}
\label{prop:pairing-end-simple}
    A pairing is strongly $\Kh$-simple.
\end{prop}

\begin{proof}
    For a pairing $\sf{T}$, the complex $[\sf{T}]$ is the one-step complex with $\sf{T}$ in homological degree $0$ and trivial differential, so $\uEnd_{\Bn}([\sf{T}])$ is concentrated in homological degree $0$, and hence so is its cohomology. It remains to prove
    \[
        \Hom_{\Cob(\sfB)}(\sf{T}, \sf{T}) = \Bn \cdot I_\sf{T} ,
    \]
    where $I_\sf{T} = \sf{T} \times I$ is the identity cobordism of $\sf{T}$. 

    Let $\sf{S}$ be a dotted cobordism from $\sf{T}$ to itself, and let $\sf{S}_1, \ldots, \sf{S}_r$ be its connected components, with $g_a$ the genus of $\sf{S}_a$ and $b_a$ its number of boundary circles. Using the neck-cutting relation, we may assume that $g_a = 0$ and $b_a \leq 1$, and hence each $\sf{S}_a$ is a sphere or a disk, possibly with dots. Furthermore, a dotted sphere evaluates to a scalar by the local relations. Thus we are left with an $R$-linear combination of dotted cobordisms all of whose components are disks, and it suffices to prove that any such term is a $\Bn$-multiple of $I_\sf{T}$.

    Consider such a cobordism. Each of its disks has a single boundary circle of the form $\gamma \times \{0, 1\} \cup \partial \gamma \times I$, for an arc $\gamma$ of $\sf{T}$. Thus each disk is isotopic to $\gamma \times I$, and there is exactly one for each of the $n$ arcs of $\sf{T}$. Each dot slides to a boundary point $p$ of $\gamma$, where it is $x_p$ or $h - x_p$ by \eqref{eqn:x-p}, so the cobordism is a $\Bn$-multiple of $I_\sf{T}$.
\end{proof}

Following \cite[Lemmas 8.8 and 8.9]{Bar:05}, for a tangle diagram $T$ we write $TX$ for a diagram obtained from $T$ by adding one crossing $X$ along the boundary, so that two adjacent legs of $X$ are joined to $T$ and two remain free. Then $TX$ has boundary $\sfB'$ with the same $n$, differing from $\sfB$ in those two points.

\begin{prop}
\label{prop:TX-end-simple}
    A tangle diagram $T$ is strongly $\Kh$-simple if and only if $TX$ is.
\end{prop}

\begin{proof}
    $TX$ can be written as $\sfD(T, X)$ for a suitable $2$-input planar arc diagram $\sfD$. Leaving such a $\sfD$ implicit, for endomorphisms $f$ of $[T]$ and $g$ of $[X]$, we write $f \otimes g$ for $\sfD(f, g)$. Furthermore, we write $TXX^{-1}$ for the diagram obtained from $TX$ by adjoining the inverse crossing $X^{-1}$ along the two free legs of $X$, so that the two free legs of $X^{-1}$ sit at the two points of $\sfB$, and we use the same notation for the horizontal composition of morphisms.
    
    First, assume that $TX$ is strongly $\Kh$-simple, and take a chain map $\alpha\colon [T] \to [T]$ of any degree. Let $\sf{E}_2$ denote the $2$-component crossingless tangle diagram obtained by straightening $XX^{-1}$, and $F\colon [\sf{E}_2] \to [XX^{-1}]$ the Reidemeister II equivalence over $R$, with homotopy inverse $G$, given in \cite[Section 4.3]{Bar:05}. With $GF = \id_{\sf{E}_2}$, we have 
    \[
        \alpha 
        = (\id_T \otimes GF) \circ ( \alpha \otimes \id_{\sf{E}_2} ) 
        = (\id_T \otimes G) \circ ( \alpha \otimes \id_X \otimes \id_{X^{-1}} ) \circ (\id_T \otimes F).
    \]
    If $\deg_t(\alpha) \neq 0$ then $\alpha \otimes \id_X \htpy 0$, since $H^*(\uEnd_{\Bn}([TX]))$ is concentrated in degree $0$, so $\alpha \htpy 0$.

    Suppose $\deg_t(\alpha) = 0$. The condition \eqref{eqn:end-simple-H0} for $TX$ gives $\alpha \otimes \id_X \htpy b \cdot \id_{TX}$ for some $b \in \Bn$ acting as dots in $\sfB'$. We relabel the $2n$ variables of $\Bn$ as $\bfx = (x_1, x_2, \ldots)$ when acting on $[T]$, and as $\bfw = (w_1, w_2, \ldots)$ when acting on $[TX]$, so that $x_1, x_2$ act as dots at the two legs of $T$ joined to $X$, and $w_1, w_2$ act at the two free legs of $X$, with $x_i - w_i = [d, \epsilon_i \chi]$ for $i = 1, 2$ and some $\epsilon_i \in \{\pm 1\}$ by the dot-sliding homotopy $\chi$ for $X$, while $x_i = w_i$ for $i > 2$. Regarding $b$ as a polynomial in $2n$ variables, $b(\bfx)$ acts on $[T]$ and $b(\bfw)$ acts on $[TX]$. Then, as actions on $[TX]$,
    \begin{align*}
        b(\bfx) - b(\bfw)
        &= \big( b(x_1, x_2, \ldots) - b(w_1, x_2, \ldots) \big) + \big( b(w_1, x_2, \ldots) - b(w_1, w_2, \ldots) \big) \\
        &= (x_1 - w_1) b_1 + (x_2 - w_2) b_2 \\
        &= [d, \epsilon_1 \chi] b_1 + [d, \epsilon_2 \chi] b_2 \\
        &= [d, (\epsilon_1 b_1 + \epsilon_2 b_2) \chi ],
    \end{align*}
    for some polynomials $b_1, b_2$ in $\bfx, \bfw$ (the first divided differences), and the last equality holds since the polynomial actions commute with $d$. Thus,
    \begin{align*}
        \alpha
        &= (\id_T \otimes G) \circ ( \alpha \otimes \id_X \otimes \id_{X^{-1}} ) \circ (\id_T \otimes F) \\
        &\htpy (\id_T \otimes G) \circ ( b(\bfw) \otimes \id_{X^{-1}} ) \circ (\id_T \otimes F) \\
        &\htpy (\id_T \otimes G) \circ ( b(\bfx) \otimes \id_X \otimes \id_{X^{-1}} ) \circ (\id_T \otimes F) \\
        &= (\id_T \otimes GF) \circ ( b(\bfx) \otimes \id_{\sf{E}_2} ) \\
        &= b(\bfx) .
    \end{align*}
    This shows $\alpha \htpy b \cdot \id_T$ and hence $T$ is strongly $\Kh$-simple.

    Conversely, suppose that $T$ is strongly $\Kh$-simple. Since $\id_T \otimes F$ is a homotopy equivalence $[T] \to [TXX^{-1}]$ over $\Bn$, and $\End$-simplicity depends only on the homotopy type by \Cref{prop:end-simple-homotopy}, $TXX^{-1}$ is strongly $\Kh$-simple. Applying the above argument to $TX$ and $X^{-1}$ in place of $T$ and $X$ shows that $TX$ is strongly $\Kh$-simple.
\end{proof}

\begin{cor}
\label{cor:pairing-crossings-end-simple}
    A tangle diagram obtained from a pairing by successively adjoining crossings along the boundary is strongly $\Kh$-simple.
\end{cor}

\begin{proof}
    This follows from \Cref{prop:pairing-end-simple} and \Cref{prop:TX-end-simple}.
\end{proof}

In particular, a braid diagram is strongly $\Kh$-simple.

\subsubsection{Reidemeister moves}
\label{subsubsec:reidemeister}

For the Reidemeister moves, we fix the following setting. Let $T, T' \in \Diag_*(\sfB)$ be diagrams related by a Reidemeister move, performed inside a disk $D \subset \operatorname{Int} D^2$, such that $T_1 := T \cap D$ and $T'_1 := T' \cap D$ are the standard local diagrams of the move, up to planar isotopy. We also assume that the basepoints lie outside $D$ and are fixed during the move. Put $\sfB_1 := \partial T_1 = \partial T'_1$, with the associated $ab$-coloring on $\sfB_1$ induced from that on $\sfB$. Both $[T]$ and $[T']$ admit the $\mcA^w_{n, l}$-actions of \Cref{prop:tangle-module}, and $[T_1]$ and $[T'_1]$ the $\mcA^{w_1}_{n_1}$-actions, with $n, l, w, n_1, w_1$ defined accordingly. Note that both dgas satisfy the strong degree condition \eqref{cond:degrees}, and hence lifting (\Cref{subsec:end-simple}) and induction (\Cref{subsubsec:induction-nonlinear}) can be applied. 

\begin{prop}
\label{prop:local-invariance}
    $\kos[T_1]$ and $\kos[T'_1]$ are homotopy equivalent in $\kKob_{\kd{\mcA^{w_1}_{n_1}}}(\sfB_1)$, by an equivalence whose constant term is the homotopy equivalence $[T_1] \to [T'_1]$ of \cite{Bar:05}.
\end{prop}

\begin{proof}
    Let $f\colon [T_1] \to [T'_1]$ be the homotopy equivalence over $B_{n_1}$ of \cite{Bar:05}. Both diagrams are strongly $\Kh$-simple by \Cref{cor:pairing-crossings-end-simple}, each being a pairing with at most three crossings adjoined along the boundary. So parts (1) and (3) of \Cref{prop:lift-end-simple} give a homotopy equivalence $F$ extending $f$.
\end{proof}

\begin{rem}
\label{rem:local-invariance-unique}
    If $R$ has no negative degrees, we may further prove that the equivalence of \Cref{prop:local-invariance} is unique up to homotopy and a unit of $R$. Indeed, for two such equivalences $F$ and $F'$, \Cref{cor:lift-end-simple} gives $F' \htpy b F$ for some $b \in B_{n_1}$ whose class in $B_{n_1} / \hAnn([T_1])$ is a unit. Here, $\hAnn([T_1])$ denotes the homotopy annihilator of $[T_1]$ (see \Cref{subsec:end-simple}). Let $R^0$ denote the degree $0$ part of $R$. Comparing quantum degrees, we may take $b \in R^0$, and then $b$ is a unit in $R^0 / (\hAnn([T_1]) \cap R^0)$. Since $R^0$ acts faithfully on $[T_1]$ up to homotopy,\footnote{%
        To see this, let $L$ be a link diagram obtained by closing $T_1$ arbitrarily. If $b \cdot \id_{[T_1]} \htpy 0$ for $b \in R^0$, then $b$ acts by $0$ on $\Kh(L; R^0)$, so it suffices to show that $R^0$ acts faithfully on $\Kh(L; R^0)$. Indeed, $\Kh(L; R^0)$ is obtained by the base change along the projection $R \to R^0$, under which $h$ and $t$ map to $0$, since they have positive degrees. It contains $\Kh(L; \ZZ) \otimes R^0$ as a direct summand by the universal coefficient theorem, and $\Kh(L; \ZZ)$ has a nonzero free part, since the graded Euler characteristic of $\Kh(L; \QQ)$ is the Jones polynomial \cite{Kho:00}.
    }
    we have $\hAnn([T_1]) \cap R^0 = \{0\}$, and hence $b$ is a unit of $R$.
\end{rem}

\begin{prop}
\label{prop:tangle-invariance}
    $\kos [T]$ and $\kos [T']$ are homotopy equivalent in $\kKob_{\kd{\mcA^w_{n, l}}}(\sfB)$, by an equivalence whose constant term is the homotopy equivalence $[T] \to [T']$ of \cite{Bar:05}.
\end{prop}

\begin{proof}
    As in \Cref{rem:tangle-as-composition}, take pairwise disjoint small disks $D_2, \ldots, D_m \subset D^2 \setminus D$ around the crossings of $T$ outside $D$, avoiding the basepoints. Put $T_a := T \cap D_a = T' \cap D_a$ for $a \geq 2$, $E := D^2 \setminus (\operatorname{Int} D \cup \bigcup_{a \geq 2} \operatorname{Int} D_a)$ and $\sfD := T \cap E = T' \cap E$. Then $\sfD$ is a planar arc diagram with $m$ inputs, and
    \[
        T = \sfD(T_1, T_2, \ldots, T_m), \qquad T' = \sfD(T'_1, T_2, \ldots, T_m) .
    \]
    Take $f$ and $F$ as in the proof of \Cref{prop:local-invariance}. Applying \Cref{prop:planar-morphism} for $m$ inputs with $\Omega_a = [T_a]$ $(a \geq 2)$ turns it into a homotopy equivalence
    \[
        \Ind_\fra \sfD(F, \id, \ldots, \id) \colon \kos([T]^\sfD) \to \kos([T']^\sfD).
    \]
    By \Cref{thm:composition-iso} those two are isomorphic to $\kos [T]$ and $\kos [T']$, and composing gives an equivalence $\kos [T] \to \kos [T']$.

    It remains to show that this equivalence has constant term the homotopy equivalence $[T] \to [T']$ of \cite{Bar:05}. Its constant term is that of $\Ind_\fra \sfD(F, \id, \ldots, \id)$, since the isomorphisms of \Cref{thm:composition-iso} are the identity modulo $(\bfz)$. Since $\Ind_\fra$ preserves constant terms by \Cref{thm:induction}~(1), this constant term is $\sfD(f, \id, \ldots, \id)$.
\end{proof}

\begin{rem}
\label{rem:compare-explicit}
    Observe that none of the hand-crafted work in \cite[Section 3]{Sano:26} is needed to prove \Cref{prop:tangle-invariance}. Below we reinterpret within the present framework the construction given there, where the dga carries only $u = u_2$.

    For the Markov move II, which is an R1 move on the closure, the R2 move, and the commutation of distant braid generators \cite[Propositions 3.28, 3.16 and 3.17]{Sano:26}, the equivalence is strictly linear over the dga. So for these the lift is given by \Cref{prop:kappa-functor}, with every component at $\hat{\alpha}^J$, $|J| \geq 1$, equal to zero.

    The R3 move \cite[Proposition 3.18]{Sano:26} is the only one for which higher components are needed. There the equivalence is a zig-zag
    \[
        [T] \xleftarrow{\ F\ } E \xrightarrow{\ \Phi\ } E' \xrightarrow{\ F'\ } [T'] ,
    \]
    where $E$ and $E'$ are strong deformation retracts of $[T]$ and $[T']$ carrying the transferred actions. All three maps are strictly $\mcA^w_n$-linear and $F, F'$ are homotopy equivalences. Since $\End$-simplicity depends only on the homotopy type, $E$ and $E'$ are $\End$-simple as well. After passing to $\kos$-extensions, part (3) of \Cref{prop:lift-end-simple} gives a homotopy inverse $\tilde{G}$ of $F$, unique up to homotopy, extending the homotopy inverse $G$ of $F$ given in \cite{Bar:05} for the underlying complex, and the composite is the desired isomorphism. For $\tilde{G}$ we may take the transferred retraction of \Cref{prop:transfer}. Its order-one part consists of the maps $g_i, g_u$ of \Cref{ex:six-maps}, here written with capital letters, $G_i = G \xi_i H$ and $G_u = -G u H$, which are the ones written down in \cite{Sano:26}. Step 4 of \cite[Proposition 3.18]{Sano:26} verifies that these are $\mcA^w_n$-linear, and the extension then stops there.
\end{rem}

\subsubsection{Basepoint independence}
\label{subsubsec:basepoints}

For $T \in \Diag_*(\sfB)$, the $\kos$-extended Khovanov complex $\kos [T]$ depends on the basepoints $\bar{P}_1, \ldots, \bar{P}_l$ chosen on the closed components, through the operators $\bar{x}_j$ and $u_k$. Moving one of them changes the $B_{n, l}$-action on the same underlying complex $[T]$, so the identity of $\kos [T]$ is not a morphism of $\kKob_{\kd{\mcA^w_{n, l}}}(\sfB)$, whose morphisms must commute with all of $B_{n, l}$. The relaxed morphisms of \Cref{subsubsec:relaxed} are what the situation calls for.

Recall from \Cref{def:A-tangle} that $\mcA^w_n = \mcA^w_{n, 0}$ is a dga over $B_n = B_{n, 0}$, and its Koszul dual is
\[
    \kd{\mcA^w_n} = \Bn[y_1, \ldots, y_n] \otimes \Wedge(z_1, \ldots, z_M) .
\]

\begin{lem}
\label{lem:tangle-curved-subalgebra}
    $\kd{\mcA^w_n}$ is a curved subalgebra of $\kd{\mcA^w_{n, l}}$ over $B_n$.
\end{lem}

\begin{proof}
    Through $\Bn \subset B_{n, l}$, $\kd{\mcA^w_n}$ is a graded $\Bn$-subalgebra of $\kd{\mcA^w_{n, l}} = B_{n, l}[\bfy, \bar{\bfy}] \otimes \Wedge(\bfz)$. In \eqref{eqn:dual-tangle} and \eqref{eqn:dual-d-tangle}, the curvature $Z$ and the differentials $d^!(y_i)$ and $d^!(z_k)$ involve neither $\bar{x}_j$ nor $\bar{y}_j$, and agree with those of $\kd{\mcA^w_n}$. Hence $\kd{\mcA^w_n}$ is closed under $d^!$ and contains $Z$, as required in \eqref{eqn:curved-subalgebra}.
\end{proof}

Note that $\Bn$ is determined by $\sfB$, whereas $B_{n, l}$, $\kd{\mcA^w_n}$ and $\kd{\mcA^w_{n, l}}$ depend on $T$, through the number $l$ of closed components and the permutation $w$. Nonetheless, they are unchanged under Reidemeister moves and moves of basepoints. Hereafter, we write $\Lambda := \kd{\mcA^w_n}$ for this curved subalgebra.

Fix a closed component $C_0$ of $T$, and let $P$ be its basepoint. Let $T'$ be the same diagram with the basepoint $P$ replaced by another regular point $P'$ on $C_0$. Let $\alpha$ be the path along $C_0$, in the direction of its orientation, from $P$ to $P'$, and $\beta$ the one from $P'$ back to $P$. Then $\bar{\gamma}_0 := \alpha * \beta$ is the path based at $P$, and $\bar{\gamma}'_0 := \beta * \alpha$ based at $P'$. Write $\bar{x}_0, \bar{\xi}_0, u_k$ for the operators of \eqref{eqn:xi-u-for-tangle} based at $P$, and $\bar{x}'_0, \bar{\xi}'_0, u'_k$ for those based at $P'$. The following generalizes \cite[Proposition 2.30]{Sano:26} to all of the $u_k$. 

\begin{prop}
\label{prop:basepoint-operators}
    With this notation, $\bar{\xi}_0 = \bar{\xi}'_0$ and $\bar{x}_0 - \bar{x}'_0 = [d, \xi_\alpha]$. Moreover, for every $k$,
    \begin{equation}
    \label{eqn:basepoint-u}
        u_k - u'_k
            \htpyS k\, h_{k - 2}(\bar{x}_0, \bar{x}'_0)\, \xi_\alpha \xi_\beta ,
    \end{equation}
    and $u_1 = u'_1$, $u_2 - u'_2 = 2\, \xi_\alpha \xi_\beta$.
\end{prop}

\begin{proof}
    From \Cref{prop:d-eta}, 
    \[
        \bar{\xi}_0 = \xi(\bar{\gamma}_0) = \xi(\alpha) + \xi(\beta) = \xi(\bar{\gamma}'_0) = \bar{\xi}'_0.
    \]
    The second identity is \eqref{eqn:d-eta} for $\alpha$, whose endpoints carry $\bar{x}_0 = x_P$ and $\bar{x}'_0 = x_{P'}$.

    For the third, \eqref{eqn:xi-u-for-tangle} gives $u_k - u'_k = U_k(\alpha * \beta) - U_k(\beta * \alpha)$. By \eqref{eqn:decompose} for both concatenations, this equals
    \[
        \big( h_{k - 2}(P, P', P) + h_{k - 2}(P', P, P') \big)\, \xi_\alpha \xi_\beta + [d, W_k] ,
        \qquad
        W_k := V_k(\alpha, \beta) - V_k(\beta, \alpha) ,
    \]
    where $V_k$ is as in \eqref{eqn:V-alpha-beta}, and the coefficient is $k\, h_{k - 2}(P, P')$ by \Cref{lem:h-rotation}. Here $W_k$ lies in $\mcS(T)$, since $\alpha$ and $\beta$ are paths in $\mcS(T)$. The last claims follow from $h_{-1} = 0$, $h_0 = 1$ and $V_k = 0$ for $k \leq 2$.
\end{proof}

\begin{prop}
\label{prop:basepoint-independence}
    $\kos[T]$ and $\kos[T']$ are isomorphic in $\kKob_{\kd{\mcA^w_{n, l}}, \Lambda}(\sfB)$.
\end{prop}

\begin{proof}
    Write the differentials of $\kos[T]$ and $\kos[T']$ in the form \eqref{eqn:D-tangle},
    \[
        D = D_y + \sum_k F_k z_k,
        \qquad
        D' = D'_y + \sum_k F'_k z_k,
    \]
    with $D_y, F_k$ and $D'_y, F'_k$ as in \eqref{eqn:Dy-F-tangle}. Then $D_y = D'_y$, since the operators $\xi_i$ and $\bar{\xi}_j$ occurring there are the same for both by \Cref{prop:basepoint-operators}. So $D - D' = \sum_k (F_k - F'_k)\, z_k$ with
    \[
        F_k - F'_k
        = (u_k - u'_k) + k\, \big( \bar{x}_0^{\,k - 1} - \bar{x}'^{\,k - 1}_0 \big)\, \del{\bar{y}_0} .
    \]

    Put $c_k := k\, h_{k - 2}(\bar{x}_0, \bar{x}'_0)$ and
    \[
        G_k := c_k\, \xi_\alpha\, \del{\bar{y}_0} + W_k ,
    \]
    where $W_k \in \mcS(T)$ is chosen so that $[d, W_k]$ is the difference of the two sides of \eqref{eqn:basepoint-u}. We claim that \Cref{lem:product-lift} applies with $\varphi := \id$, $\mcW'_k := 0$ and $\mcW_k := - G_k$, where $\mcS$ and $\mcS'$ are the subalgebras of $\uEnd_{B_{n, l}}(y[T])$ and $\uEnd_{B_{n, l}}(y[T'])$ generated by $\mcS(T)$ and the operators $\del{y_i}$ and $\del{\bar{y}_j}$. As in the proof of \Cref{thm:composition-iso}, they satisfy the assumptions of the lemma. First, $[D_y, \id] = 0$ since $D'_y = D_y$, and \eqref{eqn:product-lift} reads $F'_k - F_k = - [D_y, G_k]$. Indeed, expanding $D_y = d + \sum_i \xi_i y_i + \sum_j \bar{\xi}_j \bar{y}_j$, we have
    \begin{align*}
        [D_y, G_k]
            &= c_k\, [ D_y,\ \xi_\alpha \del{\bar{y}_0} ]
                + [D_y, W_k] \\
            &= c_k\, [d, \xi_\alpha]\, \del{\bar{y}_0}
                + c_k\, \big[ \bar{\xi}_0 \bar{y}_0,\ \xi_\alpha \del{\bar{y}_0} \big]
                + [d, W_k] \\
            &= c_k\, (\bar{x}_0 - \bar{x}'_0)\, \del{\bar{y}_0}
                + c_k\, \xi_\alpha \bar{\xi}_0
                + [d, W_k] \\
            &= k\, \big( \bar{x}_0^{\,k - 1} - \bar{x}'^{\,k - 1}_0 \big)\, \del{\bar{y}_0}
                + (u_k - u'_k) \\
            &= F_k - F'_k .
    \end{align*}
    The first line uses that $c_k$ is even and commutes with every term of $D_y$. For the second, only $d$ and $\bar{\xi}_0 \bar{y}_0$ of $D_y$ contribute, since $\xi_\alpha$ and $W_k$ lie in $\mcS(T)$, hence commute with every $\xi_i$ and $\bar{\xi}_j$, and $\del{\bar{y}_0}$ commutes with every $y_i$ and with $\bar{y}_j$ for $C_j \neq C_0$. For the third line, the first term is \eqref{eqn:d-eta} for $\alpha$, and the second term is $\big[ \bar{\xi}_0 \bar{y}_0,\ \xi_\alpha \del{\bar{y}_0} \big] = \xi_\alpha \bar{\xi}_0\, [\del{\bar{y}_0}, \bar{y}_0] = \xi_\alpha \bar{\xi}_0$ by \Cref{lem:partial}. In the fourth line, the first term follows from the definition of $c_k$, and the two remaining terms are $u_k - u'_k$ by \Cref{prop:basepoint-operators}, since $\xi_\alpha \bar{\xi}_0 = \xi_\alpha (\xi_\alpha + \xi_\beta) = \xi_\alpha \xi_\beta$. The last equality is the expression for $F_k - F'_k$ displayed above.

    Finally, $G_k$ lies in $\mcS$, since $\xi_\alpha$, $W_k$ and $c_k$ lie in $\mcS(T)$. Moreover $G_k$ is $\Lambda$-linear, since $\del{\bar{y}_0}$ commutes with $\Bn$, with every $y_i$ and with every $z_k$, and $\xi_\alpha$, $W_k$ and the $c_k$ commute with $\Lambda$ as well. So
    \[
        \Phi := \prod_k \big( 1 + G_k z_k \big)
    \]
    is an isomorphism from $\kos [T]$ to $\kos [T']$ in $\kKob_{\kd{\mcA^w_{n, l}}, \Lambda}(\sfB)$. It has bidegree $(0, 0)$, as each $G_k z_k$ has.
\end{proof}

\begin{rem}
\label{rem:basepoint-compare}
    For $k = 2$, \Cref{prop:basepoint-operators} and \Cref{prop:basepoint-independence} recover \cite[Proposition 3.41]{Sano:26}: the formula reads $u_2 - u'_2 = 2 \xi_\alpha \bar{\xi}_0$, and over the dga of \cite{Sano:26}, which carries only $u = u_2$, $\Phi$ reduces to $1 + G_2 z_2$ with $G_2 = 2 \xi_\alpha \del{\bar{y}_0}$, which is the operator called $K$ there.
\end{rem}

Combining the results of \Cref{subsubsec:reidemeister,subsubsec:basepoints}, we obtain the following.

\begin{thm}
\label{thm:invariance-with-basepoints}
    Let $T, T' \in \Diag_*(\sfB)$ be related by a Reidemeister move, with basepoints chosen independently on each. Then $\kos [T]$ and $\kos [T']$ are isomorphic in $\mathrm{h}(\kKob_{\kd{\mcA^w_{n, l}}, \Lambda}(\sfB))$.
\end{thm}

\begin{proof}
    Move the basepoints of $T$ out of the disk of the move, apply \Cref{prop:tangle-invariance}, and move them to those of $T'$. Each move of a single basepoint is \Cref{prop:basepoint-independence}, and \Cref{prop:tangle-invariance} gives an isomorphism in $\mathrm{h}(\kKob_{\kd{\mcA^w_{n, l}}}(\sfB))$, hence in $\mathrm{h}(\kKob_{\kd{\mcA^w_{n, l}}, \Lambda}(\sfB))$ by \Cref{subsubsec:relaxed}.
\end{proof}

\subsubsection{\texorpdfstring{$y$}{y}-ified Khovanov complex and the \texorpdfstring{$F_k$}{Fk}-operators}
\label{subsubsec:y-kh}

Reducing modulo the ideal $(\bfz)$ as in \Cref{prop:F-chain} turns \Cref{thm:invariance-with-basepoints} into a statement about the $y$-ified Khovanov complex and the operators $F_k$. Here we take $M \geq 3$ and assume $F_k$ are defined for all $k \geq 1$ by \Cref{prop:F-unbounded}. 

The following \Cref{prop:y-invariance} states the invariance under Reidemeister moves, and \Cref{prop:y-basepoint} states the independence of the choice of basepoints, analogous to \Cref{prop:tangle-invariance} and \Cref{prop:basepoint-independence}, respectively.

\begin{prop}
\label{prop:y-invariance}
    Let $T, T'$ be as in \Cref{prop:tangle-invariance}. Then the $y$-ified Khovanov complexes $(y[T], D_y)$ and $(y[T'], D'_y)$ are homotopy equivalent over $B_{n, l}[\bfy, \bar{\bfy}]$, by an equivalence commuting with every $F_k$ up to homotopy.
\end{prop}

\begin{proof}
    Let $\Phi\colon \kos [T] \to \kos [T']$ be a homotopy equivalence in $\kKob_{\kd{\mcA^w_{n, l}}}(\sfB)$ given by \Cref{prop:tangle-invariance}, and write it as $\Phi = \sum_J \varphi_J\, \bfz^J$ as in \Cref{lem:mod-z}. By \eqref{eqn:D-tangle}, \Cref{lem:mod-z} applies with $\Lambda = \kd{\mcA^w_{n, l}}$. Hence $\varphi_0$ is a homotopy equivalence $y[T] \to y[T']$, and it commutes with $F_k$ up to the homotopy $-\varphi_k$ for $k = 1, 2, 3$. It is a homotopy equivalence over $B_{n, l}[\bfy, \bar{\bfy}]$ by \Cref{lem:A-dual-linear-form}, since $\Phi$, its homotopy inverse and the homotopies are $\kd{\mcA^w_{n, l}}$-linear. Since every $F_k$ is an $R$-linear combination of $F_1$, $F_2$ and $F_3$ with coefficients independent of $T$, $\varphi_0$ also commutes with every $F_k$ up to homotopy.
\end{proof}

\begin{prop}
\label{prop:y-basepoint}
    Let $T, T'$ be as in \Cref{prop:basepoint-independence}. Then $(y[T], D_y)$ and $(y[T'], D'_y)$ are equal as complexes, and
    \[
        \bar{x}_0 - \bar{x}'_0 = [D_y, \xi_\alpha],
        \qquad
        F_k - F'_k = [D_y, G_k]
    \]
    with $\xi_\alpha$ as in \Cref{prop:basepoint-operators} and $G_k$ as in the proof of \Cref{prop:basepoint-independence}.
\end{prop}

\begin{proof}
    Both underlying objects are $[T] \otimes B_{n, l}[\bfy, \bar{\bfy}]$, and $D_y = D'_y$ by the proof of \Cref{prop:basepoint-independence}. The second identity is immediate from the computation there, and the first from \Cref{prop:basepoint-operators}.
\end{proof}

\begin{thm}
\label{thm:y-invariance-with-basepoints}
    Let $T, T'$ be tangle diagrams related by a Reidemeister move, with basepoints chosen independently on each, as in \Cref{thm:invariance-with-basepoints}. Then the $y$-ified Khovanov complexes $(y[T], D_y)$ and $(y[T'], D'_y)$ are homotopy equivalent over $\Bn[\bfy]$, by an equivalence commuting with every $F_k$ up to homotopy.
\end{thm}

\begin{proof}
    Combine \Cref{prop:y-invariance} and \Cref{prop:y-basepoint} as in the proof of \Cref{thm:invariance-with-basepoints}.
\end{proof}

Now we focus on links. For link diagrams, we omit the bars from the $x$- and $y$-variables, since they are the only ones present. The following is the Khovanov analogue of \cite[Theorem 1.10]{GHM:24}.

\begin{thm}
\label{thm:y-kh-invariance}
    Let $L \in \Diag_*(\emptyset)$ be a link diagram with $l$ components. Then the $y$-ified Khovanov homology $y\Kh_\varpi(L)$ carries an action of $R[\bfx, \bfy] = R[x_1, \ldots, x_l, y_1, \ldots, y_l]$ together with operators $F_k$ $(k \geq 1)$ satisfying
    \[
        [F_k, F_m] = 0,
        \qquad
        [F_k, x_j] = 0,
        \qquad
        [F_k, y_j] = k\, x_j^{\,k - 1} .
    \]
    All of this depends only on the underlying link.
\end{thm}

\begin{proof}
    The relations hold on $y[L]$ by \Cref{prop:F-chain} with $n = 0$, which applies to every $k$ by \Cref{prop:F-unbounded}. \Cref{prop:y-invariance,prop:y-basepoint} give homotopy equivalences for the Reidemeister moves and the basepoint moves, which are $R[\bfy]$-linear and commute with every $F_k$ up to homotopy. The map of \Cref{prop:y-invariance} is also $R[\bfx]$-linear, and the identity map of \Cref{prop:y-basepoint} is $R[\bfx]$-linear up to homotopy, hence $R[\bfx]$-linear on homology.
\end{proof}

\subsection{Restriction to knots}
\label{subsec:knots}

Here we specialize to knots. Throughout this subsection, we consider the dga $\mcAb_1 = \mcA_{0, 1}$ over the base ring $R_1 = R[x]$, with generators $\xi$ and $u_k$ and duals $y$ and $z_k$. Note that its Koszul dual $\kd{\mcAb_1}$ has curvature $Z = 0$ by \eqref{eqn:dual-tangle}, since $n = 0$.

\subsubsection{\texorpdfstring{$\xi$}{xi}-trivial \texorpdfstring{$\kos$}{kappa}-extensions}
\label{subsubsec:xi-trivial}

First, we give a formal treatment of a structure that $\kos[K]$ possesses, namely $\xi$-triviality, which will also be used in \Cref{sec:slice}.

\begin{defn}
\label{def:xi-trivial}
    The action of an $\mcAb_1$-module $C$ is \emph{$\xi$-trivial} if $\xi$ acts as $0$. Such $C$ is called a \emph{$\xi$-trivial $\mcAb_1$-module}. A $\kos$-extension $(C \kd{\mcAb_1}, D)$ over $\kd{\mcAb_1}$ is \emph{$\xi$-trivial} if every structure map of $D$ involving $y$ is zero.
\end{defn}

In particular, a strict $\kos$-extension $\kos(C)$ is $\xi$-trivial if (and only if) $C$ is, since the coefficient of $y$ in the canonical twisting cochain $\tau$ is $\xi$ \eqref{eqn:tau-tangle}. For a general $\xi$-trivial $\kos$-extension $(C \kd{\mcAb_1}, D)$, write $u_k$ for its structure map at $z_k$, which is the action of the generator $u_k$ when the extension is strict. Using $d^! = \sum_k k\, x^{k - 1} \del{y}\, z_k$ from \eqref{eqn:dd-coords-tangle}, we see that a $\xi$-trivial $\kos$-extension has differential
\begin{equation}
\label{eqn:xi-trivial}
    D = d + \sum_k F_k\, z_k + (\text{higher $z$-degree terms}),\qquad
    F_k := u_k + k\, x^{k - 1} \del{y}.
\end{equation}
Modding out $(\bfz)$ then gives the $y$-ification
\[
    C_y := C \kd{\mcAb_1} / (\bfz) = C \otimes R_1[y],
    \qquad
    D_y = d ,
\]
whose $y$-degree $0$ part is the underlying complex $(C, d)$. Thus $(C, d)$ is a subcomplex preserved by every $F_k$, and $F_k$ acts on it as $u_k$.

Put $\Lambda = \kd{\mcA_{0, 0}} = \Wedge(\bfz)$, the curved subalgebra of $\kd{\mcAb_1}$ given in \Cref{lem:tangle-curved-subalgebra} for $n = 0$ and $l = 1$. Let $(C \kd{\mcAb_1}, D)$ and $(C' \kd{\mcAb_1}, D')$ be $\xi$-trivial $\kos$-extensions over $\kd{\mcAb_1}$, with structure maps $u_k$ and $u'_k$ at $z_k$ as in \eqref{eqn:xi-trivial}. Let $\Phi\colon C \kd{\mcAb_1} \to C' \kd{\mcAb_1}$ be a $\Lambda$-linear (not necessarily $\kd{\mcAb_1}$-linear) chain map of any bidegree, written as $\Phi = \sum_J \varphi_J\, \bfz^J$ with operators $\varphi_J\colon C_y \to C'_y$ as in \Cref{lem:A-dual-linear-form}. We write $\varphi_0$ for the coefficient of $1$, and $\varphi_k$ for the coefficient of $z_k$ $(k > 0)$. Furthermore, write the restriction $\varphi_k|_C\colon C \to \bigoplus_j C' y^j$ $(k \geq 0)$ as $\varphi_k|_C = \sum_j \varphi_{k, j}\, y^j$ with $\varphi_{k, j}\colon C \to C'$. These maps form the commutative diagram
\[
\begin{tikzcd}[column sep=large]
    C \kd{\mcAb_1} \arrow[r, "\Phi"] & C' \kd{\mcAb_1} \arrow[d, two heads] \\
    C_y \arrow[u, hook] \arrow[r, "\varphi_k z_k"] & C'_y \, z_k \arrow[d, two heads] \\
    C \arrow[u, hook] \arrow[r, "\varphi_{k, j}\, y^j z_k"] & C' y^j z_k
\end{tikzcd}
\]
where the left vertical arrows are the inclusions of the parts of $z$- and $y$-degree $0$, and the right ones are the projections onto the $z_k$-component (with $z_0 := 1$) and onto the $y^j$-component. Note that neither $\varphi_0$ nor $\varphi_k$ is necessarily $R[y]$-linear.

\begin{lem}
\label{lem:xi-trivial-equivariance}
    In the above setting, suppose $u_1 = u'_1 = 0$. Then $f := \varphi_{0, 0}$ satisfies $[d, f] = 0$, and for every $k$,
    \[
        u'_k\, f - f\, u_k \htpy 0 .
    \]
    Furthermore, if $\Phi$ is $\kd{\mcAb_1}$-linear, then $f$ is the constant term of $\Phi$, and the homotopy is $R[x]$-linear.
\end{lem}

\begin{proof}
    Let $F_k$ and $F'_k$ be the operators of \eqref{eqn:xi-trivial} for $D$ and $D'$, and put $\epsilon := (-1)^{|\Phi|}$. Since $C \kd{\mcAb_1}$ is $\xi$-trivial, the decomposition of $D$ in \Cref{lem:z-decomposition} has $D_y = d$, and likewise for $D'$. So \Cref{lem:mod-z}~(1) gives $[d, \varphi_0] = 0$ and
    \[
        F'_k \varphi_0 - \varphi_0 F_k + \epsilon\, [d, \varphi_k] = 0 .
    \]
    Furthermore, the differential $d$ preserves the $y$-degree, so $[d, f] = 0$. We compare the components of $y$-degree $0$ on $C$. The first term gives
    \[
        u'_k f + k\, x^{k - 1} \del{y} (\varphi_{0, 1}\, y) = u'_k f + k\, x^{k - 1} \varphi_{0, 1} ,
    \]
    and the other terms are obtained by simply replacing $\varphi_0$, $\varphi_k$ and $F_k$ with $f$, $\varphi_{k, 0}$ and $u_k$, since $\del{y} = 0$ on $C$. Thus we get
    \begin{equation}
    \label{eqn:knot-order-k}
        u'_k f - f u_k + k\, x^{k - 1} \varphi_{0, 1} + \epsilon\, [d, \varphi_{k, 0}] = 0 .
    \end{equation}
    For $k = 1$ the hypothesis $u_1 = u'_1 = 0$ makes the first two terms vanish, so \eqref{eqn:knot-order-k} reads $\varphi_{0, 1} = -\epsilon\, [d, \varphi_{1, 0}]$. Substituting this back and using $[d, x] = 0$ gives the claim with homotopy
    \[
        \epsilon\, (k\, x^{k - 1} \varphi_{1, 0} - \varphi_{k, 0}) .
    \]
    This is $R[x]$-linear if $\Phi$ is $\kd{\mcAb_1}$-linear.
\end{proof}

\subsubsection{\texorpdfstring{$F_k$}{F\_k}-operators on \texorpdfstring{$[K]$}{[K]}}

For the remainder of this subsection, let $K$ be a knot diagram with $N$ crossings and basepoint $P$, regarded as an object of $\Diag_*(\emptyset)$, which has $n = 0$ and $l = 1$. The base ring is $R_1 = R[x]$ with $x$ acting as $x_P$, and the dga is $\mcAb_1$. Let
\[
    \gamma_K\colon P = p_0 \xrightarrow{c_0} p_1 \xrightarrow{c_1} \cdots \xrightarrow{c_{2N - 1}} p_{2N} = P
\]
be the loop of \eqref{eqn:path} traversing $K$ once from $P$ along its orientation, with $\eta_s = \epsilon_{p_s} \chi_{c_s}$. Note that each crossing of $K$ is traversed exactly twice, so the length of $\gamma_K$ is $2N$.

\begin{prop}
\label{prop:knot-operators}
    $[K]$ is $\xi$-trivial, and $[d, u_k] = 0$ for every $k$.
\end{prop}

\begin{proof}
    The first claim, $\xi = 0$ on $[K]$, is \cite[Proposition 3.48]{Sano:26}, and holds since $\gamma_K$ traverses each crossing of $K$ exactly twice with opposite signs. The second follows from the first with \eqref{eqn:d-Anl}.
\end{proof}

\begin{cor}
\label{cor:knot-complex}
    The $\kos$-extended Khovanov complex of $K$ is given by
    \[
        \kos [K] = [K] \otimes R_1[y] \otimes \Wedge(\bfz),
        \qquad
        D = d + \sum_k F_k\, z_k,
        \qquad
        F_k = u_k + k\, x^{k - 1} \del{y} ,
    \]
    which is $\xi$-trivial and has zero curvature.
\end{cor}

\begin{cor}
\label{cor:knot-y-complex}
    The $y$-ified Khovanov complex of $K$ is 
    \[
        y[K] = [K] \otimes R_1[y],
        \qquad
        D_y = d ,
    \]
    and the $y$-degree $0$ part forms the subcomplex $[K]$, which is preserved by every $F_k$, and $F_k$ acts on it as $u_k$.
\end{cor}

Hereafter we denote the restriction $F_k |_{[K]} = u_k$ by the same symbol $F_k$. 

\begin{thm}
\label{thm:knot-invariance}
    Let $K, K'$ be diagrams of the same knot, with $x, F_k$ on $[K]$ and $x', F'_k$ on $[K']$. Take a sequence of Reidemeister moves from $K$ to $K'$, and let $f\colon [K] \to [K']$ be the composite of the corresponding homotopy equivalences given in \cite{Bar:05}. Then
    \[
        x' f - f x \htpy 0,
        \qquad
        F'_k f - f F_k \htpy 0
    \]
    for every $k$.
\end{thm}

\begin{proof}
    As in the proof of \Cref{thm:y-kh-invariance}, it suffices to consider a Reidemeister move away from the basepoint and a change of the basepoint. For the former, the equivalence $\Phi\colon \kos [K] \to \kos [K']$ of \Cref{prop:tangle-invariance} is $\kd{\mcAb_1}$-linear with constant term $f$. As $\kos[K]$ and $\kos[K']$ are $\xi$-trivial with $u_1 = 0$, \Cref{lem:xi-trivial-equivariance} applies to $\Phi$. For the latter, the complex $[K]$ does not change, and we take $f = \id$. The relations follow from \Cref{prop:basepoint-operators} and $\xi = 0$.
\end{proof}

For $k = 2$, \Cref{thm:knot-invariance} recovers \cite[Theorem 3.50]{Sano:26}.

\begin{cor}
\label{cor:kh-knot-invariance}
    $\Kh_\varpi(K)$ carries an action of $R[x, \sle]$, which depends only on the underlying knot.
\end{cor}

\subsubsection{Transferring the \texorpdfstring{$F_k$}{F\_k}-operators}

Next, we consider transferring the $F_k$-operators to a strong deformation retract, without checking any linearity over $\mcAb_1$ but only over $R[x]$, analogously to \cite[Proposition 5.4]{Sano:26}. 

Let $(E, d_E)$ be a strong deformation retract of $[K]$ with $R[x]$-linear maps $(i, p, h)$. By \Cref{prop:transfer}, this extends to a strong deformation retract $(E \kd{\mcAb_1}, D_E)$ of $\kos[K]$ with the $\kd{\mcAb_1}$-linear maps $(i^\delta, p^\delta, h^\delta)$ of \Cref{prop:curved-pl}. For an endomorphism $\varphi$ of $[K]$, we write $\varsigma(\varphi) = p \varphi i$ for its transferred endomorphism of $E$, as in \Cref{subsec:transfer}.

\begin{prop}
\label{prop:knot-lazy}
    The $\kos$-extension $(E \kd{\mcAb_1}, D_E)$ is $\xi$-trivial with structure maps $\varsigma(u_k)$ at $z_k$. For every $k$, the transferred operator $\varsigma(F_k)$ is a chain map on $E$ and satisfies
    \[
        \varsigma(F_k)\, p - p\, F_k \htpy 0,
        \qquad
        F_k\, i - i\, \varsigma(F_k) \htpy 0.
    \]
\end{prop}

\begin{proof}
    First, the operators $\varsigma(F_k) = p\, u_k\, i$ are chain maps, since $p$ and $i$ are, and so is $u_k$ by \Cref{prop:knot-operators}. Next, we show that $D_E$ is $\xi$-trivial. Since $D$ is $\xi$-trivial, the perturbation of \Cref{prop:transfer} is $\delta = \sum_k u_k z_k$, with no term in $y$. As $D$ is strict, by \Cref{cor:transfer-low-order}, every structure map of $D_E$ involving $y$ carries a factor $\xi = 0$. Hence $D_E$ is $\xi$-trivial and its structure map at $z_k$ is $\varsigma(u_k)$ by the same corollary. In particular $\varsigma(u_1) = 0$ at $z_1$.

    Now, we claim that \Cref{lem:xi-trivial-equivariance} applies to $\Phi = p^\delta$ and $\Phi = i^\delta$, which gives the desired relations. Both $\kos[K]$ and $(E \kd{\mcAb_1}, D_E)$ are $\xi$-trivial with vanishing structure maps at $z_1$. The maps $p^\delta$ and $i^\delta$ are $\kd{\mcAb_1}$-linear, and their constant terms are $p$ and $i$, since the corrections $p^\delta - p = p \Delta h$ and $i^\delta - i = h \Delta i$ have positive degree in the $z_k$, as every term of $\Delta = (1 - \delta h)^{-1} \delta$ does.
\end{proof}

Composed with $H \circ \mcF_\varpi$, the homotopy equivalences $p$ and $i$ give mutually inverse isomorphisms
\[
\begin{tikzcd}
    \Kh_\varpi(K)
        \arrow[r, "p_*", shift left]
    & \Kh_\varpi(E),
        \arrow[l, "i_*", shift left]
\end{tikzcd}
\]
where we write $\Kh_\varpi(E) := H(\mcF_\varpi(E))$. We write $F_k$ and $\varsigma(F_k)$ also for the induced maps on $\Kh_\varpi(K)$ and $\Kh_\varpi(E)$. Thus from \Cref{prop:knot-lazy}, we have the following.

\begin{cor}
\label{cor:knot-lazy-homology}
    The maps $p_*$ and $i_*$ intertwine $F_k$ with $\varsigma(F_k)$ for every $k$, and the maps $\varsigma(F_k)$ on $\Kh_\varpi(E)$ commute with each other.
\end{cor}

\Cref{cor:knot-lazy-homology} says that the computation of the $F_k$-operators on $\Kh_\varpi(K)$ can be performed on a strong deformation retract, without even computing the extended maps $(i^\delta, p^\delta, h^\delta)$. Compared with \cite[Proposition 5.4]{Sano:26}, there are two improvements. First, $K$ is assumed there to decompose as $\sfD(T_1, T_2)$ with a strong deformation retract $E_a$ of each $[T_a]$, while \Cref{prop:knot-lazy} applies to any strong deformation retract of $[K]$. Second, the $\mcA^{w_a}_{n_a}$-action is assumed there to transfer to each $E_a$. Here no such condition is assumed, since the transferred extension of \Cref{prop:transfer} is allowed to be non-strict.

For example, the computations of the $\QQ[\sle]$-module structures on $\Kh(K; \QQ)$ for the $(2, q)$-torus knots and the twist knots in \cite[Corollaries 5.14 and 5.16]{Sano:26} can be upgraded to include the $x$-action. Indeed, if the basepoint is taken on an endpoint of the tangle pieces, the strong deformation retracts built by delooping and Gaussian elimination are $R[x]$-linear, so \Cref{cor:knot-lazy-homology} applies.

\subsubsection{Mirror duality}
\label{subsubsec:mirror}

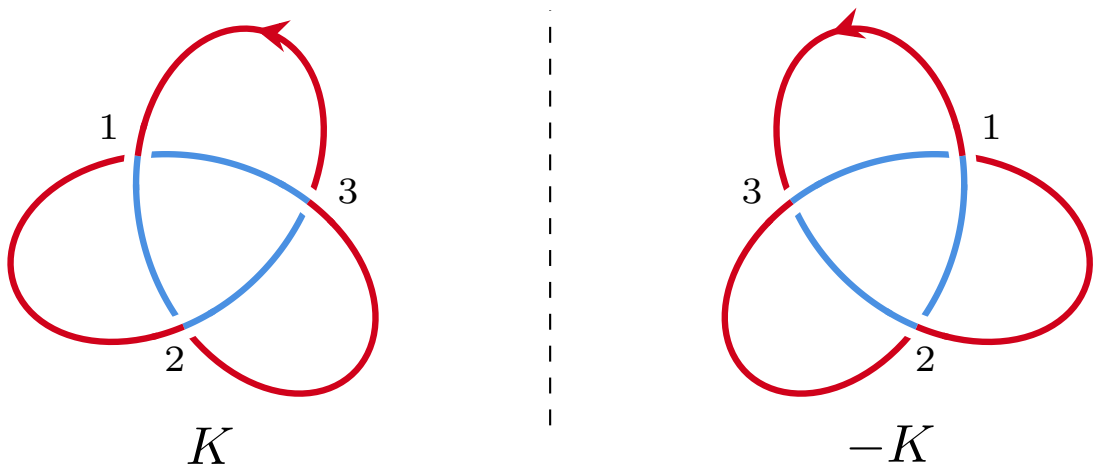
\begin{figure}[t]
    \centering
    \begin{tikzpicture}[scale=0.45]
    \definecolor{cola}{RGB}{208,2,27}
    \definecolor{colb}{RGB}{74,144,226}
    \foreach \sx/\r/\overlist/\labels in {
        -5.0/-15/{15.522/10.522/20.522/9.522/21.522/colb/cola, 135.522/130.522/140.522/129.522/141.522/colb/cola, 255.522/250.522/260.522/249.522/261.522/colb/cola}/{-1.82/1.05/1, 0/-2.0/2, 1.82/1.05/3},
        5.0/15/{104.478/99.478/109.478/98.478/110.478/cola/colb, 224.478/219.478/229.478/218.478/230.478/cola/colb, 344.478/339.478/349.478/338.478/350.478/cola/colb}/{-1.82/1.05/3, 0/-2.0/2, 1.82/1.05/1}%
    } {
        \begin{scope}[shift={(\sx, 0)}, rotate=\r]
            \foreach \a/\b in {15.522/104.478, 135.522/224.478, 255.522/344.478} {
                \draw[cola, line width=1.2pt] plot[domain=\a:\b, samples=50, variable=\t] ({sin(\t) + 2*sin(2*\t)}, {2*cos(2*\t) - cos(\t)});
            }
            \foreach \a/\b in {104.478/135.522, 224.478/255.522, 344.478/375.522} {
                \draw[colb, line width=1.2pt] plot[domain=\a:\b, samples=30, variable=\t] ({sin(\t) + 2*sin(2*\t)}, {2*cos(2*\t) - cos(\t)});
            }
            \foreach \c/\hl/\hh/\cl/\ch/\cbefore/\cafter in \overlist {
                \draw[white, line width=5pt] plot[domain=\hl:\hh, samples=10, variable=\t] ({sin(\t) + 2*sin(2*\t)}, {2*cos(2*\t) - cos(\t)});
                \draw[\cbefore, line width=1.2pt] plot[domain=\cl:\c, samples=10, variable=\t] ({sin(\t) + 2*sin(2*\t)}, {2*cos(2*\t) - cos(\t)});
                \draw[\cafter, line width=1.2pt] plot[domain=\c:\ch, samples=10, variable=\t] ({sin(\t) + 2*sin(2*\t)}, {2*cos(2*\t) - cos(\t)});
            }
            \draw[cola, line width=1.2pt, {Stealth[length=6pt, width=6pt]}-] plot[domain=178:184, samples=4, variable=\t] ({sin(\t) + 2*sin(2*\t)}, {2*cos(2*\t) - cos(\t)});
            \foreach \x/\y/\n in \labels {
                \node[font=\scriptsize] at (\x, \y) {$\n$};
            }
        \end{scope}
    }
    \draw[dashed] (0, -2.9) -- (0, 3.2);
    \node at (-5.0, -3.2) {$K$};
    \node at (5.0, -3.2) {$-K$};
\end{tikzpicture}
    \caption{Diagrams $K$ and $-K$, with the associated $ab$-colorings.}
    \label{fig:mirror}
\end{figure}

Here we compare the operators of a knot and of its mirror, extending \cite[Section 3.9]{Sano:26}. Let $-K$ denote the diagram obtained by reflecting $K$ in a line in the plane and reversing the orientation, which represents the mirror-reverse (a concordance inverse) of the knot.\footnote{%
    In \cite[Section 3.9]{Sano:26}, the mirror-reverse of $K$, which we denote here by $-K'$, is obtained by reflecting $K$ about the plane of the diagram and reversing the orientation. $-K'$ and $-K$ represent the same knot, while they have different $ab$-colorings. Indeed, the $ab$-colorings of $K$ and $-K'$ are opposite, but the result there ($k = 2$) still holds, since $\sle = F_2$ is quadratic in the signs $\epsilon_p$. However, in the notation below, $\overline{x_p} = h - x_p$ on $\CKh_\varpi(-K')$, and the $x$-action is not self-adjoint.
}
We order its crossings oppositely to $K$ and take the corresponding basepoint. The reflection identifies each resolution of $-K$ with a resolution of $K$, and carries the associated $ab$-coloring of $K$ to that of $-K$. See \Cref{fig:mirror} for an example. Let
\[
    \langle \cdot, \cdot \rangle \colon \CKh_\varpi(K) \otimes \CKh_\varpi(-K) \longrightarrow R
\]
be the non-degenerate pairing defined as in \cite[Section 3.9]{Sano:26}, using the identification of resolutions given by the reflection. For an endomorphism $g$ of $\CKh_\varpi(K)$ given by a matrix of cobordisms, let $\overline{g}$ be the endomorphism of $\CKh_\varpi(-K)$ given by its entrywise reversal, transported by the reflection. By the argument of \cite[Proposition 3.55]{Sano:26},
\begin{equation}
\label{eqn:mirror-adjoint}
    \langle g v, w \rangle = \langle v, \overline{g} w \rangle.
\end{equation}
In particular, $\langle d v, w \rangle = \langle v, d w \rangle$, with appropriate sign assignments for the two complexes. Moreover, $\overline{x_p} = x_p$ on $\CKh_\varpi(-K)$ for any regular point $p$, and in particular the $x$-action is self-adjoint.

To compare the operators $F_k$ of $K$ and $-K$, we use the following lemma.

\begin{lem}
\label{lem:h-index-swap}
    Let $\gamma$ be a closed path as in \eqref{eqn:abstract-path} with $\xi_\gamma = 0$. Then
    \[
        U_k(\gamma)
        = \sum_{s < s'} h_{k - 2}(p_0, p_s, p_{s + 1})\, \eta_s \eta_{s'} .
    \]
\end{lem}

Note that the difference from \eqref{eqn:u-k-gamma-expanded} is that the coefficient is indexed by the earlier $s$, not by the later $s'$.

\begin{proof}
    Put $g_s := h_{k - 2}(p_0, p_s, p_{s + 1})$. Substituting $U_k(\gamma)$ by \eqref{eqn:u-k-gamma-expanded}, the difference of the two sides is
    \[
        \sum_{s' < s} g_s\, \eta_{s'} \eta_s - \sum_{s < s'} g_s\, \eta_s \eta_{s'}
        = - \sum_s g_s\, \eta_s \sum_{s' \neq s} \eta_{s'}
        = - \sum_s g_s\, \eta_s\, \xi_\gamma ,
    \]
    which vanishes since $\xi_\gamma = 0$.
\end{proof}

\begin{prop}
\label{prop:F-adjoint}
    For every $k$ and all $v \in \CKh_\varpi(K)$ and $w \in \CKh_\varpi(-K)$,
    \[
        \langle F_k v, w \rangle = \langle v, F_k w \rangle .
    \]
\end{prop}

\begin{proof}
    Consider the loop $\gamma_{-K}$ of $-K$. Since $\xi(\gamma_{-K}) = 0$, \Cref{lem:h-index-swap} applies. $\gamma_{-K}$ runs through the crossings in the reversed order, and its step of index $s$ is $-\overline{\eta}_{2N - 1 - s}$. Reindexing by $s \mapsto 2N - 1 - s$, the pairs of indices $s < s'$ become the pairs $s' < s$, and the coefficients are unchanged. Thus
    \[
        F_k(-K) = U_k(\gamma_{-K}) = \sum_{s' < s} h_{k - 2}(p_0, p_s, p_{s + 1})\, \overline{\eta}_s \overline{\eta}_{s'}
    \]
    on $[-K]$. Since $\overline{\eta}_s \overline{\eta}_{s'} = \overline{\eta_{s'} \eta_s}$ and $\overline{x_p} = x_p$, this is the entrywise reversal of $F_k(K)$ given by \eqref{eqn:u-k-gamma-expanded}. Hence by \eqref{eqn:mirror-adjoint},
    \[
        \langle F_k(K)\, v, w \rangle = \langle v, \overline{F_k(K)}\, w \rangle = \langle v, F_k(-K)\, w \rangle .
        \qedhere
    \]
\end{proof}

\begin{cor}
\label{cor:F-dual}
    Suppose that $R = F$ is a field. Then $\langle \cdot, \cdot \rangle$ induces isomorphisms
    \[
        \Kh^{i, j}_\varpi(-K) \isom \big( \Kh^{-i, -j}_\varpi(K) \big)^* ,
    \]
    under which the actions of $x$ and $F_k$ on $\Kh_\varpi(-K)$ correspond to the transposes of those on $\Kh_\varpi(K)$.
\end{cor}

\subsection{Reduced versions}
\label{subsec:reduced}

Now, we consider the reduced version of the $\kos$-extended Khovanov complex, extending \cite[Section 3.7]{Sano:26} to all the $u_k$-operators. Most of the arguments carry over from the unreduced case, and only the change of the basepoint used for the reduction needs an additional argument.

Throughout this subsection we assume $t = 0$ in $R$, so that $A_\varpi = R[X]/(X^2 - hX)$. Fix a link diagram $L \in \Diag_*(\emptyset)$ with $l$ components, and among the basepoints we fix one $P$, so that $(L, P)$ is a pointed link diagram. We keep $P$ implicit in the notation below. We also omit $\sfB = \emptyset$ and simply write $\kKob_{\kd{\mcAb_l}}$, and similarly for its variants. The complex $\CKh_\varpi(L)$ carries the $\mcAb_l$-action of \Cref{prop:tangle-module}. As in \Cref{thm:y-kh-invariance}, we drop the bars from the variables and the operators, so that the base ring is $B_{0, l} = R_l = R[x_1, \ldots, x_l]$. The \emph{reduced Khovanov complex} of $(L, P)$ is the subcomplex
\[
    \rCKh_\varpi(L) := \Ima\big( x_P \colon \CKh_\varpi(L) \to \CKh_\varpi(L) \big)
\]
whose homotopy type is an invariant of the pointed link by \cite[Propositions 3.16 and 3.18]{SS:24}. Taking $R = \ZZ[h]$ gives the reduced $U(1)$-equivariant theory.

The following generalizes \cite[Proposition 3.42]{Sano:26} to every generator $u_k$.

\begin{prop}
\label{prop:reduced-action}
    The $\mcAb_l$-action on $\CKh_\varpi(L)$ commutes with $x_P$. Hence it restricts to $\rCKh_\varpi(L)$, and descends to $\CKh_\varpi(L) / \Ima(x_P)$. Moreover, $x_P$ and $h - x_P$ induce isomorphisms of $\mcAb_l$-modules
    \[
        \CKh_\varpi(L) / \Ima(h - x_P) \isom \Ima(x_P),
        \qquad
        \CKh_\varpi(L) / \Ima(x_P) \isom \Ima(h - x_P).
    \]
\end{prop}

\begin{proof}
    By \Cref{prop:tangle-module}, the $\mcAb_l$-action on $[L]$ takes values in $\mcS(L)$, which is graded-commutative and contains $x_P$. The isomorphisms follow as in the proof of \cite[Proposition 3.43]{Sano:26}, since $\Ker(X) = \Ima(h - X)$ and $\Ker(h - X) = \Ima(X)$ in $A_\varpi$, and each vertex module of $\CKh_\varpi(L)$ is free over $A_\varpi$, where $X$ acts as $X_P$.
\end{proof}

Thus $\rCKh_\varpi(L)$ admits a strict $\kos$-extension $\kos \rCKh_\varpi(L)$ over $\kd{\mcAb_l}$, called the \emph{reduced $\kos$-extended Khovanov complex}, which has vanishing curvature by \eqref{eqn:dual-tangle} and is a subcomplex of $\kos \CKh_\varpi(L)$.

Next we consider the invariance of $\kos \rCKh_\varpi(L)$. The functor $\mcF_\varpi$ carries morphisms and homotopies of $\kKob^{\str}_{\kd{\mcAb_l}}$ to those of $\kos\Kom^{\str}_{\kd{\mcAb_l}}$, as in \Cref{subsec:kappa-kh}. Since $P$ is one of the basepoints, the operator $x_P$ lies in $R_l$, and every morphism of $\kos\Kom^{\str}_{\kd{\mcAb_l}}$ is $\kd{\mcAb_l}$-linear, hence commutes with $x_P$ and preserves $\Ima(x_P)$. So every statement proved in $\kKob_{\kd{\mcAb_l}}$ or in $\mathrm{h}(\kKob_{\kd{\mcAb_l}})$, in particular the invariance under Reidemeister moves (\Cref{prop:tangle-invariance}), restricts to the reduced complexes verbatim. However, the isomorphism for the basepoint independence (\Cref{prop:basepoint-independence}) is only $\Lambda$-linear, with $\Lambda = \Wedge(\bfz)$, and need not intertwine the actions of $R_l$. 

To deal with this, we instead move the basepoint $P$ by moves that pass an arc through the point at infinity of $S^2$, as in \cite[Section 3]{Kho:03} and \cite[Proposition 4.4]{AZ:22}. The argument needed here is identical to that of \cite[Proposition 3.45]{Sano:26}: the chain isomorphism $J_\sigma = \tilde{\sigma} \circ J$ in its proof intertwines the dot operators and the signed dot-sliding homotopies, hence the two $\mcAb_l$-actions by \eqref{eqn:u-k-gamma}, and carries $\Ima(x_P)$ onto $\Ima(x_{P'})$. Thus we obtain the following, which extends \cite[Theorem 3.46]{Sano:26} to the curved setting. Here, $\mathrm{h}(\kos\Kom_{\kd{\mcAb_l}, \Lambda})$ denotes $\hDGMod^{\kos}_{\kd{\mcAb_l}, \Lambda}$ considered over $\Mod_R$.

\begin{prop}
\label{prop:reduced-invariance}
    Let $L, L' \in \Diag_*(\emptyset)$ be diagrams of the same link, such that the basepoints $P, P'$ fixed for the reductions lie on corresponding components. Then $\kos \rCKh_\varpi(L)$ and $\kos \rCKh_\varpi(L')$ are isomorphic in $\mathrm{h}(\kos\Kom_{\kd{\mcAb_l}, \Lambda})$.
\end{prop}

Next, we consider the $y$-ifications. The operators $D_y$ and $F_k$ of \eqref{eqn:Dy-F-tangle} commute with $x_P$, so reducing modulo $(\bfz)$ as in \Cref{prop:F-chain} gives the \emph{reduced $y$-ified Khovanov complex} $y\rCKh_\varpi(L)$ together with its commuting chain endomorphisms $F_k$. As in \Cref{thm:y-kh-invariance}, we write $y\rKh_\varpi(L)$ for the homology of $y\rCKh_\varpi(L)$. The following two propositions are immediate from \Cref{prop:reduced-invariance}, as in the proofs of \Cref{thm:y-kh-invariance} and \Cref{thm:knot-invariance}, respectively.

\begin{prop}
\label{prop:reduced-y-kh}
    $y\rKh_\varpi(L)$ carries an action of $R[\bfx, \bfy]$, in which $x_P$ acts as $h$, together with operators $F_k$ $(k \geq 1)$ satisfying the relations of \Cref{thm:y-kh-invariance}. All of this depends only on the underlying link and on the component containing $P$.
\end{prop}

\begin{prop}
\label{prop:reduced-kh-knot-invariance}
    For a knot diagram $K$, $\rCKh_\varpi(K)$ is the subcomplex of $y\rCKh_\varpi(K)$ of $y$-degree $0$. Its homology $\rKh_\varpi(K)$ carries an action of $R[\sle]$, which depends only on the underlying knot.
\end{prop}

\begin{rem}
\label{rem:reduced-quotient}
    By \Cref{prop:reduced-action}, the quotient $\CKh_\varpi(L) / \Ima(x_P) \isom \Ima(h - x_P)$ gives an alternative definition of the reduced version, for $\rCKh_\varpi(L)$, $\kos \rCKh_\varpi(L)$ and $y\rKh_\varpi(L)$, on which $x_P$ acts as $0$. Everything above holds for it, with $h - x_P$ in place of $x_P$. Over $R$, the two versions are isomorphic by the automorphism $\tilde{\sigma}$ of \cite[Proposition 3.44]{Sano:26}.
\end{rem}

\begin{rem}
\label{rem:reduced-split}
    The same construction works whenever $\varpi(X) = (X - a)(X - b)$ for some $a, b \in R$, with $x_P - a$ and $b - a$ in place of $x_P$ and $h$, so that $h - x_P$ becomes $b - x_P$. See \cite[Section 3]{SS:24}. In particular, with $R = \ZZ[\alpha_1, \alpha_2]$ and $(a, b) = (\alpha_1, \alpha_2)$, this gives the \emph{reduced $U(1) \times U(1)$-equivariant theory}.
\end{rem}

\subsection{Comparison with the HOMFLY--PT \texorpdfstring{$F_k$}{F\_k}-operators}
\label{subsec:homfly}

Finally, we prove that the $F_k$-operators on the reduced $y$-ified HOMFLY--PT homology induce ours under the $y$-ified spectral sequence. Here we use the setting and notation of \cite[Section 4]{Sano:26}, with $R = \QQ$ and $t = 0$, and fix a potential with derivative $\varpi(X) = X^2 - hX \in \QQ[X]$ for some $h \in \QQ$. Let $L = \bbeta$ be the closure of an $n$-strand braid diagram $\beta$, such that the underlying $4$-valent graph of $L$ is connected. Let $w \in \mfS_n$ be the permutation of $\beta$, and $l$ the number of components of $L$. We put a basepoint $P_j$ on the $j$-th component of $L$ for each $j = 1, \ldots, l$, on the arcs closing the braid. Fix one of them, $P$, and color $L$ so that $\theta(P) = a$. Write $\CKh_\varpi(L)$ for its Khovanov complex, $\rCKh_\varpi(L) := \CKh_\varpi(L)/\Ima(x_P)$ for the reduced complex (see \Cref{rem:reduced-quotient}), and $\rKh_\varpi(L)$ and $y\rKh_\varpi(L)$ for the reduced homology and its $y$-ification. 

On the HOMFLY--PT side, let $R_L$ be the edge ring of $L$, in which each regular point $p$ of $L$ gives the variable $z_p$ of the edge containing $p$ (see \cite[Definition 2.3]{Ras:15}). Let $\mathbf{C}_\varpi$ be Rasmussen's complex of $L$ over $R_L$, denoted $C_p(D)$ in \cite[Section 2.6]{Ras:15} with $\partial p = \varpi$, and $\overline{\mathbf{C}}_\varpi := \mathbf{C}_\varpi/(z_P)$ the reduced complex, the quotient by the basepoint variable $z_P$. It has three differentials $d_+$, $d_-$ and $d_v$, of which only $d_-$ depends on $\varpi$. The reduced HOMFLY--PT homology and the reduced $\sl_2$-homology are obtained from $\overline{\mathbf{C}}_\varpi$ as
\[
    \rHHH(L) = H(H(\overline{\mathbf{C}}_\varpi, d_+), d_v),
    \qquad
    \overline{H}_\varpi(L) = H(H(\overline{\mathbf{C}}_\varpi, d_+ + d_-), d_v)
\]
(see \cite[Lemma 2.12 and Definitions 2.13, 2.15]{Ras:15}). Using this description, Rasmussen constructed a spectral sequence from $\rHHH(L)$ to $\overline{H}_\varpi(L)$ \cite[Theorem 5.1]{Ras:15}.

Chandler and Gorsky gave a $y$-ified version of this construction. For a crossing $c$ of $L$, let $\xi^{(c)}$ denote the dot-sliding homotopy on $\overline{\mathbf{C}}_\varpi$ of \cite[Lemma 3.13]{CG:24}. Consider the $y$-ified complex $\overline{\mathbf{C}}_\varpi[\bfy] := \overline{\mathbf{C}}_\varpi \otimes_\QQ \QQ[\bfy]$, where $\bfy = (y_1, \ldots, y_l)$, with the differential $D_v$ of \cite[Section 3.4]{CG:24} (the explicit descriptions of $\xi^{(c)}$ and $D_v$ will be given in the proof of \Cref{prop:homfly-diagram}). The $y$-ifications $y\rHHH(L)$ and $y\overline{H}_\varpi(L)$ are obtained by replacing $\overline{\mathbf{C}}_\varpi$ with $\overline{\mathbf{C}}_\varpi[\bfy]$ and $d_v$ with $D_v$ in the formulas above, and they constructed the $y$-ified spectral sequence from $y\rHHH(L)$ to $y\overline{H}_\varpi(L)$ \cite[Theorem 3.19]{CG:24}.

The chain isomorphism $\Theta$ of \cite[Section 5]{Hug:14}, generalized to general $\varpi$ in \cite[Section 4.1]{Sano:26}, identifies the reduced Khovanov homology $\rKh_\varpi(L^*)$ with the reduced $\sl_2$-homology $\overline{H}_\varpi(L)$. In \cite[Propositions 4.1 and 4.2]{Sano:26} we showed that it also intertwines the polynomial actions and the dot-sliding homotopies on both sides, thus extending the identification to the $y$-ified setting. The following theorem states that the spectral sequences are compatible with the $F_k$-operators on the HOMFLY--PT side and the Khovanov side, generalizing \cite[Theorem 4.8]{Sano:26}.

\begin{thm}
\label{thm:homfly-comparison}
    The $F_k$-operators on $y\rKh_\varpi(L^*)$ coincide with the operators induced by the $F_k$-operators on $y\rHHH(L)$ under the $y$-ified spectral sequence to the $y$-ified $\sl_2$-homology $y\overline{H}_\varpi(L)$. In particular, the same holds for $\rKh_\varpi(K^*)$ and $\rHHH(K)$ of a knot $K$, under Rasmussen's spectral sequence.
\end{thm}

Since the $F_k$-operators on $y\rHHH(L)$ of \cite{GHM:24} are defined differently for $k \leq n$ and for $k > n$, we prove the coincidence separately in the two cases, in \Cref{prop:homfly-diagram} and \Cref{prop:phi-relation}. 

\subsubsection{Case \texorpdfstring{$k \leq n$}{k <= n}}

Following \cite{GHM:24}, we take $M = n$ for the bound of \Cref{subsec:kappa-kh}, so that $u_1, \ldots, u_n \in \mcA^w_n$. Accordingly, $[\beta]$ and $[L]$ carry the actions of $\mcA^w_n$ and $\mcAb_l$ given by \Cref{prop:tangle-module} with this bound. Let $\mcAb^w_n := \mcA^w_n/(x_i - x'_i)_i$ be the dga of \Cref{ex:closure}, and let $\frq\colon \mcA^w_n \to \mcAb^w_n$ be the quotient map. As for $\fri$, we omit $\frq$ from the notation when it is clear from the context. The operator $F_k$ $(k \leq n)$ of \cite{GHM:24} on $y\rHHH(L)$ is defined as follows. The $\mcA^w_n$-action on the Rouquier complex $T_\beta$ of $\beta$ is built from $u_k = 0$ on each crossing \cite[Lemma 4.1]{GHM:24} by the iterated coproduct of \cite[Theorem 4.3]{GHM:24}. After passing to the Hochschild homology, it induces an action of $\mcAb^w_n$ on $H(\overline{\mathbf{C}}_\varpi, d_+)$, written in $z_p$ and $\xi^{(c)}$ by \cite[Lemmas 3.9 and 3.13]{CG:24}. By the argument before \cite[Corollary 6.11]{GHM:24}, pulling it back by the morphism of dgas $\fra\colon \mcAb_l \to \mcAb^w_n$ of \Cref{ex:closure}\footnote{%
    This is the map denoted $\beta$ in \cite[Proposition 5.13]{GHM:24}, with a particular choice of its correction term. The correction term given explicitly in the proof of \cite[Proposition 5.13 (a)]{GHM:24} is the right-bracketed iterate of \eqref{eqn:circledast} over the strands of each component, whereas that of $\fra$ is the left-bracketed one. By \cite[Proposition 5.13 (c)]{GHM:24}, the isomorphism class of the pullback does not depend on this choice.
} gives an $\mcAb_l$-module, whose $y$-ification carries the operator $F_k$ \cite[Theorem 6.4 (b)]{GHM:24}. Explicitly, in our notation, $F_k$ is induced on $y\rCHH(L) = H(\overline{\mathbf{C}}_\varpi[\bfy], d_+)$ by the operator
    \begin{equation}
    \label{eqn:F-k-homfly}
        \fra(\bar{u}_k) + \sum_j k\, z_j^{\,k - 1} \del{y_j}
    \end{equation}
    on $\overline{\mathbf{C}}_\varpi[\bfy]$, where $z_j := z_{P_j}$ is the variable of the basepoint $P_j$.

\begin{prop}
\label{prop:homfly-diagram}
    For $k \leq n$, the $F_k$-operator on $y\rKh_\varpi(L^*)$ coincides with the operator induced by the $F_k$-operator on $y\rHHH(L)$ under the $y$-ified spectral sequence.
\end{prop}

\begin{proof}
    Since $L$ has only closed components, we drop the bars from the operators $\bar{\xi}_j$. We follow the proof of \cite[Theorem 4.8]{Sano:26}, with $u_k$ in place of $u = u_2$. The operators $\xi_j$ and $u_k$ of \eqref{eqn:xi-u-for-tangle} on $\CKh_\varpi(L^*)$ are polynomials in $x_p$ and the signed dot-sliding homotopies $\hchi_c = \epsilon_{p_1(c)} \chi_c$. The operators $x_p$ and $\hchi_c$ commute strictly with one another by \eqref{eqn:chi-commute}, and so do $z_p$ and $\xi^{(c)}$ \cite[proof of Proposition 3.24]{GH:22}. We define operators $\xi'_j$, $u'_k$ on $\overline{\mathbf{C}}_\varpi$ and $F'_k$ on $\overline{\mathbf{C}}_\varpi[\bfy]$ by the formulas identical to those of $\xi_j$, $u_k$ and $F_k$, with the polynomial action $z_p$ and the dot-sliding homotopies $\xi^{(c)}$ used in place of $x_p$ and $\hchi_c$. Namely,
    \[
        F'_k := u'_k + \sum_j k\, z_j^{\,k - 1} \del{y_j}.
    \]
    Since $D_v$ is given by the same formula as $D_y$, we have $D_v = d_v + \sum_j \xi'_j y_j$. The rest of the proof consists of three steps.

    \begin{claim}[Step 1]
        Each $F'_k$ commutes with $D_v$ on $H(\overline{\mathbf{C}}_\varpi[\bfy], d_+)$ and on $H(\overline{\mathbf{C}}_\varpi[\bfy], d_+ + d_-)$.
    \end{claim}

    Indeed, $F'_k$ commutes with $d_\pm$, since $z_p$ and $\xi^{(c)}$ do \cite[Lemma 3.13]{CG:24}, so it acts on both homologies. Tracing the proof of \Cref{prop:tangle-module} gives $[D_v, F'_k] = - \sum_c c_k(c)\, \xi^{(c)}$, where $c_k(c) := h_{k - 1}(p_1, p'_2) - h_{k - 1}(p_2, p'_1)$, abbreviating $p_i := z_{p_i(c)}$ and $p'_i := z_{p'_i(c)}$ $(i = 1, 2)$. However, unlike in that proof, $c_k(c)\, \xi^{(c)}$ is not zero on the nose. Nonetheless, it is null-homotopic with respect to $d_+$ by a homotopy commuting with $d_-$.\footnote{%
        This argument is missing from \cite[Section 4.2]{Sano:26}, where $[D_v, \sle] = 0$ is stated on the chain level.
    } Indeed, regarding $c_k(c)$ as a polynomial in $p_1$, substituting $p'_1$ for $p_1$ together with the relation $p_1 + p_2 = p'_1 + p'_2$ gives
    \[
        c_k(c)|_{p_1 = p'_1} = h_{k - 1}(p'_1, p_2) - h_{k - 1}(p_2, p'_1) = 0 .
    \]
    Thus, $c_k(c)$ is divisible by $p_1 - p'_1$, and the quotient commutes with $d_\pm$, being a polynomial in $z_p$. So it suffices to prove that $(p_1 - p'_1)\, \xi^{(c)}$ is null-homotopic with respect to $d_+$ by a homotopy commuting with $d_-$. By \cite[Lemmas 3.8, 3.13]{CG:24},\footnote{%
        We follow the sign convention of \cite[(2-7a), (2-7b)]{GH:22} and \cite[Lemma 4.1]{GHM:24} for $\xi^{(c)}$. The signs in the left diagram differ from \cite[Lemma 3.13]{CG:24}, since the lift of $b_i^*$ in \cite[Lemma 3.8 (b)]{CG:24} is that of $-b_i^*$ in this convention.
    }
    the operator $\xi^{(c)}$ is given by the downward vertical arrows of the left or the right diagram
    
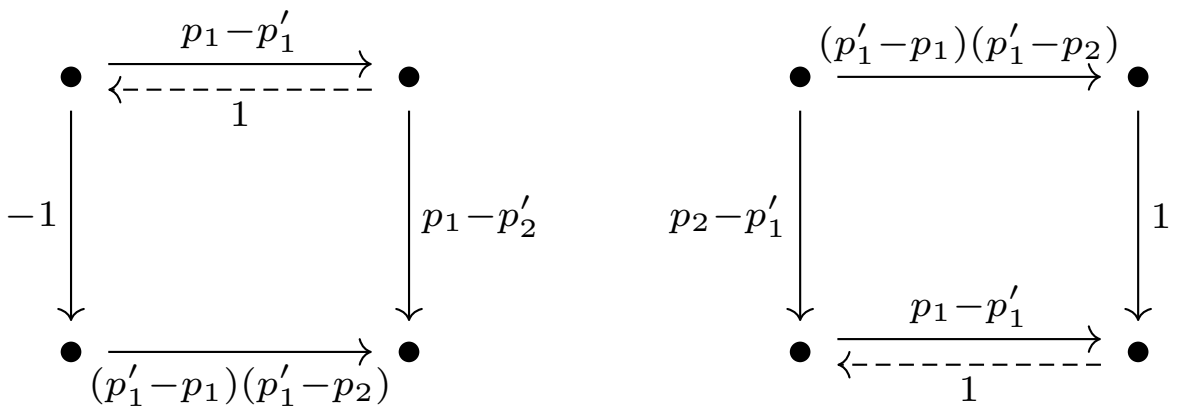
\[
    \begin{tikzcd}[column sep=5em, row sep=4em]
        \bullet \arrow[r, shift left, "p_1 - p'_1"] \arrow[d, "-1"'] & \bullet \arrow[l, shift left, dashed, "1"] \arrow[d, "p_1 - p'_2"] \\
        \bullet \arrow[r, "(p'_1 - p_1)(p'_1 - p_2)"'] & \bullet
    \end{tikzcd}
    \qquad
    \begin{tikzcd}[column sep=5em, row sep=4em]
        \bullet \arrow[r, "(p'_1 - p_1)(p'_1 - p_2)"] \arrow[d, "p_2 - p'_1"'] & \bullet \arrow[d, "1"] \\
        \bullet \arrow[r, shift left, "p_1 - p'_1"] & \bullet \arrow[l, shift left, dashed, "1"]
    \end{tikzcd}
    \]
    each of which represents the local complex associated to the crossing $c$, depending on its sign. The solid horizontal arrows are $d_+$. Let $s$ be the homotopy given by the dashed horizontal arrow and zero elsewhere, so that $[d_+, s] = p_1 - p'_1$ on that row. Since $\xi^{(c)}$ commutes with $d_+$, we get
    \[
        [d_+, \xi^{(c)} s] = - (p_1 - p'_1)\, \xi^{(c)}
        \quad \text{(left)},
        \qquad
        [d_+, s\, \xi^{(c)}] = (p_1 - p'_1)\, \xi^{(c)}
        \quad \text{(right)}.
    \]
    These homotopies commute with $d_-$, since $s$ and $d_-$ both lower the horizontal degree and hence $[d_-, s] = 0$, and $\xi^{(c)}$ commutes with $d_-$ by \cite[Lemma 3.13]{CG:24}.
    Thus $[D_v, F'_k] = [d_+, K]$ for the corresponding sum $K$ of these homotopies, and also $[D_v, F'_k] = [d_+ + d_-, K]$ since $[d_-, K] = 0$.

    \begin{claim}[Step 2]
        The operators induced by $F'_k$ on the abutment of the $y$-ified spectral sequence and on $y\overline{H}_\varpi(L)$ agree, and correspond to our $F_k$ on $y\rKh_\varpi(L^*)$ under $\Theta$.
    \end{claim}

    Indeed, the abutment of the spectral sequence and $y\overline{H}_\varpi(L)$ are identified by the canonical isomorphisms \cite[(8)]{CG:24},
    \begin{align*}
        y\overline{H}_\varpi(L)
        &= H(H(\overline{\mathbf{C}}_\varpi[\bfy], d_+ + d_-), D_v) \\
        &\isom H(H(H(\overline{\mathbf{C}}_\varpi[\bfy], d_+), d_-), D_v) \\
        &\isom H(H(\overline{\mathbf{C}}_\varpi[\bfy], d_+), d_- + D_v),
    \end{align*}
    so $F'_k$ induces compatible operators on them. Since $z_p$ and $\xi^{(c)}$ correspond to $x_p$ and $\hchi_c$ under $\Theta$ \cite[Propositions 4.1 and 4.2]{Sano:26}, the operator induced on $y\overline{H}_\varpi(L)$ corresponds to our $F_k$.

    \begin{claim}[Step 3]
        The operator $F'_k$ and the $F_k$-operator of \cite{GHM:24} induce the same maps on every page of the $y$-ified spectral sequence and on its abutment.
    \end{claim}

    Indeed, the $F_k$-operator of \cite{GHM:24} is induced by the operator \eqref{eqn:F-k-homfly}, whose difference from $F'_k$ is $\fra(\bar{u}_k) - u'_k$. Regard the loop $\gamma_j$ running once around the $j$-th component of $L$ as a path in the dga $\uEnd_R(\overline{\mathbf{C}}_\varpi)$ with differential $[d_v, -]$, with each point $p$ carrying $z_p$ and with the step $\pm \xi^{(c)}$ at a crossing $c$. By \Cref{rem:composition-bracketing,prop:left-bracketed}, on each $\gamma_j$, both $\fra(\bar{u}_k)$ and $u'_k$ are iterates of \eqref{eqn:circledast} over its steps, with possibly different bracketings on each strand, since the bracketing of the iterated coproduct of \cite[Theorem 4.3]{GHM:24} is not specified there.
    So \Cref{prop:associator} gives $\fra(\bar{u}_k) - u'_k = [d_v, W_k]$ for some operator $W_k$. Since $W_k$ is built from $z_p$ and $\xi^{(c)}$, it commutes with $d_\pm$, $\xi'_j$ and $y_j$, and preserves the filtration induced by the horizontal degree. Hence the two operators differ by $[D_v + d_-, W_k]$, and so they are homotopic as filtered maps.
\end{proof}

\begin{rem}
    In the proof of \Cref{prop:homfly-diagram}, for $k = 2$, the coproduct of \cite{GHM:24} is strictly coassociative on $u_2$ \cite[Remark A.3]{GHM:24}, and the associator vanishes by \Cref{prop:associator}. Therefore $\fra(\bar{u}_2) = u'_2$ on the nose. This is the case treated in \cite[Theorem 4.8]{Sano:26}.
\end{rem}

\begin{rem}
    If the $y$-ified spectral sequence were natural over $\QQ[F_1, F_2, \ldots]$, the case $k > n$ would immediately follow from \Cref{prop:homfly-diagram}. Indeed, stabilize $\beta$ to get a braid diagram $\beta'$ of $k$ strands with closure $L'$, and apply \Cref{prop:homfly-diagram} to get 
    \[
        y\rHHH(L) \isom y\rHHH(L') \Longrightarrow y\rKh_\varpi(L'^*) \isom y\rKh_\varpi(L^*)
    \]
    with the operators up to $F_k$ acting equivariantly. To the author's knowledge, this is not known, so we treat the case $k > n$ separately.
\end{rem}

\subsubsection{Case \texorpdfstring{$k > n$}{k > n}}

Here, we vary the bound $M$, and explicitly write $\bnd{M}{\mcA^w_n}$, $\bnd{M}{\mcAb^w_n}$ and $\bnd{M}{\mcAb_l}$ for the dgas $\mcA^w_n$, $\mcAb^w_n$ and $\mcAb_l$ with the bound $M$ of \Cref{subsec:kappa-kh}, so that they contain the generators $u_1, \ldots, u_M$. Throughout, we fix $k > n$. For $[\beta]$ and $[L]$, we take $M = k$, so that they carry the actions of $\bnd{k}{\mcA^w_n}$ and $\bnd{k}{\mcAb_l}$ given by \Cref{prop:tangle-module}. Unbarred letters $x_i, x'_i, \xi_i, u_m$ are the elements of $\bnd{k}{\mcA^w_n}$ acting on $[\beta]$ and $y_i$ are the variables of $y[\beta]$, and barred letters $\bar{x}_j, \bar{\xi}_j, \bar{u}_m$ are the elements of $\bnd{k}{\mcAb_l}$ acting on $[L] = [\bbeta]$ and $\bar{y}_j$ are the variables of $y[L]$. The index $i$ runs over the strands of $\beta$, $j$ over the components of $L$, and $\ell$ over $1, \ldots, n$. Put $\bfx = (x_1, \ldots, x_n)$ and $\bar{\bfx} = (\bar{x}_1, \ldots, \bar{x}_l)$.

First, we recall how the $F_k$-operator on $y\rHHH(L)$ is defined. For $m \geq 1$, let $p_m$ be the $m$-th power sum in $n$ variables. Over $\QQ$, the ring of symmetric polynomials in $n$ variables is the polynomial ring $\QQ[p_1, \ldots, p_n]$. For $m > n$ there is a unique polynomial $\hat{p}_m$ with $p_m = \hat{p}_m(p_1, \ldots, p_n)$, and for $1 \leq \ell \leq n$, we write $\ddel{p_m}{p_\ell}(\bfx) \in \QQ[\bfx]$ for $\ddel{\hat{p}_m}{p_\ell}$ evaluated at $(p_1(\bfx), \ldots, p_n(\bfx))$. Let $\lambda_j$ be the number of strands of the $j$-th component of $L$, so that $\sum_j \lambda_j = n$, and let $\bar{\bfx}^\lambda$ denote the sequence $(\bar{x}_1, \ldots, \bar{x}_1, \bar{x}_2, \ldots, \bar{x}_l)$ of length $n$, in which each $\bar{x}_j$ appears $\lambda_j$ times. For $m > n$ and $1 \leq \ell \leq n$, put
\[
    g_{m \ell} := \ddel{p_m}{p_\ell}(\bar{\bfx}^\lambda) \in \QQ[\bar{\bfx}] .
\]
The morphism of dgas $\Phi\colon \bnd{k}{\mcAb_l} \to \bnd{n}{\mcAb_l}$ of \cite[Proposition 5.15]{GHM:24} fixes $\bar{x}_j$, $\bar{\xi}_j$ and $\bar{u}_\ell$ $(\ell \leq n)$, and for $n < m \leq k$,
\[
    \bar{u}_m \mapsto \sum_{\ell \leq n} g_{m \ell}\, \bar{u}_\ell.
\]
Pulling back the $\bnd{n}{\mcAb_l}$-action on $H(\overline{\mathbf{C}}_\varpi, d_+)$ along $\Phi$ gives a $\bnd{k}{\mcAb_l}$-action, in which $\bar{u}_k$ acts by $\Phi(\bar{u}_k)$. The operator $F_k$ on $y\rHHH(L)$ of \cite{GHM:24} is induced on $y\rCHH(L)$ by the operator \eqref{eqn:F-k-homfly}, with $\fra(\bar{u}_k)$ replaced by $\fra(\Phi(\bar{u}_k))$. See \cite[Theorem 5.17]{GHM:24} and the paragraph before \cite[Corollary 6.11]{GHM:24}.

\begin{lem}
\label{lem:g-identity}
    We have
    \begin{equation}
    \label{eqn:g-identity}
        \sum_{\ell \leq n} \ell\, g_{k \ell}\, \bar{x}_j^{\,\ell - 1} = k\, \bar{x}_j^{\,k - 1}
    \end{equation}
    for each $j$.
\end{lem}

\begin{proof}
    This follows from $[d, \Phi](\bar{u}_k) = 0$, by comparing the coefficients of each $\bar{\xi}_j$. 
\end{proof}

\begin{lem}
\label{lem:F-relation}
    The operator $F_k$ on $y\rCHH(L)$ satisfies
    \begin{equation}
    \label{eqn:F-relation}
        F_k = \sum_{\ell \leq n} g_{k \ell} F_\ell .
    \end{equation}
\end{lem}

\begin{proof}
    Write $F_\ell = \fra(\bar{u}_\ell) + \sum_j \ell\, \bar{x}_j^{\,\ell - 1} \del{y_j}$, where $\bar{x}_j$ acts as $z_j$. Since $\fra$ is a morphism of dgas, the first terms give
    \[
        \sum_{\ell \leq n} g_{k \ell}\, \fra(\bar{u}_\ell) = \fra\Big( \sum_{\ell \leq n} g_{k \ell}\, \bar{u}_\ell \Big) = \fra(\Phi(\bar{u}_k)),
    \]
    and by \eqref{eqn:g-identity}, the second terms give
    \[
        \sum_j \Big( \sum_{\ell \leq n} \ell\, g_{k \ell}\, \bar{x}_j^{\,\ell - 1} \Big) \del{y_j} = \sum_j k\, \bar{x}_j^{\,k - 1} \del{y_j} .
    \]
    These are the two terms of $F_k$.
\end{proof}

We show that our $F_k$ on $y\rKh_\varpi(L^*)$ satisfy the same relation \eqref{eqn:F-relation} up to homotopy. Then the claim for $k > n$ follows from \Cref{prop:homfly-diagram}. To this end, we introduce morphisms
\[
\begin{tikzcd}[column sep=4em]
    \bnd{M}{\mcAb_l} \arrow[r, shift left, "\fra"] & \bnd{M}{\mcAb^w_n} \arrow[l, shift left, "\frr"]
\end{tikzcd}
\]
for $M = n$ or $k$, analogous to those of \cite[Proposition 5.13]{GHM:24}.\footnote{%
    For $M = n$, the maps $\fra$ and $\frr$ below are the maps denoted $\beta$ and $\alpha$ in \cite[Proposition 5.13]{GHM:24}, with the correction term of the former chosen as in \Cref{subsec:homfly}.
}
As in \Cref{ex:closure}, $w_j$ denotes the $j$-th cycle of $w$, so the $j$-th component of $L$ consists of the strands $i \in w_j$, and $i_j$ denotes the first index of $w_j$. We have the ring map $\fri\colon R_l = R[\bar{\bfx}] \to R_n = R[\bfx]$ and the morphism of dgas $\fra\colon \bnd{M}{\mcAb_l} \to \bnd{M}{\mcAb^w_n}$ along $\fri$, given by
\[
    \fri(\bar{x}_j) = x_{i_j},
    \qquad
    \fra(\bar{\xi}_j) = \sum_{i \in w_j} \xi_i,
    \qquad
    \fra(\bar{u}_k) = u_k + \sum_j U_k(\bar{\gamma}_j) .
\]
Let $\frj\colon R_n \to R_l$ be the retraction of $\fri$ given by $\frj(x_i) = \bar{x}_j$ for $i \in w_j$, and let $\frr\colon \bnd{M}{\mcAb^w_n} \to \bnd{M}{\mcAb_l}$ be the morphism of dgas along $\frj$ given by
\[
    \frr(\xi_i) =
    \begin{cases}
        \bar{\xi}_j & (i = i_j), \\
        0 & (i \neq i_j)
    \end{cases}
    \quad (i \in w_j),
    \qquad
    \frr(u_k) = \bar{u}_k .
\]
By \eqref{eqn:u-k-gamma-expanded}, each $U_k(\bar{\gamma}_j)$ is a sum of terms containing $\xi_i \xi_{i'}$ with distinct $i, i' \in w_j$, so $\frr(U_k(\bar{\gamma}_j)) = 0$. Together with $\frj \fri = \id$, this gives $\frr \fra = \id$, that is, $\frr$ is a retraction of $\fra$. As in the proof of \cite[Proposition 5.13 (a)]{GHM:24}, both $\fra$ and $\frr$ are quasi-isomorphisms.

We first replace the operator $u_k$ on $y[\beta]$ by a homotopic operator that comes from $\bnd{n}{\mcA^w_n}$, and then pass to the closure $y[\bbeta]$ using $\fra$ and $\frr$.

\begin{lem}
\label{lem:u-tilde}
    For every $m > n$, there is an element
    \[
        \tilde{u}_m = \sum_{\ell \leq n} \ddel{p_m}{p_\ell}(\bfx)\, u_\ell + \sum_{i, i'} C_{i i'}\, \xi_i \xi_{i'}
    \]
    in $\bnd{n}{\mcA^w_n}$, with $C_{i i'}$ in the ideal $I := (x_i - x'_{w(i)})_i$ of $\Bn$, such that $d(\tilde{u}_m) = \sum_i h_{m - 1}(x_i, x'_{w(i)})\, \xi_i$. Moreover, $\frr\colon \bnd{n}{\mcAb^w_n} \to \bnd{n}{\mcAb_l}$ sends $\frq(\tilde{u}_m)$ to $\sum_{\ell \leq n} g_{m \ell}\, \bar{u}_\ell$.
\end{lem}

\begin{proof}
    First consider $\bnd{n}{\mcA^{\id}_n}$, where $d(\xi_i) = x_i - x'_i$. From \cite[Lemma A.8 and Example A.6]{GHM:24}, applied to $Q = p_m$, there is an element of $\bnd{n}{\mcA^{\id}_n}$ of the same form as $\tilde{u}_m$, with coefficients in the ideal $(x_i - x'_i)_i$, whose differential is $\sum_i h_{m - 1}(x_i, x'_i)\, \xi_i$. The automorphism of $\Bn$ that preserves $x_i$ and sends $x'_i$ to $x'_{w(i)}$ fixes $\ddel{p_m}{p_\ell}(\bfx)$ and carries this ideal onto $I$. By \eqref{eqn:d-Anl}, it extends to a dga isomorphism $\bnd{n}{\mcA^{\id}_n} \to \bnd{n}{\mcA^w_n}$ fixing every $\xi_i$ and $u_1, \ldots, u_n$, which carries that element to the desired $\tilde{u}_m$. For the last claim, note that $\frq$ fixes $\ddel{p_m}{p_\ell}(\bfx)$, and that
    \[
        \frj \big( \ddel{p_m}{p_\ell}(\bfx) \big)
        = \ddel{p_m}{p_\ell}(\frj(\bfx))
        = g_{m \ell}
    \]
    since $\ddel{p_m}{p_\ell}$ is symmetric. Moreover, $\frj(\frq(C_{i i'})) = 0$, since $\frq(I)$ is generated by the elements $x_i - x_{w(i)}$, which are killed by $\frj$. Thus $\frr(\frq(\tilde{u}_m)) = \sum_{\ell \leq n} g_{m \ell}\, \bar{u}_\ell$.
\end{proof}

\begin{lem}
\label{lem:u-tilde-homotopy}
    The operator $u_k - \tilde{u}_k$ on $y[\beta]$ is null-homotopic. Here, $u_k \in \bnd{k}{\mcA^w_n}$ and $\tilde{u}_k \in \bnd{n}{\mcA^w_n} \subset \bnd{k}{\mcA^w_n}$ as in \Cref{lem:u-tilde}.
\end{lem}

\begin{proof}
    Since $d(\tilde{u}_k) = d(u_k)$, we have $[d, u_k - \tilde{u}_k] = 0$ on $[\beta]$. Both $u_k$ and $\tilde{u}_k$ lie in $\mcS(\beta)$ and do not involve any $y_i$, so they commute with $D_y - d = \sum_i \xi_i y_i$. Therefore, $[D_y, u_k - \tilde{u}_k] = 0$ on $y[\beta]$, that is, $u_k - \tilde{u}_k$ is a cycle of degree $-2$ in its Hom-complex. Since $\beta$ is a braid diagram, $[\beta]$ is strongly $\Kh$-simple by \Cref{cor:pairing-crossings-end-simple}, so $u_k \htpy \tilde{u}_k$ on $y[\beta]$ by \Cref{prop:lift-cohomology}. Here, $y[\beta]$ is regarded as the $\kos$-extension of $[\beta]$ over $\kd{\mcE(\mcA^w_n)} = \Bn[\bfy]$, so that the proposition applies.
\end{proof}

Note that $u_k \htpy \tilde{u}_k$ is \emph{not} a relation in the dga $\bnd{k}{\mcA^w_n}$. Next, using \Cref{lem:u-tilde}, we construct a morphism of dgas $\Psi$ that is compatible with $\Phi$ under $\frr$. Let $\Psi\colon \bnd{k}{\mcA^w_n} \to \bnd{n}{\mcA^w_n}$ be the morphism of dgas that fixes $x_i$, $x'_i$, $\xi_i$ and $u_\ell$, and sends $u_m$ to $\tilde{u}_m$ for $n < m \leq k$. It is well-defined since $d(\tilde{u}_m) = d(u_m)$, and it induces a morphism $\Psi\colon \bnd{k}{\mcAb^w_n} \to \bnd{n}{\mcAb^w_n}$, denoted by the same symbol. Consider the diagram
\[
\begin{tikzcd}[column sep=4em]
    \bnd{k}{\mcAb_l} \arrow[r, "\fra"] \arrow[d, "\Phi"'] & \bnd{k}{\mcAb^w_n} \arrow[r, "\frr"] \arrow[d, "\Psi"] & \bnd{k}{\mcAb_l} \arrow[d, "\Phi"] \\
    \bnd{n}{\mcAb_l} \arrow[r, "\fra"'] & \bnd{n}{\mcAb^w_n} \arrow[r, "\frr"'] & \bnd{n}{\mcAb_l}
\end{tikzcd}
\]
Both rows compose to the identity. The right square commutes, since both composites are morphisms of dgas along $\frj$ and they agree on the generators by \Cref{lem:u-tilde}. The two composites of the left square agree on $\bar{x}_j$ and $\bar{\xi}_j$, and the following lemma asserts that they agree on $\bar{u}_k$ up to a boundary.

\begin{lem}
\label{lem:left-square}
    In $\bnd{n}{\mcAb^w_n}$, the element
    \begin{equation}
    \label{eqn:E-k}
        \Psi \fra(\bar{u}_k) - \fra \Phi(\bar{u}_k)
        = \tilde{u}_k + \sum_j U_k(\bar{\gamma}_j) - \sum_{\ell \leq n} g_{k \ell}\, \fra(\bar{u}_\ell)
    \end{equation}
    is a boundary.
\end{lem}

\begin{proof}
    The identity follows from the definitions of $\fra$, $\Phi$ and $\Psi$, since $\Psi$ fixes every $U_k(\bar{\gamma}_j)$. We now denote the element \eqref{eqn:E-k} by $E_k$. The two composites $\Psi \fra, \fra \Phi\colon \bnd{k}{\mcAb_l} \to \bnd{n}{\mcAb^w_n}$ are morphisms of dgas along $\fri$ that agree on every $\bar{x}_j$ and $\bar{\xi}_j$. With $d(\bar{u}_k) = \sum_j k\, \bar{x}_j^{\,k - 1} \bar{\xi}_j$ by \eqref{eqn:d-Anl}, it follows that $d(E_k) = \Psi \fra(d(\bar{u}_k)) - \fra \Phi(d(\bar{u}_k)) = 0$ and hence $E_k$ is a cycle. Moreover, $\frr(E_k) = \Phi \frr \fra(\bar{u}_k) - \frr \fra \Phi(\bar{u}_k) = 0$ by the right square and $\frr \fra = \id$. Since $\frr$ is a quasi-isomorphism, $E_k$ is a boundary.
\end{proof}

\begin{lem}
\label{lem:u-bar-homotopy}
    We have
    \[
        \bar{u}_k \htpy \sum_{\ell \leq n} g_{k \ell}\, \bar{u}_\ell,
        \qquad
        F_k \htpy \sum_{\ell \leq n} g_{k \ell} F_\ell
    \]
    on $y[L]$.
\end{lem}

\begin{proof}
    Let $[L]^{\cl}$ denote the dg-module with the same underlying complex $\cl([\beta])$ as $[L]$, but equipped with the $\bnd{k}{\mcAb_l}$-action through $\fra$, as in \Cref{ex:closure}. On $[L]^{\cl}$, $\bar{u}_k$ acts by
    \[
        u^{\cl}_k = \fra(\bar{u}_k) = u_k + \sum_j U_k(\bar{\gamma}_j) .
    \]
    Furthermore, by \Cref{cor:composition-y}, $y[L] = y([L]^{\cl})$, and $\bar{u}_m \htpy u^{\cl}_m$ on $y[L]$ for every $m \leq k$. By \Cref{prop:composition-y-functor} applied to the closure, $\Ind_{\mcE(\fra)} \cl(-)$ carries the homotopy between $u_k$ and $\tilde{u}_k$ on $y[\beta]$ of \Cref{lem:u-tilde-homotopy} to one on $y([L]^{\cl})$. Thus,
    \begin{alignat*}{2}
        \bar{u}_k &\htpy u^{\cl}_k &\qquad\qquad \sum_{\ell \leq n} g_{k \ell}\, \bar{u}_\ell &\htpy \sum_{\ell \leq n} g_{k \ell}\, u^{\cl}_\ell \\
        &\htpy \tilde{u}_k + \sum_j U_k(\bar{\gamma}_j), & &= \sum_{\ell \leq n} g_{k \ell}\, \fra(\bar{u}_\ell)
    \end{alignat*}
    on $y[L]$. Taking the difference, we get $\bar{u}_k - \sum_{\ell \leq n} g_{k \ell}\, \bar{u}_\ell \htpy E_k$, where $E_k$ denotes the element \eqref{eqn:E-k}. By \Cref{lem:left-square}, $E_k$ is a boundary in $\bnd{n}{\mcAb^w_n}$, and thus in $\bnd{k}{\mcAb^w_n}$, and so we have $E_k \htpy 0$ on $y[L]$. The second relation follows from the first, since the $\del{\bar{y}_j}$-parts of both sides agree by \eqref{eqn:g-identity}.
\end{proof}

\begin{prop}
\label{prop:phi-relation}
    The $F_k$-operator on $y\rKh_\varpi(L^*)$ coincides with the operator induced by the $F_k$-operator on $y\rHHH(L)$ under the $y$-ified spectral sequence.
\end{prop}

\begin{proof}
    By \Cref{lem:u-bar-homotopy}, we have $F_k \htpy \sum_{\ell \leq n} g_{k \ell} F_\ell$ on $y[L]$. All the operators involved commute with $x_P$, so the same holds on the reduced version. Applying this to $L^*$, which is again a closed $n$-strand braid diagram with the same $\lambda_j$, we obtain the result from \Cref{prop:homfly-diagram}.
\end{proof}

\begin{proof}[Proof of \Cref{thm:homfly-comparison}]
    The first claim follows from \Cref{prop:homfly-diagram} and \Cref{prop:phi-relation}. For a knot, $\bar{\xi}_1 = 0$ on both sides as in \Cref{prop:knot-operators}, so the last claim follows by restricting to the $y$-degree $0$ parts, as in \Cref{cor:knot-y-complex}.
\end{proof}
\section{Cobordism maps and slice obstructions}
\label{sec:slice}

In this section we show that the cobordism map on Khovanov homology induced by a knot concordance is $R[x, \sle]$-linear (\Cref{thm:concordance-equivariant}), and we derive obstructions to sliceness and to ribbon concordance (\Cref{thm:slice,thm:ribbon}). 

All diagrams in this section are link diagrams, and we write $\Kob_A$ and $\kKob_{\kd{A}}$ for $\Kob_A(\emptyset)$ and $\kKob_{\kd{A}}(\emptyset)$, regarded as graded $R$-linear categories with $R = B_0$. As in \Cref{subsec:reduced}, we drop the bars from the variables and the operators of the closed components, so that $\bar{x}_j$, $\bar{\xi}_j$ and $\bar{y}_j$ are simply written $x_j$, $\xi_j$ and $y_j$. 

\subsection{Treed links along a cobordism}
\label{subsec:treed-links}

We first describe the combinatorial data that we associate to a link cobordism. Every regular level of the cobordism will carry an ordered tree. Its edges record how the surface joins the components. We begin with the basic notions.

\begin{defn}
\label{def:tree}
    A \emph{directed graph} $\Gamma = (V, E)$ consists of a finite set of \emph{vertices} $V = V(\Gamma)$ and a finite set of \emph{edges} $E = E(\Gamma)$, which are ordered pairs $e = (v, w)$ of distinct vertices, abbreviated $e = vw$ or $v \xrightarrow{e} w$. For an edge $vw$, the vertex $v$ is the \emph{parent} of $w$, and $w$ is a \emph{child} of $v$. A \emph{tree} is a connected directed graph in which every vertex has at most one parent, and whose underlying undirected graph has no cycle. The \emph{root} $r(\Gamma)$ of a tree is its unique vertex without parent, and a \emph{leaf} is a vertex without children. The vertices of a tree are partially ordered by setting $v \leq w$ if $v$ lies on the path from the root to $w$. An \emph{ordered tree} is a tree together with a linear order $\sib$ on the children of each vertex.
\end{defn}

\begin{figure}[t]
    \centering
    \begin{tikzpicture}[line width=0.75pt, vertex/.style={circle, fill, inner sep=1.2pt}]
    \node[vertex, label=below:{$1$}] (v1) at (0, 0) {};
    \node[vertex, label=left:{$2$}] (v2) at (-0.8, 1) {};
    \node[vertex, label=above:{$3$}] (v3) at (-1.3, 2) {};
    \node[vertex, label=above:{$4$}] (v4) at (-0.3, 2) {};
    \node[vertex, label=above:{$5$}] (v5) at (0.8, 1) {};
    \draw (v1) -- (v2);
    \draw (v2) -- (v3);
    \draw (v2) -- (v4);
    \draw (v1) -- (v5);
\end{tikzpicture}
    \caption{An ordered tree with root $1$. The children of $1$ are $2 \sib 5$, and those of $2$ are $3 \sib 4$.}
    \label{fig:ordered-tree}
\end{figure}
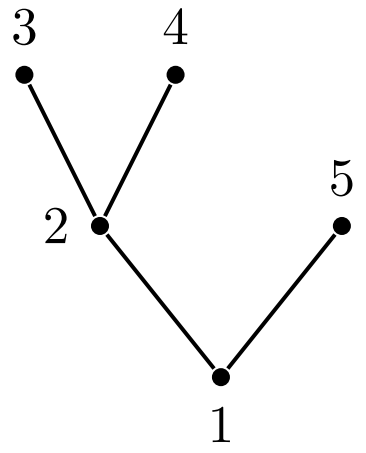

Note that an ordered tree admits a canonical embedding into the upper half-plane up to isotopy, with only its root on the boundary. We draw ordered trees with the root at the bottom, and the children of each vertex from left to right in their order, as in \Cref{fig:ordered-tree}.

\begin{defn}
\label{def:tree-moves}
    Let $\Gamma = (V, E)$ be an ordered tree. The following two operations are called the \emph{elementary tree moves}.
    \begin{enumerate}[label=(\arabic*)]
        \item \emph{Leaf insertion}: for $v \in V$, a new vertex $w$ and $e := vw$, let $\Gamma \cup e := (V \sqcup \{w\}, E \sqcup \{e\})$, where $w$ becomes the first child of $v$, before the other children of $v$ in their order.

        \item \emph{Leaf removal}: for a leaf $w$ which is the first child of its parent $v$, with $e := vw$, let $\Gamma \setminus e := (V \setminus \{w\}, E \setminus \{e\})$, the other children of $v$ keeping their order.
    \end{enumerate}
\end{defn}

Next, we consider link cobordisms in a special form, which allows us to put an ordered tree on each regular level, so that the trees change by elementary tree moves along the cobordism.

\begin{defn}
\label{def:link-cobordism}
    A \emph{link cobordism} $S\colon L \to L'$ between links $L, L' \subset \RR^3$ is a compact oriented surface properly embedded in $\RR^3 \times [0, 1]$, with oriented boundary $\partial S = -(L \times \{0\}) \sqcup (L' \times \{1\})$. It is \emph{generic} if the height function on $S$ is a Morse function with its critical points at different levels. A minimum of $S$ is called a \emph{cup}, and a maximum a \emph{cap}. A saddle of $S$ is a \emph{merge} if it joins two components of the level below it into one, and a \emph{split} if it separates one component into two. The \emph{reversal} $\bar{S}\colon L' \to L$ of $S$ is $S$ reversed with respect to the $[0, 1]$ direction. 
\end{defn}

Hereafter, we always assume that link cobordisms are generic. Since a link cobordism is oriented, every saddle is a merge or a split. For a link cobordism $S$ and $t \in [0, 1]$, we write $L_t := S \cap (\RR^3 \times \{t\})$.

\begin{defn}
\label{def:normal-form}
    A link cobordism $S\colon L \to L'$ of genus $0$ is in \emph{normal form} if the following hold. Its critical points are cups, merges, splits and caps, lying at heights in the open intervals $(0, 1/4)$, $(1/4, 1/2)$, $(1/2, 3/4)$ and $(3/4, 1)$, respectively. The merges are given by pairwise disjoint bands attached to the link obtained from $L$ by the cups. The same holds for the reversal $\bar{S}$. For such $S$ between nonempty links, the \emph{merging band graph} $G_S$ of $S$ is the graph with a vertex $v_C$ for each component $C$ of $L$ and each circle $C$ produced by a cup, and an edge joining $v_C$ and $v_{C'}$ for each band of the merges attached to $C$ and $C'$. The \emph{splitting band graph} $G'_S$ of $S$ is the merging band graph $G_{\bar{S}}$ of $\bar{S}$.
\end{defn}

\begin{figure}[t]
    \centering
    \begin{subfigure}[t]{.3\textwidth}
        \centering
        \begin{tikzpicture}[
    x = 0.55cm,
    y = 0.5cm,
    every node/.style = {inner sep = 1pt},
    surf/.style = {line width = 0.6pt},
    back/.style = {densely dashed, line width = 0.4pt},
    levelcircle/.pic = {
        \draw[surf] (-0.4, 0) arc[start angle = 180, end angle = 360, x radius = 0.4, y radius = 0.15];
        \draw[back] (0.4, 0) arc[start angle = 0, end angle = 180, x radius = 0.4, y radius = 0.15];
    },
]
\pic at (1.6, 0) {levelcircle};
\pic at (2.8, 0) {levelcircle};
\draw[surf] (1.2, 0) -- (1.2, 1.8);
\draw[surf] (2.0, 0) -- (2.0, 1.8);
\draw[surf] (2.4, 0) -- (2.4, 3.4);
\draw[surf] (3.2, 0) -- (3.2, 3.4);
\draw[surf] (-0.4, 1.8) -- (-0.4, 1.0) arc[start angle = 180, end angle = 360, x radius = 0.4, y radius = 0.5] -- (0.4, 1.8);
\pic at (0, 1.4) {levelcircle};
\pic at (1.6, 1.4) {levelcircle};
\pic at (2.8, 1.4) {levelcircle};
\draw[surf] (-0.4, 1.8) .. controls (-0.4, 2.3) and (0.4, 2.3) .. (0.4, 2.8) -- (0.4, 3.4);
\draw[surf] (2.0, 1.8) .. controls (2.0, 2.3) and (1.2, 2.3) .. (1.2, 2.8) -- (1.2, 3.4);
\draw[surf] (0.4, 1.8) .. controls (0.4, 2.25) and (1.2, 2.25) .. (1.2, 1.8);
\pic at (0.8, 3.1) {levelcircle};
\pic at (2.8, 3.1) {levelcircle};
\draw[surf] (0.4, 3.4) .. controls (0.4, 3.9) and (1.4, 3.9) .. (1.4, 4.4) -- (1.4, 5.0);
\draw[surf] (3.2, 3.4) .. controls (3.2, 3.9) and (2.2, 3.9) .. (2.2, 4.4) -- (2.2, 5.0);
\draw[surf] (1.2, 3.4) .. controls (1.2, 3.85) and (2.4, 3.85) .. (2.4, 3.4);
\pic at (1.8, 4.7) {levelcircle};
\draw[surf] (1.4, 5.0) .. controls (1.4, 5.5) and (0.6, 5.5) .. (0.6, 6.0) -- (0.6, 7.4);
\draw[surf] (2.2, 5.0) .. controls (2.2, 5.5) and (3.0, 5.5) .. (3.0, 6.0);
\draw[surf] (1.4, 6.0) .. controls (1.4, 5.55) and (2.2, 5.55) .. (2.2, 6.0);
\draw[surf] (1.4, 6.0) -- (1.4, 7.4);
\pic at (1.0, 6.3) {levelcircle};
\pic at (2.6, 6.3) {levelcircle};
\draw[surf] (2.2, 6.0) -- (2.2, 6.6) arc[start angle = 180, end angle = 0, x radius = 0.4, y radius = 0.5] -- (3.0, 6.0);
\draw[surf] (1.0, 7.4) ellipse [x radius = 0.4, y radius = 0.15];
\node[below = 3pt] at (1.6, -0.15) {$K_1$};
\node[below = 3pt] at (2.8, -0.15) {$K_2$};
\node[below = 3pt] at (0, 0.5) {$O$};
\node[above = 3pt] at (1.0, 7.55) {$K'$};
\node[above = 3pt] at (2.6, 7.1) {$O'$};
\node[right] at (3.7, 0.5) {\small cup};
\node[right] at (3.7, 2.14) {\small merge};
\node[right] at (3.7, 3.74) {\small merge};
\node[right] at (3.7, 5.66) {\small split};
\node[right] at (3.7, 7.1) {\small cap};
\end{tikzpicture}
        \caption{}
        \label{fig:normal-form}
    \end{subfigure}
    \begin{subfigure}[t]{.15\textwidth}
        \centering
        \begin{tikzpicture}[line width=0.75pt, vertex/.style={circle, fill, inner sep=1.2pt}]
    \node[vertex, label=below:{$v_{K_1}$}] (k1) at (0, 0) {};
    \node[vertex, label=above:{$v_O$}] (o) at (-0.6, 1) {};
    \node[vertex, label=above:{$v_{K_2}$}] (k2) at (0.6, 1) {};
    \draw (k1) -- (o);
    \draw (k1) -- (k2);
\end{tikzpicture}
        \caption{}
        \label{fig:merging-band-graph}
    \end{subfigure}
    \begin{subfigure}[t]{.15\textwidth}
        \centering
        \begin{tikzpicture}[line width=0.75pt, vertex/.style={circle, fill, inner sep=1.2pt}]
    \node[vertex, label=right:{$v_{K'}$}] (k) at (0, 0) {};
    \node[vertex, label=right:{$v_{O'}$}] (o) at (0, 1) {};
    \draw (k) -- (o);
\end{tikzpicture}
        \caption{}
        \label{fig:splitting-band-graph}
    \end{subfigure}
    \caption{(a) A connected link cobordism $S\colon L \to L'$ of genus $0$ in normal form, with $L = K_1 \sqcup K_2$ and $L' = K'$, and its critical points listed on the right. (b) The ordered tree $G_S(K_1)$, where the band of the second merge is attached to $K_1$ and $K_2$. (c) The ordered tree $G'_S(K')$.}
\end{figure}
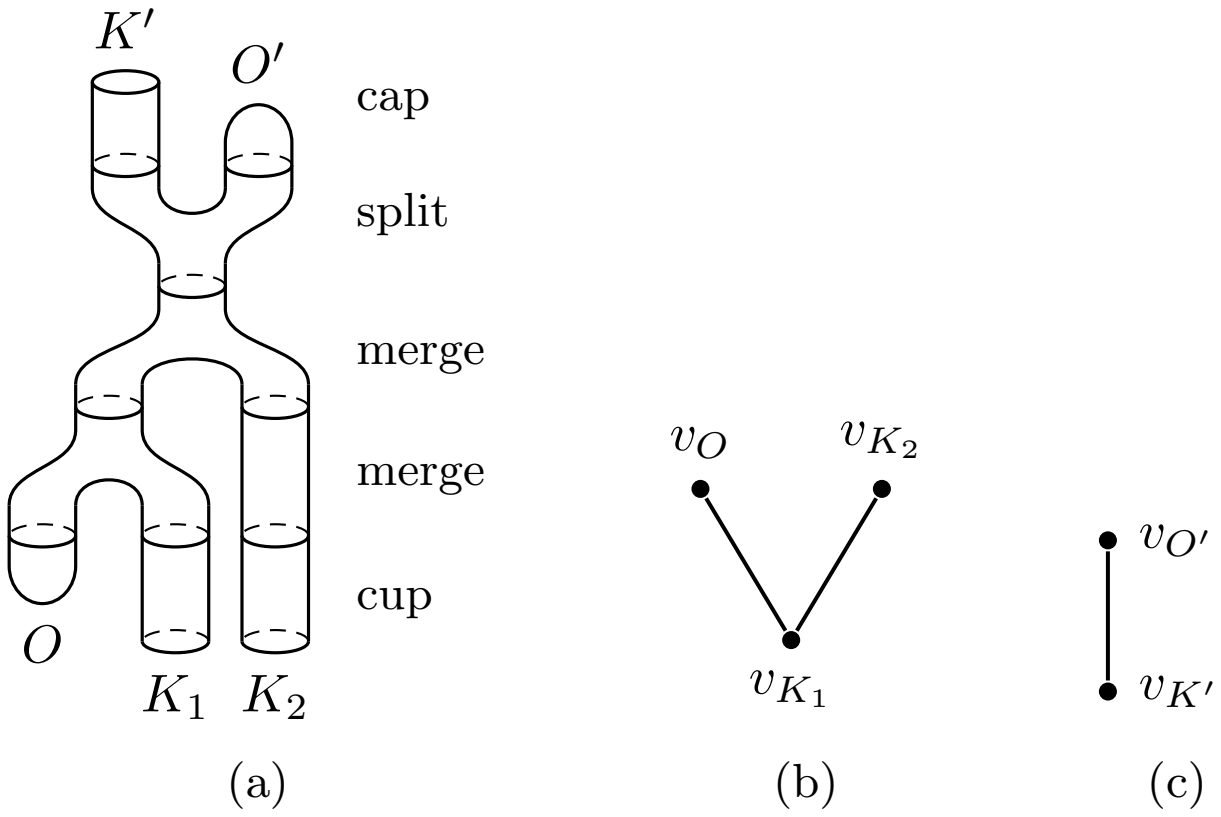

By \cite[Theorem 3.1]{KSS:82}, every connected link cobordism of genus $0$ is isotopic relative to the boundary to a surface whose critical points are cups, merges along disjoint bands, splits along disjoint bands, and caps, at four levels in this order. Moving these critical points slightly to different levels and rescaling the heights, we obtain one in normal form of \Cref{def:normal-form}. Hereafter, for $S\colon L \to L'$ in normal form with $L$ and $L'$ nonempty, we use letters such as $C$ and $K$ for circles, and $v_C$ and $v_K$ for the corresponding vertices of graphs. We number the circles produced by the cups $O_1, \ldots, O_b$ from the \emph{bottom}. Similarly, we number the circles killed by the caps $O'_1, \ldots, O'_{b'}$ from the \emph{top}, so that these are the circles produced by the cups of $\bar{S}$, numbered from the \emph{bottom} of $\bar{S}$. \Cref{fig:normal-form} shows an example of $S$, and \Cref{fig:merging-band-graph,fig:splitting-band-graph} its merging and splitting band graphs. 

Each merge joins two circles into one, and since $S$ is connected, only one circle is left after the merges, that is, $L_{1/2}$ is a knot. So $G_S$ is connected and has one edge fewer than vertices, hence it has no cycle. By choosing any component $K$ of $L$, we may regard $G_S$ as a tree with root $v_K$, by orienting each edge away from $v_K$ along the unique paths from $v_K$. For a vertex $v_C \neq v_K$ of $G_S$ with parent $v_{C'}$, the band of the edge $v_{C'} \to v_C$ is called the \emph{merging band} of $v_C$. We say that $C$ \emph{merges into} $C'$ along it. We make $G_S$ an ordered tree, ordering the children of each vertex as their merging bands appear from the bottom, in other words, for siblings $v_C$ and $v_{C'}$ we set $v_C \sib v_{C'}$ if $C$ merges before $C'$. This is possible since $S$ is assumed to be generic. We write $G_S(K)$ for this ordered tree. The same applies to the splitting band graph $G'_S$ with a component $K'$ of $L'$, giving the ordered tree $G'_S(K')$.

\begin{defn}
\label{def:normal-form-K}
    For a component $K$ of $L$, we say that $S$ is in \emph{normal form relative to $K$} if the ordered tree $G_S(K)$ satisfies the following.
    \begin{enumerate}[label=(\arabic*)]
        \item For any component $C$ of $L$, any $C'$ such that $v_{C'} \leq v_C$ is also a component of $L$.
        \item If $v_{O_i} < v_{O_j}$, then $i < j$.
        \item If $v_C < v_{C'}$ with $C \neq K$, then $C'$ merges before $C$.
        \item For children of the same vertex, $v_{O_i} \sib v_{O_j}$ if $i > j$, and $v_{O_i} \sib v_C$ if $C$ is a component of $L$.
    \end{enumerate}
    In addition, for a component $K'$ of $L'$, we say that $S$ is in \emph{normal form relative to $K$ and $K'$} if $S$ is in normal form relative to $K$, and the reversal $\bar{S}$ is in normal form relative to $K'$.
\end{defn}

Condition (1) says that the vertices of the components of $L$ span a subtree containing the root $v_K$. Conditions (2) and (3) say that the cups occur from the root to the leaves, and the merges from the leaves to the root. Condition (4) says that among the children of each vertex, the cup circles come first, in the reverse order of the cups. For example, the cobordism $S$ of \Cref{fig:normal-form} is in normal form relative to $K_1$ and $K'$, and \Cref{fig:merging-band-graph,fig:splitting-band-graph} show the ordered trees $G_S(K_1)$ and $G'_S(K')$. 

Given any components $K$ of $L$ and $K'$ of $L'$, every connected link cobordism $S\colon L \to L'$ of genus $0$ between nonempty links is isotopic relative to the boundary to one in normal form relative to $K$ and $K'$. Indeed, starting from one in normal form, (1) is achieved by band slides, moving the ends of merging bands toward $K$, and (2), (3) and (4) by reordering the cups and the merges. We do the same for $\bar{S}$ and $K'$, which only changes $S$ above the level $t = 1/2$. 

Next we define the combinatorial data associated to each regular level of a link cobordism.

\begin{defn}
\label{def:treed-link}
    A \emph{treed link} is a pair $(L, \Gamma)$ of a link $L \subset \RR^3$ and an ordered tree $\Gamma$ whose vertices are labeled by the components of $L$, that is, with a bijection $\pi_0(L) \to V(\Gamma)$, $K \mapsto v_K$. We call $\Gamma$ a \emph{tree on} $L$. Similarly, a \emph{treed link diagram} is a pair $(L, \Gamma)$ of a link diagram $L \in \Diag_*(\emptyset)$ and a tree $\Gamma$ on $L$.
\end{defn}

\begin{prop}
\label{prop:movie-trees}
    Let $L, L'$ be nonempty links, $K$ and $K'$ components of $L$ and $L'$, and $S\colon L \to L'$ a connected link cobordism of genus $0$ in normal form relative to $K$ and $K'$. Then there is a unique family of trees $\Gamma_t$ on the links $L_t$ at the regular levels $t$ of $S$, such that the following hold.
    \begin{enumerate}[label=(\roman*)]
        \item $\Gamma_0$ is the ordered subtree of $G_S(K)$ spanned by the vertices $v_C$ of the components $C$ of $L$. Similarly, $\Gamma_1$ is the ordered subtree of $G'_S(K')$ spanned by the vertices of the components of $L'$.
        \item Between consecutive critical points, the components of the levels correspond to each other, $\Gamma_t$ stays the same, and corresponding components have the same vertex.
        \item Let $t$ be the height of a critical point of $S$, and $\epsilon > 0$ so small that no other critical point lies between the heights $t - \epsilon$ and $t + \epsilon$. Then $\Gamma_{t - \epsilon}$ and $\Gamma_{t + \epsilon}$ are related by an elementary tree move as follows, and the circles not involved in the critical point keep their vertices.
        \begin{enumerate}[label=(\alph*)]
            \item At the cup producing $O_i$, we have $\Gamma_{t + \epsilon} = \Gamma_{t - \epsilon} \cup e$ for the edge $e$ of $G_S(K)$ from the parent of $v_{O_i}$ to $v_{O_i}$.
            \item At the merge where $C'$ merges into $C$, $v_C \xrightarrow{e} v_{C'}$ is an edge of $\Gamma_{t - \epsilon} \subset G_S(K)$, and $\Gamma_{t + \epsilon} = \Gamma_{t - \epsilon} \setminus e$ under the identification $v_{C''} = v_C$ for the merged circle $C''$.
            \item At a split, where $C'$ splits off from $C$, that is, $C'$ merges into $C$ in $\bar{S}$, $v_C \xrightarrow{e} v_{C'}$ is an edge of $\Gamma_{t + \epsilon} \subset G'_S(K')$, and $\Gamma_{t - \epsilon} = \Gamma_{t + \epsilon} \setminus e$ under the identification $v_{C''} = v_C$ for the split circle $C''$.
            \item At the cap of $O'_j$, we have $\Gamma_{t - \epsilon} = \Gamma_{t + \epsilon} \cup e$ for the edge $e$ of $G'_S(K')$ from the parent of $v_{O'_j}$ to $v_{O'_j}$.
        \end{enumerate}
    \end{enumerate}
\end{prop}

\begin{proof}
    Starting from $\Gamma_0$, we attach $v_{O_1}, \ldots, v_{O_b}$ at the cups as in (a), which is possible by \Cref{def:normal-form-K}~(2). By \Cref{def:normal-form-K}~(4), the resulting tree just above the cups is the ordered tree $G_S(K)$. Each merge then removes a vertex of $G_S(K)$ other than $v_K$ as in (b), after its children and its siblings ahead of it, by \Cref{def:normal-form-K}~(3) and the order of $G_S(K)$. The same construction for $\bar{S}$, read upside down, gives the trees above the merges, with (c) and (d). The two constructions meet at the level $t = 1/2$. Conversely, (i), (ii), (a) and (b) determine $\Gamma_t$ for $t < 1/2$ from $\Gamma_0$, and (i), (ii), (c) and (d) determine $\Gamma_t$ for $t > 1/2$ from $\Gamma_1$, so the family is unique.
\end{proof}

We call $\{\Gamma_t\}$ the \emph{family of ordered trees} associated to the normal form of $S$ relative to $K$ and $K'$. As shown in the proof of \Cref{prop:movie-trees}, we have $\Gamma_{1/4} = G_S(K)$ and $\Gamma_{3/4} = G'_S(K')$, and $\Gamma_{1/2}$ consists of a single vertex, since $L_{1/2}$ is a knot.

\begin{ex}
\label{ex:movie-trees}
    Let $S\colon L \to L'$ be the cobordism of \Cref{fig:normal-form}, with $L = K_1 \sqcup K_2$ and $L' = K'$. By \Cref{prop:movie-trees}, $\Gamma_0$ has the single edge from $v_{K_1}$ to $v_{K_2}$, and the trees along $S$ are
    
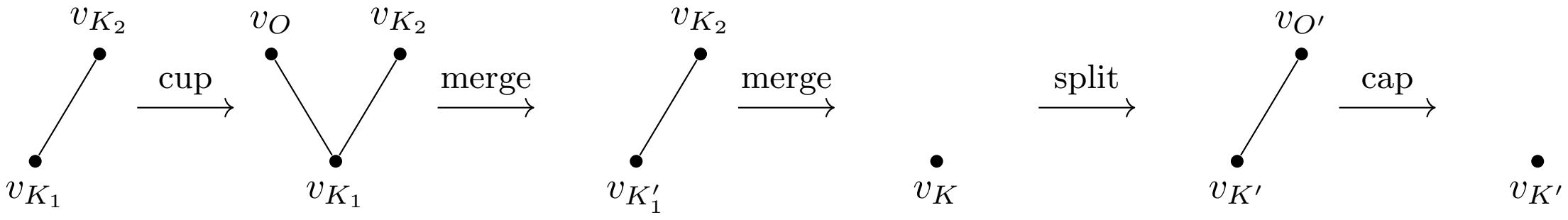
\[
        \begin{tikzpicture}[vertex/.style={circle, fill, inner sep=1.2pt}]
            \begin{scope}
                \node[vertex, label=below:{$v_{K_1}$}] (a0) at (0, 0) {};
                \node[vertex, label=above:{$v_{K_2}$}] (b0) at (0.6, 1) {};
                \draw (a0) -- (b0);
            \end{scope}
            \draw[->] (0.95, 0.5) -- node[above] {\small cup} (1.85, 0.5);
            \begin{scope}[xshift=2.8cm]
                \node[vertex, label=below:{$v_{K_1}$}] (a1) at (0, 0) {};
                \node[vertex, label=above:{$v_O$}] (o1) at (-0.6, 1) {};
                \node[vertex, label=above:{$v_{K_2}$}] (b1) at (0.6, 1) {};
                \draw (a1) -- (o1);
                \draw (a1) -- (b1);
            \end{scope}
            \draw[->] (3.75, 0.5) -- node[above] {\small merge} (4.65, 0.5);
            \begin{scope}[xshift=5.6cm]
                \node[vertex, label=below:{$v_{K'_1}$}] (a2) at (0, 0) {};
                \node[vertex, label=above:{$v_{K_2}$}] (b2) at (0.6, 1) {};
                \draw (a2) -- (b2);
            \end{scope}
            \draw[->] (6.55, 0.5) -- node[above] {\small merge} (7.45, 0.5);
            \begin{scope}[xshift=8.4cm]
                \node[vertex, label=below:{$v_K$}] (a3) at (0, 0) {};
            \end{scope}
            \draw[->] (9.35, 0.5) -- node[above] {\small split} (10.25, 0.5);
            \begin{scope}[xshift=11.2cm]
                \node[vertex, label=below:{$v_{K'}$}] (a4) at (0, 0) {};
                \node[vertex, label=above:{$v_{O'}$}] (o4) at (0.6, 1) {};
                \draw (a4) -- (o4);
            \end{scope}
            \draw[->] (12.15, 0.5) -- node[above] {\small cap} (13.05, 0.5);
            \begin{scope}[xshift=14cm]
                \node[vertex, label=below:{$v_{K'}$}] (a5) at (0, 0) {};
            \end{scope}
        \end{tikzpicture}
    \]
    where $K'_1$ is the circle obtained by the first merge, and $K := L_{1/2}$ the knot obtained by the second. Note that $K'_1$ need not be isotopic to $K_1$, since the band joining $K_1$ and $O$ may be knotted. The first merge is where $O$ merges into $K_1$, which removes $v_O$, the first child of $v_{K_1}$, with $v_{K'_1} = v_{K_1}$. The second merge is where $K_2$ merges into $K'_1$, with $v_K = v_{K'_1}$. The split is where $O'$ merges into $K'$ in $\bar{S}$, which inserts $v_{O'}$, with $v_{K'} = v_K$, and the cap removes $v_{O'}$ again.
\end{ex}

\subsection{Dgas associated to ordered trees}
\label{subsec:tree-dga}

Next, we associate dgas to the ordered trees and dga morphisms to their moves, given in \Cref{subsec:treed-links}.

\begin{defn}
\label{def:Abar-tree}
    Let $\Gamma = (V, E)$ be a directed graph, and put $R_V := R[x_v]_{v \in V}$. Let $\mcAb_V$ be the free graded-commutative $R_V$-algebra on odd generators $\xi_v$ $(v \in V)$ of bidegree $(-1, 2)$ and even generators $u_1, \ldots, u_M$, where $u_k$ has bidegree $(-2, 2k)$, with the differential
    \begin{equation}
    \label{eqn:Abar-V}
        d \xi_v = 0,
        \qquad
        d u_k = \sum_{v \in V} k\, x_v^{k - 1} \xi_v .
    \end{equation}
    Let $\Lambda_E := \Wedge_{R_V}(\xi_e)_{e \in E}$ be the exterior algebra over $R_V$ on odd generators $\xi_e$ $(e \in E)$ of bidegree $(-1, 2)$, with the differential
    \begin{equation}
    \label{eqn:Lambda-E}
        d_E\, \xi_e = x_v - x_w \quad (e = vw) .
    \end{equation}
    We then define $\mcAb_\Gamma := \Lambda_E \otimes_{R_V} \mcAb_V$.
\end{defn}

With $l := |V|$, $\mcAb_V$ is isomorphic to the dga $\mcAb_l$ of \Cref{def:A-tangle}, and $\Lambda_E$ is the Koszul complex over $R_V$ of the differences $x_v - x_w$ along the edges $e = vw$ of $\Gamma$. Clearly, $\mcAb_\Gamma$ is the free graded-commutative $R_V$-algebra on the generators $\xi_v$, $\xi_e$ and $u_k$, and a linear dga over $R_V$ satisfying the strong degree condition \eqref{cond:degrees}. 

For a vertex $v$ of $\Gamma$, we write $\Gamma_v$ for the subtree of $\Gamma$ with root $v$, spanned by the vertices $w$ with $v \leq w$, with the induced order.

\begin{defn}
\label{def:traversal}
    Let $\Gamma$ be an ordered tree. The \emph{traversal} $\gamma(\Gamma)$ of $\Gamma$ is a closed path in $\mcAb_\Gamma$, starting from the root $r(\Gamma)$, defined recursively as follows. If $\Gamma$ consists of a single vertex $v$, then $\gamma(\Gamma)$ is the path 
    \[
        \gamma(\Gamma)\colon v \xrightarrow{\ \xi_v\ } v
    \]
    of length $1$, and $\xi_v$ is called the \emph{loop step} of $v$. Otherwise, let $v_0 := r(\Gamma)$ be the root, $w_1 \sib \cdots \sib w_c$ the children of $v_0$, and $e_i := v_0 w_i$ the edges from $v_0$. Then $\gamma(\Gamma)$ is
    \[
        \gamma(\Gamma)\colon \begin{tikzcd}
            v_0 \arrow[loop above, "\xi_{v_0}"] \arrow[r, "\xi_{e_1}"]
            & w_1 \arrow[loop, out=130, in=50, min distance=8mm, "\gamma(\Gamma_{w_1})"] \arrow[r, "-\xi_{e_1}"]
            & v_0 \ \cdots\ v_0 \arrow[r, "\xi_{e_c}"]
            & w_c \arrow[loop, out=130, in=50, min distance=8mm, "\gamma(\Gamma_{w_c})"] \arrow[r, "-\xi_{e_c}"]
            & v_0 ,
        \end{tikzcd}
    \]
    where a vertex $v$, as a point of the path, carries $x_v$, and the loop at $w_i$ stands for the traversal $\gamma(\Gamma_{w_i})$ of the subtree $\Gamma_{w_i}$.
\end{defn}

Note that the traversal $\gamma(\Gamma)$ uses the loop step of each vertex of $\Gamma$ exactly once, and the steps $\pm \xi_e$ of each edge of $\Gamma$ exactly once. It is indeed a path, since $d \xi_v = 0$, $d \xi_e = x_v - x_w$, and $\mcAb_\Gamma$ is graded-commutative. Since $\gamma(\Gamma)$ is a path in $\mcAb_\Gamma$, the elements $\xi(\gamma(\Gamma))$ and $U_k(\gamma(\Gamma))$ of \eqref{eqn:abstract-xi-u} are well-defined.  

\begin{ex}
\label{ex:traversal}
    Let $\Gamma$ be the ordered tree with root $1$, children $2 \sib 3$ of $1$, and edges $e = (1, 2)$ and $f = (1, 3)$:
    
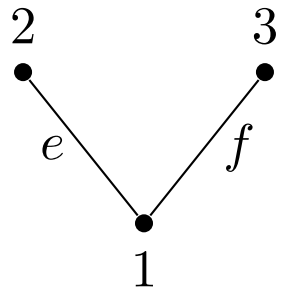
\[
        \begin{tikzpicture}[vertex/.style={circle, fill, inner sep=1.2pt}]
            \node[vertex, label=below:{$1$}] (v1) at (0, 0) {};
            \node[vertex, label=above:{$2$}] (v2) at (-0.8, 1) {};
            \node[vertex, label=above:{$3$}] (v3) at (0.8, 1) {};
            \draw (v1) -- node[left] {$e$} (v2);
            \draw (v1) -- node[right] {$f$} (v3);
        \end{tikzpicture}
    \]
    Its traversal has $7$ steps:
    \[
        \begin{tikzcd}
            1 \arrow[loop above, "\xi_1"] \arrow[r, "\xi_e"]
            & 2 \arrow[loop above, "\xi_2"] \arrow[r, "-\xi_e"]
            & 1 \arrow[r, "\xi_f"]
            & 3 \arrow[loop above, "\xi_3"] \arrow[r, "-\xi_f"]
            & 1.
        \end{tikzcd}
    \]
    Since the two steps of each edge cancel, $\xi(\gamma(\Gamma)) = \xi_1 + \xi_2 + \xi_3$. For simplicity, we only give $U_2$, which is 
    \begin{align*}
        U_2(\gamma(\Gamma))
        &= \xi_1 \xi_e + (\xi_1 + \xi_e)\, \xi_2 - (\xi_1 + \xi_e + \xi_2)\, \xi_e \\
        &\quad + (\xi_1 + \xi_2)\, \xi_f + (\xi_1 + \xi_2 + \xi_f)\, \xi_3 - (\xi_1 + \xi_2 + \xi_f + \xi_3)\, \xi_f \\
        &= 2\, \xi_e \xi_2 + \xi_1 \xi_2 + 2\, \xi_f \xi_3 + (\xi_1 + \xi_2)\, \xi_3 .
    \end{align*}
\end{ex}

\begin{prop}
\label{prop:traversal-xi-u}
    For an ordered tree $\Gamma$,
    \begin{equation}
    \label{eqn:xi-traversal}
        \xi(\gamma(\Gamma)) = \sum_{v \in V(\Gamma)} \xi_v ,
    \end{equation}
    and for every $k \geq 1$,
    \begin{equation}
    \label{eqn:d-u-traversal}
        d(U_k(\gamma(\Gamma))) = \sum_{v \in V(\Gamma)} k \big( x_0^{k - 1} - x_v^{k - 1} \big)\, \xi_v ,
    \end{equation}
    where $x_0 := x_{r(\Gamma)}$.
\end{prop}

\begin{proof}
    The two steps $\xi_e$ and $-\xi_e$ of an edge cancel in the sum of the steps, which gives \eqref{eqn:xi-traversal}. For \eqref{eqn:d-u-traversal}, writing $p_s$, $\eta_s$ for the points and steps of $\gamma(\Gamma)$, \eqref{eqn:abstract-d-u} gives
    \[
        d(U_k(\gamma(\Gamma)))
        = k\, x_0^{k - 1}\, \xi(\gamma(\Gamma)) - \sum_s h_{k - 1}(p_s, p_{s + 1})\, \eta_s.
    \]
    The steps of $\gamma(\Gamma)$ are the loop steps $\xi_v$ from $v$ to $v$, and for each edge $e = vw$, the step $\xi_e$ from $v$ to $w$ and the step $-\xi_e$ from $w$ to $v$. So the second term is
    \[
        \sum_s h_{k - 1}(p_s, p_{s + 1})\, \eta_s
        = \sum_{v} h_{k - 1}(v, v)\, \xi_v
        + \sum_{e = vw} \big( h_{k - 1}(v, w) - h_{k - 1}(w, v) \big)\, \xi_e
        = \sum_{v} k\, x_v^{k - 1}\, \xi_v ,
    \]
    by the symmetry of $h_{k - 1}$. Now \eqref{eqn:xi-traversal} gives \eqref{eqn:d-u-traversal}.
\end{proof}

Recall the dga $\mcAb_1$ over $R_1 = R[x]$ from \Cref{subsec:knots}. It is canonically isomorphic to the dga $\mcAb_{\{*\}}$ for the tree with a single vertex $\Gamma = \{*\}$, over $R_{\{*\}} \isom R_1$. To distinguish its generators $u_k$ from those of $\mcAb_\Gamma$, we write $\mcU_k$ for $u_k$, so
\[
    \mcAb_1 = \Wedge(\xi) \otimes R_1[\mcU_k]_k
\]
as an $R_1$-algebra. Let $\fri_\Gamma \colon R_1 \to R_V$ be the ring map $x \mapsto x_{r(\Gamma)}$, and define the \emph{traversal map} $\fra_\Gamma \colon \mcAb_1 \to \mcAb_\Gamma$ over $\fri_\Gamma$ on the generators by
\begin{equation}
\label{eqn:fra-tree}
    \fra_\Gamma(\xi) := \xi(\gamma(\Gamma)),
    \qquad
    \fra_\Gamma(\mcU_k) := u_k + U_k(\gamma(\Gamma)) .
\end{equation}

\begin{prop}
\label{prop:fra-tree}
    $\fra_\Gamma$ is a morphism of dgas over $\fri_\Gamma$.
\end{prop}

\begin{proof}
    That $\fra_\Gamma$ preserves bidegrees is obvious from \eqref{eqn:abstract-xi-u}. We have $d \fra_\Gamma(\xi) = 0 = \fra_\Gamma(d \xi)$ by \eqref{eqn:xi-traversal}. For $\mcU_k$, put $x_0 := x_{r(\Gamma)}$, and add $d u_k$ of \eqref{eqn:Abar-V} to \eqref{eqn:d-u-traversal}. The terms $k\, x_v^{k - 1} \xi_v$ cancel, and \eqref{eqn:xi-traversal} gives
    \[
        d \fra_\Gamma(\mcU_k)
        = \sum_{v \in V(\Gamma)} k\, x_0^{k - 1}\, \xi_v
        = k\, x_0^{k - 1}\, \xi(\gamma(\Gamma))
        = \fra_\Gamma(d \mcU_k) .
        \qedhere
    \]
\end{proof}

For an edge $e = vw$ of an ordered tree $\Gamma$, consider the closed path in $\mcAb_\Gamma$
\begin{equation}
\label{eqn:delta-e}
    \delta_e \colon
    \begin{tikzcd}
        v \arrow[loop above, "\xi_v"] \arrow[r, "\xi_e"]
        & w \arrow[loop above, "\xi_w"] \arrow[r, "-\xi_e"]
        & v .
    \end{tikzcd}
\end{equation}
This is the traversal $\gamma(\Gamma_e)$ of the subtree $\Gamma_e$ consisting of the single edge $e$.

\begin{lem}
\label{lem:single-edge}
    We have $\xi(\delta_e) = \xi_v + \xi_w$ and
    \begin{equation}
    \label{eqn:u-k-delta-e}
        U_k(\delta_e) = k\, h_{k - 2}(v, w)\, \xi_e \xi_w + h_{k - 2}(v, w, w)\, \xi_v \xi_w .
    \end{equation}
    In particular, $U_k(\delta_e)$ lies in the ideal generated by $\xi_w$.
\end{lem}

\begin{proof}
    The steps $\pm \xi_e$ cancel, so $\xi(\delta_e) = \xi_v + \xi_w$. By \eqref{eqn:abstract-xi-u},
    \begin{align*}
        U_k(\delta_e)
        &= h_{k - 2}(v, v, w)\, \xi_v \xi_e + h_{k - 2}(v, w, w)\, (\xi_v + \xi_e)\, \xi_w \\
        &\qquad + h_{k - 2}(v, w, v)\, (\xi_v + \xi_e + \xi_w)(-\xi_e) \\
        &= \big( h_{k - 2}(v, v, w) - h_{k - 2}(v, w, v) \big)\, \xi_v \xi_e
        + \big( h_{k - 2}(v, w, w) + h_{k - 2}(v, w, v) \big)\, \xi_e \xi_w \\
        &\qquad + h_{k - 2}(v, w, w)\, \xi_v \xi_w \\
        &= k\, h_{k - 2}(v, w)\, \xi_e \xi_w + h_{k - 2}(v, w, w)\, \xi_v \xi_w ,
    \end{align*}
    where the third equality uses the symmetry of $h_{k - 2}$ and \Cref{lem:h-rotation}.
\end{proof}

Next we describe how the traversal maps $\fra_\Gamma$ are related before and after an elementary tree move. Let $\Gamma = (V, E)$ be an ordered tree, and $\Gamma \to \Gamma \cup e$ a leaf insertion with $e = vw$. By \Cref{def:traversal}, the traversal of $\Gamma \cup e$ is obtained from $\gamma(\Gamma)$ by replacing the loop step $\xi_v$ with the four steps of the path $\delta_e$ of \eqref{eqn:delta-e} for the edge $e$ of $\Gamma \cup e$. Accordingly, let $\fra_e \colon \mcAb_\Gamma \to \mcAb_{\Gamma \cup e}$ be the algebra map over the inclusion $\fri_e \colon R_V \hookrightarrow R_{V \sqcup \{w\}}$ given by
\begin{equation}
\label{eqn:fra-e}
    \fra_e(\xi_v) := \xi(\delta_e),
    \qquad
    \fra_e(u_k) := u_k + U_k(\delta_e) ,
\end{equation}
and the identity on the other generators.

\begin{prop}
\label{prop:tree-moves}
    $\fra_e \colon \mcAb_\Gamma \to \mcAb_{\Gamma \cup e}$ is a morphism of dgas over $\fri_e$.
\end{prop}

\begin{proof}
    It suffices to check $d \fra_e = \fra_e d$ on $\xi_v$ and $u_k$, since $\fra_e$ fixes the other generators and their differentials. This follows as in the proof of \Cref{prop:fra-tree}.
\end{proof}

In the special case $V = \{v\}$, we have $\Gamma \cup e = \Gamma_e$, $\gamma(\Gamma_e) = \delta_e$, and $\fra_e$ coincides with $\fra_{\Gamma_e}$ under the canonical isomorphism $\mcAb_{\{v\}} \isom \mcAb_1$. More generally, the traversal maps are compatible with $\fra_e$ as follows.

\begin{prop}
\label{prop:tree-contraction}
    For a leaf insertion $\Gamma \to \Gamma \cup e$ with $e = vw$ as above, consider the following triangle of morphisms:
    
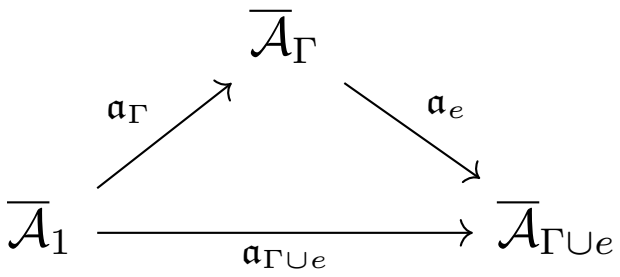
\[
        \begin{tikzcd}
            & \mcAb_\Gamma \arrow[dr, "\fra_e"] & \\
            \mcAb_1 \arrow[ur, "\fra_\Gamma"] \arrow[rr, "\fra_{\Gamma \cup e}"'] & & \mcAb_{\Gamma \cup e}
        \end{tikzcd}
    \]
    Then $\fra_{\Gamma \cup e}$ and $\fra_e \fra_\Gamma$ are morphisms over the same ring map $\fri_{\Gamma \cup e}$ and agree on $\xi$. For each $k$, there is an element $W^e_k$ of bidegree $(-3, 2k)$ in the ideal $(\xi_w) \subset \mcAb_{\Gamma \cup e}$ such that
    \[
        \fra_{\Gamma \cup e}(\mcU_k) - \fra_e \fra_\Gamma(\mcU_k) = d(W^e_k) .
    \]
\end{prop}

\begin{proof}
    The map $\fra_{\Gamma \cup e}$ is a morphism over $\fri_{\Gamma \cup e}$, whereas $\fra_e \fra_\Gamma$ is a morphism over $\fri_e \fri_\Gamma$, and the two ring maps agree since a leaf insertion keeps the root. The two morphisms agree on $\xi$, since by \eqref{eqn:xi-traversal},
    \[
        \fra_{\Gamma \cup e}(\xi)
        = \xi(\gamma(\Gamma \cup e))
        = \xi(\gamma(\Gamma)) + \xi_w
        = \fra_e(\xi(\gamma(\Gamma)))
        = \fra_e \fra_\Gamma(\xi) .
    \]
    For $\mcU_k$, recall \Cref{prop:decompose-iterated} and consider the decomposition $\wt{\gamma}$ of $\gamma(\Gamma \cup e)$ in which the four steps of $\delta_e$ form a single piece, and each of the other steps forms a piece by itself. With $v_0 := r(\Gamma)$, its coarse path is
    \[
        c(\wt{\gamma})\colon v_0 \to \cdots \to v \xrightarrow{\ \xi(\delta_e)\ } v \to \cdots \to v_0 ,
    \]
    that is, the traversal $\gamma(\Gamma)$ with the loop step $\xi_v$ replaced by $\xi(\delta_e)$. Let $\gamma'$ be the initial subpath of $c(\wt{\gamma})$ before the step $\xi(\delta_e)$, possibly of length $0$. We apply \eqref{eqn:decompose-iterated} to $\wt{\gamma}$. The first sum leaves only $U_k(\delta_e)$, since a path of length $1$ has $U_k = 0$. The second term is $U_k(c(\wt{\gamma})) = \fra_e(U_k(\gamma(\Gamma)))$, since $\fra_e$ fixes the other steps of $\gamma(\Gamma)$ and $\xi(\delta_e) = \fra_e(\xi_v)$. The element $W_k(\wt{\gamma})$ leaves only $W^e_k := V_k(\gamma', \delta_e)$, since $V_k(\alpha, \beta) = 0$ if $\beta$ has length $1$. Hence
    \[
        U_k(\gamma(\Gamma \cup e)) = U_k(\delta_e) + \fra_e(U_k(\gamma(\Gamma))) + d(W^e_k) .
    \]
    By \eqref{eqn:V-alpha-beta} and \eqref{eqn:nu}, with the steps $\xi_v, \xi_e, \xi_w, -\xi_e$ of $\delta_e$,
    \begin{align*}
        W^e_k
        &= \xi(\gamma') \Big( h_{k - 3}(v_0, v, v, w)\, \xi_v\, \xi_e + h_{k - 3}(v_0, v, w, w)\, (\xi_v + \xi_e)\, \xi_w \\
        &\qquad\qquad - h_{k - 3}(v_0, v, w, v)\, (\xi_v + \xi_e + \xi_w)\, \xi_e \Big) .
    \end{align*}
    Its terms without $\xi_w$ cancel, since $h_{k - 3}$ is symmetric and $\xi_e^2 = 0$. Hence $W^e_k \in (\xi_w)$.
    By \eqref{eqn:fra-tree} and \eqref{eqn:fra-e}, this gives the desired equation.
\end{proof}

\subsection{\texorpdfstring{$\kos$}{kappa}-extensions for treed links}
\label{subsec:tree-links}

Hereafter, we abbreviate a treed link diagram $(L, \Gamma)$ of \Cref{def:treed-link} as $L_\Gamma$, and write $V := V(\Gamma)$ and $E := E(\Gamma)$. Recall the dga $\mcAb_\Gamma = \Lambda_E \otimes_{R_V} \mcAb_V$ of \Cref{def:Abar-tree}. For $v_K \in V$, we abbreviate $x_{v_K}, \xi_{v_K} \in \mcAb_V$ as $x_K$ and $\xi_K$. Numbering the components of $L$ as $K_1, \ldots, K_l$ gives an isomorphism $\mcAb_l \to \mcAb_V$ from the dga $\mcAb_l$ of \Cref{def:A-tangle}, by $x_j \mapsto x_{K_j}$, $\xi_j \mapsto \xi_{K_j}$ and $u_k \mapsto u_k$. Through it, \Cref{prop:tangle-module} makes the Khovanov complex $[L]$ an $\mcAb_V$-module, where $x_K$ acts as $x_P$ for the basepoint $P$ of $K$, and $\xi_K$ acts as the operator \eqref{eqn:xi-u-for-tangle} of the loop $\gamma_K$ around $K$.

For a treed link $L_\Gamma$, put
\[
    \Lambda_E [L] := \Lambda_E \otimes_{R_V} [L] ,
\]
with the differential $d_E \otimes \id + \id \otimes d$, given by the Koszul rule \eqref{eqn:koszul-rule}. Explicitly,
\begin{equation}
\label{eqn:tree-d}
    d(\xi_{e_1} \cdots \xi_{e_m} \otimes c)
    = \Big( \sum_{i = 1}^{m} (-1)^{i - 1} (x_{v_i} - x_{w_i})\, \xi_{e_1} \cdots \widehat{\xi_{e_i}} \cdots \xi_{e_m} \otimes c \Big)
    + (-1)^m\, \xi_{e_1} \cdots \xi_{e_m} \otimes d c
\end{equation}
for distinct edges $e_i = v_i w_i$. The generator $\xi_e$ acts by left multiplication on the first factor, and an element $a$ of $\mcAb_V$ acts by $a\, (\lambda \otimes c) = (-1)^{|a| |\lambda|}\, \lambda \otimes a c$. This makes $\Lambda_E [L]$ an $\mcAb_\Gamma$-module, isomorphic to the module
\[
    \mcAb_\Gamma \otimes_{\mcAb_V} [L]
\]
induced from $[L]$ along the inclusion $\mcAb_V \subset \mcAb_\Gamma$. Recall the traversal map $\fra_\Gamma \colon \mcAb_1 \to \mcAb_\Gamma$ of \eqref{eqn:fra-tree}.

\begin{defn}
\label{def:tree-link}
    For a treed link diagram $L_\Gamma$, put
    \[
        [L_\Gamma] := \fra_\Gamma^* (\Lambda_E [L]) ,
    \]
    the $\mcAb_1$-module obtained from the $\mcAb_\Gamma$-module $\Lambda_E [L]$ by restriction along $\fra_\Gamma$.
\end{defn}

We extend \Cref{def:S-T} to treed link diagrams as follows.

\begin{defn}
\label{def:S-L-Gamma}
    For a treed link diagram $L_\Gamma$, let $\mcS(L_\Gamma) \subset \uEnd_{R_1}([L_\Gamma])$ be the graded-commutative sub-dga generated by $\mcS(L)$ and the operators $\xi_e$ for $e \in E$. For operators $\varphi$, $\psi$ on $[L_\Gamma]$, we again say that $\varphi$ and $\psi$ are $\mcS$-homotopic, written $\varphi \htpyS \psi$, if $\varphi - \psi = [d, W]$ for some $W \in \mcS(L_\Gamma)$.
\end{defn}

Here $\mcS(L)$ and $\xi_e$ act on the underlying complex $\Lambda_E [L]$ of $[L_\Gamma]$ as above. $\mcS(L_\Gamma)$ is indeed strictly graded-commutative, since $\mcS(L)$ super-commutes with every $\xi_e$ by the Koszul rule and the operators $\xi_e$ anticommute with one another and square to zero, and closed under $[d, -]$, since $[d, \xi_e] = x_v - x_w$ lies in $\mcS(L)$. Moreover, the $\mcAb_\Gamma$-action on $\Lambda_E [L]$ takes values in $\mcS(L_\Gamma)$ by \Cref{prop:tangle-module}, and hence so does the $\mcAb_1$-action on $[L_\Gamma]$.

If $K$ is a knot, its only tree is a single vertex, so $[K_\Gamma] = \Lambda_E [K] = [K]$. The following proposition shows that even for any treed link $L_\Gamma$, the $\mcAb_1$-module $[L_\Gamma]$ behaves like $[K]$ (compare \Cref{prop:knot-operators}).

\begin{prop}
\label{prop:xi-sum}
    The $\mcAb_1$-module $[L_\Gamma]$ is $\xi$-trivial. On it, $x \in R_1$ acts as $x_{r(\Gamma)} \in R_V$, the generator $\mcU_k$ acts as $u_k + U_k(\gamma(\Gamma))$ (in particular, $\mcU_1$ acts by $0$), and $d(\mcU_k)$ acts by $0$ for every $k$.
\end{prop}

\begin{proof}
    The generator $\xi$ acts as $\fra_\Gamma(\xi) = \xi(\gamma(\Gamma))$, and by \eqref{eqn:xi-traversal},
    \[
        \xi(\gamma(\Gamma)) = \sum_K \xi_K ,
    \]
    the sum running over the components $K$ of $L$. It acts by $0$ on $[L]$, as in \cite[Proposition 3.6]{Sano:26}, and hence by $0$ on $\Lambda_E [L]$. Thus $[L_\Gamma]$ is $\xi$-trivial. The variable $x$ acts as $\fri_\Gamma(x) = x_{r(\Gamma)}$, and $\mcU_k$ acts as $\fra_\Gamma(\mcU_k) = u_k + U_k(\gamma(\Gamma))$ by \eqref{eqn:fra-tree}. In particular, $\mcU_1$ acts as $u_1 + U_1(\gamma(\Gamma)) = 0$, since $u_1 = 0$ by \eqref{eqn:xi-u-for-tangle}, and $U_1(\gamma(\Gamma)) = 0$ since $h_{-1} = 0$. Finally, the claim on $d(\mcU_k)$ follows from the $\xi$-triviality, since $d(\mcU_k) = k\, x^{k - 1} \xi$ by \eqref{eqn:Abar-V}.
\end{proof}

\begin{ex}
\label{ex:hopf-tree}
    Let $L$ be the Hopf link diagram with components $K_1, K_2$, oriented as in the figure, crossings $c_1, c_2$ and basepoints $P_1, P_2$. Let $\Gamma_e$ be the ordered tree on $L$ with the single edge $e = vw$, where $v = v_{K_1}$ and $w = v_{K_2}$. We draw its edge $e$ as a dashed arc joining the basepoints:
    
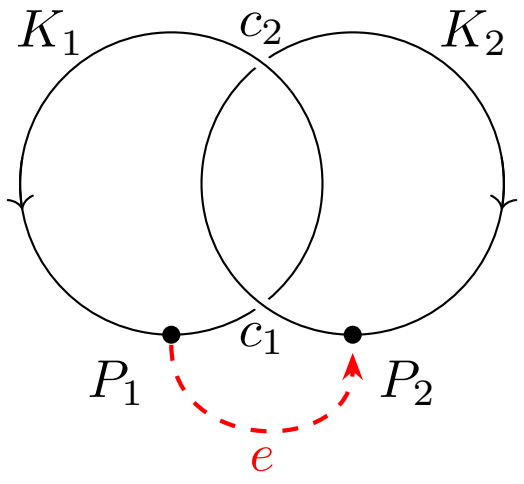
\[
        \begin{tikzpicture}[basept/.style={circle, fill, inner sep=1.2pt}]
    \draw (1.2, 0) circle (1);
    \draw (0, 0) circle (1);
    \draw[->] ([shift={(170:1)}] 0, 0) arc (170:190:1);
    \draw[->] ([shift={(10:1)}] 1.2, 0) arc (10:-10:1);
    \draw[preaction={draw, white, line width=3pt}] ([shift={(38:1)}] 0, 0) arc (38:68:1);
    \draw[preaction={draw, white, line width=3pt}] ([shift={(218:1)}] 1.2, 0) arc (218:248:1);
    \node[above] at (0.6, 0.8) {$c_2$};
    \node[below] at (0.6, -0.8) {$c_1$};
    \node[basept, label=below left:{$P_1$}] (p1) at (0, -1) {};
    \node[basept, label=below right:{$P_2$}] (p2) at (1.2, -1) {};
    \draw[red, dashed, line width = 0.8pt, -{Stealth[length = 1.8mm]}, shorten > = 1.5pt]
        (p1) .. controls (0, -1.8) and (1.2, -1.8) .. node[below] {$e$} (p2);
    \node at (-0.8, 1) {$K_1$};
    \node at (2, 1) {$K_2$};
\end{tikzpicture}
    \]
    Its traversal $\gamma(\Gamma_e)$ is exactly $\delta_e$ of \eqref{eqn:delta-e}, where the points $v$ and $w$ carry $x_1 := x_{K_1}$ and $x_2 := x_{K_2}$.
    By \Cref{lem:single-edge}, $\xi(\gamma(\Gamma_e)) = \xi(\delta_e)$ acts as $\xi_{K_1} + \xi_{K_2}$, which is $0$ by \Cref{prop:xi-sum}, and $U_k(\gamma(\Gamma_e)) = U_k(\delta_e)$ acts as
    \[
        k\, h_{k - 2}(x_1, x_2)\, \xi_e \xi_{K_2} + h_{k - 2}(x_1, x_2, x_2)\, \xi_{K_1} \xi_{K_2}
        = k\, h_{k - 2}(x_1, x_2)\, \xi_e \xi_{K_2} ,
    \]
    since $\xi_{K_1} \xi_{K_2} = - \xi_{K_2}^2 = 0$. By \eqref{eqn:tree-d}, $\Lambda_{\{e\}} [L] = [L] \oplus \xi_e [L]$ with $d(\xi_e c) = (x_1 - x_2)\, c - \xi_e\, d c$, and $\mcU_k = u_k + k\, h_{k - 2}(x_1, x_2)\, \xi_e \xi_{K_2}$, where $u_k$ is the operator \eqref{eqn:xi-u-for-tangle} of $[L]$.
\end{ex}

\begin{defn}
\label{def:tree-kappa}
    For a treed link diagram $L_\Gamma$, put
    \[
        \kos[L_\Gamma] := \kos([L_\Gamma]) ,
    \]
    that is, the strict $\kos$-extension of the $\mcAb_1$-module $[L_\Gamma]$ over $\kd{\mcAb_1}$.
\end{defn}

As in \Cref{subsec:knots}, we write $y$ and $z_k$ for the duals of $\xi$ and $\mcU_k$, and put $\Lambda_\bfz := \Wedge_R(\bfz)$. Then $\kd{\mcAb_1} = R[x, y] \otimes \Lambda_\bfz$ with zero curvature. 

\begin{prop}
\label{prop:tree-xi-trivial}
    $\kos[L_\Gamma]$ is $\xi$-trivial with the underlying $\kd{\mcAb_1}$-module $[L_\Gamma] \otimes R[y] \otimes \Lambda_\bfz$ and the differential
    \[
        D = d + \sum_k F_k z_k ,
        \qquad
        F_k = \mcU_k + k\, x_0^{k - 1} \del{y} ,
    \]
    where $x_0 := x_{r(\Gamma)}$. If $L$ is a knot, then $\kos[L_\Gamma] = \kos[L]$ and $\mcU_k = u_k$.
\end{prop}

\begin{proof}
    This follows from \Cref{prop:xi-sum}, as \Cref{cor:knot-complex} follows from \Cref{prop:knot-operators}. If $L$ is a knot, then $\Gamma$ is a single vertex and $\fra_\Gamma$ is the identity.
\end{proof}

We write $y[L_\Gamma] := \kos[L_\Gamma] / (\bfz)$, the $y$-ification associated to the $\mcAb_1$-module $[L_\Gamma]$.

\begin{cor}
\label{cor:tree-y-complex}
    $y[L_\Gamma]$ is $[L_\Gamma] \otimes R[y]$ with the differential $d$, and the $F_k$ are commuting chain maps on it. Its part of $y$-degree $0$ is the subcomplex $[L_\Gamma]$, which is preserved by every $F_k$, and $F_k$ acts on it as $\mcU_k$.
\end{cor}

\begin{proof}
    This follows from \Cref{prop:tree-xi-trivial}, as \Cref{cor:knot-y-complex} follows from \Cref{cor:knot-complex}. The operators $F_k$ are commuting chain maps since $D^2 = 0$, as $\kd{\mcAb_1}$ has zero curvature.
\end{proof}

\subsection{Reidemeister and basepoint moves}
\label{subsec:tree-invariance}

Next, we show that $\kos[L_\Gamma]$ is invariant under Reidemeister moves and basepoint moves, and that the induced chain maps of the $y$-ifications $y[L_\Gamma]$ commute with $F_k$ up to homotopy, in analogy with the results of \Cref{subsec:invariance,subsec:knots}.

\subsubsection{Reidemeister moves}

The invariance under Reidemeister moves is established for the $\kos$-extensions (\Cref{prop:tangle-invariance}), and we carry the homotopy equivalences to $\kos[L_\Gamma]$ along the bottom row of the diagram
\begin{equation}
\label{eqn:tree-reidemeister-diagram}
\begin{tikzcd}
    \Kob_{\mcAb_V} \arrow[r, "\mcAb_\Gamma \otimes_{\mcAb_V} -"] \arrow[d, "\kos"'] & \Kob_{\mcAb_\Gamma} \arrow[r, "\fra_\Gamma^*"] \arrow[d, "\kos"] & \Kob_{\mcAb_1} \arrow[d, "\kos"] \\
    \mathrm{h}(\kKob^{\str}_{\kd{\mcAb_V}}) \arrow[r, dashed, "\mcT_E"] & \mathrm{h}(\kKob^{\str}_{\kd{\mcAb_\Gamma}}) \arrow[r, "\Ind_{\fra_\Gamma}"] & \mathrm{h}(\kKob^{\str}_{\kd{\mcAb_1}})
\end{tikzcd}
\end{equation}
whose top row sends $[L]$ to $\Lambda_E [L]$ and then to $[L_\Gamma]$. By \Cref{def:Abar-tree}, $\mcAb_\Gamma$ and $\mcAb_1$ satisfy the strong degree condition \eqref{cond:degrees}, so \Cref{thm:induction} applies to the traversal map $\fra_\Gamma$, and the right square is that of its part~(3). We construct the dashed functor $\mcT_E$ so that the left square commutes. Let us observe how the objects should correspond. 

Write $y_e$ for the dual of $\xi_e$, and put $\bfy_E := (y_e)_{e \in E}$. The Koszul dual of the dga $\Lambda_E$ of \eqref{eqn:Lambda-E} is
\[
    \kd{\Lambda_E} = R_V[\bfy_E],
    \qquad
    Z = \sum_{e = vw} (x_v - x_w)\, y_e ,
\]
with $d^!_E = 0$ by \eqref{eqn:dual-d}. Because $\mcAb_\Gamma = \Lambda_E \otimes_{R_V} \mcAb_V$ as dgas, the Koszul dual of $\mcAb_\Gamma$ factors as $\kd{\mcAb_\Gamma} = \kd{\mcAb_V} \otimes_{R_V} \kd{\Lambda_E}$, as in the proof of \Cref{lem:composed-dual}, with differential $d^!_\otimes = d^! \otimes \id$ and curvature $Z = 1 \otimes Z$. An object $C$ of the upper left of \eqref{eqn:tree-reidemeister-diagram} is sent to $\mcAb_\Gamma \otimes_{\mcAb_V} C = \Lambda_E \otimes_{R_V} C$ on the right, and then below to its strict $\kos$-extension $(C_E, D_E)$, where
\[
    C_E := (\mcAb_\Gamma \otimes_{\mcAb_V} C) \otimes_{R_V} \kd{\mcAb_\Gamma},
    \qquad
    D_E := (d_E + d) \otimes 1 + 1 \otimes d^! + \tau_{\mcAb_\Gamma} .
\]
Here, as in \Cref{prop:strict-dual}, $d$ is the differential of $C$, $d^!$ is that of $\kd{\mcAb_\Gamma}$, and $\tau_{\mcAb_\Gamma}$ is the canonical twisting cochain of $\mcAb_\Gamma$. Since $\kd{\mcAb_\Gamma} = \kd{\mcAb_V} \otimes_{R_V} \kd{\Lambda_E}$ and $\tau_{\mcAb_\Gamma} = \tau_{\mcAb_V} + \sum_e \xi_e \otimes y_e$, we have
\[
    C_E = \Lambda_E \otimes_{R_V} C \kd{\mcAb_V} \otimes_{R_V} \kd{\Lambda_E},
    \qquad
    D_E = d_E + D + \sum_e \xi_e y_e ,
\]
where $D = d \otimes 1 + 1 \otimes d^! + \tau_{\mcAb_V}$ is the differential of $\kos(C)$. Thus $\mcT_E$ should send $\kos(C) \mapsto (C_E, D_E)$.

Next, we extend this to morphisms. For objects $C, C'$ of $\Kob_{\mcAb_V}$ and a $\kd{\mcAb_V}$-linear operator $\Phi\colon \kos(C) \to \kos(C')$, put
\[
    \Phi_E \colon C_E \longrightarrow C'_E,
    \qquad
    \Phi_E(\lambda \otimes c \otimes \zeta) := (-1)^{|\Phi| |\lambda|}\, \lambda \otimes \Phi(c) \otimes \zeta ,
\]
for $\lambda \in \Lambda_E$, $c \in C \kd{\mcAb_V}$ and $\zeta \in \kd{\Lambda_E}$. This is well defined on the tensor product over $R_V$, since $\Phi$ is $\kd{\mcAb_V}$-linear and hence commutes with $R_V$.

\begin{lem}
\label{lem:tree-extension}
    The assignments $\kos(C) \mapsto (C_E, D_E)$ and $\Phi \mapsto \Phi_E$ define a faithful functor 
    \[
        \mcT_E \colon \kKob^{\str}_{\kd{\mcAb_V}} \to \kKob^{\str}_{\kd{\mcAb_\Gamma}}
    \]
    and $[D_E, \Phi_E] = [D, \Phi]_E$ for every $\kd{\mcAb_V}$-linear operator $\Phi\colon \kos(C) \to \kos(C')$. Moreover, the following diagram commutes:
    \[
    \begin{tikzcd}
        \Kob_{\mcAb_V} \arrow[r, "\mcAb_\Gamma \otimes_{\mcAb_V} -"] \arrow[d, "\kos"'] & \Kob_{\mcAb_\Gamma} \arrow[d, "\kos"] \\
        \kKob^{\str}_{\kd{\mcAb_V}} \arrow[r, "\mcT_E"] & \kKob^{\str}_{\kd{\mcAb_\Gamma}}
    \end{tikzcd}
    \]
    Hence $\mcT_E$ descends to the homotopy categories, and the left square of \eqref{eqn:tree-reidemeister-diagram} commutes.
\end{lem}

\begin{proof}
    The square commutes on objects by the construction of $(C_E, D_E)$. The other claims follow directly from the Koszul rule \eqref{eqn:koszul-rule}, by which $\Phi_E$ super-commutes with $d_E$ and with every $\xi_e y_e$, so that $[D_E, \Phi_E] = [D, \Phi]_E$.
    %
\end{proof}

By \Cref{lem:tree-extension}, the diagram \eqref{eqn:tree-reidemeister-diagram} commutes. In its bottom row, $\kos[L]$ is sent to $\kos(\Lambda_E [L])$ and then to $\kos[L_\Gamma]$.

\begin{prop}
\label{prop:tree-reidemeister}
    Let $L, L' \in \Diag_*(\emptyset)$ be related by a Reidemeister move performed inside a disk that contains no basepoint, as in \Cref{subsubsec:reidemeister}. Let $\Gamma$ be a tree on both, such that corresponding components of $L$ and $L'$ map to the same vertex of $\Gamma$. Then $\kos[L_\Gamma]$ and $\kos[L'_\Gamma]$ are homotopy equivalent in $\kKob_{\kd{\mcAb_1}}$ by an equivalence $\Phi$ whose constant term coincides with the map induced by the homotopy equivalence $f\colon [L] \to [L']$ of the move given in \cite{Bar:05}.
\end{prop}

\begin{proof}
    \Cref{prop:tangle-invariance} gives a homotopy equivalence $\Psi\colon \kos[L] \to \kos[L']$ in $\kKob_{\kd{\mcAb_V}}$ with constant term $f$. Its image $\Phi := \Ind_{\fra_\Gamma} \Psi_E$ under the bottom row of \eqref{eqn:tree-reidemeister-diagram} is a homotopy equivalence between $\kos[L_\Gamma]$ and $\kos[L'_\Gamma]$. For the constant term, $\Ind_{\fra_\Gamma}$ preserves constant terms by \Cref{thm:induction}~(1), so the constant term of $\Phi$ is that of $\Psi_E$, which is $1 \otimes f$.
\end{proof}

\subsubsection{Basepoint moves}

Moving the basepoint of the root changes the action of $x$, so we use the category $\kKob_{\kd{\mcAb_1}, \Lambda_\bfz}$ of relaxed morphisms, for the curved subalgebra $\Lambda_\bfz$ of $\kd{\mcAb_1}$ over $R$ (compare \Cref{lem:tangle-curved-subalgebra} with $n = 0$, $l = 1$).

Let $L_\Gamma = (L, \Gamma)$ be a treed link diagram. Fix a component $K$ of $L$, and let $P$ be its basepoint. Let $L'$ be the same diagram with the basepoint $P$ replaced by another regular point $P'$ on $K$, and put $L'_\Gamma := (L', \Gamma)$. We first give an explicit isomorphism $\rho$ between the two dg-modules $\Lambda_E [L]$ and $\Lambda_E [L']$. 

\begin{figure}[t]
    \centering
    \begin{tikzpicture}[
    every node/.style = {inner sep = 1pt},
    strand/.style = {line width = 1.2pt},
    tip/.style = {line width = 1.2pt, -{Stealth[length = 2.2mm]}},
    basept/.style = {circle, fill, inner sep = 1.6pt},
    edge/.style = {red, dashed, line width = 0.8pt, -{Stealth[length = 1.8mm]}, shorten < = 2pt, shorten > = 2pt},
]
\begin{scope}[shift = {(0, 4.4)}]
    \draw[strand] (240:3) arc[start angle = 240, end angle = 300, radius = 3];
    \coordinate (c) at (270:3);
    \node[right = 3pt] at (300:3) {$C$};
\end{scope}
\node[basept] at (c) {};

\begin{scope}[shift = {(0, -4)}]
    \draw[strand] (120:4) arc[start angle = 120, end angle = 60, radius = 4];
    \draw[tip] (103:4) arc[start angle = 103, end angle = 88.4, radius = 4];
    \coordinate (p) at (103:4);
    \coordinate (q) at (77:4);
    \node[below = 3pt] at (90:4) {$\xi_\alpha$};
    \node[right = 3pt] at (60:4) {$K$};
\end{scope}
\node[basept] at (p) {};
\node[basept] at (q) {};
\node[below = 3pt] at (p) {$P$};
\node[below = 3pt] at (q) {$P'$};

\draw[edge] (p) -- node[pos = 0.4, left = 3pt] {$\xi_e$} (c);
\draw[edge] (q) -- node[pos = 0.4, right = 3pt] {$\xi'_e$} (c);
\end{tikzpicture}
    \caption{An edge $v_K \xrightarrow{e} v_C$ acting as $\xi_e$ and $\xi'_e$. The steps $\xi_e$ and $\xi'_e$ start at $P$ and $P'$. Adding $\xi_\alpha$ to $\xi'_e$ makes it start at $P$, as $\xi_e$ does.}
    \label{fig:xi-rho}
\end{figure}
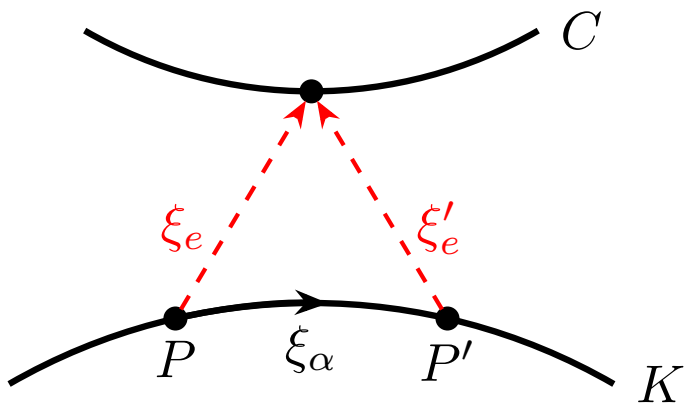

As in \Cref{subsubsec:basepoints}, let $\alpha$ be the path along $K$ from $P$ to $P'$, and $\beta$ the one from $P'$ back to $P$. Then $\gamma_K = \alpha * \beta$ is the loop of $K$ based at $P$, and $\gamma'_K := \beta * \alpha$ the one based at $P'$. Write $x_K, \xi_K, \xi_e, u_k, F_k, \mcU_k$ for the operators based at $P$, and $x'_K, \xi'_K, \xi'_e, u'_k, F'_k, \mcU'_k$ for those based at $P'$. For each edge $e$, define the operator $\xi^\rho_e$ on $\Lambda_E [L']$ by
\[
    \xi^\rho_e :=
    \begin{cases}
        \xi'_e + \xi_\alpha & \text{if $e$ starts at $K$}, \\
        \xi'_e - \xi_\alpha & \text{if $e$ ends at $K$}, \\
        \xi'_e & \text{otherwise}.
    \end{cases}
\]
Here, $\xi'_e$ acts on the first factor by left multiplication, and $\xi_\alpha$ on the second factor by the Koszul rule \eqref{eqn:koszul-rule}. Note that $\xi^\rho_e$ is not an element of $\Lambda_E$. See \Cref{fig:xi-rho} for a visual interpretation of $\xi^\rho_e$.

\begin{lem}
\label{lem:tree-xi-rho}
    For every edge $e$ of $\Gamma$, the operators $[d, \xi_e]$ on $\Lambda_E [L]$ and $[d, \xi^\rho_e]$ on $\Lambda_E [L']$ act identically on their common underlying $R$-module.
\end{lem}

\begin{proof}
    Let $e = vw$, and suppose $v = v_K$. By \eqref{eqn:tree-d}, $[d, \xi_e]$ acts on $\Lambda_E [L]$ as $x_P - x_w$. On $\Lambda_E [L']$, by \eqref{eqn:tree-d} and \eqref{eqn:d-eta},
    \[
        [d, \xi^\rho_e] = [d, \xi'_e] + [d, \xi_\alpha] = (x_{P'} - x_w) + (x_P - x_{P'}) = x_P - x_w .
    \]
    The other cases are similar.
\end{proof}

Since the operators $\xi^\rho_e$ are odd elements of $\mcS(L'_\Gamma)$, they anticommute with one another and square to zero. So we can define an $R$-linear map $\rho\colon \Lambda_E [L] \to \Lambda_E [L']$ by
\begin{equation}
\label{eqn:tree-rho}
    \rho(\xi_{e_1} \cdots \xi_{e_m} \otimes c) := \xi^\rho_{e_1} \cdots \xi^\rho_{e_m} (1 \otimes c) .
\end{equation}
By definition, $\rho\, \xi_e = \xi^\rho_e\, \rho$ for every edge $e$.

\begin{lem}
\label{lem:tree-rho}
    The map $\rho$ is an isomorphism of chain complexes over $R$. Moreover, $\rho$ commutes with $x_p$ and $\chi_c$ for any regular point $p$ on $L$ and crossing $c$ of $L$, and $\rho\, \xi_e\, \rho^{-1} = \xi^\rho_e$ for every edge $e$.
\end{lem}

\begin{proof}
    The operators $x_p$ and $\chi_c$ belong to both $\mcS(L_\Gamma)$ and $\mcS(L'_\Gamma)$, and $\xi_e$ to $\mcS(L_\Gamma)$ and $\xi^\rho_e$ to $\mcS(L'_\Gamma)$, so $x_p$ and $\chi_c$ commute with $\rho$ by \eqref{eqn:tree-rho}. Hence $\rho$ is a chain map by \Cref{lem:tree-xi-rho} and the graded Leibniz rule. Since $\xi_\alpha^2 = 0$, the difference $\rho(\xi_{e_1} \cdots \xi_{e_m} \otimes c) - \xi_{e_1} \cdots \xi_{e_m} \otimes c$ has fewer factors $\xi_e$. So $\rho$ is unitriangular with respect to the number of factors $\xi_e$, hence invertible, and $\rho\, \xi_e = \xi^\rho_e\, \rho$ gives $\rho\, \xi_e\, \rho^{-1} = \xi^\rho_e$.
\end{proof}

Let $\gamma(\Gamma)$ and $\gamma'(\Gamma)$ be the traversals of $L_\Gamma$ and $L'_\Gamma$, and let $\gamma^\rho(\Gamma)$ be the path in the dga $\mcS(L'_\Gamma)$ obtained from $\gamma(\Gamma)$ by replacing the steps $\pm \xi_e$ with $\pm \xi^\rho_e = \pm \rho\, \xi_e\, \rho^{-1}$.

\begin{lem}
\label{lem:tree-basepoint-traversal}
    For every $k$, we have
    \[
        U_k(\gamma^\rho(\Gamma)) - U_k(\gamma'(\Gamma)) \htpyS - k\, h_{k - 2}(P, P')\, \xi_\alpha \xi_\beta
    \]
    as operators on $\Lambda_E [L']$.
\end{lem}

\begin{proof}
    We divide the proof into three cases, according to the position of $v_K$ in $\Gamma$. Note that $\xi_\alpha \xi_\beta = \xi_\alpha (\xi_\alpha + \xi_\beta) = \xi_\alpha \xi_K$, which we use in Cases 1 and 2.

    \begin{claim}[Case 1]
        $\Gamma = \{*\}$.
    \end{claim}

    Both sides vanish, since a path of length $1$ has $U_k = 0$ and $\xi_K$ acts by $0$ by \Cref{prop:xi-sum}.

    \begin{claim}[Case 2]
        $\Gamma \neq \{*\}$, and $v_K$ is not the root.
    \end{claim}

    Let $v_C \xrightarrow{e_0} v_K$ be the edge from the parent $v_C$ of $v_K$, with $P_0$ the basepoint of $C$, and $v_K \xrightarrow{e_i} v_{C_i}$ $(i = 1, \ldots, m)$ the edges to its children, in their order:
    
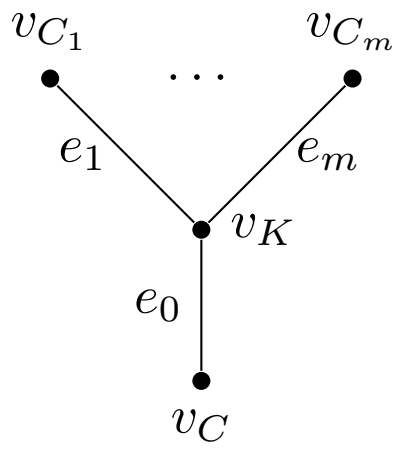
\[
        \begin{tikzpicture}[vertex/.style={circle, fill, inner sep=1.2pt}]
            \node[vertex, label=below:{$v_C$}] (c) at (0, 0) {};
            \node[vertex, label=right:{$v_K$}] (k) at (0, 1) {};
            \node[vertex, label=above:{$v_{C_1}$}] (c1) at (-1, 2) {};
            \node[vertex, label=above:{$v_{C_m}$}] (cm) at (1, 2) {};
            \node at (0, 2) {$\cdots$};
            \draw (c) -- node[left] {$e_0$} (k);
            \draw (k) -- node[left] {$e_1$} (c1);
            \draw (k) -- node[right] {$e_m$} (cm);
        \end{tikzpicture}
    \]
    Around $v_K$, the path $\gamma^\rho(\Gamma)$ runs as
    \[
        \begin{tikzcd}[column sep=2em]
            P_0 \arrow[r, "\xi^\rho_{e_0}"] & P \arrow[loop above, "\xi_K"] \arrow[r, "\xi^\rho_{e_1}"] & \cdots \arrow[r, "-\xi^\rho_{e_m}"] & P \arrow[r, "-\xi^\rho_{e_0}"] & P_0 ,
        \end{tikzcd}
    \]
    where $\cdots$ consists of the excursions into the subtrees of the children. Let $\gamma^\rho_{(1)}$ be the finer path obtained by splitting each step $\pm \xi^\rho_e$ with $e = e_0, e_1, \ldots, e_m$ into two steps through $P'$, according to the definition of $\xi^\rho_e$. Around $v_K$, it runs as
    \[
        \begin{tikzcd}[column sep=1.6em]
            P_0 \, (\arrow[r, "\xi'_{e_0}"] & P' \arrow[r, "-\xi_\alpha"] & )\, P \, ( \arrow[loop above, "\xi_K"] \arrow[r, "\xi_\alpha"] & P' \arrow[r, "\xi'_{e_1}"] & )\, \cdots \, ( \arrow[r, "-\xi'_{e_m}"] & P' \arrow[r, "-\xi_\alpha"] & )\, P \, ( \arrow[r, "\xi_\alpha"] & P' \arrow[r, "-\xi'_{e_0}"] & )\, P_0.
        \end{tikzcd}
    \]
    Consider the decomposition $\wt{\gamma} = (\wt{\gamma}_0, \ldots, \wt{\gamma}_{N - 1})$ of $\gamma^\rho_{(1)}$ into the two-step pieces and the remaining single steps, so that its coarse path is exactly $\gamma^\rho(\Gamma)$. Then by \eqref{eqn:decompose-iterated},
    \[
        U_k(\gamma^\rho_{(1)}) \htpyS \sum_s U_k(\wt{\gamma}_s) + U_k(\gamma^\rho(\Gamma)) .
    \]
    The first term vanishes, because a piece of length $1$ has $U_k = 0$, and the two pieces of each edge cancel, for instance 
    \[
        h_{k - 2}(P_0, P', P)\, \xi'_{e_0} (-\xi_\alpha) + h_{k - 2}(P, P', P_0)\, \xi_\alpha (-\xi'_{e_0}) = 0
    \]
    for $e_0$. Next, let $\gamma^\rho_{(2)}$ be the path obtained from $\gamma^\rho_{(1)}$ by removing the backtrackings
    \[
        \begin{tikzcd}
            P' \arrow[r, "-\xi_\alpha"] & P \arrow[r, "\xi_\alpha"] & P'
        \end{tikzcd}
    \]
    between two excursions and before the last step $-\xi'_{e_0}$. Then $U_k(\gamma^\rho_{(2)}) = U_k(\gamma^\rho_{(1)})$ by \Cref{lem:path-insertion}, and around $v_K$, $\gamma^\rho_{(2)}$ runs as
    \[
        \begin{tikzcd}[column sep=1.6em, execute at end picture={
            \draw[decorate, decoration={brace, mirror, amplitude=4pt}]
                ([yshift=-3pt]\tikzcdmatrixname-1-2.south west) -- node[below=4pt] {$\delta$} ([yshift=-3pt]\tikzcdmatrixname-1-4.south east);
        }]
            P_0 \arrow[r, "\xi'_{e_0}"] & P' \arrow[r, "-\xi_\alpha"] & P \arrow[loop above, "\xi_K"] \arrow[r, "\xi_\alpha"] & P' \arrow[r, "\xi'_{e_1}"] & \cdots \arrow[r, "-\xi'_{e_m}"] & P' \arrow[r, "-\xi'_{e_0}"] & P_0 .
        \end{tikzcd}
    \]
    This is the traversal $\gamma'(\Gamma)$ of $L'_\Gamma$, except that the loop step $\xi'_K$ at $P'$ is replaced by the closed path $\delta$ marked by the brace. So by \Cref{prop:decompose-iterated}, we have
    \[
        U_k(\gamma^\rho(\Gamma)) \htpyS U_k(\gamma'(\Gamma)) + U_k(\delta) ,
    \]
    where
    \[
        U_k(\delta) = - \big( h_{k - 2}(P', P, P) + h_{k - 2}(P', P, P') \big)\, \xi_\alpha \xi_K = - k\, h_{k - 2}(P, P')\, \xi_\alpha \xi_\beta
    \]
    by \Cref{lem:h-rotation} and $\xi_\alpha \xi_K = \xi_\alpha \xi_\beta$. Thus the lemma holds in this case.

    \begin{claim}[Case 3]
        $\Gamma \neq \{*\}$, and $v_K$ is the root.
    \end{claim}

    The argument of Case 2 applies without the steps $\pm \xi^\rho_{e_0}$ at the start and the end of the path. By the same argument, the final path $\gamma^\rho_{(2)}$ starts at $P$ with the loop step $\xi_K$, and ends with the step $-\xi_\alpha$ into $P$. Let $\sigma_2$ be the final subpath of length $1$, and $\sigma_1$ the preceding path, so that $\gamma^\rho_{(2)} = \sigma_1 * \sigma_2$:
    \[
        \begin{tikzcd}[column sep=1.6em, execute at end picture={
            \draw[decorate, decoration={brace, mirror, amplitude=4pt}]
                ([yshift=-3pt]\tikzcdmatrixname-1-1.south) -- node[below=4pt] {$\sigma_1$} ([yshift=-3pt]\tikzcdmatrixname-1-4.south);
            \draw[decorate, decoration={brace, mirror, amplitude=4pt}]
                ([yshift=-3pt]\tikzcdmatrixname-1-4.south) -- node[below=4pt] {$\sigma_2$} ([yshift=-3pt]\tikzcdmatrixname-1-5.south);
        }]
            P \arrow[loop above, "\xi_K"] \arrow[r, "\xi_\alpha"] & P' \arrow[r, "\xi'_{e_1}"] & \cdots \arrow[r, "-\xi'_{e_m}"] & P' \arrow[r, "-\xi_\alpha"] & P .
        \end{tikzcd}
    \]
    By \eqref{eqn:decompose} for both concatenations, as in the proof of \Cref{prop:basepoint-operators}, we have
    \[
        U_k(\sigma_1 * \sigma_2) - U_k(\sigma_2 * \sigma_1)
        \htpyS \big( h_{k - 2}(P, P', P) + h_{k - 2}(P', P, P') \big)\, \xi(\sigma_1) \xi(\sigma_2) .
    \]
    Here $\xi(\sigma_1) \xi(\sigma_2) = \xi(\sigma_1) \xi(\sigma_1 * \sigma_2)$ acts by $0$, since
    \[
        \xi(\sigma_1 * \sigma_2)
        = \xi(\gamma^\rho_{(2)})
        = \xi(\gamma^\rho_{(1)})
        = \xi(\gamma^\rho(\Gamma))
        = \rho\, \xi(\gamma(\Gamma))\, \rho^{-1}
    \]
    and $\xi(\gamma(\Gamma))$ acts by $0$ by \Cref{prop:xi-sum}. Thus $U_k(\sigma_1 * \sigma_2) \htpyS U_k(\sigma_2 * \sigma_1)$. Now $\sigma_2 * \sigma_1$ is the traversal $\gamma'(\Gamma)$ of $L'_\Gamma$ with the loop step $\xi'_K$ at $P'$ replaced by $\delta$. So we have 
    \[
        U_k(\gamma^\rho(\Gamma))
            \htpyS U_k(\gamma'(\Gamma)) + U_k(\delta) .
    \]
    With the value of $U_k(\delta)$ above, the lemma also holds in this case.
\end{proof}

\begin{lem}
\label{lem:tree-basepoint-operators}
    For every $k$, we have
    \[
        \rho\, \mcU_k\, \rho^{-1} \htpyS \mcU'_k
    \]
    as operators on $\Lambda_E [L']$.
\end{lem}

\begin{proof}
    By \Cref{prop:xi-sum}, $\mcU_k = u_k + U_k(\gamma(\Gamma))$ and $\mcU'_k = u'_k + U_k(\gamma'(\Gamma))$. We have $\rho\, U_k(\gamma(\Gamma))\, \rho^{-1} = U_k(\gamma^\rho(\Gamma))$, and $u_k$ commutes with $\rho$ by \Cref{lem:tree-rho}, so
    \[
        \rho\, \mcU_k\, \rho^{-1} - \mcU'_k = (u_k - u'_k) + \big( U_k(\gamma^\rho(\Gamma)) - U_k(\gamma'(\Gamma)) \big) .
    \]
    By \Cref{prop:basepoint-operators} and \Cref{lem:tree-basepoint-traversal}, respectively, we have
    \begin{align*}
        u_k - u'_k &\htpyS \phantom{-} k\, h_{k - 2}(P, P')\, \xi_\alpha \xi_\beta , \\
        U_k(\gamma^\rho(\Gamma)) - U_k(\gamma'(\Gamma)) &\htpyS - k\, h_{k - 2}(P, P')\, \xi_\alpha \xi_\beta ,
    \end{align*}
    where the first holds since $\mcS(L') \subset \mcS(L'_\Gamma)$. Hence $\rho\, \mcU_k\, \rho^{-1} \htpyS \mcU'_k$.
\end{proof}

\begin{prop}
\label{prop:tree-basepoint}
    The $\kos$-extensions $\kos[L_\Gamma]$ and $\kos[L'_\Gamma]$ are isomorphic in $\kKob_{\kd{\mcAb_1}, \Lambda_\bfz}$, by an isomorphism $\kos[L_\Gamma] \to \kos[L'_\Gamma]$ whose coefficient of $1$ is $\rho \otimes \id$.
\end{prop}

\begin{proof}
    By \Cref{lem:tree-basepoint-operators}, there is $W^\rho_k \in \mcS(L'_\Gamma)$ with $\rho\, \mcU_k\, \rho^{-1} - \mcU'_k = [d, W^\rho_k]$. To apply \Cref{lem:product-lift}, we compare $\rho F_k \rho^{-1}$ with $F'_k$. By \Cref{prop:xi-sum}, $x \in R_1$ acts on $\kos[L_\Gamma]$ as $x_0 := x_{r(\Gamma)} \in R_V$. The same holds for $\kos[L'_\Gamma]$. 
    
    If $v_K$ is not the root of $\Gamma$, then $x_0$ acts the same on both sides, and $\rho$ commutes with it by \Cref{lem:tree-rho}. So the derivative terms of $\rho F_k \rho^{-1}$ and $F'_k$ are both $k\, x_0^{k - 1} \del{y}$, and $\rho F_k \rho^{-1} - F'_k = \rho\, \mcU_k\, \rho^{-1} - \mcU'_k = [d, W^\rho_k]$. This is the required condition \eqref{eqn:product-lift} for the chain map $\varphi := \rho \otimes \id$, with $\mcW_k := 0$ and $\mcW'_k := W^\rho_k$, where $\mcS$ and $\mcS'$ are the subalgebras of $\uEnd_{R_1}(y[L_\Gamma])$ and $\uEnd_{R_1}(y[L'_\Gamma])$ generated by $\mcS(L_\Gamma)$, resp.\ $\mcS(L'_\Gamma)$, and the operator $\del{y}$. As in the proof of \Cref{thm:composition-iso}, they satisfy the other assumptions of the lemma. So the lemma gives the isomorphism $\prod_k (1 + W^\rho_k z_k)\, (\rho \otimes \id)$. 
    
    If $v_K$ is the root, then $x_0$ acts as $x_P$ on $\kos[L_\Gamma]$ and as $x_{P'}$ on $\kos[L'_\Gamma]$, and the derivative terms differ by $k\, (x_P^{k - 1} - x_{P'}^{k - 1})\, \del{y} = [d, k\, h_{k - 2}(P, P')\, \xi_\alpha \del{y}]$ as in the proof of \Cref{prop:basepoint-independence}. Since $k\, h_{k - 2}(P, P')\, \xi_\alpha \del{y}$ belongs to $\mcS'$, the same argument applies after adding it to $W^\rho_k$.
\end{proof}

\subsection{Morse moves}
\label{subsec:elementary}

A \emph{Morse move} $L \to L'$ between link diagrams corresponds to a critical point of a link cobordism, and we use the same terms, \emph{cup}, \emph{cap}, \emph{merge} and \emph{split}, for the moves. By \Cref{prop:movie-trees}~(iii), the cup and the split are leaf insertions, and the merge and the cap are leaf removals. We construct four maps, $\iota_e$ for a cup, $\epsilon_e$ for a cap, $\phi_e$ for a merge and $\psi_e$ for a split, in the form $[L_\Gamma] \to [L'_{\Gamma \cup e}]$ for a leaf insertion and $[L_{\Gamma \cup e}] \to [L'_\Gamma]$ for a leaf removal, and extend them to maps between the $\kos$-extensions. Here we allow chain maps of any bidegree: an operator $\Phi$ is a chain map if $[D, \Phi] = 0$ in the sense of \eqref{eqn:partial}. 

If $L$ has the tree $\Gamma \cup e$, we have
\[
    [L_{\Gamma \cup e}] = \Lambda_E [L] \, \oplus \, \xi_e \Lambda_E [L]
\]
as graded objects, where $\Lambda_E [L] = \Lambda_E \otimes_{R_V} [L]$ is defined as in \Cref{subsec:tree-links} for $V = V(\Gamma)$ and $E = E(\Gamma)$. The second summand is a copy of $\Lambda_E [L]$ with the bidegree shifted by $\deg_{tq}(\xi_e) = (-1, 2)$. We call the two summands the \emph{$\xi_e$-degree $0$ part} and the \emph{$\xi_e$-degree $1$ part}. Hereafter, we make this decomposition implicit, and write $\lambda \otimes c + \xi_e \lambda' \otimes c'$ for an arbitrary element of $[L_{\Gamma \cup e}]$, with $\lambda, \lambda' \in \Lambda_E$.

We also compare the constructed maps with those of \cite{Bar:05} on ordinary Khovanov complexes as follows. We denote these maps by $\iota$, $\epsilon$, $\phi$ and $\psi$ for a cup, a cap, a merge and a split, respectively. For a treed link diagram $L_\Gamma$, let $i_\Gamma\colon [L] \to [L_\Gamma]$ be the inclusion $c \mapsto 1 \otimes c$, which is a chain map by \eqref{eqn:tree-d}. Let $\xi^E := \prod_{e \in E} \xi_e \in \Lambda_E$, the product taken in a fixed order, which is an element of highest exterior degree, and let $p_\Gamma\colon [L_\Gamma] \to [L]$ be the projection sending $\xi^E \otimes c$ to $c$, and the other monomials in the generators $\xi_e$ to $0$. Note that $i_\Gamma$ preserves the bidegree, whereas $p_\Gamma$ has bidegree $(|E|, -2|E|)$, since $\xi^E$ has bidegree $|E| \cdot (-1, 2)$. For maps $f\colon [L] \to [L']$ and $\tilde{f}\colon [L_\Gamma] \to [L'_{\Gamma'}]$, we say that $\tilde{f}$ is \emph{compatible with $f$ along the inclusions} if the left square below commutes, and \emph{along the projections} if the right square commutes:
\[
    \begin{tikzcd}
        {[L_\Gamma]} \arrow[r, "\tilde{f}"] & {[L'_{\Gamma'}]} \\
        {[L]} \arrow[r, "f"] \arrow[u, "i_\Gamma"] & {[L']} \arrow[u, "i_{\Gamma'}"']
    \end{tikzcd}
    \qquad\qquad
    \begin{tikzcd}
        {[L_\Gamma]} \arrow[r, "\tilde{f}"] \arrow[d, "p_\Gamma"'] & {[L'_{\Gamma'}]} \arrow[d, "p_{\Gamma'}"] \\
        {[L]} \arrow[r, "f"] & {[L']}
    \end{tikzcd}
\]
Both notions are preserved by composition. We may also consider compatibility up to sign.

We show that $\iota_e, \phi_e$ are compatible with $\iota, \phi$ along the inclusions, and $\epsilon_e, \psi_e$ are compatible with $\epsilon, \psi$ along the projections up to sign. Thus the four maps are sorted as follows:
\begin{center}
    \renewcommand{\arraystretch}{1.2}
    \begin{tabular}{l|cc}
        & along the inclusions & along the projections \\
        \hline
        leaf insertion & cup $\iota_e$ & split $\psi_e$ \\
        leaf removal & merge $\phi_e$ & cap $\epsilon_e$
    \end{tabular}
\end{center}

\subsubsection{Cups and caps}
\label{subsubsec:cup-cap}

Let $L_\Gamma$ be a treed link diagram, $C$ a component of $L$, and $O$ a crossingless circle disjoint from $L$, with any basepoint. We write $L \sqcup O$ for the split union of $L$ and $O$. Give $L \sqcup O$ the tree $\Gamma \cup e$ with $v_C \xrightarrow{e} v_O$, obtained by inserting $v_O$ as the first child of $v_C$. Here $\iota\colon [L] \to [L \sqcup O]$ and $\epsilon\colon [L \sqcup O] \to [L]$ are the maps of the cup and the cap cobordisms on $O$, and we define
\begin{alignat*}{2}
    \iota_e &\colon [L_\Gamma] \longrightarrow [(L \sqcup O)_{\Gamma \cup e}],
    &\qquad
    \iota_e(\lambda \otimes c) &:= \lambda \otimes \iota(c) , \\
    \epsilon_e &\colon [(L \sqcup O)_{\Gamma \cup e}] \longrightarrow [L_\Gamma],
    &\qquad
    \epsilon_e(\lambda \otimes c + \xi_e \lambda' \otimes c') &:= \lambda' \otimes \epsilon(c')
\end{alignat*}
for $\lambda, \lambda' \in \Lambda_E$. Note that $\iota_e$ maps into the $\xi_e$-degree $0$ part, and $\epsilon_e$ acts only on the $\xi_e$-degree $1$ part.

\begin{prop}
\label{prop:tree-cup-cap-maps}
    The maps $\iota_e$ and $\epsilon_e$ are chain maps of bidegree $(0, -1)$ and $(1, -3)$, compatible with $\iota$ along the inclusions and with $\epsilon$ along the projections up to sign, respectively. Moreover, they commute with $x_{r(\Gamma)}$ and with every $\mcU_k$.
\end{prop}

\begin{proof}
    By \cite[Definition 6.2]{Bar:05}, with $\deg_q$ negated, both $\iota$ and $\epsilon$ have bidegree $(0, -1)$, so $\iota_e$ has the same bidegree $(0, -1)$ and $\epsilon_e$ has bidegree $(1, -3)$. The cup $\iota$ and the cap $\epsilon$ commute with $d$ and with the operators of $L$, being supported near $O$. The edges of $\Gamma$ do not meet $O$, so by \eqref{eqn:tree-d}, $\iota_e$ commutes with $d$. For $\epsilon_e$, \eqref{eqn:tree-d} gives
    \begin{align*}
        \epsilon_e\, d(\lambda \otimes c + \xi_e \lambda' \otimes c')
        &= \epsilon_e \big( d(\lambda \otimes c) + d(\xi_e)\, \lambda' \otimes c' - \xi_e\, d(\lambda' \otimes c') \big) \\
        &= - d(\lambda' \otimes \epsilon(c')) \\
        &= - d\, \epsilon_e(\lambda \otimes c + \xi_e \lambda' \otimes c') ,
    \end{align*}
    so $\epsilon_e$ anticommutes with $d$, giving $[d, \epsilon_e] = 0$ since $\epsilon_e$ is odd. The compatibility is obvious, since $\iota_e$ sends $1 \otimes c$ to $1 \otimes \iota(c)$, and $\epsilon_e$ sends $\xi^{E \cup \{e\}} \otimes c'$ to $\pm \xi^E \otimes \epsilon(c')$ and kills the $\xi_e$-degree $0$ part.

    The root and its basepoint are unchanged, so both maps commute with $x_{r(\Gamma)}$. For $\mcU_k$, observe that the circle $O$ has no crossings, so its loop operators $\xi_O$ and $U_k(\gamma_O)$ vanish, and the operators $u_k$ of $L$ and of $L \sqcup O$ agree. By \Cref{prop:xi-sum,prop:tree-contraction}, $\mcU_k$ acts on $[L_\Gamma]$ and on $[(L \sqcup O)_{\Gamma \cup e}]$ as
    \begin{align*}
        \fra_\Gamma(\mcU_k) &= u_k + U_k(\gamma(\Gamma)) \in \mcAb_\Gamma , \\
        \fra_{\Gamma \cup e}(\mcU_k) &= \fra_e(u_k + U_k(\gamma(\Gamma))) + d(W^e_k) \in \mcAb_{\Gamma \cup e} ,
    \end{align*}
    respectively. Regarding $\mcAb_\Gamma$ as a subalgebra of $\mcAb_{\Gamma \cup e}$ by the inclusion, their difference is
    \[
        U_k(\delta_e) + \big( \fra_e(U_k(\gamma(\Gamma))) - U_k(\gamma(\Gamma)) \big) + d(W^e_k) .
    \]
    Each term lies in the ideal $(\xi_O)$: the first by \Cref{lem:single-edge}, the second since $\fra_e$ replaces $\xi_C$ by $\xi_C + \xi_O$ and fixes the other generators in $U_k(\gamma(\Gamma))$, and the third since $W^e_k \in (\xi_O)$ and $d(\xi_O) = 0$. So the difference acts by $0$. Hence $\mcU_k$ acts on both sides as $u_k + U_k(\gamma(\Gamma))$, which involves neither $\xi_e$ nor $O$, and so commutes with $\iota_e$ and $\epsilon_e$.
\end{proof}

\subsubsection{Merges and splits}
\label{subsubsec:merge-split}

\begin{figure}[t]
    \centering
    \begin{tikzpicture}[
    every node/.style = {inner sep = 1pt},
    strand/.style = {line width = 1.2pt},
    tip/.style = {line width = 1.2pt, -{Stealth[length = 2.2mm]}},
    outside/.style = {densely dotted, line width = 0.8pt},
    basept/.style = {circle, fill, inner sep = 1.6pt},
]
\begin{scope}
    \draw[dashed] (0, 0) circle (1);
    \draw[outside] (135:1) to[out = 135, in = 90] (-1.6, 0) to[out = -90, in = -135] (-135:1);
    \draw[outside] (-45:1) to[out = -45, in = -90] (1.6, 0) to[out = 90, in = 45] (45:1);
    \draw[strand] (-135:1) to[out = 45, in = -90] (-0.4, 0) to[out = 90, in = -45] (135:1);
    \draw[strand] (45:1) to[out = -135, in = 90] (0.4, 0) to[out = -90, in = 135] (-45:1);
    \draw[tip] (-0.4, -0.12) -- (-0.4, 0.12);
    \draw[tip] (0.4, 0.12) -- (0.4, -0.12);
    \draw[red, dashed, line width = 0.8pt, -{Stealth[length = 1.8mm]}, shorten > = 1.5pt]
        (-135:1) to[out = 20, in = -160] node[pos = 0.5, above left = -1pt] {$e$} (45:1);
    \node[basept] at (-135:1) {};
    \node[basept] at (45:1) {};
    \node[below = 2pt] at (-135:1) {$P_1$};
    \node[above = 2pt] at (135:1) {$P_4$};
    \node[above = 2pt] at (45:1) {$P_3$};
    \node[below = 2pt] at (-45:1) {$P_2$};
    \node[left] at (-1.6, 0) {$\beta_1$};
    \node[right] at (1.6, 0) {$\beta_2$};
    \node at (-0.72, 0) {$K_1$};
    \node at (0.72, 0) {$K_2$};
    \node at (0, -1.5) {$L$};
\end{scope}

\draw[->] (2.3, 0.2) -- node[above] {$\phi$} (3.3, 0.2);
\draw[<-] (2.3, -0.2) -- node[below] {$\psi$} (3.3, -0.2);

\begin{scope}[xshift = 5.6cm]
    \draw[dashed] (0, 0) circle (1);
    \draw[outside] (135:1) to[out = 135, in = 90] (-1.6, 0) to[out = -90, in = -135] (-135:1);
    \draw[outside] (-45:1) to[out = -45, in = -90] (1.6, 0) to[out = 90, in = 45] (45:1);
    \draw[strand] (-135:1) to[out = 45, in = 180] (0, -0.4) to[out = 0, in = 135] (-45:1);
    \draw[strand] (45:1) to[out = -135, in = 0] (0, 0.4) to[out = 180, in = -45] (135:1);
    \draw[tip] (-0.12, -0.4) -- (0.12, -0.4);
    \draw[tip] (0.12, 0.4) -- (-0.12, 0.4);
    \node[basept] at (45:1) {};
    \node[below = 2pt] at (-135:1) {$P_1$};
    \node[above = 2pt] at (135:1) {$P_4$};
    \node[above = 2pt] at (45:1) {$P_3$};
    \node[below = 2pt] at (-45:1) {$P_2$};
    \node[left] at (-1.6, 0) {$\beta_1$};
    \node[right] at (1.6, 0) {$\beta_2$};
    \node at (0, 0) {$K'$};
    \node at (0, -1.5) {$L'$};
\end{scope}
\end{tikzpicture}
    \caption{The saddle between $L$ and $L'$ in the disk $D$, whose boundary is dashed. The dotted arcs stand for the paths $\beta_1$ and $\beta_2$ outside $D$, and the dots mark the basepoints, $P_1$ of $K_1$ and $P_3$ of $K_2$ and $K'$. The red dashed arrow indicates the edge $v_{K_1} \xrightarrow{e} v_{K_2}$ of the tree $\Gamma \cup e$ on $L$.}
    \label{fig:saddle}
\end{figure}
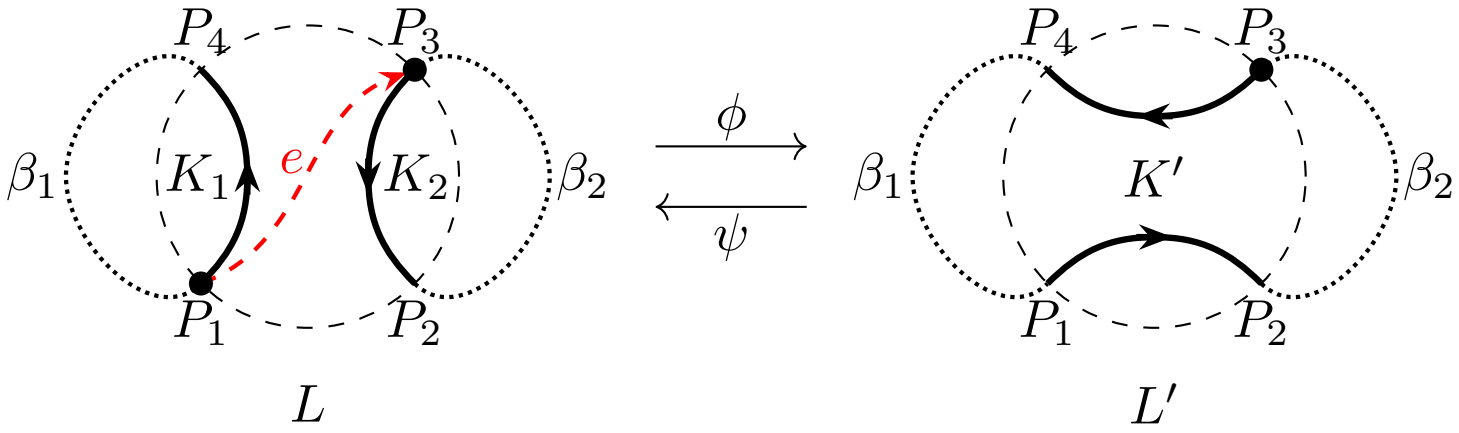

Let $L, L' \in \Diag_*(\emptyset)$ differ by a saddle inside a small disk $D$, in which $L$ consists of two arcs $P_1 \to P_4$ and $P_3 \to P_2$ on different components $K_1$ and $K_2$, and $L'$ of the two arcs $P_1 \to P_2$ and $P_3 \to P_4$, which lie on one component $K'$. See \Cref{fig:saddle}. Here $\phi\colon [L] \to [L']$ and $\psi\colon [L'] \to [L]$ are the cobordism maps corresponding to the merge and the split cobordisms, given at every vertex of the cube by the saddle cobordism in $D \times I$. (Note that at each vertex of the cube, the saddle may either merge two circles of the resolution into one or split one circle into two, for both $\phi$ and $\psi$.) Give $K_1$ the basepoint $P_1$, and $K_2$ the basepoint $P_3$. Let $\beta_1$ be the path of crossings along $K_1$ from $P_4$ to $P_1$, and $\beta_2$ the one along $K_2$ from $P_2$ to $P_3$. Give $K'$ the basepoint $P_3$, so that the loop of $K'$ is
\[
    P_3 \longrightarrow P_4 \xrightarrow{\ \beta_1\ } P_1 \longrightarrow P_2 \xrightarrow{\ \beta_2\ } P_3 ,
\]
where the unlabeled arrows are the arcs in $D$. Let
\[
    W'_k := V_k(\beta_1, \beta_2)
\]
be the operator on $[L']$ given by \eqref{eqn:V-alpha-beta}, so that
\begin{equation}
\label{eqn:u-k-saddle}
    U_k(\gamma_{K'}) = U_k(\beta_1) + U_k(\beta_2) + h_{k - 2}(P_3, P_1, P_3)\, \xi(\beta_1) \xi(\beta_2) + [d, W'_k]
\end{equation}
and $W'_1 = W'_2 = 0$. For the dot operators, write $x_1 := x_{P_1} = x_{P_4}$ and $x_2 := x_{P_2} = x_{P_3}$ on $[L]$, and $x' := x_{P_3} = x_{P_4}$ on $[L']$. For the loops $\gamma_{K_1}$, $\gamma_{K_2}$ of $L$ and $\gamma_{K'}$ of $L'$, write $\xi_{K_1} := \xi(\gamma_{K_1})$ and $\xi_{K_2} := \xi(\gamma_{K_2})$ on $[L]$, and $\xi_{K'} := \xi(\gamma_{K'})$ on $[L']$.

\begin{lem}
\label{lem:saddle-operators}
    Let $H_k := h_{k - 2}(x_1, x_1, x_1)\, \xi_{K_1} \xi_{K_2}$, an operator on $[L]$. Then
    \begin{alignat*}{3}
        &\text{(1)} \qquad
        && x'\, \phi = \phi\, x_1 = \phi\, x_2 ,
        &\qquad& x_1 \psi = x_2 \psi = \psi\, x' , \\
        &\text{(2)}
        && \xi_{K'}\, \phi = \phi\, (\xi_{K_1} + \xi_{K_2}) ,
        && (\xi_{K_1} + \xi_{K_2})\, \psi = \psi\, \xi_{K'} , \\
        &\text{(3)}
        && \big( u_k - [d, W'_k] \big)\, \phi = \phi\, \big( u_k + H_k \big) ,
        && \big( u_k + H_k \big)\, \psi = \psi\, \big( u_k - [d, W'_k] \big) .
    \end{alignat*}
    Furthermore, both $\phi$ and $\psi$ commute with $x_p$ for every regular point $p$ outside $D$, and with $\xi(\gamma_C)$ for the other components $C$.
\end{lem}

\begin{proof}
    We first prove the last claim. The maps $\phi$ and $\psi$ are supported in $D$, so they commute with every $\chi_c$ and with $x_p$ for every $p$ outside $D$. Hence they also commute with $\xi(\gamma_C)$, which is a linear combination of the operators $\chi_c$.

    (1) More generally, $x_p\, \phi = \phi\, x_{p'}$ and $x_p\, \psi = \psi\, x_{p'}$ hold for all $p, p' \in \{P_1, \ldots, P_4\}$, since a dot moves freely along the saddle, and the four points have the same $ab$-coloring.

    (2) Since the arcs in $D$ carry no crossings, $\xi_{K'} = \xi(\beta_1) + \xi(\beta_2)$ on $L'$, and $\xi_{K_1} = \xi(\beta_1)$ and $\xi_{K_2} = \xi(\beta_2)$ on $L$. As $\phi$ and $\psi$ commute with every $\chi_c$, this gives (2).

    (3) On $[L]$, we have $U_k(\gamma_{K_a}) = U_k(\beta_a)$ for $a = 1, 2$, and on $[L']$, \Cref{prop:decompose} for $\beta_1 * \beta_2$ gives \eqref{eqn:u-k-saddle}. By the proof of (1) and the last claim, we have $U_k(\beta_a)\, \phi = \phi\, U_k(\beta_a)$ and similarly $\psi\, U_k(\beta_a) = U_k(\beta_a)\, \psi$. Likewise, since $\xi(\beta_a) = \xi_{K_a}$ on $[L]$, we have
    \[
        h_{k - 2}(P_3, P_1, P_3)\, \xi(\beta_1) \xi(\beta_2)\, \phi = \phi\, H_k ,
        \qquad
        \psi\, h_{k - 2}(P_3, P_1, P_3)\, \xi(\beta_1) \xi(\beta_2) = H_k\, \psi .
    \]
    The loops of the other components are not affected. Summing up gives (3).
\end{proof}

Now, let $\Gamma$ be a tree on $L'$, and $\Gamma \cup e$ the tree on $L$ with the vertex $v_{K'}$ replaced by $v_{K_1}$ and $v_{K_2}$ inserted as the first child of $v_{K_1}$. Define
\begin{alignat*}{2}
    \phi_e &\colon [L_{\Gamma \cup e}] \longrightarrow [L'_\Gamma],
    &\qquad
    \phi_e(\lambda \otimes c + \xi_e \lambda' \otimes c') &:= \lambda \otimes \phi(c) , \\
    \psi_e &\colon [L'_\Gamma] \longrightarrow [L_{\Gamma \cup e}],
    &\qquad
    \psi_e(\lambda \otimes c) &:= \xi_e \lambda \otimes \psi(c)
\end{alignat*}
for $\lambda, \lambda' \in \Lambda_E$. Note that $\phi_e$ acts only on the $\xi_e$-degree $0$ part, and $\psi_e$ maps into the $\xi_e$-degree $1$ part. Let $W_k := W^e_k \in \mcAb_{\Gamma \cup e}$ be the element of \Cref{prop:tree-contraction} for the leaf insertion $\Gamma \to \Gamma \cup e$, acting on $[L_{\Gamma \cup e}]$, and let $W'_k$ act on $[L'_\Gamma]$ through $[L']$. Write $\mcU_k$ and $\mcU'_k$ for the operators of \Cref{prop:xi-sum} on $[L_{\Gamma \cup e}]$ and $[L'_\Gamma]$.

\begin{prop}
\label{prop:tree-saddle-maps}
    The maps $\phi_e$ and $\psi_e$ are chain maps of bidegree $(0, 1)$ and $(-1, 3)$, compatible with $\phi$ along the inclusions and with $\psi$ along the projections up to sign, respectively. Moreover, they commute with $x_{r(\Gamma)}$, and for every $k$,
    \[
        \big( \mcU'_k - [d, W'_k] \big)\, \phi_e = \phi_e\, \big( \mcU_k - [d, W_k] \big) ,
        \qquad
        \big( \mcU_k - [d, W_k] \big)\, \psi_e = \psi_e\, \big( \mcU'_k - [d, W'_k] \big) .
    \]
\end{prop}

\begin{proof}
    By \cite[Definition 6.2]{Bar:05}, both $\phi$ and $\psi$ have bidegree $(0, 1)$, so the claim for the bidegrees holds. For $\phi_e$, by \eqref{eqn:tree-d} and \Cref{lem:saddle-operators}~(1),
    \begin{align*}
        \phi_e\, d(\lambda \otimes c + \xi_e \lambda' \otimes c')
        &= \phi_e \big( d(\lambda \otimes c) + (x_1 - x_2)\, \lambda' \otimes c' - \xi_e\, d(\lambda' \otimes c') \big) \\
        &= d(\lambda \otimes \phi(c)) \\
        &= d\, \phi_e(\lambda \otimes c + \xi_e \lambda' \otimes c') ,
    \end{align*}
    so $\phi_e$ is a chain map. It sends $1 \otimes c$ to $1 \otimes \phi(c)$, so it is compatible with $\phi$ along the inclusions. It commutes with $x_{r(\Gamma)}$ by \Cref{lem:saddle-operators}~(1) if $v_{K_1}$ is the root, and by the last claim of \Cref{lem:saddle-operators} otherwise.
    Similarly for $\psi_e$, it is odd and $d \psi_e = - \psi_e d$, since the term $(x_1 - x_2)\, \lambda \otimes \psi c$ of $d(\xi_e \lambda \otimes \psi c)$ vanishes by \Cref{lem:saddle-operators}~(1). So $\psi_e$ is a chain map. That it is compatible with $\psi$ along the projections up to sign and that it commutes with $x_{r(\Gamma)}$ are proved similarly.

    As in the proof of \Cref{prop:tree-cup-cap-maps}, the operators $\mcU_k$ and $\mcU'_k$ act as
    \begin{align*}
        \fra_{\Gamma \cup e}(\mcU_k) &= \fra_e(u_k + U_k(\gamma(\Gamma))) + d(W_k) \in \mcAb_{\Gamma \cup e} , \\
        \fra_\Gamma(\mcU_k) &= u_k + U_k(\gamma(\Gamma)) \in \mcAb_\Gamma ,
    \end{align*}
    respectively. So the two identities amount to
    \begin{align}
        \fra_\Gamma(\mcU_k)\, \phi_e &= \phi_e\, \fra_e \fra_\Gamma(\mcU_k) + [d, W'_k]\, \phi_e ,
        \label{eqn:tree-saddle-phi}
        \\
        \fra_e \fra_\Gamma(\mcU_k)\, \psi_e &= \psi_e\, \fra_\Gamma(\mcU_k) - \psi_e\, [d, W'_k] .
        \label{eqn:tree-saddle-psi}
    \end{align}

    The first identity is proved as follows. We first claim that $a\, \phi_e = \phi_e\, \fra_e(a)$ for every $a = x_v \in R_V$ and $a = \xi_v, \xi_f \in \mcAb_\Gamma$ $(v \in V,\ f \in E)$. For $x_v$ and $\xi_C$ $(C \neq K')$, this holds by \Cref{lem:saddle-operators}, for $\xi_f$ by the definition of $\phi_e$, and for $\xi_{K'}$ it is \Cref{lem:saddle-operators}~(2), since $\fra_e(\xi_{K'}) = \xi_{K_1} + \xi_{K_2}$ preserves the $\xi_e$-degree $0$ part. Since $U_k(\gamma(\Gamma))$ is a polynomial in these elements, we have $U_k(\gamma(\Gamma))\, \phi_e = \phi_e\, \fra_e(U_k(\gamma(\Gamma)))$. Thus the summand $U_k(\gamma(\Gamma))$ of $\fra_\Gamma(\mcU_k)$ cancels out in \eqref{eqn:tree-saddle-phi}, and it suffices to show that \eqref{eqn:tree-saddle-phi} holds after replacing $\fra_\Gamma(\mcU_k)$ with $u_k$. For $u_k$, by \eqref{eqn:fra-e} we have $\fra_e(u_k) = u_k + U_k(\delta_e)$, and from \eqref{eqn:u-k-delta-e}, the first term of $U_k(\delta_e)$ acts as $k\, h_{k - 2}(x_1, x_2)\, \xi_e \xi_{K_2}$, which carries the $\xi_e$-degree $0$ part into the $\xi_e$-degree $1$ part, killed by $\phi_e$. The second term acts as $h_{k - 2}(x_1, x_2, x_2)\, \xi_{K_1} \xi_{K_2}$, and applying $\phi$ from the left gives $\phi\, H_k$ by \Cref{lem:saddle-operators}~(1). So \Cref{lem:saddle-operators}~(3) gives
    \begin{align*}
        \phi_e\, \fra_e(u_k)\, (\lambda \otimes c)
        &= \lambda \otimes \phi\, \big( u_k + H_k \big)\, c \\
        &= \lambda \otimes \big( u_k - [d, W'_k] \big)\, \phi(c) \\
        &= \big( u_k - [d, W'_k] \big)\, \phi_e(\lambda \otimes c) ,
    \end{align*}
    while both sides vanish on the $\xi_e$-degree $1$ part. Thus \eqref{eqn:tree-saddle-phi} is shown. 

    \eqref{eqn:tree-saddle-psi} is proved similarly. First, $\fra_e(a)\, \psi_e = (-1)^{|a|}\, \psi_e\, a$ for every $a = x_v \in R_V$ and $a = \xi_v, \xi_f \in \mcAb_\Gamma$ $(v \in V,\ f \in E)$, by \Cref{lem:saddle-operators}, as $\xi_e$ anticommutes with $\xi_v$ and $\xi_f$. Since $U_k(\gamma(\Gamma))$ is an even polynomial in these elements, this shows that $\fra_e(U_k(\gamma(\Gamma)))\, \psi_e = \psi_e\, U_k(\gamma(\Gamma))$, and hence it suffices to show that \eqref{eqn:tree-saddle-psi} holds after replacing $\fra_\Gamma(\mcU_k)$ with $u_k$. For $u_k$, the first term of $U_k(\delta_e)$ acts as $k\, h_{k - 2}(x_1, x_2)\, \xi_e \xi_{K_2}$. It kills the image of $\psi_e$, since $\xi_e^2 = 0$. The second term acts as $h_{k - 2}(x_1, x_2, x_2)\, \xi_{K_1} \xi_{K_2}$, and applying $\psi$ from the right gives $H_k\, \psi$ by \Cref{lem:saddle-operators}~(1). The remaining argument is straightforward.
\end{proof}

\subsubsection{Maps for \texorpdfstring{$\kos$}{kappa}-extensions}
\label{subsubsec:morse-kappa}

\begin{prop}
\label{prop:tree-morse} \
    \begin{enumerate}
        \item For a cup $L \to L \sqcup O$ and a cap $L \sqcup O \to L$ as in \Cref{subsubsec:cup-cap}, the maps $\iota_e$ and $\epsilon_e$, extended by the identity as maps between $\kos[L_\Gamma]$ and $\kos[(L \sqcup O)_{\Gamma \cup e}]$, are $\kd{\mcAb_1}$-linear chain maps.
        \item For a merge $L \to L'$ and a split $L' \to L$ as in \Cref{subsubsec:merge-split}, put
        \[
            g := \prod_k \big( 1 - W_k z_k \big) ,
            \qquad
            g' := \prod_k \big( 1 - W'_k z_k \big) ,
        \]
        where $W_k$ and $W'_k$ are the operators on $[L_{\Gamma \cup e}]$ and $[L'_\Gamma]$ in \Cref{prop:tree-saddle-maps}. Then the operators $\widetilde{\phi}_e := g' \phi_e g^{-1}$ and $\widetilde{\psi}_e := g \psi_e g'^{-1}$ between $\kos[L_{\Gamma \cup e}]$ and $\kos[L'_\Gamma]$ are $\kd{\mcAb_1}$-linear chain maps, and their constant terms are $\phi_e$ and $\psi_e$.
    \end{enumerate}
\end{prop}

\begin{proof}
    By \Cref{prop:tree-xi-trivial}, each $\kos$-extension is $\xi$-trivial with differential of the form $D = d + \sum_k F_k z_k$ with $F_k = \mcU_k + k\, x^{k - 1} \del{y}$, where $x \in R_1$ acts as $x_{r(\Gamma)}$. The four maps commute with $x_{r(\Gamma)}$ by \Cref{prop:tree-cup-cap-maps,prop:tree-saddle-maps}, and with $\del{y}$, so they commute with the derivative terms of $F_k$. They are also linear over $y$ and $z_k$.

    (1) By \Cref{prop:tree-cup-cap-maps}, $\iota_e$ and $\epsilon_e$ are chain maps for $d$ and commute with every $\mcU_k$. Hence they commute with every $F_k$, and so they are chain maps for $D$.

    (2) Write $F_k$ and $F'_k$ for the operators of \Cref{prop:tree-xi-trivial} on the $\kos$-extensions of $L$ and $L'$. Then \Cref{prop:tree-saddle-maps} gives
    \[
        \big( F'_k - [d, W'_k] \big)\, \phi_e = \phi_e\, \big( F_k - [d, W_k] \big) ,
        \qquad
        \big( F_k - [d, W_k] \big)\, \psi_e = \psi_e\, \big( F'_k - [d, W'_k] \big) .
    \]
    These are the conditions \eqref{eqn:product-lift} of \Cref{lem:product-lift} for $\varphi := \phi_e$ with $\mcW'_k := - W'_k$ and $\mcW_k := - W_k$, and for $\varphi := \psi_e$ with $\mcW'_k := - W_k$ and $\mcW_k := - W'_k$. In both cases, we take for $\mcS$ and $\mcS'$ the subalgebras generated by the operator $\del{y}$ and by $\mcS(L_{\Gamma \cup e})$ or $\mcS(L'_\Gamma)$ for the source and the target respectively, as in the proof of \Cref{prop:tree-basepoint}. They contain the operators $\mcW_k$ and $\mcW'_k$, since $W_k$ is the action of an element of $\mcAb_{\Gamma \cup e}$ and hence lies in $\mcS(L_{\Gamma \cup e})$, and $W'_k$ lies in $\mcS(L') \subset \mcS(L'_\Gamma)$. So the lemma shows that $\widetilde{\phi}_e$ and $\widetilde{\psi}_e$ are chain maps with constant terms $\phi_e$ and $\psi_e$. They are $\kd{\mcAb_1}$-linear, as their factors are.
\end{proof}

\subsection{Cobordism maps}
\label{subsec:concordance}

Now we put together the maps of the elementary moves of \Cref{subsec:tree-invariance,subsec:elementary} along a movie, and define the cobordism map of a connected genus $0$ link cobordism. We then specialize it to concordances, and derive slice and ribbon obstructions.

\subsubsection{Genus \texorpdfstring{0}{0} cobordisms}
\label{subsubsec:genus-zero}

Let $S\colon L \to L'$ be a connected link cobordism of genus $0$ between nonempty links, in normal form relative to components $K$ of $L$ and $K'$ of $L'$. Let $\{\Gamma_t\}$ be the associated family of ordered trees. We define the \emph{cobordism map} between the $\kos$-extensions for treed links
\[
    \Phi_S\colon \kos[L_{\Gamma_0}] \longrightarrow \kos[L'_{\Gamma_1}]
\]
after fixing the auxiliary data as follows. 

After a small isotopy, if necessary, $S$ is represented as a \emph{movie} between diagrams of $L$ and $L'$, which is a finite sequence of link diagrams called \emph{stills}, in which consecutive diagrams differ, up to planar isotopy, by an elementary move: a Reidemeister move or a Morse move \cite{CS:93,CS:98}. We identify $L$ and $L'$ with their diagrams and $S$ with the movie, and denote them by the same symbols. We put basepoints on the components of $L$, and make $S$ a based movie (see \Cref{subsubsec:multi-based}) by inserting basepoint moves, which we also regard as elementary moves. We further move the basepoints, so that no Reidemeister move involves a basepoint, and the merge and split moves align with the configuration used to define the corresponding maps in \Cref{subsubsec:merge-split}. Choose regular heights $0 = t_0 < t_1 < \cdots < t_N = 1$ with exactly one move between consecutive ones, and write $L_{(i)}$ for the still at $t_i$. Each elementary move is represented as
\[
    S_i\colon L_{(i)} \longrightarrow L_{(i + 1)}
    \qquad (0 \leq i < N),
\]
so that $S = S_{N - 1} \circ \cdots \circ S_0$. Each $S_i$ is a morphism of $\Diag_*(\emptyset)$, and so is the composite $S$. 

On ordinary Khovanov complexes, the cobordism map $[S]\colon [L] \to [L']$ of $S$ is the composite of the corresponding maps $[S_i]$ of $S$, as given in \cite{Bar:05} (for a basepoint move, put $[S_i] = \id$), and it depends only on the isotopy class of $S$ relative to the boundary, up to homotopy and sign \cite{Jac:04,Bar:05,Kho:06a}. Furthermore, by \cite[Theorem 1.1]{Sano:21}, the sign ambiguity is removed by adjusting the signs of the maps $[S_i]$, and we use these adjusted maps hereafter. We write $\Kh_\varpi(S)\colon \Kh_\varpi(L) \to \Kh_\varpi(L')$ for the map induced by $[S]$ on Khovanov homology. 

Analogously, we extend the cobordism map to the $\kos$-extensions. Each still $L_{(i)}$, with the tree $\Gamma_{(i)} := \Gamma_{t_i}$, is a treed link diagram, which we abbreviate as $\bfL_{(i)} := (L_{(i)}, \Gamma_{(i)})$. Similarly, we write $\bfL_t := (L_t, \Gamma_t)$ for a regular height $t$. For each elementary move $S_i$, a map
\[
    \Phi_{S_i}\colon \kos[\bfL_{(i)}] \longrightarrow \kos[\bfL_{(i + 1)}]
\]
is given by one of the maps of \Cref{prop:tree-reidemeister,prop:tree-basepoint,prop:tree-morse}, composed with the isomorphism induced by the planar isotopy, and with its sign adjusted accordingly. We consider the following hierarchy of maps:
\[
\begin{tikzcd}[column sep=large]
    \kos[\bfL_{(i)}] \arrow[r, "\Phi_{S_i}"] & \kos[\bfL_{(i + 1)}] \arrow[d, two heads] \\
    y[\bfL_{(i)}] \arrow[u, hook] \arrow[r, "\varphi^y_{S_i}"] & y[\bfL_{(i + 1)}] \arrow[d, two heads] \\
    {[\bfL_{(i)}]} \arrow[u, hook] \arrow[r, "\varphi_{S_i}"] \arrow[d, shift left, "p"] & {[\bfL_{(i + 1)}]} \arrow[d, shift left, "p"] \\
    {[L_{(i)}]} \arrow[u, shift left, "i"] \arrow[r, "{[S_i]}"] & {[L_{(i + 1)}]} \arrow[u, shift left, "i"]
\end{tikzcd}
\]
Here the upper two squares are those of the diagram in \Cref{subsubsec:xi-trivial} with $k = j = 0$, for the $\xi$-trivial $\kos$-extensions $\kos[\bfL_{(i)}]$ and $\kos[\bfL_{(i + 1)}]$ (\Cref{prop:tree-xi-trivial}). Namely, the vertical arrows are the inclusions and the projections of the parts of $\bfz$-degree $0$ and of $y$-degree $0$, $\varphi^y_{S_i}$ is the coefficient $\varphi_0$ of $1 = \bfz^0$ in $\Phi_{S_i}$, and $\varphi_{S_i}$ is the component $\varphi_{0, 0}$ of $\varphi^y_{S_i}$ between the parts of $y$-degree $0$. In the lowest square, $i$ and $p$ denote the maps $i_\Gamma$ and $p_\Gamma$ of \Cref{subsec:elementary}, where we omit the subscripts $\Gamma = \Gamma_{(i)}, \Gamma_{(i + 1)}$. Recall from \Cref{prop:xi-sum} that $x \in R_1$ acts on each $\kos[\bfL_{(i)}]$ as $x_{r(\Gamma_{(i)})}$.

\begin{prop}
\label{prop:move-compatibility}
    Let $S_i$ be one of the elementary moves of $S$. Then $\Phi_{S_i}$ is a $\Lambda_\bfz$-linear chain map, and its coefficient $\varphi^y_{S_i}$ of $1 = \bfz^0$ is linear over $R[y]$, so that $\varphi_{S_i}$ is the constant term of $\varphi^y_{S_i}$. Moreover, $\varphi_{S_i}$ satisfies $x\, \varphi_{S_i} \htpy \varphi_{S_i}\, x$, and is compatible with $[S_i]$
    \begin{enumerate}
        \item along both the inclusions and the projections if $S_i$ is a Reidemeister move or a basepoint move,
        \item along the inclusions if $S_i$ is a cup or a merge, and
        \item along the projections if $S_i$ is a split or a cap.
    \end{enumerate}
\end{prop}

\begin{proof}
    Each $\Phi_{S_i}$ is composed with the isomorphism induced by a planar isotopy. This isomorphism is $\kd{\mcAb_1}$-linear and compatible with the corresponding isomorphism of the ordinary Khovanov complexes along both the inclusions and the projections, so we may ignore it. We consider the three kinds of elementary moves separately.

    \emph{Reidemeister moves.} By \Cref{prop:tree-reidemeister}, $\Phi_{S_i}$ is $\kd{\mcAb_1}$-linear, so its coefficient of $1$ is linear over $R_1[y] = R[x, y]$. Its constant term $\varphi_{S_i}$ is $\id \otimes f$, where $f$ is Bar-Natan's equivalence. Thus the compatibility (1) is obvious.

    \emph{Basepoint moves.} By \Cref{prop:tree-basepoint}, $\Phi_{S_i}$ is $\Lambda_\bfz$-linear with coefficient of $1$ equal to $\rho \otimes \id$, which is linear over $R[y]$, and $\varphi_{S_i} = \rho$. Moreover, $x\, \rho \htpy \rho\, x$, since $\rho$ commutes with $x_p$ for each fixed regular point $p$ by \Cref{lem:tree-rho}, while the action of $x$ changes from $x_P$ to $x_{P'}$ if $v_K$ is the root, with $x_P - x_{P'} = [d, \xi_\alpha]$ by \eqref{eqn:d-eta}, and does not change otherwise. It remains to show that $\rho$ is compatible with the identity map along both the inclusions and the projections. Indeed, $\rho$ is the identity on the image of $i_\Gamma$, which contains no $\xi_e$. It also preserves the coefficient of $\xi^E$, since by \eqref{eqn:tree-rho} it replaces each $\xi_e$ by $\xi^\rho_e$, which is either $\xi'_e$ or $\xi'_e \pm \xi_\alpha$, where $\xi_\alpha$ acts on the factor $[L']$, so the terms with $\xi_\alpha$ have fewer factors $\xi_e$ and are killed by $p_\Gamma$.

    \emph{Morse moves.} By \Cref{prop:tree-morse}, $\Phi_{S_i}$ is $\kd{\mcAb_1}$-linear, so its coefficient of $1$ is linear over $R[x, y]$, and $\varphi_{S_i}$ is one of the four maps defined in \Cref{subsubsec:cup-cap,subsubsec:merge-split}. So the compatibility (2) follows from \Cref{prop:tree-cup-cap-maps,prop:tree-saddle-maps}. For a cap or a split, these propositions give the compatibility (3) up to a sign, which depends on the orders of the products $\xi^E$. We adjust the sign of $\Phi_{S_i}$, replacing it by $-\Phi_{S_i}$ if necessary, so that (3) holds exactly.
\end{proof}

Grouping the elementary moves into four phases, the cobordism map $\Phi_S$ is defined as the composite of the maps $\Phi_{S_i}$
\[
    \begin{tikzcd}[column sep=large]
        \kos[\bfL_0] \arrow[r, "\text{cups}"]
        & \kos[\bfL_{1/4}] \arrow[r, "\text{merges}"]
        & \kos[\bfL_{1/2}] \arrow[r, "\text{splits}"]
        & \kos[\bfL_{3/4}] \arrow[r, "\text{caps}"]
        & \kos[\bfL_1] ,
    \end{tikzcd}
\]
where we take the heights $1/4$, $1/2$ and $3/4$ of \Cref{def:normal-form} to be among the regular heights $t_i$, so that $L_{1/4}$, $L_{1/2}$ and $L_{3/4}$ are stills. Recall from \Cref{subsec:treed-links} that $L_{1/2}$ is a knot and $\Gamma_{1/2}$ is a single vertex, so $\kos[\bfL_{1/2}] = \kos[L_{1/2}]$. Let $\mcU_k$ and $\mcU'_k$ be the operators of \Cref{prop:tree-xi-trivial} for the treed link diagrams $\bfL_0 = L_{\Gamma_0}$ and $\bfL_1 = L'_{\Gamma_1}$. The following proposition shows that $\Phi_S$ is compatible with the cobordism map $[S]$ of \cite{Bar:05}.

\begin{prop}
\label{prop:genus-zero}
    Let $l'$ be the number of components of $L'$. Then $\Phi_S$ is a $\Lambda_\bfz$-linear chain map of the bidegree of $[S]$ shifted by $(-(l' - 1), 2(l' - 1))$, and its coefficient $\varphi^y_S$ of $1 = \bfz^0$ is linear over $R[y]$. Moreover, the constant term $\varphi_S$ of $\varphi^y_S$ makes the square
    \[
        \begin{tikzcd}
            {[L_{\Gamma_0}]} \arrow[r, "\varphi_S"] & {[L'_{\Gamma_1}]} \arrow[d, "p_{\Gamma_1}"] \\
            {[L]} \arrow[u, "i_{\Gamma_0}"] \arrow[r, "{[S]}"] & {[L']}
        \end{tikzcd}
    \]
    commute, and $x\, \varphi_S \htpy \varphi_S\, x$ and $\mcU'_k\, \varphi_S \htpy \varphi_S\, \mcU_k$ for every $k$.
\end{prop}

\begin{proof}
    Each of the maps along the movie is a $\Lambda_\bfz$-linear chain map, and hence so is $\Phi_S$. Relative to the cobordism maps, each cap shifts the bidegree by $(1, -2)$ and each split by $(-1, 2)$. Above $1/2$, each split adds a circle and each cap removes one, so there are $l' - 1$ more splits than caps, and therefore the shifts add up to the bidegree shift given in the statement. The coefficient $\varphi^y_S$ of $1$ in $\Phi_S$ is the composite of the coefficients $\varphi^y_{S_i}$ of $1$ in the maps $\Phi_{S_i}$, which are linear over $R[y]$ by \Cref{prop:move-compatibility}. So $\varphi^y_S$ is linear over $R[y]$, and $\varphi_S$ is the composite of the constant terms $\varphi_{S_i}$, which commute with $x$ up to homotopy by \Cref{prop:move-compatibility}. The last claim follows from \Cref{lem:xi-trivial-equivariance} applied to $\Phi_S$, since $\kos[L_{\Gamma_0}]$ and $\kos[L'_{\Gamma_1}]$ are $\xi$-trivial $\kos$-extensions over $\kd{\mcAb_1}$, with structure maps $\mcU_k$ and $\mcU'_k$ and $\mcU_1 = \mcU'_1 = 0$, by \Cref{prop:tree-xi-trivial,prop:xi-sum}. It remains to show that the square commutes.

    Let $S_-$ and $S_+$ be the parts of the movie below and above $1/2$, and $\varphi_{S_-}$ and $\varphi_{S_+}$ the composites of the $\varphi_{S_i}$ along them, so that $\varphi_S = \varphi_{S_+} \circ \varphi_{S_-}$ and $[S] = [S_+] \circ [S_-]$. By \Cref{prop:move-compatibility}, $\varphi_{S_-}$ is compatible with $[S_-]$ along the inclusions, and $\varphi_{S_+}$ with $[S_+]$ along the projections. At $1/2$, the tree has a single vertex, so $i_{\Gamma_{1/2}}$ and $p_{\Gamma_{1/2}}$ are the identity. Hence
    \begin{align*}
        p_{\Gamma_1} \circ \varphi_S \circ i_{\Gamma_0}
        &= \big( p_{\Gamma_1} \circ \varphi_{S_+} \big) \circ \big( \varphi_{S_-} \circ i_{\Gamma_0} \big) \\
        &= \big( [S_+] \circ p_{\Gamma_{1/2}} \big) \circ \big( i_{\Gamma_{1/2}} \circ [S_-] \big) \\
        &= [S_+] \circ [S_-] = [S] .
        \qedhere
    \end{align*}
\end{proof}

\begin{rem}
\label{rem:future-work}
    Here, we do not claim isotopy invariance of the map $\Phi_S$; the construction depends on the choice of a movie of $S$ in normal form relative to components of $L$ and $L'$. We leave for future work whether it is invariant, up to homotopy, under isotopy of $S$ relative to the boundary.
\end{rem}

\begin{rem}
\label{rem:positive-genus}
    Another open case is for a general cobordism of positive genus. In this case, a merge may follow a split, and for the merge and split maps of \Cref{subsubsec:merge-split} the compatibility in \Cref{prop:genus-zero} does not hold: if a merge joins the two circles of an earlier split along its edge $e$, then $\phi_e \psi_e = 0$, while the composite $\phi \psi$ of the cobordism maps is not zero in general.
\end{rem}

\subsubsection{Concordances}

A \emph{concordance} between knots is a link cobordism which is diffeomorphic to an annulus, in other words, a connected link cobordism of genus $0$ between knots. Let $C\colon K \to K'$ be a concordance. By the paragraph after \Cref{def:normal-form-K}, after an isotopy relative to the boundary, which changes $[C]$ only up to homotopy and sign, we may assume that $C$ is in normal form relative to $K$ and $K'$. Consider the map $\Phi_C$. The trees at both ends have a single vertex, so $\kos[K_{\Gamma_0}] = \kos[K]$ and $\kos[K'_{\Gamma_1}] = \kos[K']$ by \Cref{prop:tree-xi-trivial}, so $\Phi_C$ is a map
\[
    \Phi_C\colon \kos[K] \longrightarrow \kos[K'] .
\]

\begin{prop}
\label{prop:concordance}
    The map $\Phi_C$ is a $\Lambda_\bfz$-linear chain map of bidegree $(0, 0)$, and its coefficient $\varphi^y_C$ of $1 = \bfz^0$ is linear over $R[y]$. Moreover, the constant term $\varphi_C$ of $\varphi^y_C$ is equal to $[C]$, and satisfies $x\, \varphi_C \htpy \varphi_C\, x$ and $F'_k\, \varphi_C \htpy \varphi_C\, F_k$ for every $k$.
\end{prop}

\begin{proof}
    This follows from \Cref{prop:genus-zero} with $l' = 1$, since $[C]$ has bidegree $(0, 0)$, $i_{\Gamma_0}$ and $p_{\Gamma_1}$ are the identity, and $\mcU_k$ and $\mcU'_k$ act on $[K]$ and $[K']$ as $F_k$ and $F'_k$.
\end{proof}

This gives the equivariance of the cobordism maps of concordances on Khovanov homology.

\begin{thm}
\label{thm:concordance-equivariant}
    Let $C\colon K \to K'$ be a knot concordance. Then $\Kh_\varpi(C)\colon \Kh_\varpi(K) \to \Kh_\varpi(K')$ is a graded $R[x, \sle]$-linear map.
\end{thm}

\begin{proof}
    Take diagrams of $K$ and $K'$, also denoted by $K$ and $K'$, and assume as above that $C$ is in normal form relative to $K$ and $K'$, which does not change $\Kh_\varpi(C)$, as noted in \Cref{subsubsec:genus-zero}. Then $[C] = \varphi_C$ has bidegree $(0, 0)$ and commutes with $x$ and $\sle = F_2$ up to homotopy by \Cref{prop:concordance}.
\end{proof}

\subsubsection{Slice and ribbon obstructions}
\label{subsec:slice-obstruction}

Finally, we apply \Cref{thm:concordance-equivariant} to slice knots and ribbon concordances. Let $U$ be the crossingless diagram of the unknot. Then $\Kh_\varpi(U) \isom q^{-1} A_\varpi$, and $\sle = 0$ on it, since $U$ has no crossings.

\begin{lem}
\label{lem:dotted-sphere}
    Let $\Sigma$ be any knotted sphere, and $\Sigma_\bullet$ the same sphere with a dot placed at one point. Regarding these as link cobordisms $\emptyset \to \emptyset$, they evaluate as $\mcF_\varpi([\Sigma]) = 0$ and $\mcF_\varpi([\Sigma_\bullet]) = 1$ in $R$.
\end{lem}

\begin{proof}
    All the maps are defined over $\ZZ[h, t]$, so we may assume $R = \ZZ[h, t]$, where $\mcF_\varpi$ identifies $\End_{\Cob(\emptyset)}(\emptyset)$ with $R$. Then $[\Sigma] = 0$ by \cite[Theorem 1.3]{Sano:21}. Now attach to $\Sigma$ a small unknotted handle. This inserts the multiplication by $m(\Delta(1)) = 2X - h$ at a point of $\Sigma$. So the resulting torus $\Sigma'$ has $[\Sigma'] = 2 [\Sigma_\bullet] - h [\Sigma] = 2 [\Sigma_\bullet]$. By \cite[Theorem 1.3]{Sano:21} again, $[\Sigma'] = 2$, and hence $[\Sigma_\bullet] = 1$, as $\ZZ[h, t]$ has no torsion.
\end{proof}

Recall that a knot $K$ is \emph{slice} if it bounds a smoothly and properly embedded disk in $B^4$. Such a disk is called a \emph{slice disk} of $K$.

\begin{thm}
\label{thm:slice}
    Let $K$ be a slice knot. Then $\Kh_\varpi(K)$ contains $\Kh_\varpi(U)$ as a graded direct summand over $R[x, \sle]$, on which $\sle$ vanishes. If $t = 0$, an analogous statement holds for the reduced homology.
\end{thm}

\begin{proof}
    Let $\Sigma \subset B^4$ be a slice disk for $K$. Removing a small ball around an interior point of $\Sigma$ gives a concordance $C\colon U \to K$. Let $\bar{C}\colon K \to U$ be its reverse, and put $f := \Kh_\varpi(C)$ and $g := \Kh_\varpi(\bar{C})$. By \Cref{thm:concordance-equivariant}, $f$ and $g$ are graded $R[x, \sle]$-linear.
    Then $g f$ is an endomorphism of $\Kh_\varpi(U) \isom A_\varpi = R[X]/(\varpi(X))$ induced by $[\bar{C}] \circ [C] = [\bar{C} \circ C]$. It commutes with $x$, hence with $X$, so it is determined by $v := g f(1) \in \Kh_\varpi(U)$. Write $v = \alpha + \beta X$ with $\alpha, \beta \in R$. Then $\epsilon(v) = \beta$ and $\epsilon(X v) = \alpha + \beta h$ are evaluations of the $2$-spheres obtained by capping $C \cup \bar{C}$ with disks, one with an undotted cup and the other with a dotted cup, and both with an undotted cap at the end, which are $0$ and $1$ from \Cref{lem:dotted-sphere}. So $\beta = 0$ and $\alpha = 1$, that is, $g f = \id$. Hence $g$ is a retraction of $f$, and $\Kh_\varpi(K) = f(\Kh_\varpi(U)) \oplus \Ker(g)$ as graded $R[x, \sle]$-modules, and $\sle$ vanishes on $\Kh_\varpi(U)$.

    For the reduced homology, assume $t = 0$. By \Cref{prop:reduced-kh-knot-invariance}, we may choose the diagrams of $U$ and $K$ and the basepoints $P$ used for the reduction, so that $P$ lies on the boundary of the unbounded region at both ends of $C$. Draw a monotone arc in $C$ from $P \times \{0\}$ to $P \times \{1\}$, and make it vertical by an isotopy preserving the height. Removing a small neighborhood of the arc turns $C$ into a cobordism of $(1, 1)$-tangles, whose movie has no elementary move touching $P$. Along such a movie, all the chain maps and homotopies of \Cref{subsec:concordance} commute with $x_P$, and hence restrict to $\Ima(x_P)$. Thus $f$ and $g$ restrict to graded $R[\sle]$-linear maps between $\rKh_\varpi(U) = x \Kh_\varpi(U)$ and $\rKh_\varpi(K)$, whose composite is the restriction of $g f = \id$. The rest of the argument is the same.
\end{proof}

A similar argument gives an obstruction to ribbon concordances, extending the theorem of Levine and Zemke \cite[Theorem 1]{LZ:19}. Recall that a concordance is \emph{ribbon} if it is isotopic to a concordance with no caps, that is, no local maxima. Agol showed that ribbon concordance defines a partial order on knots \cite{Ago:22}. The following theorem is an algebraic reflection of this property. 

\begin{thm}
\label{thm:ribbon}
    Let $C\colon K_0 \to K_1$ be a ribbon concordance. Then $\Kh_\varpi(K_0)$ is a direct summand of $\Kh_\varpi(K_1)$ as a graded $R[x, \sle]$-module. If $t = 0$, an analogous statement holds for the reduced homology.
\end{thm}

\begin{proof}
    Let $\bar{C}$ be the reverse of $C$. By \Cref{thm:concordance-equivariant}, $\Kh_\varpi(C)$ and $\Kh_\varpi(\bar{C})$ are graded $R[x, \sle]$-linear. The argument of \cite[Theorem 1]{LZ:19} works over any $R$ and $h, t \in R$, and gives $\Kh_\varpi(\bar{C}) \circ \Kh_\varpi(C) = \pm \id$. The remaining argument is similar to the proof of \Cref{thm:slice}. For the reduced homology, we argue as in the proof of \Cref{thm:slice}, choosing the isotopies in the argument of \cite{LZ:19} away from the vertical arc through $P$. This is possible if $P$ is chosen away from the bands of $C$, since the births take place in small balls.
\end{proof}

In \cite{Imo+:25b}, the author, jointly with Imori, Sato and Taniguchi, showed that a knot concordance from a negative two-bridge torus knot, which is not necessarily ribbon, satisfies an analogous injectivity result. The proof is based on the compatibility of Khovanov homology and singular instanton Floer homology under Kronheimer and Mrowka's spectral sequence of \cite{KM:11}. Together with \Cref{thm:concordance-equivariant}, this can be strengthened as follows.

\begin{thm}
\label{thm:torus-concordance}
    Assume that $R$ is a PID. Let $C\colon T \to K$ be any knot concordance from a negative two-bridge torus knot $T$ to a knot $K$. Then $\Kh_\varpi(T)$ is a direct summand of $\Kh_\varpi(K)$ as a graded $R[x, \sle]$-module.
\end{thm}

\begin{proof}
    Let $\bar{C}$ be the reverse of $C$. By \Cref{thm:concordance-equivariant}, $\Kh_\varpi(C)$ and $\Kh_\varpi(\bar{C})$ are graded $R[x, \sle]$-linear. By \cite[Theorem 5.29]{Imo+:25b}, $\Kh_\varpi(\bar{C}) \circ \Kh_\varpi(C) = \pm \id$. The remaining argument is similar to the proof of \Cref{thm:slice}.
\end{proof}

\section{Computations}
\label{sec:computations}

Here, we focus on knots and consider the $R[x, \sle]$-module structure on $\Kh_\varpi(K)$. Recall from \Cref{prop:knot-u} that the higher $F_k$ can be computed from $x$ and $\sle = F_2$, so it suffices to compute these two. In \Cref{subsec:algorithm} we extend Bar-Natan's local algorithm for computing Khovanov homology, so that it also computes $x$ and $\sle$. In \Cref{subsec:slice-test} we turn \Cref{thm:slice} into a computable invariant $r(K)$. Finally, in \Cref{subsec:results} we present the results of our computations.

\subsection{Chain reduction}
\label{subsec:algorithm}

The operator $\sle$ on $\Kh_\varpi(K)$ can be computed directly from \eqref{eqn:u-k-gamma} on the cube of resolutions of $K$. This was implemented in \cite{Sano:26}, and computations were performed over $\QQ$ for prime knots with up to 11 crossings, showing that the $\sle$-action strictly refines Khovanov homology. However, this approach limits the computation to small diagrams due to the exponential growth of the computational cost. Bar-Natan's local algorithm \cite{Bar:07} avoids constructing the full cube: it incrementally builds the Khovanov complex one crossing at a time, and simplifies it after each step. Here, we extend the algorithm so that it computes $x$ and $\sle$ as well.

Here, we write $u := u_2$ for the operator of \Cref{prop:tangle-module} on tangle diagrams. The basic methods we use in the algorithm are the horizontal composition of $\mcA$-actions in \Cref{subsec:composition}, and the simplification of complexes by \emph{deloopings} and \emph{Gaussian eliminations} \cite[Lemmas 3.1 and 3.2]{Bar:07} (see \cite[Propositions 5.1 and 5.2]{Sano:26} for those that hold over arbitrary $(R, h, t)$). We refer to a \emph{computational ring} $R$ as a commutative ring $R$ that can be implemented such that its operations are computationally exact. A \emph{computational Euclidean domain} $R$ is a computational ring equipped with a Euclidean function (a division-with-remainder function) that makes $R$ a Euclidean domain. The homology of a finitely generated free complex over a computational Euclidean domain can be computed directly by standard methods, such as the Smith normal form. Examples of computational Euclidean domains include $R = \ZZ, \QQ, \FF_p, F[h]$, where $F$ is a computational field. $R = \ZZ[h, t]$ is computational, but not Euclidean. $R = \RR, \CC$ are not computational.  

\begin{algo}
\label{alg:F-k} This algorithm computes the bigraded $R[x, \sle]$-module structure of $\Kh_\varpi(K; R)$ for a knot $K$ and a computational Euclidean domain $R$.
    \begin{itemize}[leftmargin=5em]
        \item[Input:] a knot diagram $K$ and a triple $(R, h, t)$ as in \Cref{subsec:setup}.
        \item[Output:] a decomposition of $\Kh_\varpi(K; R)$ into cyclic bigraded $R$-modules with explicit generators, and the matrices of $x$ and $\sle$ with respect to these generators.
    \end{itemize}

    \begin{enumerate}[label=Step \arabic*., start=0, leftmargin=5em]
    \item Choose a basepoint $P$ on $K$. If $K$ has no crossings, return $\Kh_\varpi(K) = \Kh_\varpi(U) \isom q^{-1} A_\varpi$ with the generators $1$, $X$, where $x$ acts as $x_P$ and $\sle = 0$. Otherwise, fix an order of the crossings of $K$. Cut $K$ open at $P$ into a tangle diagram $K^\circ$ with a single open strand from $P_1$ to $P'_1$. Let $T$ be a short segment of $K^\circ$ starting at $P_1$, with no crossings, and put $E := [T]$ with $x^E := x_{P_1}$, $\xi^E_1 := 0$ and $u^E := 0$.

    \item Take the next crossing $c$ with its one-crossing tangle $T_c$, and put $E' := \sfD(E, [T_c])$ for the $2$-input planar arc diagram $\sfD$ attaching $T_c$ to the boundary of $E$. Number the external virtual strands in $E'$ as $\gamma_1, \ldots, \gamma_n$, and write each $\gamma_i$ as in \eqref{eqn:virtual-path}, with points $p_{i, 0}, \ldots, p_{i, r_i}$ and steps $\zeta^E_{i, 0}, \ldots, \zeta^E_{i, r_i - 1}$. Put $x^{E'} := \sfD(x^E, \id)$, and following \eqref{eqn:fra-composition}, define the other operators on $E'$ by
    \begin{equation}
    \label{eqn:algorithm-glue}
        \xi^{E'}_i := \sum_s \zeta^E_{i, s},
        \qquad
        u^{E'} := u^E + \sum_i \sum_{s' < s} \zeta^E_{i, s'}\, \zeta^E_{i, s} .
    \end{equation}

    \item Apply deloopings and Gaussian eliminations to $E'$ as far as possible to get a strong deformation retract $E''$ over $R$ with maps $(i, p, h)$. Then replace $E$ by $E''$, and redefine $x^E, \xi^E_i, u^E$ by applying $\varphi \mapsto p \varphi i$ to the operators $x^{E'}, \xi^{E'}_i, u^{E'}$ on $E'$. If an unprocessed crossing is left, return to Step 1.

    \item At this point, no crossing is left and the boundary points are $P_1$ and $P'_1$. Glue them together using the closure functor $\cl$ of \Cref{ex:closure}, to get $\bar{E} := \cl(E)$ with $x := \cl(x^E)$ and $\sle := \cl(u^E)$.

    \item Apply deloopings and Gaussian eliminations to $\bar{E}$ as far as possible, and redefine $\bar{E}$, $x$ and $\sle$ as in Step 2. After this step, all objects of $\bar{E}$ are direct sums of empty diagrams, and all entries of the differential are evaluated as elements of $R$ and are non-invertible.

    \item Apply the Khovanov TQFT $\mcF_\varpi$ to $\bar{E}$ and the endomorphisms $x$, $\sle$, to get the complex $C_E := \mcF_\varpi(\bar{E})$ equipped with chain endomorphisms, again denoted by $x$ and $\sle$, in the ordinary category of $R$-modules.

    \item Compute and decompose $H(C_E)$ into cyclic bigraded $R$-modules with explicit generators, and return it together with the matrices of the endomorphisms induced by $x$ and $\sle$.
    \end{enumerate}
\end{algo}

\begin{prop}
\label{prop:algorithm}
    \Cref{alg:F-k} is valid.
\end{prop}

For the proof, we introduce the following notion. Let $C$ be a complex equipped with operators $x$, $\xi = (\xi_1, \ldots, \xi_n)$ and $u$, and let $C'$ be a strong deformation retract of $C$ with maps $(i, p, h)$. Put $\varsigma(\varphi) := p\, \varphi\, i$ for an operator $\varphi$ on $C$, as in \Cref{subsec:transfer}. For operators $x'$, $\xi' = (\xi'_1, \ldots, \xi'_n)$ and $u'$ on $C'$, we say that $(C', x', \xi', u')$ is \emph{compatible} with $(C, x, \xi, u)$ via $(i, p, h)$ if
\begin{equation}
\label{eqn:algorithm-compatible}
    x' = \varsigma(x),
    \qquad
    \xi'_i = \varsigma(\xi_i),
    \qquad
    u' - \varsigma(u) = [d_{C'}, W]
\end{equation}
for some operator $W$ on $C'$.

\begin{lem}
\label{lem:compatibility-composition}
    The compatibility condition is preserved by composition. Namely, if $(C', x', \xi', u')$ is compatible with $(C, x, \xi, u)$ via $(i, p, h)$, and $(C'', x'', \xi'', u'')$ is compatible with $(C', x', \xi', u')$ via $(i', p', h')$, then $(C'', x'', \xi'', u'')$ is compatible with $(C, x, \xi, u)$ via $(i i', p' p, h + i h' p)$.
\end{lem}

\begin{proof}
    Composing the two strong deformation retracts gives the stated one. The relations for $x''$ and $\xi''_i$ are immediate. For $u''$, let $W$ and $W'$ be the operators of \eqref{eqn:algorithm-compatible} for the two compatibilities, and put $\varsigma'(\varphi) := p'\, \varphi\, i'$ for an operator $\varphi$ on $C'$. Since $p'$ and $i'$ are chain maps,
    \[
        u'' - \varsigma' \varsigma(u) = (u'' - \varsigma'(u')) + \varsigma'(u' - \varsigma(u)) = [d_{C''}, W' + \varsigma'(W)] . \qedhere
    \]
\end{proof}

Let $c_1, \ldots, c_N$ be the crossings of $K$ in the order fixed in Step 0. For $0 \leq m \leq N$, let $T_m$ be the tangle diagram obtained from the initial segment of Step 0 by adjoining $c_1, \ldots, c_m$. Thus $T_0$ is the segment, $T_N = K^\circ$, and $T_m = \sfD(T_{m - 1}, T_{c_m})$ for the planar arc diagram $\sfD$ of the $m$-th round of Steps 1 and 2. We regard $[T_m]$ as the tuple $([T_m], x^{T_m}, \xi^{T_m}, u^{T_m})$, where $x^{T_m} := x_{P_1}$, and $\xi^{T_m} = (\xi^{T_m}_i)_i$ and $u^{T_m}$ are the actions of $\xi_i$ and $u$ on $[T_m]$ defined directly from the crossings by \Cref{prop:tangle-module}. Likewise, $E$, $E'$, $E''$ and $\bar{E}$ denote the tuples with the operators defined in the algorithm, where $E$ is the one at the step under consideration.

\begin{proof}[Proof of \Cref{prop:algorithm}]
    If $K$ has no crossings, the output of Step 0 is clear. Otherwise, we show the following statement for each step.

    \begin{claim}[Step 0]
        $E$ is compatible with $[T_0]$ via $(\id, \id, 0)$.
    \end{claim}
    Here $E = [T_0]$ and $x^E = x^{T_0}$, and $\xi^E_1 = \xi^{T_0}_1 = 0$ and $u^E = u^{T_0} = 0$ since $T_0$ has no crossings.

    \begin{claim}[Step 1]
        In the $m$-th round, if $E$ is compatible with $[T_{m - 1}]$, then $E'$ is compatible with $[T_m]$.
    \end{claim}
    Write $T := T_{m - 1}$ and $T' := T_m$, so that $T' = \sfD(T, T_c)$ with $c = c_m$. Let $\xi^\sfD = (\xi^\sfD_i)_i$ and $u^\sfD$ be the composed action of \Cref{prop:composed-action} on $[T'] = \sfD([T], [T_c])$, defined from $\xi^T_i$, $u^T$ and the operators on $[T_c]$. By \Cref{prop:composition-tangle}, $\xi^{T'}_i = \xi^\sfD_i$ and $u^{T'} = u^\sfD$. Let $(i, p, h)$ be the maps of the compatibility of $E$ with $[T]$, and $W$ an operator on $E$ such that $u^E - \varsigma(u^T) = [d_E, W]$. Write $\zeta^\sfD_{i, s}$ for the steps of the external virtual strand in $\sfD([T], [T_c])$ corresponding to $\gamma_i$. Then $\zeta^\sfD_{i, s} = \xi^T_j$ if $\zeta^E_{i, s} = \xi^E_j$, and $\zeta^\sfD_{i, s} = \zeta^E_{i, s}$ otherwise, since the internal virtual strands $\xi^T_j$ of $[T]$ and $\xi^E_j$ of $E$ both correspond to the $j$-th open strand of $T$. Since $u^{T_c} = 0$, \eqref{eqn:fra-composition} gives
    \[
        \xi^\sfD_i = \sum_s \zeta^\sfD_{i, s},
        \qquad
        u^\sfD = u^T + \sum_i \sum_{s' < s} \zeta^\sfD_{i, s'}\, \zeta^\sfD_{i, s} ,
    \]
    which is \eqref{eqn:algorithm-glue} with $\zeta^E_{i, s}$ replaced by $\zeta^\sfD_{i, s}$. 
    
    Applying $\sfD(-, [T_c])$ to $(i, p, h)$ and $W$, which we write the resulting maps by the same symbols, $E'$ is a strong deformation retract of $[T']$. With $\varsigma$ defined for the extended maps, $\varsigma(x^{T'}) = x^{E'}$, since $x^{T'} = \sfD(x^T, \id)$, and $\varsigma(\zeta^\sfD_{i, s}) = \zeta^E_{i, s}$, hence $\varsigma(\xi^\sfD_i) = \xi^{E'}_i$. By \eqref{eqn:transfer-nonmult}, we get
    \[
        \varsigma(\zeta^\sfD_{i, s'}\, \zeta^\sfD_{i, s}) = \zeta^E_{i, s'}\, \zeta^E_{i, s} + \big[ d_{E'},\ \varsigma(\zeta^\sfD_{i, s'}\, h\, \zeta^\sfD_{i, s}) \big] .
    \]
    Together with $\varsigma(u^T) = u^E - [d_{E'}, W]$, this shows that
    \begin{align*}
        u^{E'} - \varsigma(u^\sfD)
        &= \big( u^E - \varsigma(u^T) \big) + \sum_i \sum_{s' < s} \big( \zeta^E_{i, s'}\, \zeta^E_{i, s} - \varsigma(\zeta^\sfD_{i, s'}\, \zeta^\sfD_{i, s}) \big) \\
        &= \Big[ d_{E'},\ W - \sum_i \sum_{s' < s} \varsigma(\zeta^\sfD_{i, s'}\, h\, \zeta^\sfD_{i, s}) \Big] .
    \end{align*}
    Thus $E'$ is compatible with $[T']$.

    \begin{claim}[Step 2]
        In the $m$-th round, if $E'$ is compatible with $[T_m]$, then so is $E''$.
    \end{claim}
    This is \Cref{lem:compatibility-composition}. Hence, after the $m$-th round, $E$ is compatible with $[T_m]$, and after the last round, with $[T_N] = [K^\circ]$.

    \begin{claim}[Step 3]
        If $E$ is compatible with $[K^\circ]$ via $(i, p, h)$, then $\bar{E}$ is compatible with $[K]$ via $(\cl(i), \cl(p), \cl(h))$, where $\bar{E}$ is equipped with $x^{\bar{E}} := \cl(x^E)$ and $\sle^{\bar{E}} := \cl(u^E)$.
    \end{claim}
    As for $[T_m]$, we regard $[K]$ as the tuple with $x^K := x_P$ and $u^K := \sle$, and with no $\xi^K_i$ since $K$ has no open strands. Since $P$ lies on the arc added by $\cl$, $x^K = \cl(x^{K^\circ})$ is the operator $x$ on $[K]$. By \eqref{eqn:u-k-gamma}, $u^K = \cl(u^{K^\circ})$, since the loop of $K$ from $P$ has the same steps as the open strand of $K^\circ$. So the claim follows by applying $\cl$ to \eqref{eqn:algorithm-compatible}.

    \begin{claim}[Step 4]
        If $\bar{E}$ is compatible with $[K]$, then so is the tuple obtained from it through the reductions.
    \end{claim}
    This is \Cref{lem:compatibility-composition}.

    \begin{claim}[Step 5]
        If $\bar{E}$ is compatible with $[K]$ via $(i, p, h)$, then $i$ and $p$ induce mutually inverse isomorphisms between $H(C_E)$ and $\Kh_\varpi(K)$, which intertwine the actions of $x$ and $\sle$.
    \end{claim}
    $C_E$ is a strong deformation retract of $\mcF_\varpi([K])$, and on homology $x^{\bar{E}} = p\, x\, i$ and $\sle^{\bar{E}} = p\, \sle\, i$ by \eqref{eqn:algorithm-compatible}.

    \begin{claim}[Conclusion]
        The homology computed in Step 6 is $\Kh_\varpi(K)$ with the actions of $x$ and $\sle$, and it does not depend on the choices made in Step 0, up to isomorphism of bigraded $R[x, \sle]$-modules, by \Cref{cor:kh-knot-invariance}.
        \qedhere
    \end{claim}
\end{proof}

\begin{rem}
\label{rem:algorithm}
    We make a few remarks on \Cref{alg:F-k} and its variants.

    \begin{enumerate}
    \item The order of the crossings fixed in Step 0 does not affect the result, but it affects the efficiency of the computation. As in \cite[Section 6]{Bar:07}, we choose it so that the part of $K^\circ$ processed so far has few endpoints.

    \item \Cref{alg:F-k} is valid even when $(R, h, t)$ does not satisfy the degree assumptions of \Cref{subsec:setup}, for example for $(R, h, t) = (\ZZ, 0, 1)$, which gives Lee's theory \cite{Lee:05} over $\ZZ$. In this case, $\Kh_\varpi(K; R)$ is graded only by $\gr_t$. For the algorithm to respect the quantum filtration, a more careful treatment would be needed, as in \cite{Sch:21}. 

    \item When $R$ is computational but not Euclidean, for example $R = \ZZ[h, t]$, \Cref{alg:F-k} still works up to Step 5. In simple cases, such as when the differential of $C_E$ is zero, we may further compute its homology together with the endomorphisms $x$, $\sle$.

    \item For $t = 0$, \Cref{alg:F-k} also works for the reduced homology $\rKh_\varpi(K)$ of \Cref{subsec:reduced} with the action of $\sle$, where the basepoint $P$ of Step 0 is used for the reduction. The difference is as follows. After the last Step 2, every object of $E$ is a single arc from $P_1$ to $P'_1$, and hence after Step 3 every object of $\bar{E}$ is the single circle through $P$. We then skip Step 4, and in Step 5 we apply $\mcF_\varpi$ with the circle through $P$ sent to $R\langle X \rangle = X A_\varpi$ instead of $A_\varpi$. This version is also valid, since the maps $(i, p, h)$ of Steps 1 and 2 commute with $x_{P_1}$ by \Cref{prop:cob-Bn-linear}, and so do the operators $\chi_c$ by \eqref{eqn:chi-commute}. Hence all the maps and operators in the proof of \Cref{prop:algorithm} commute with $x_P = \cl(x_{P_1})$ after Step 3, and they restrict to the images of $x_P$ in $\mcF_\varpi([K])$ and $\mcF_\varpi(\bar{E})$. The former is $\rCKh_\varpi(K)$, and the latter is the complex described above.

    \item For a future extension to the $\sl_N$-homology, we note that \Cref{alg:F-k} extends to the operators $F_k$ for $k \geq 2$. Replace $u^E$ with operators $u^E_k$, defined recursively in Step 1 following \eqref{eqn:fra-composition} by
    \[
        u^{E'}_k := u^E_k + \sum_i \sum_{s' < s} h_{k - 2}(p_{i, 0}, p_{i, s}, p_{i, s + 1})\, \zeta^E_{i, s'}\, \zeta^E_{i, s} .
    \]
    The proof proceeds similarly. The only difference is that for $k \geq 3$, the operators $u^{T'}_k$ and $u^\sfD_k$ coincide only up to homotopy, $u^{T'}_k \htpyS u^\sfD_k$ by \Cref{prop:composition-tangle}.
    \end{enumerate}
\end{rem}

\subsection{Computable slice obstruction}
\label{subsec:slice-test}

Here, we restrict to the case where $R = F$ is a field and $h = t = 0$, so that $x^2 = 0$ on $\Kh(K)$. We turn \Cref{thm:slice} into an algorithmically computable invariant, which is also applicable after reducing the complex using \Cref{alg:F-k}. 

For a knot $K$, put $V := \Kh(K)$, and write $V^{i, j}$ for its part of bidegree $(i, j)$. Let us focus on the following part of $V$, where $x$ and $\sle$ have bidegrees $(0, 2)$ and $(-2, 4)$:
\[
\begin{tikzcd}
    & V^{0, 1} & V^{2, -3} \arrow[l, "\sle"'] \\
    V^{-2, 3} & V^{0, -1} \arrow[l, "\sle"'] \arrow[u, "x"']
\end{tikzcd}
\]
Put
\[
    N := \Ker\big( \sle\colon V^{0, -1} \to V^{-2, 3} \big) \subset V^{0, -1},
    \qquad
    M := \Ima\big( \sle\colon V^{2, -3} \to V^{0, 1} \big) \subset V^{0, 1}.
\]
Also put $V_0 := \Kh(U) = q^{-1}F \langle 1 \rangle \oplus q^{1}F \langle x \rangle$. 

\begin{defn}
\label{def:r-invariant}
    In the above setting, define
    \[
        r(K) := \dim_F \big( (x N + M) / M \big) \in \ZZ.
    \]
\end{defn}

By \Cref{cor:kh-knot-invariance}, $r(K)$ is an invariant of $K$. The following proposition shows that $r(K)$ is the maximal number $m$ such that $V_0^{\oplus m}$ is a graded direct summand of $V$ over $F[x, \sle]$, that is, the number of direct summands isomorphic to $V_0$ in a decomposition of $V$ into indecomposable graded $F[x, \sle]$-modules, which is unique by the Krull--Schmidt theorem.

\begin{prop}
\label{prop:splitting-test}
    In the above setting, for an integer $m \geq 0$, the following are equivalent.
    \begin{enumerate}
        \item $V_0^{\oplus m}$ is a graded direct summand of $V$ over $F[x, \sle]$.
        \item There are graded $F[x, \sle]$-linear maps
            \[
            \begin{tikzcd}
                V_0^{\oplus m} \arrow[r, shift left, "f"] & V \arrow[l, shift left, "g"]
            \end{tikzcd}
            \]
            such that $gf = \id$.
        \item $r(K) \geq m$.
    \end{enumerate}
\end{prop}

\begin{proof}
    Equivalence of (1) and (2) is elementary. Thus it suffices to prove the equivalence of (2) and (3). For $i = 1, \dots, m$, write $1_i$ and $x_i := x \cdot 1_i$ for the elements $1$ and $x$ of the $i$-th summand of $V_0^{\oplus m}$.

    Suppose (2) holds, and put $v_i := f(1_i) \in V^{0, -1}$. Then $v_i \in N$, since $\sle v_i = f(\sle 1_i) = 0$. Define linear functionals $g^+_i$ on $V^{0, 1}$ by $g(v) = \sum_i g^+_i(v)\, x_i$ for $v \in V^{0, 1}$. Then $g^+_i$ vanishes on $M$, since $g(\sle b) = \sle g(b) = 0$ for $b \in V^{2, -3}$, and $g^+_i(x v_j) = \delta_{ij}$, since $g(x v_j) = gf(x_j) = x_j$. Hence $x v_1, \dots, x v_m$ are linearly independent modulo $M$, and $r(K) \geq m$.

    Conversely, suppose $r(K) \geq m$. Then there exist $v_1, \dots, v_m \in N$ such that $x v_1, \dots, x v_m$ are linearly independent modulo $M$, and hence linear functionals $g^+_1, \dots, g^+_m$ on $V^{0, 1}$ that vanish on $M$ and satisfy $g^+_i(x v_j) = \delta_{ij}$. Define $F$-linear maps $f$ and $g$ by $f(1_i) := v_i$, $f(x_i) := x v_i$, and
    \[
        g(v_+) := \sum_i g^+_i(v_+)\, x_i,
        \qquad
        g(v_-) := \sum_i g^+_i(x v_-)\, 1_i
    \]
    for $v_\pm \in V^{0, \pm 1}$, and $g := 0$ on the other bidegrees. Both maps are graded, and are $F[x]$-linear since $x^2 = 0$. They are $F[x, \sle]$-linear, since $\sle v_i = 0$ and $\sle x v_i = x \sle v_i = 0$ for $f$, and $g^+_i \sle = 0$ and $g^+_i x \sle = g^+_i \sle x = 0$ for $g$. Finally, $gf(1_i) = \sum_j g^+_j(x v_i)\, 1_j = 1_i$, and similarly $gf(x_i) = x_i$.
\end{proof}

\begin{cor}
\label{cor:r-slice}
    If a knot $K$ is smoothly slice, then $r(K) \geq 1$.
\end{cor}

\begin{proof}
    This follows from \Cref{thm:slice} and \Cref{prop:splitting-test} with $m = 1$.
\end{proof}

\begin{prop}
\label{prop:r-mirror}
    For a knot $K$, let $K^r$ and $K^*$ denote its reverse and its mirror image. Then $r(K^r) = r(K^*) = r(K)$.
\end{prop}

\begin{proof}
    By \cite[Proposition 3.32]{Sano:26}, reversing the orientation of $K$ identifies the complexes and replaces $x$ and $\sle$ by $-x$ and $-\sle$, which leaves $N$, $M$ and $x N + M$ unchanged. Hence $r(K^r) = r(K)$. Next, by \Cref{cor:F-dual}, $\Kh(-K)$ is isomorphic to the graded dual of $V$, on which $x$ and $\sle$ act by their transposes. Taking graded duals preserves graded direct sums, and $V_0$ is self-dual by $x^* \mapsto 1$ and $1^* \mapsto x$. So \Cref{prop:splitting-test} gives $r(-K) = r(K)$. Since $K^* = (-K)^r$, we obtain $r(K^*) = r(K)$.
\end{proof}

We may compute the invariant $r(K)$ as follows, without explicitly computing bases of $N$ and $M$.

\begin{prop}
\label{prop:r-rank}
    In the above setting, let
    \[
        \Phi := \begin{pmatrix} x & \sle \\ \sle & 0 \end{pmatrix}\colon V^{0, -1} \oplus V^{2, -3} \to V^{0, 1} \oplus V^{-2, 3},
    \]
    and put
    \begin{align*}
        r_1 &:= \rank(\Phi), \\
        r_2 &:= \rank\big( \sle\colon V^{0, -1} \to V^{-2, 3} \big), \\
        r_3 &:= \rank\big( \sle\colon V^{2, -3} \to V^{0, 1} \big).
    \end{align*}
    Then
    \[
        r(K) = r_1 - r_2 - r_3.
    \]
\end{prop}

\begin{proof}
    Let $I := \Ima(\Phi) \subset V^{0, 1} \oplus V^{-2, 3}$, that is, the set of $(x v + \sle w, \sle v)$ for $v \in V^{0, -1}$ and $w \in V^{2, -3}$, and let $\pi\colon I \to V^{-2, 3}$ be the projection to the second component. Then $\Ima(\pi) = \sle(V^{0, -1})$, which has dimension $r_2$. An element $(x v + \sle w, \sle v)$ of $I$ lies in $\Ker(\pi)$ if and only if $\sle v = 0$, that is, $v \in N$. So $\Ker(\pi) = (x N + M) \oplus 0$. By the rank--nullity theorem for $\pi$, we have $r_1 = \dim I = \dim (x N + M) + r_2$. Since $r(K) = \dim (x N + M) - \dim M$ and $\dim M = r_3$, we obtain $r(K) = r_1 - r_2 - r_3$.
\end{proof}

\subsection{Computational results}
\label{subsec:results}

We implemented \Cref{alg:F-k} and the computation of $r(K)$ in \cite{Sano:YUI}. Unless otherwise stated, all computations below are over $R = \QQ$ with $h = t = 0$.

Dunfield and Gong \cite{DG:25} studied the $3.9$ million prime knots with at most $19$ crossings that are \emph{plausibly slice}. They show that $1{,}633{,}786$ of them are smoothly slice, by searching for band moves that turn the knot into an unlink, which give a ribbon disk. A further $22{,}412$ are topologically slice, mainly because the knot has trivial Alexander polynomial or is ribbon concordant to such a knot. On the other hand, they show that $2{,}211{,}914$ of them are not topologically slice, mainly by twisted Alexander polynomials. A further $12{,}458$ are not smoothly slice, mainly by slice obstructions from Khovanov homology, including Rasmussen's $s$-invariant over $\QQ$, $\FF_2$ and $\FF_3$ and its refinements using odd Khovanov homology \cite[Section 4]{DG:25}. The invariants $\tau$, $\nu$ and $\varepsilon$ from knot Floer homology were also computed there, although they add nothing beyond $s$. 

This leaves $11{,}383$ knots whose smooth slice status is unknown, which we call \emph{plausibly smoothly slice}. Of these, $10{,}250$ are topologically slice, and for the remaining $1{,}133$, it is unknown whether they are topologically slice or not (see \Cref{tab:census} in \Cref{sec:intro}). Among these knots, we found the following.

\begin{table}[p]
\centering
\small
\renewcommand{\arraystretch}{1.15}
\begin{tabular}{@{}lcrrrrrrrr@{}}
    \toprule
    & & & \multicolumn{3}{c}{$(0, 1)$ summand} & \multicolumn{3}{c}{$(0, -1)$ summand} & \\
    \cmidrule(lr){4-6} \cmidrule(lr){7-9}
    $K$ & top.\ sl. & $\dim$ & $\dim$ & $e_\QQ(1)$ & $e_{\FF_3}(1)$ & $\dim$ & $e_\QQ(1)$ & $e_{\FF_3}(1)$ & $r(K)$ \\
    \midrule
    $K15n_{40402}$ & Y & 98 & 4 & 1 & 1 & 3 & \textbf{0} & \textbf{0} & \textbf{0} \\
    $17nh_{0383661}$ & Y & 194 & 8 & 2 & 1 & 3 & \textbf{0} & \textbf{0} & \textbf{0} \\
    $17nh_{1683447}$ & Y & 290 & 7 & \textbf{0} & \textbf{0} & 10 & 1 & 1 & \textbf{0} \\
    $17nh_{1683450}$ & Y & 290 & 7 & \textbf{0} & \textbf{0} & 10 & 1 & 1 & \textbf{0} \\
    $17nh_{1683451}$ & Y & 290 & 7 & \textbf{0} & \textbf{0} & 10 & 1 & 1 & \textbf{0} \\
    $17nh_{1985682}$ & Y & 290 & 10 & 1 & 1 & 7 & \textbf{0} & \textbf{0} & \textbf{0} \\
    $18nh_{03451018}$ & Y & 242 & 10 & 2 & 2 & 5 & \textbf{0} & \textbf{0} & \textbf{0} \\
    $18nh_{11422076}$ & Y & 482 & 9 & \textbf{0} & \textbf{0} & 17 & 2 & 1 & \textbf{0} \\
    $18nh_{11422077}$ & Y & 482 & 9 & \textbf{0} & \textbf{0} & 17 & 2 & 1 & \textbf{0} \\
    $18nh_{11422078}$ & Y & 482 & 9 & \textbf{0} & \textbf{0} & 17 & 2 & 1 & \textbf{0} \\
    $18nh_{18633098}$ & Y & 530 & 14 & \textbf{0} & \textbf{0} & 22 & 1 & 1 & \textbf{0} \\
    $19nh_{000760139}$ & ? & 170 & 5 & 1 & 1 & 3 & \textbf{0} & \textbf{0} & \textbf{0} \\
    $19nh_{001590432}$ & Y & 290 & 12 & 3 & 3 & 3 & \textbf{0} & \textbf{0} & \textbf{0} \\
    $19nh_{002042676}$ & Y & 226 & 6 & 1 & 1 & 4 & \textbf{0} & \textbf{0} & \textbf{0} \\
    $19nh_{029924994}$ & Y & 578 & 20 & 1 & 1 & 13 & \textbf{0} & \textbf{0} & \textbf{0} \\
    $19nh_{029924995}$ & Y & 578 & 13 & \textbf{0} & \textbf{0} & 20 & 1 & 1 & \textbf{0} \\
    $19nh_{029924998}$ & Y & 578 & 20 & 1 & 1 & 13 & \textbf{0} & \textbf{0} & \textbf{0} \\
    $19nh_{046546205}$ & Y & 674 & 10 & \textbf{0} & \textbf{0} & 24 & 3 & 1 & \textbf{0} \\
    $19nh_{046546206}$ & Y & 674 & 10 & \textbf{0} & \textbf{0} & 24 & 3 & 1 & \textbf{0} \\
    $19nh_{046546208}$ & Y & 674 & 10 & \textbf{0} & \textbf{0} & 24 & 3 & 1 & \textbf{0} \\
    $19nh_{079200647}$ & Y & 674 & 24 & 4 & 1 & 7 & \textbf{0} & \textbf{0} & \textbf{0} \\
    \midrule
    $18nh_{02065345}$ & Y & 322 & 12 & 1 & 1 & 11 & 2 & \textbf{0} & \textbf{0} \\
    $18nh_{02065347}$ & Y & 322 & 12 & 1 & 1 & 11 & 2 & \textbf{0} & \textbf{0} \\
    $18nh_{16883657}$ & Y & 578 & 20 & 3 & 4 & 17 & 1 & \textbf{0} & \textbf{0} \\
    $19nh_{038022956}$ & Y & 674 & 25 & 3 & 4 & 16 & 1 & \textbf{0} & \textbf{0} \\
    \midrule
    $19nh_{001148176}$ & Y & 162 & 5 & 1 & 1 & 8 & 2 & 2 & \textbf{0} \\
    $19nh_{026425618}$ & ? & 410 & 13 & 3 & 3 & 22 & 4 & 4 & \textbf{0} \\
    $19nh_{151105455}$ & Y & 770 & 14 & 2 & 2 & 32 & 8 & 6 & \textbf{0} \\
    $19nh_{199072022}$ & ? & 1786 & 47 & 13 & 12 & 76 & 14 & 13 & \textbf{0} \\
    \bottomrule
\end{tabular}
\vspace{1em}
\caption{The $29$ knots of \Cref{prop:non-slice}, computed from the PD codes of \cite{DG:25} over $F = \QQ$ and $\FF_3$, with $h = t = 0$. The column ``top.\ sl.'' shows whether $K$ is topologically slice (Y) or its status is unknown (?). The next column ``$\dim$'' gives the total dimension of $\Kh(K; F)$: for these knots, the total dimensions and the dimensions in each bidegree agree for the two fields. For each of the bidegrees $(0, \pm 1)$, the columns give the dimension of $\Kh(K; F)$ and the number $e_F(1)$ of summands $F[e]/(e)$ in the $e$-string decomposition with respect to $\sle$ \cite[Section 6.1]{Sano:26}. The last column gives $r(K)$, whose values also agree for the two fields. A zero in bold in these columns obstructs $K$ from being smoothly slice. The first group is detected by both $e_\QQ(1)$ and $e_{\FF_3}(1)$, the second only by $e_{\FF_3}(1)$, and the third only by $r(K)$.}
\label{tab:non-slice}
\end{table}

\begin{prop}
\label{prop:non-slice}
    The $29$ knots $K$ listed in \Cref{tab:non-slice} have $r(K) = 0$, and hence are not smoothly slice. Of these, $26$ are topologically slice.
\end{prop}

\begin{proof}
    Direct computation by \Cref{alg:F-k,prop:r-rank} showed that $r(K) = 0$ for each of these knots. So they are not smoothly slice by \Cref{cor:r-slice}. The topological sliceness is from the data of \cite{DG:25}.
\end{proof}

The computation of $r(K)$ over $\QQ$ for these $11{,}383$ knots was run on a Mac Studio (Apple M1 Ultra, \SI{128}{GB} of memory), with $10$ processes in parallel. The average time per knot was \SI{0.20}{s} for knots with at most $16$ crossings, \SI{0.46}{s} for $17$ crossings, \SI{0.81}{s} for $18$ crossings, and \SI{1.71}{s} for $19$ crossings. The maximum time was \SI{71.59}{s}, for $19nh_{232238176}$. 

To see the dependence on the base field $F$, we also computed $r(K)$ for $F = \FF_3, \FF_5$, and the $e$-string decomposition of $\Kh(K; F)$ \cite[(3.39)]{Sano:26} for $F = \QQ, \FF_3, \FF_5$. ($F = \FF_2$ is dropped since $\sle = 0$ by \Cref{rem:char-two}.) For the knots of \Cref{tab:non-slice}, the dimensions of $\Kh(K; F)$ in each bidegree agree for the three fields. On all knots of \Cref{tab:census}, the three fields gave the same value of $r(K)$. On the other hand, different $F$ did give different $e$-string decompositions, in particular on the summands of bidegrees $(0, \pm 1)$, as shown in \Cref{tab:non-slice}. The $e$-string decomposition also gives a slice obstruction from \Cref{thm:slice}, but the table shows that $r(K)$ is strictly stronger for these knots: the four knots in the last group cannot be detected by the $e$-string decomposition over any of $\QQ$, $\FF_3$ and $\FF_5$. For $F = \FF_5$, the $e$-string decompositions agree with those for $F = \QQ$, except for $K = 19nh_{000760139}$, whose decomposition differs from those for $\QQ$ and $\FF_3$.

As a consistency check, we also ran the computation on smoothly slice knots.

\begin{prop}
\label{prop:known-slice}
    Every smoothly slice knot $K$ of \cite{DG:25} with at most $17$ crossings, or with $18$ or $19$ crossings and trivial Alexander polynomial, has $r(K) = 1$. These are $96{,}343$ and $14{,}668$ knots, respectively, $111{,}011$ in total.
\end{prop}

\begin{proof}
    This was checked by computer.
\end{proof}

\begin{table}[t]
    \centering
    \small
    \begin{tabular}{@{}ll@{\qquad}ll@{\qquad}ll@{}}
        \toprule
        $K$ & $K'$ & $K$ & $K'$ & $K$ & $K'$ \\
        \midrule
        $K15n_{40402}$ & $K15n_{40938}$ & $18nh_{11422078}$ & $18nh_{11422075}$ & $19nh_{029924998}$ & $19nh_{029924996}$ \\
        $17nh_{0383661}$ & $17nh_{0383660}$ & $18nh_{16883657}$ & $18nh_{16883656}$ & $19nh_{038022956}$ & $19nh_{038022955}$ \\
        $17nh_{1683447}$ & $17nh_{1683449}$ & $19nh_{000760139}$ & $19nh_{000760138}$ & $19nh_{046546205}$ & $19nh_{046546209}$ \\
        $17nh_{1683450}$ & $17nh_{1683449}$ & $19nh_{001148176}$ & $19nh_{001148175}$ & $19nh_{046546206}$ & $19nh_{046546209}$ \\
        $17nh_{1683451}$ & $17nh_{1683446}$ & $19nh_{001590432}$ & $19nh_{001590431}$ & $19nh_{046546208}$ & $19nh_{046546210}$ \\
        $17nh_{1985682}$ & $17nh_{1985681}$ & $19nh_{002042676}$ & $19nh_{002042677}$ & $19nh_{079200647}$ & $19nh_{079200648}$ \\
        $18nh_{03451018}$ & $18nh_{03451017}$ & $19nh_{026425618}$ & $19nh_{026425620}$ & $19nh_{199072022}$ & $19nh_{199072023}$ \\
        $18nh_{11422076}$ & $18nh_{11422079}$ & $19nh_{029924994}$ & $19nh_{029924996}$ & & \\
        $18nh_{11422077}$ & $18nh_{11422075}$ & $19nh_{029924995}$ & $19nh_{029924997}$ & & \\
        \bottomrule
    \end{tabular}
    \caption{The knots of \Cref{prop:mutants}. Each knot $K$ is, up to mirror image, a Conway mutant of the ribbon knot $K'$ next to it.}
    \label{tab:mutants}
\end{table}

Next, we observe that most of the knots of \Cref{prop:non-slice} are Conway mutants of ribbon knots.

\begin{prop}
\label{prop:mutants}
    Up to mirror image, each of the $25$ knots $K$ of \Cref{tab:non-slice} listed in \Cref{tab:mutants} is a Conway mutant of the ribbon knot $K'$ listed next to it. Each of these is a positive mutant, except possibly for $K = 19nh_{026425618}$.
\end{prop}

\begin{proof}
    Verified by computer using SnapPy \cite{SnapPy}. All the knots $K$ and $K'$ listed in \Cref{tab:mutants} are hyperbolic. Each knot $K$ has a mutant $K''$ whose exterior has a triangulation combinatorially isomorphic to that of the counterpart $K'$. Thus the exteriors of $K''$ and $K'$ are homeomorphic, and hence $K''$ and $K'$ are equivalent up to mirror image by \cite{GL:89}. The mutation is positive, except for $K = 19nh_{026425618}$, for which we found only a negative one.
\end{proof}

The search for \Cref{prop:mutants} was performed as follows. Since mutation preserves the hyperbolic volume \cite{Rub:87}, for each of the $29$ knots $K$ in \Cref{tab:non-slice}, we first listed the ribbon knots of \cite{DG:25} with the same volume as $K$, using the volumes computed there. For the following four knots, $18nh_{02065345}$, $18nh_{02065347}$, $18nh_{18633098}$ and $19nh_{151105455}$, no such knot was found, and hence they were dropped from the search. For each of the other $25$ knots, one to three such knots were found. We produced diagrams of $K$ by random Reidemeister moves, searched each of them for circles meeting the diagram in four points, and applied the three mutations along each of them. We compared each resulting knot with these ribbon knots by the isometry signature of the exterior, and for a match, verified that the two exteriors have combinatorially isomorphic triangulations. The search for each knot stopped at the first positive mutation or after $240$ seconds, and was repeated for up to $900$ seconds when only negative ones were found.

Up to mirror image, two of the four knots that were dropped from the search, $K_1 = 18nh_{02065345}$ and $K_2 = 18nh_{02065347}$, are positive mutants of each other, and each of them is a positive mutant of both $K_3 = 18nh_{02065346}$ and $K_4 = 18nh_{02065348}$. The knots $K_3$ and $K_4$ are topologically slice and of unknown smooth slice status \cite{DG:25}, and have $r(K_3) = r(K_4) = 1$, so they are not in \Cref{tab:non-slice}. If $K_3$ or $K_4$ turns out to be ribbon, then $K_1$ and $K_2$ are also positive mutants of a ribbon knot. Since the list of \cite{DG:25} stops at $19$ crossings, there could be ribbon mutants of the four knots with more crossings.

\begin{rem}
\label{rem:conway}
    The Conway knot $C = 11n_{34}$ is the generalized Conway knot $C_{2, 1}$ of \cite[Figure 2]{GP:26}. It is topologically slice, as it has trivial Alexander polynomial, and is a positive mutant of the ribbon Kinoshita--Terasaka knot $11n_{42}$. Piccirillo \cite{Pic:20} showed that $C$ is not smoothly slice, using a knot with the same $0$-trace as $C$ and nonzero Rasmussen invariant. Golla and Pinz\'{o}n-Caicedo further showed that $C_{2, n}$ has infinite order in the smooth concordance group for every $n \neq 0$ \cite[Theorems 1.1 and 1.3]{GP:26}. This is not detected by \Cref{cor:r-slice}, since $r(C) = 1$ over each of $\QQ$, $\FF_3$ and $\FF_5$. It is natural to ask whether the $F_k$-operators on $\sl_N$ homology for $N \geq 3$ can improve \Cref{prop:non-slice}, and in particular, whether they can show directly that $C$ is not smoothly slice.
\end{rem}

\appendix
\section{Proof of \texorpdfstring{\Cref{thm:induction}}{Theorem \ref{thm:induction}}}
\label{sec:quadratic}

In this appendix, we prove \Cref{thm:induction} of \Cref{subsubsec:induction-nonlinear}, which gives the induction $\Ind_\fra$ along a morphism $\fra$ of dgas that is not necessarily linear. The idea is to consider the transpose $\fra^\trans_{\mathrm{lin}}$ of the linear part $\fra_{\mathrm{lin}}$ of $\fra$, given by the same formula as \eqref{eqn:fra-transpose}, and measure how it fails to satisfy the properties that hold when $\fra$ is linear.

\subsection{Hom-complexes and compatible operators}
\label{subsec:quadratic-hom}

In this subsection, we let $A$ be an arbitrary linear dga over $B$, with Koszul dual $\kd{A}$ and canonical twisting cochain $\tau$. Let $C$ or $C_1, C_2$ be arbitrary bounded $A$-modules with differential $d$. The strict $\kos$-extension $\kos(C) = (C \kd{A}, D)$ has $D = d + d^! + \tau$. We write
\[
    \mcH := \uHom_{\kd{A}}(\kos(C_1), \kos(C_2))
\]
for the Hom-complex, and $\Phi$ for its elements. For $a \in A$, define operators $L_a$ and $R_a$ on $\mcH$ by $L_a(\Phi) := a \Phi$ and $R_a(\Phi) := (-1)^{|a||\Phi|}\, \Phi a$, where $a$ acts on $\kos(C_2)$ and on $\kos(C_1)$, respectively. Note that $[L_a, R_b] = 0$ for $a, b \in A$ by associativity. Similarly, we define $L_\zeta$ and $R_\zeta$ for $\zeta \in \kd{A}$, where $L_\zeta = R_\zeta$ since elements of $\mcH$ are $\kd{A}$-linear. We thus abbreviate $L_\zeta$ as $\zeta$. 

\begin{defn}
\label{def:compatible-operators}
    A family $E$ of homogeneous operators $E_C$ on $\kos(C)$ of the same bidegree, one for each bounded $A$-module $C$, is \emph{compatible with the actions of $A$ and $\kd{A}$} if for every $a \in A$ and $\zeta \in \kd{A}$, there are elements $[E, a] \in A$ and $[E, \zeta] \in \kd{A}$ whose actions on $\kos(C)$ are $[E_C, a]$ and $[E_C, \zeta]$ for every $C$. We then simply call $E$ a \emph{compatible operator}. For $\Phi \in \mcH$, we put $\ad_E(\Phi) := [E, \Phi] = E_{C_2} \Phi - (-1)^{|E||\Phi|}\, \Phi E_{C_1}$ as in \eqref{eqn:partial}. We simply write $E$ for $E_C$ when $C$ is clear from the context.
\end{defn}

For instance, $D$ and each $b \in A$, acting on every $\kos(C)$, are compatible operators. Indeed, for $a \in A$ and $\zeta \in \kd{A}$, we have $[D, a] = d(a)$ and $[D, \zeta] = d^!(\zeta)$ by \Cref{prop:strict-dual}, and $[b, a] = [b, \zeta] = 0$. 

\begin{lem}
\label{lem:compatible-operators}
    Let $E$ and $F$ be compatible operators.
    \begin{enumerate}
        \item The family $[E, F]$ of the operators $[E_C, F_C]$ is again a compatible operator.
        \item $\ad_E$ is an operator on $\mcH$, and for $a \in A$ and $\zeta \in \kd{A}$,
        \[
        \begin{gathered}
            [\ad_E, \ad_F] = \ad_{[E, F]}, \\
            [\ad_E, L_a] = L_{[E, a]},
            \qquad
            [\ad_E, R_a] = R_{[E, a]},
            \qquad
            [\ad_E, L_\zeta] = L_{[E, \zeta]} .
        \end{gathered}
        \]
    \end{enumerate}
\end{lem}

\begin{proof}
    (1) For $\zeta \in \kd{A}$, the graded Jacobi identity gives
    \[
        [[E, F], \zeta] = [E, [F, \zeta]] - (-1)^{|E||F|}\, [F, [E, \zeta]],
    \]
    whose right-hand side is the action of one element of $\kd{A}$ on every $\kos(C)$, and the same holds for $a \in A$ in place of $\zeta$.

    (2) Let $\Phi \in \mcH$. As in the proof of \Cref{prop:hom-complex}, the graded Jacobi identity shows that $\ad_E(\Phi) = [E, \Phi]$ is $\kd{A}$-linear, since $[E, \zeta] \in \kd{A}$ for every $\zeta \in \kd{A}$. The first displayed identity is the graded Jacobi identity, and the other three follow from the graded Leibniz rule.
\end{proof}

\subsection{Setup for \texorpdfstring{\Cref{thm:induction}}{Theorem \ref{thm:induction}}}
\label{subsec:quadratic-setup}

We now fix the setting of \Cref{thm:induction} and the notation, starting with the dgas. Let $\fra\colon \bar{A} \to A$ be a morphism of dgas over $\fri\colon \bar{B} \to B$, where $A$ and $\bar{A}$ satisfy \eqref{cond:degrees}, that is, every generator of $A$ and of $\bar{A}$ has homological degree $-1$ or $-2$. As in \Cref{subsec:induction}, $B$-modules are regarded as $\bar{B}$-modules through $\fri$. The generators of $A$ are $\xi_j$ of degree $-1$ and $u_\mu$ of degree $-2$. Their duals in $\kd{A}$ are $y_j$, which is even, and $z_\mu$, which is odd, and $\del{j}$ is the partial derivative with respect to $y_j$, as in \Cref{subsec:quadratic-hom}. Similarly, $\bar{\xi}_i$ and $\bar{u}_\lambda$ are the generators of $\bar{A}$, $\bar{y}_i$ and $\bar{z}_\lambda$ are their duals, and $\bar{\partial}_i$ is the partial derivative with respect to $\bar{y}_i$. We fix total orders on the generators of $A$ and of $\bar{A}$, so that for multi-exponents $J$, $\hat{\alpha}^J$ is a monomial in $y_j$ and $z_\mu$. Since there is no generator in degree $0$ or $-3$, the differentials are
\begin{equation}
\label{eqn:two-degrees}
    d(\xi_j) = c_j, \quad d(u_\mu) = \sum_j b_{\mu j}\, \xi_j,
    \qquad
    d^!(y_j) = \sum_\mu b_{\mu j}\, z_\mu, \quad d^!(z_\mu) = 0 ,
\end{equation}
with $c_j, b_{\mu j} \in B$. Likewise $\bar{d}(\bar{\xi}_i) = \bar{c}_i$ and $\bar{d}(\bar{u}_\lambda) = \sum_i \bar{b}_{\lambda i}\, \bar{\xi}_i$ with $\bar{c}_i, \bar{b}_{\lambda i} \in \bar{B}$, and $\bar{d}^{!}$ is given by the same formulas with bars. Since $d^!$ and $\bar{d}^{!}$ vanish on the odd dual generators, \Cref{prop:dd-coords} gives
\begin{equation}
\label{eqn:dd-coords-app}
    d^! = \sum_j d^!(y_j)\, \del{j},
    \qquad
    \bar{d}^{!} = \sum_i \bar{d}^{!}(\bar{y}_i)\, \bar{\partial}_i .
\end{equation}
The canonical twisting cochains of $A$ and $\bar{A}$ (\Cref{def:tau}) are
\[
    \tau = \sum_j \xi_j \otimes y_j + \sum_\mu u_\mu \otimes z_\mu \in A \otimes_B \kd{A} ,
    \qquad
    \bar{\tau} = \sum_i \bar{\xi}_i \otimes \bar{y}_i + \sum_\lambda \bar{u}_\lambda \otimes \bar{z}_\lambda \in \bar{A} \otimes_{\bar{B}} \kd{\bar{A}} .
\]

Since $\fra$ preserves bidegrees and the generators of $A$ and $\bar{A}$ lie in negative degrees, we may write
\begin{equation}
\label{eqn:fra-quadratic-app}
    \fra(\bar{\xi}_i) = \sum_j p_{ij}\, \xi_j,
    \qquad
    \fra(\bar{u}_\lambda) = \sum_\mu p_{\lambda\mu}\, u_\mu + Q_\lambda,
    \qquad
    Q_\lambda = \sum_{j < k} q^\lambda_{jk}\, \xi_j \xi_k ,
\end{equation}
where $p_{ij}, p_{\lambda\mu}, q^\lambda_{jk} \in B$. Thus $\fra$ is at most quadratic, and linear exactly when every $q^\lambda_{jk}$ vanishes. We extend the coefficients $q^\lambda_{jk}$ antisymmetrically by $q^\lambda_{kj} := -q^\lambda_{jk}$ and $q^\lambda_{jj} := 0$, and put
\begin{equation}
\label{eqn:e-lambda}
    e^\lambda_j := - \sum_k q^\lambda_{jk}\, c_k 
    \, \in \, B,
\end{equation}
so that
\[
    d(Q_\lambda) = \sum_{j<k} q^\lambda_{jk}(c_j \xi_k - \xi_j c_k) = \sum_j e^\lambda_j\, \xi_j .
\]
Comparing the constant terms of $\fra(\bar{d}(\bar{\xi}_i)) = d(\fra(\bar{\xi}_i))$, and the coefficients of $\xi_j$ in $\fra(\bar{d}(\bar{u}_\lambda)) = d(\fra(\bar{u}_\lambda))$, gives
\begin{equation}
\label{eqn:fra-chain-quadratic}
    \fri(\bar{c}) = p\, c,
    \qquad
    \big( \fri(\bar{b})\, p - p\, b \big)_{\lambda j} = e^\lambda_j ,
\end{equation}
the second because $d(Q_\lambda) = \sum_j e^\lambda_j\, \xi_j$. Here, as in \eqref{eqn:fra-chain}, $c$ and $\bar{c}$ are the column vectors $(c_j)$ and $(\bar{c}_i)$, $b$ and $\bar{b}$ are the matrices $(b_{\mu j})$ and $(\bar{b}_{\lambda i})$, $p$ is the matrix with the entries $p_{ij}$ and $p_{\lambda\mu}$, and $\fri$ is applied entrywise. 

The strict $\kos$-extension of $C$ along $\fra$ is $\kos_\fra(C) = (C \otimes_{\bar{B}} \kd{\bar{A}}, D_\fra)$ with $D_\fra = d + \bar{d}^{!} + \fra_*(\bar{\tau})$ (\Cref{prop:restriction-dual}). We write
\[
    \mcH := \uHom_{\kd{A}}(\kos(C_1), \kos(C_2)),
    \qquad
    \mcH_\fra := \uHom_{\kd{\bar{A}}}(\kos_\fra(C_1), \kos_\fra(C_2))
\]
for the Hom-complexes. As in \Cref{subsec:quadratic-hom}, we have the operators $L_a$ and $R_a$ for $a \in A$ and $L_\zeta$ for $\zeta \in \kd{A}$ on $\mcH$, and the operator $\ad_E$ on $\mcH$ for any compatible operator $E$, and \Cref{lem:compatible-operators} holds for them. Everything holds similarly for $\mcH_\fra$, with $\kos_\fra(C)$ and $\kd{\bar{A}}$ in place of $\kos(C)$ and $\kd{A}$. 

Each $\Phi \in \mcH$ is written as $\Phi = \sum_J \varphi_J\, \hat{\alpha}^J$ with $B$-linear maps $\varphi_J\colon C_1 \to C_2$ (\Cref{lem:A-dual-linear-form}). The partial derivative $\del{j}$, acting on the factor $\kd{A}$ of every $\kos(C)$, is a compatible operator. Indeed, for $a \in A$ and $\zeta \in \kd{A}$, we have $[\del{j}, a] = 0$, and $[\del{j}, \zeta] = \del{j}(\zeta)$. Hence $\ad_{\del{j}}(\Phi) = \sum_J \varphi_J\, \del{j}(\hat{\alpha}^J)$, since $\del{j}$ commutes with each $\varphi_J$. That is, $\ad_{\del{j}}$ differentiates the coefficients of $\Phi$, and we also write $\del{j}(\Phi) := \ad_{\del{j}}(\Phi)$.

From \eqref{eqn:two-degrees}, \eqref{eqn:dd-coords-app} and \Cref{lem:partial}, we have
\begin{equation}
\label{eqn:D-xi-del-app}
    [D, \xi_j] = c_j,
    \qquad
    [D, \del{j}] = -\xi_j
\end{equation}
as operators on every $\kos(C)$.

The operators $L_{\xi_j}$, $R_{\xi_j}$ and $\ad_{\del{j}}$ on $\mcH$ satisfy the following relations, which will be used in \Cref{subsec:quadratic-defect}.

\begin{lem}
\label{lem:xi-del}
    As operators on $\mcH$, the following hold.
    \begin{enumerate}
        \item The operators $L_{\xi_j}$, $R_{\xi_j}$ and $\ad_{\del{j}}$ pairwise commute.
        \item $[\ad_D, L_{\xi_j}] = [\ad_D, R_{\xi_j}] = c_j$ and $[\ad_D, \ad_{\del{j}}] = -\ad_{\xi_j}$.
    \end{enumerate}
\end{lem}

\begin{proof}
    We use \Cref{lem:compatible-operators}.

    (1) As operators on every $\kos(C)$, $\xi_j$ and $\xi_k$ commute since $A$ is graded-commutative, $\del{j}$ and $\del{k}$ commute, and $\xi_j$ and $\del{k}$ commute since they act on different factors. So $\ad_{\del{j}}$ commutes with $\ad_{\del{k}}$, $L_{\xi_k}$ and $R_{\xi_k}$ by these identities. Since $\xi_j$ and $\xi_k$ commute, so do $L_{\xi_j}$ and $L_{\xi_k}$, and $R_{\xi_j}$ and $R_{\xi_k}$. Finally, $L_{\xi_j}$ and $R_{\xi_k}$ commute by associativity.

    (2) By \eqref{eqn:D-xi-del-app} and \Cref{lem:compatible-operators}~(2),
    \[
        [\ad_D, L_{\xi_j}] = L_{[D, \xi_j]} = L_{c_j} ,
    \]
    and likewise for $R_{\xi_j}$, and $[\ad_D, \ad_{\del{j}}] = \ad_{[D, \del{j}]} = -\ad_{\xi_j}$.
\end{proof}

\subsection{Transpose of the linear part}
\label{subsec:quadratic-transpose}

In the notation of \eqref{eqn:fra-quadratic-app}, let $\fra_{\mathrm{lin}}\colon \bar{A} \to A$ be the \emph{linear part} of $\fra$, that is, the map of graded algebras over $\fri$ given by $\fra_{\mathrm{lin}}(\bar{\xi}_i) := \sum_j p_{ij}\, \xi_j$ and $\fra_{\mathrm{lin}}(\bar{u}_\lambda) := \sum_\mu p_{\lambda\mu}\, u_\mu$. Its transpose is the map of graded $B$-algebras $\fra^\trans_{\mathrm{lin}}\colon \kd{A} \to B \otimes_{\bar{B}} \kd{\bar{A}}$ given by the same formula as \eqref{eqn:fra-transpose},
\begin{equation}
\label{eqn:fra-transpose-app}
    \fra^\trans_{\mathrm{lin}}(y_j) := \sum_i p_{ij} \otimes \bar{y}_i,
    \qquad
    \fra^\trans_{\mathrm{lin}}(z_\mu) := \sum_\lambda p_{\lambda\mu} \otimes \bar{z}_\lambda .
\end{equation}
It carries $Z$ to $\bar{Z}$. If $\fra$ is linear, then $\fra_{\mathrm{lin}} = \fra$, and $\fra^\trans_{\mathrm{lin}}$ is the transpose of \Cref{prop:transpose}. In general, $\fra_{\mathrm{lin}}$ is not a morphism of dgas, and $\fra^\trans_{\mathrm{lin}}$ is not a morphism of curved dgas. The following lemma shows the failure of $\fra^\trans_{\mathrm{lin}}$ to be a chain map. (Compare \Cref{prop:transpose}.)

\begin{lem}
\label{lem:transpose-defect} \
    \begin{enumerate}
        \item For every $i$,
        \[
            \bar{\partial}_i \circ \fra^\trans_{\mathrm{lin}} = \sum_j p_{ij}\, \fra^\trans_{\mathrm{lin}} \circ \del{j}
        \]
        as maps $\kd{A} \to B \otimes_{\bar{B}} \kd{\bar{A}}$, where $\bar{\partial}_i$ acts on $B \otimes_{\bar{B}} \kd{\bar{A}}$ through the factor $\kd{\bar{A}}$.
        \item We have
        \[
            [d^!, \fra^\trans_{\mathrm{lin}}]
            = \sum_\lambda \bar{z}_\lambda\, \fra^\trans_{\mathrm{lin}} \circ \Big( \sum_j e^\lambda_j\, \del{j} \Big)
        \]
        as maps $\kd{A} \to B \otimes_{\bar{B}} \kd{\bar{A}}$, where $[d^!, \fra^\trans_{\mathrm{lin}}] = \bar{d}^{!} \fra^\trans_{\mathrm{lin}} - \fra^\trans_{\mathrm{lin}} d^!$ as in \eqref{eqn:partial}, and $\bar{z}_\lambda$ acts by left multiplication. If $\fra$ is linear, the right-hand side is zero.
    \end{enumerate}
\end{lem}

\begin{proof}
    (1) Since $\bar{\partial}_i$ and $\del{j}$ are even derivations and $\fra^\trans_{\mathrm{lin}}$ is multiplicative, both sides, as maps $\delta\colon \kd{A} \to B \otimes_{\bar{B}} \kd{\bar{A}}$, are $B$-linear and satisfy the $\fra^\trans_{\mathrm{lin}}$-twisted Leibniz rule $\delta(\zeta \zeta') = \delta(\zeta)\, \fra^\trans_{\mathrm{lin}}(\zeta') + \fra^\trans_{\mathrm{lin}}(\zeta)\, \delta(\zeta')$. So it suffices to compare them on the generators. On $y_{j'}$ both sides are $p_{ij'}$, since $\fra^\trans_{\mathrm{lin}}(y_{j'}) = \sum_{i'} p_{i'j'} \otimes \bar{y}_{i'}$. On $z_\mu$ both sides vanish, since $\fra^\trans_{\mathrm{lin}}(z_\mu) = \sum_\lambda p_{\lambda\mu} \otimes \bar{z}_\lambda$ and $\del{j}(z_\mu) = 0$.

    (2) Expanding $d^!$ and $\bar{d}^{!}$ by \eqref{eqn:dd-coords-app}, we get
    \begin{align*}
        [d^!, \fra^\trans_{\mathrm{lin}}]
        &= \sum_j \Big( \sum_i p_{ij}\, \bar{d}^{!}(\bar{y}_i) - \fra^\trans_{\mathrm{lin}}\big( d^!(y_j) \big) \Big)\, \fra^\trans_{\mathrm{lin}} \circ \del{j} \\
        &= \sum_{j, \lambda} \Big( \sum_i \fri(\bar{b}_{\lambda i})\, p_{ij} - \sum_\mu p_{\lambda\mu}\, b_{\mu j} \Big)\, \bar{z}_\lambda\, \fra^\trans_{\mathrm{lin}} \circ \del{j} \\
        &= \sum_\lambda \bar{z}_\lambda\, \fra^\trans_{\mathrm{lin}} \circ \Big( \sum_j e^\lambda_j\, \del{j} \Big) ,
    \end{align*}
    the first step by (1) and the multiplicativity of $\fra^\trans_{\mathrm{lin}}$, that is, $\fra^\trans_{\mathrm{lin}} \circ \zeta = \fra^\trans_{\mathrm{lin}}(\zeta)\, \fra^\trans_{\mathrm{lin}}$ for $\zeta \in \kd{A}$ acting by left multiplication, the second by \eqref{eqn:two-degrees} and \eqref{eqn:fra-transpose-app}, and the third by \eqref{eqn:fra-chain-quadratic} and the $B$-linearity of $\fra^\trans_{\mathrm{lin}}$.

    The case when $\fra$ is linear is obvious, since every $q^\lambda_{jk}$ vanishes.
\end{proof}

The following lemma shows the failure of $\fra^\trans_{\mathrm{lin}}$ to respect the twisting cochains. (Compare \Cref{lem:tau-dual}.)

\begin{lem}
\label{lem:tau-defect}
    In $A \otimes_{\bar{B}} \kd{\bar{A}}$,
    \[
        \fra(\bar{\tau}) - \fra^\trans_{\mathrm{lin}}(\tau) = \sum_\lambda Q_\lambda \otimes \bar{z}_\lambda .
    \]
    If $\fra$ is linear, the right-hand side is zero.
\end{lem}

\begin{proof}
    Applying $\fra^\trans_{\mathrm{lin}}$ to the second factor of $\tau$ and using \eqref{eqn:fra-transpose-app}, we get
    \[
        \fra^\trans_{\mathrm{lin}}(\tau) = \sum_i \Big( \sum_j p_{ij}\, \xi_j \Big) \otimes \bar{y}_i + \sum_\lambda \Big( \sum_\mu p_{\lambda\mu}\, u_\mu \Big) \otimes \bar{z}_\lambda ,
    \]
    which differs from $\fra(\bar{\tau})$ by $\sum_\lambda Q_\lambda \otimes \bar{z}_\lambda$ by \eqref{eqn:fra-quadratic-app}. The case when $\fra$ is linear is obvious.
\end{proof}

Hereafter, we drop the subscript and simply write $\fra^\trans$ for $\fra^\trans_{\mathrm{lin}}$.

\subsection{Measuring the defects}
\label{subsec:quadratic-defect}

For a $B$-linear map $f\colon \kd{A} \to \kd{A}$ or $f\colon \kd{A} \to B \otimes_{\bar{B}} \kd{\bar{A}}$, we write $f_*$ for the induced map $\mcH \to \mcH$ or $\mcH \to \mcH_\fra$, given by $f_*(\Phi) := \sum_J (-1)^{|f||\varphi_J|}\, \varphi_J\, f(\hat{\alpha}^J)$ for $\Phi = \sum_J \varphi_J\, \hat{\alpha}^J$. In particular, the transpose $\fra^\trans$ of \eqref{eqn:fra-transpose-app} induces
\[
    \fra^\trans_*\colon \mcH \to \mcH_\fra,
    \qquad
    \Phi = \sum_J \varphi_J\, \hat{\alpha}^J \mapsto \sum_J \varphi_J\, \fra^\trans(\hat{\alpha}^J) .
\]
Note also that $\ad_{d^!} = (d^!)_*$ and $\ad_{\del{j}} = (\del{j})_*$.

We measure the failure of $\fra^\trans_*$ to be a chain map between the Hom-complexes. (Compare \Cref{prop:transpose-chain}.) For each generator $\bar{u}_\lambda$ of $\bar{A}$ of degree $-2$, define the operator $\mcG_\lambda$ on $\mcH$ of homological degree $-2$ by
\begin{equation}
\label{eqn:G-app}
    \mcG_\lambda := \sum_j e^\lambda_j\, \ad_{\del{j}} + \ad_{Q_\lambda} ,
\end{equation}
that is, $\mcG_\lambda(\Phi) = \sum_j e^\lambda_j\, \del{j}(\Phi) + [Q_\lambda, \Phi]$. Equivalently, with the even compatible operator on every $\kos(C)$
\begin{equation}
\label{eqn:G-lambda-app}
    G_\lambda := \sum_j e^\lambda_j\, \del{j} + Q_\lambda
\end{equation}
we have $\mcG_\lambda = \ad_{G_\lambda}$. 

\begin{lem}
\label{lem:induction-defect}
    As maps $\mcH \to \mcH_\fra$,
    \begin{equation}
    \label{eqn:induction-defect}
        [\ad_D, \fra^\trans_*] = \sum_\lambda \bar{z}_\lambda\, \fra^\trans_*\, \mcG_\lambda ,
    \end{equation}
    where $[\ad_D, \fra^\trans_*] = \ad_{D_\fra} \fra^\trans_* - \fra^\trans_* \ad_D$ as in \eqref{eqn:partial}. If $\fra$ is linear, the right-hand side is zero.
\end{lem}

\begin{proof}
    Regarding $\tau$ and $\fra_*(\bar{\tau})$ as operators, $D = d + d^! + \tau$ and $D_\fra = d + \bar{d}^{!} + \fra_*(\bar{\tau})$ give $\ad_D = \ad_d + \ad_{d^!} + \ad_\tau$ and $\ad_{D_\fra} = \ad_d + \ad_{\bar{d}^{!}} + \ad_{\fra_*(\bar{\tau})}$. Since $d$ acts on the module factor and $\fra^\trans_*$ is multiplicative on $\kd{A}$-linear operators, $\fra^\trans_* \ad_d = \ad_d\, \fra^\trans_*$ and $\fra^\trans_* \ad_\tau = \ad_{\fra^\trans_*(\tau)}\, \fra^\trans_*$. Hence
    \[
        [\ad_D, \fra^\trans_*] = [\ad_{d^!}, \fra^\trans_*] + \big( \ad_{\fra_*(\bar{\tau})} - \ad_{\fra^\trans_*(\tau)} \big)\, \fra^\trans_* ,
    \]
    where $[\ad_{d^!}, \fra^\trans_*] = \ad_{\bar{d}^{!}}\, \fra^\trans_* - \fra^\trans_* \ad_{d^!}$ as in \eqref{eqn:partial}.

    \begin{claim}[Claim 1]
        The first term is $\sum_\lambda \bar{z}_\lambda\, \fra^\trans_* \sum_j e^\lambda_j\, \ad_{\del{j}}$.
    \end{claim}
    Since $d^!$, $\bar{d}^{!}$ and $\fra^\trans$ only act on the $\kd{A}$- and $\kd{\bar{A}}$-factors, we have
    \[
        [\ad_{d^!}, \fra^\trans_*]
        = [d^!, \fra^\trans]_*
        = \sum_\lambda \bar{z}_\lambda\, \fra^\trans_* \sum_j e^\lambda_j\, \ad_{\del{j}}
    \]
    by \Cref{lem:transpose-defect}~(2).

    \begin{claim}[Claim 2]
        The second term is $\sum_\lambda \bar{z}_\lambda\, \fra^\trans_* \ad_{Q_\lambda}$.
    \end{claim}
    By \Cref{lem:tau-defect},
    \[
        \ad_{\fra_*(\bar{\tau})} - \ad_{\fra^\trans_*(\tau)}
        = \ad_{(\fra(\bar{\tau}) - \fra^\trans(\tau))_*}
        = \sum_\lambda \ad_{Q_\lambda \bar{z}_\lambda} .
    \]
    Since $\bar{z}_\lambda$ commutes with $Q_\lambda$ and with every element of $\mcH_\fra$, we have $\ad_{Q_\lambda \bar{z}_\lambda} = \bar{z}_\lambda\, \ad_{Q_\lambda}$. Moreover, $\ad_{Q_\lambda} \fra^\trans_* = \fra^\trans_* \ad_{Q_\lambda}$, since $Q_\lambda$ only acts on the module factor. This gives the claim.

    By \eqref{eqn:G-app}, the sum of the two terms is the right-hand side of \eqref{eqn:induction-defect}. The case when $\fra$ is linear is obvious.
\end{proof}

\begin{lem}
\label{lem:G-cycle}
    As operators on $\mcH$,
    \begin{enumerate}
        \item $[\ad_D, \mcG_\lambda] = 0$,
        \item $[\mcG_{\lambda_1}, \mcG_{\lambda_2}] = 0$ for all $\lambda_1, \lambda_2$.
    \end{enumerate}
\end{lem}

\begin{proof}
    We use $\mcG_\lambda = \ad_{G_\lambda}$ with \eqref{eqn:G-lambda-app}.

    (1) By \Cref{lem:compatible-operators}~(2), $[\ad_D, \mcG_\lambda] = \ad_{[D, G_\lambda]}$. Here $[D, G_\lambda] = -\sum_j e^\lambda_j\, \xi_j + d(Q_\lambda) = 0$, since $[D, \del{j}] = -\xi_j$ by \eqref{eqn:D-xi-del-app}, and $d(Q_\lambda) = \sum_j e^\lambda_j\, \xi_j$.

    (2) As operators on every $\kos(C)$, $G_{\lambda_1}$ and $G_{\lambda_2}$ commute, since the operators $\del{j}$ commute with each other, every $Q_\lambda$ is an even element of $A$, and $\del{j}$ and $Q_\lambda$ act on different factors. Hence $[\mcG_{\lambda_1}, \mcG_{\lambda_2}] = \ad_{[G_{\lambda_1}, G_{\lambda_2}]} = 0$ by \Cref{lem:compatible-operators}~(2).
\end{proof}

\Cref{lem:G-cycle}~(1) shows that $\mcG_\lambda$ is a chain map from $\mcH$ to itself. We further show that this is null-homotopic. For each generator $\bar{u}_\lambda$ of $\bar{A}$, define the operator $\mcP_\lambda$ on $\mcH$ of homological degree $-3$ by
\begin{equation}
\label{eqn:P-app}
    \mcP_\lambda := \sum_{j < k} q^\lambda_{jk} \big( L_{\xi_j} \ad_{\del{k}} - \ad_{\del{j}} R_{\xi_k} \big) ,
\end{equation}
that is, $\mcP_\lambda(\Phi) = \sum_{j < k} q^\lambda_{jk} \big( \xi_j\, \del{k}(\Phi) + (-1)^{|\Phi| + 1} \del{j}(\Phi)\, \xi_k \big)$. 

\begin{lem}
\label{lem:GP}
    As operators on $\mcH$,
    \begin{enumerate}
        \item $[\ad_D, \mcP_\lambda] = \mcG_\lambda$,
        \item $[\mcG_{\lambda_1}, \mcP_{\lambda_2}] = 0$ for all $\lambda_1, \lambda_2$.
    \end{enumerate}
\end{lem}

\begin{proof}
    (1) Applying \Cref{lem:xi-del}~(2) to the two terms of \eqref{eqn:P-app} gives
    \[
        [\ad_D, \mcP_\lambda]
        = \sum_{j<k} q^\lambda_{jk} \big( c_j\, \ad_{\del{k}} - c_k\, \ad_{\del{j}} \big)
        + \sum_{j<k} q^\lambda_{jk} \big( L_{\xi_j} \ad_{\xi_k} + \ad_{\xi_j} R_{\xi_k} \big) .
    \]
    The first sum is $\sum_k e^\lambda_k\, \ad_{\del{k}}$ by the antisymmetry of $q^\lambda$ and \eqref{eqn:e-lambda}. The second sum is $\ad_{Q_\lambda}$, since $L_{\xi_j} \ad_{\xi_k} + \ad_{\xi_j} R_{\xi_k} = \ad_{\xi_j \xi_k}$ by the graded Leibniz rule. Hence $[\ad_D, \mcP_\lambda] = \mcG_\lambda$ by \eqref{eqn:G-app}.

    (2) Recall that $\mcG_{\lambda_1} = \ad_{G_{\lambda_1}}$ with \eqref{eqn:G-lambda-app}. As an operator on every $\kos(C)$, $G_{\lambda_1}$ commutes with every $\xi_k$ and $\del{k}$. So \Cref{lem:compatible-operators}~(2) gives $[\mcG_{\lambda_1}, L_{\xi_k}] = [\mcG_{\lambda_1}, R_{\xi_k}] = [\mcG_{\lambda_1}, \ad_{\del{k}}] = 0$, and hence $[\mcG_{\lambda_1}, \mcP_{\lambda_2}] = 0$ by \eqref{eqn:P-app}.
\end{proof}

\subsection{Definition of \texorpdfstring{$\Ind_\fra$}{the induction}}
\label{subsec:quadratic-induction}

Now we define the induction. \Cref{lem:induction-defect} reads,
\[
    \ad_{D_\fra}\, \fra^\trans_* = \fra^\trans_* \big( \ad_D + \sum_\lambda \bar{z}_\lambda\, \mcG_\lambda \big).
\]
This suggests that by twisting the differential of $\mcH$ as $\ad_D + \sum_\lambda \bar{z}_\lambda\, \mcG_\lambda$, $\fra^\trans_*$ would be a chain map. Moreover, by \Cref{lem:GP}~(1), each $\mcG_\lambda = [\ad_D, \mcP_\lambda]$ is a boundary in the $\End$-complex of $\mcH$, which suggests that an isomorphism intertwines $\ad_D$ with the twisted differential, as in \Cref{lem:product-lift}. We make this precise as follows.

Let $M$ be the number of generators $\bar{u}_\lambda$ of $\bar{A}$ of degree $-2$, and number them as $\bar{u}_1, \ldots, \bar{u}_M$ following the fixed order. Put
\[
    \mcH_{\bar{\bfz}} := B[\bar{z}_1, \ldots, \bar{z}_M] \otimes_B \mcH ,
\]
where $B[\bar{z}_1, \ldots, \bar{z}_M]$ is the free graded-commutative $B$-algebra on odd generators $\bar{z}_\lambda$ of the same bidegrees as $\bar{z}_\lambda \in \kd{\bar{A}}$. We let $\bar{z}_\lambda$ act on $\mcH_{\bar{\bfz}}$ by left multiplication, and extend each operator $X$ on $\mcH$ to $\mcH_{\bar{\bfz}}$ by the Koszul rule, so that $[X, \bar{z}_\lambda] = 0$. Then every relation among operators on $\mcH$ obtained so far remains valid on $\mcH_{\bar{\bfz}}$. We also extend $\fra^\trans_*$ to a $B[\bar{z}_1, \ldots, \bar{z}_M]$-linear map $\mcH_{\bar{\bfz}} \to \mcH_\fra$, where $\bar{z}_\lambda$ acts on $\mcH_\fra$ by the left multiplication by $\bar{z}_\lambda \in \kd{\bar{A}}$. Since $\ad_{D_\fra}$ anticommutes with the left multiplication by $\bar{z}_\lambda$ on $\mcH_\fra$, as $\bar{d}^{!}(\bar{z}_\lambda) = 0$ by \eqref{eqn:two-degrees}, \Cref{lem:induction-defect} also holds as maps $\mcH_{\bar{\bfz}} \to \mcH_\fra$.

For $0 \leq \lambda \leq M$, define the odd operator $\mcD_\lambda$ on $\mcH_{\bar{\bfz}}$, and for $1 \leq \lambda \leq M$, the even operator $\mcT_\lambda$, by
\[
    \mcD_\lambda := \ad_D + \sum_{\mu \leq \lambda} \bar{z}_\mu\, \mcG_\mu ,
    \qquad
    \mcT_\lambda := 1 + \bar{z}_\lambda\, \mcP_\lambda .
\]
Thus $\mcD_0 = \ad_D$ and $\mcD_\lambda = \mcD_{\lambda-1} + \bar{z}_\lambda\, \mcG_\lambda$. Since $\fra^\trans_*$ commutes with the left multiplication by $\bar{z}_\lambda$, \Cref{lem:induction-defect} reads
\begin{equation}
\label{eqn:defect-DM}
    \ad_{D_\fra}\, \fra^\trans_* = \fra^\trans_*\, \mcD_M
\end{equation}
as maps $\mcH_{\bar{\bfz}} \to \mcH_\fra$.

\begin{lem}
\label{lem:D-square}
    For $0 \leq \lambda \leq M$, we have $\mcD_\lambda^2 = 0$ on $\mcH_{\bar{\bfz}}$.
\end{lem}

\begin{proof}
    Since $\ad_D^2 = 0$, $\ad_D$ anticommutes with every $\bar{z}_\mu$, and every $\mcG_\mu$ is even, we have
    \[
        \mcD_\lambda^2
        = -\sum_{\mu \leq \lambda} \bar{z}_\mu\, [\ad_D, \mcG_\mu]
        + \sum_{\mu < \nu \leq \lambda} \bar{z}_\mu \bar{z}_\nu\, [\mcG_\mu, \mcG_\nu] .
    \]
    The two sums vanish by \Cref{lem:G-cycle}~(1) and (2), respectively.
\end{proof}

\begin{lem}
\label{lem:DT}
    For $1 \leq \lambda \leq M$, $\mcT_\lambda$ is an isomorphism of complexes of bidegree $(0, 0)$,
    \[
        \mcT_\lambda\colon (\mcH_{\bar{\bfz}}, \mcD_{\lambda-1}) \to (\mcH_{\bar{\bfz}}, \mcD_\lambda) .
    \]
\end{lem}

\begin{proof}
    Both are complexes by \Cref{lem:D-square}. The operator $\mcP_\lambda$ lowers the homological degree by $3$ and $\bar{z}_\lambda$ raises it by $3$. Likewise, $\mcP_\lambda$ has the quantum degree of $\bar{u}_\lambda$ and $\bar{z}_\lambda$ has the opposite one. So $\mcT_\lambda$ has bidegree $(0, 0)$. Since $(\bar{z}_\lambda\, \mcP_\lambda)^2 = -\bar{z}_\lambda^2\, (\mcP_\lambda)^2 = 0$, the operator $\mcT_\lambda$ has the inverse $1 - \bar{z}_\lambda\, \mcP_\lambda$. Since $\mcD_{\lambda-1}$ is odd, it anticommutes with $\bar{z}_\lambda$. Together with $\bar{z}_\lambda^2 = 0$, this gives
    \[
        \mcD_\lambda\, \mcT_\lambda - \mcT_\lambda\, \mcD_{\lambda-1}
        = \bar{z}_\lambda\, \mcG_\lambda - \bar{z}_\lambda\, [\mcD_{\lambda-1}, \mcP_\lambda] .
    \]
    By \Cref{lem:GP}~(1), $[\ad_D, \mcP_\lambda] = \mcG_\lambda$. For $\mu < \lambda$, since $\mcP_\lambda$ anticommutes with $\bar{z}_\mu$, we have $[\bar{z}_\mu\, \mcG_\mu, \mcP_\lambda] = \bar{z}_\mu\, [\mcG_\mu, \mcP_\lambda]$, which vanishes by \Cref{lem:GP}~(2). Hence $[\mcD_{\lambda-1}, \mcP_\lambda] = \mcG_\lambda$, and the difference vanishes.
\end{proof}

Put $\mcT := \mcT_M \cdots \mcT_1$. By \Cref{lem:DT} and \eqref{eqn:defect-DM}, the maps in the following diagram are chain maps:
\[
    \begin{tikzcd}[column sep=large]
        (\mcH, \ad_D) \arrow[r, hook] & (\mcH_{\bar{\bfz}}, \ad_D) \arrow[r, "\mcT"] & (\mcH_{\bar{\bfz}}, \mcD_M) \arrow[r, "\fra^\trans_*"] & (\mcH_\fra, \ad_{D_\fra}) .
    \end{tikzcd}
\]
Here, the first map is the inclusion, and the second is an isomorphism by \Cref{lem:DT}. We define the \emph{induction} along $\fra$ to be the composite, that is,
\begin{equation}
\label{eqn:Ind-product}
    \Ind_\fra \Phi := \fra^\trans_*\big( \mcT \Phi \big)
\end{equation}
for $\Phi \in \mcH$.

\begin{proof}[Proof of \Cref{thm:induction}~(1)]
    As the composite of the chain maps in the diagram above, $\Ind_\fra$ is a chain map. It remains to show that $\Ind_\fra$ has bidegree $(0, 0)$, that $\Ind_\fra \id = \id$, that it preserves constant terms, and that $\Ind_\fra = \fra^\trans_*$ if $\fra$ is linear. By \Cref{lem:DT}, every $\mcT_\lambda$ has bidegree $(0, 0)$, and so does $\Ind_\fra$. Since $\del{k}(\id) = 0$ for every $k$, we have $\mcP_\lambda(\id) = 0$, so $\mcT_\lambda \id = \id$ for every $\lambda$, and $\Ind_\fra \id = \fra^\trans_*(\id) = \id$. Since $\mcT_\lambda = 1 + \bar{z}_\lambda\, \mcP_\lambda$ for every $\lambda$, and $\fra^\trans$ sends dual generators to linear combinations of dual generators, the constant term of $\Ind_\fra \Phi = \fra^\trans_*(\mcT \Phi)$ is that of $\Phi$. If $\fra$ is linear, every $q^\lambda_{jk}$ vanishes, so $\mcP_\lambda = 0$ and $\mcT_\lambda = 1$ for every $\lambda$, giving $\Ind_\fra = \fra^\trans_*$.
\end{proof}

\subsection{Defect of \texorpdfstring{$\mcP_\lambda$}{P} under composition}
\label{subsec:quadratic-composition}

In order to prove \Cref{thm:induction}~(2) and (3), we first study the defect of $\mcP_\lambda$ under composition. For bounded $A$-modules $C$ and $C'$, write $\mcH(C, C') := \uHom_{\kd{A}}(\kos(C), \kos(C'))$, so that $\mcH = \mcH(C_1, C_2)$. Throughout this subsection and the next, let $C_3$ be another bounded $A$-module, and let $\Phi \in \mcH(C_1, C_2)$ and $\Psi \in \mcH(C_2, C_3)$.

The operators $L_a$, $R_a$, $\ad_E$ for compatible operators $E$ of \Cref{subsec:quadratic-hom}, and $\mcG_\lambda$ and $\mcP_\lambda$ of \Cref{subsec:quadratic-defect}, are defined in the same way on every $\mcH(C, C')$, and we denote them by the same symbols. We also adjoin the variables $\bar{z}_\lambda$ to obtain $\mcH_{\bar{\bfz}}(C, C')$, and define $\mcD_\lambda$ and $\mcT_\lambda$ on them, as in \Cref{subsec:quadratic-induction}. The results of \Cref{subsec:quadratic-hom,subsec:quadratic-defect,subsec:quadratic-induction} hold for them verbatim. The composition extends to a map $\mcH_{\bar{\bfz}}(C_2, C_3) \times \mcH_{\bar{\bfz}}(C_1, C_2) \to \mcH_{\bar{\bfz}}(C_1, C_3)$ by the Koszul rule,
\[
    (\bar{z}_\lambda\, \Psi)\, \Phi = \bar{z}_\lambda\, (\Psi \Phi) ,
    \qquad
    \Psi\, (\bar{z}_\lambda\, \Phi) = (-1)^{|\Psi|}\, \bar{z}_\lambda\, (\Psi \Phi) ,
\]
and $\fra^\trans_*$ is multiplicative for it. 
In \Cref{lem:D-derivation,lem:P-defect,lem:K,lem:one-step} below, $\Phi$ and $\Psi$ may also be elements of $\mcH_{\bar{\bfz}}(C_1, C_2)$ and $\mcH_{\bar{\bfz}}(C_2, C_3)$.

\begin{lem}
\label{lem:D-derivation}
    For $0 \leq \nu \leq M$, the operator $\mcD_\nu$ is an odd derivation for the composition, that is,
    \[
        \mcD_\nu(\Psi\Phi) = \mcD_\nu(\Psi)\, \Phi + (-1)^{|\Psi|}\, \Psi\, \mcD_\nu(\Phi) ,
    \]
    and $[\mcD_\nu, \ad_{\del{j}}] = -\ad_{\xi_j}$ for every $j$.
\end{lem}

\begin{proof}
    For $\ad_D$, these are the graded Leibniz rule for $\ad_D$ and \Cref{lem:xi-del}~(2). Recall that $\mcG_\mu = \ad_{G_\mu}$ with \eqref{eqn:G-lambda-app}. The even operator $\mcG_\mu$ is a derivation for the composition by the graded Leibniz rule for $\ad_{G_\mu}$, and commutes with every $\ad_{\del{j}}$ by \Cref{lem:compatible-operators}~(2), since $G_\mu$ commutes with every $\del{j}$. Hence $\bar{z}_\mu\, \mcG_\mu$ is an odd derivation for the composition, and it commutes with every $\ad_{\del{j}}$. Summing up over $\mu \leq \nu$ gives the claim.
\end{proof}

For each $\lambda$, define the $B$-bilinear map
\[
    \mcR_\lambda\colon \mcH_{\bar{\bfz}}(C_2, C_3) \times \mcH_{\bar{\bfz}}(C_1, C_2) \to \mcH_{\bar{\bfz}}(C_1, C_3)
\]
of homological degree $-3$ by
\[
    \mcR_\lambda(\Psi, \Phi) := \sum_{j<k} q^\lambda_{jk} \big( \ad_{\xi_j}(\Psi)\, \del{k}(\Phi) + (-1)^{|\Psi|} \del{j}(\Psi)\, \ad_{\xi_k}(\Phi) \big) .
\]

\begin{lem}
\label{lem:P-defect}
    $\mcP_\lambda(\Psi\Phi) = \mcP_\lambda(\Psi)\, \Phi + (-1)^{|\Psi|}\, \Psi\, \mcP_\lambda(\Phi) + \mcR_\lambda(\Psi, \Phi)$.
\end{lem}

\begin{proof}
    For $a \in A$, we have $L_a(\Psi\Phi) = L_a(\Psi)\, \Phi$ and $R_a(\Psi\Phi) = (-1)^{|a||\Psi|}\, \Psi\, R_a(\Phi)$. Using these, the graded Leibniz rule for $\ad_{\del{j}}$, and $\ad_{\del{j}} R_{\xi_k} = R_{\xi_k} \ad_{\del{j}}$ (\Cref{lem:xi-del}~(1)), \eqref{eqn:P-app} gives
    \begin{align*}
        &\mcP_\lambda(\Psi\Phi) - \mcP_\lambda(\Psi)\, \Phi - (-1)^{|\Psi|}\, \Psi\, \mcP_\lambda(\Phi) \\
        &\qquad = \sum_{j<k} q^\lambda_{jk} \big( (L_{\xi_j} - R_{\xi_j})(\Psi)\, \del{k}(\Phi) + (-1)^{|\Psi|}\, \del{j}(\Psi)\, (L_{\xi_k} - R_{\xi_k})(\Phi) \big) ,
    \end{align*}
    which is $\mcR_\lambda(\Psi, \Phi)$, since $\ad_{\xi_j} = L_{\xi_j} - R_{\xi_j}$.
\end{proof}

Next, we define the $B$-bilinear map
\[
    \mcK_\lambda\colon \mcH_{\bar{\bfz}}(C_2, C_3) \times \mcH_{\bar{\bfz}}(C_1, C_2) \to \mcH_{\bar{\bfz}}(C_1, C_3)
\]
of homological degree $-4$ by
\[
    \mcK_\lambda(\Psi, \Phi) := \sum_{j<k} q^\lambda_{jk}\, \del{j}(\Psi)\, \del{k}(\Phi) .
\]

\begin{lem}
\label{lem:K}
    For $0 \leq \nu \leq M$,
    \[
        \mcD_\nu\big( \mcK_\lambda(\Psi, \Phi) \big) = \mcK_\lambda(\mcD_\nu \Psi, \Phi) + (-1)^{|\Psi|}\, \mcK_\lambda(\Psi, \mcD_\nu \Phi) - \mcR_\lambda(\Psi, \Phi) .
    \]
\end{lem}

\begin{proof}
    Since $|\del{j}(\Psi)| \equiv |\Psi|$ modulo $2$, \Cref{lem:D-derivation} gives
    \[
        \mcD_\nu\big( \del{j}(\Psi)\, \del{k}(\Phi) \big)
        = \big( \del{j}(\mcD_\nu \Psi) - \ad_{\xi_j}(\Psi) \big)\, \del{k}(\Phi)
        + (-1)^{|\Psi|}\, \del{j}(\Psi)\, \big( \del{k}(\mcD_\nu \Phi) - \ad_{\xi_k}(\Phi) \big) .
    \]
    Summing with the coefficients $q^\lambda_{jk}$, the terms carrying $\mcD_\nu \Psi$ or $\mcD_\nu \Phi$ give the first two terms on the right-hand side of the claim, and the others give $-\mcR_\lambda(\Psi, \Phi)$.
\end{proof}

\begin{rem}
\label{rem:R-K}
    For a $B$-bilinear map $\mcF\colon \mcH_{\bar{\bfz}}(C_2, C_3) \times \mcH_{\bar{\bfz}}(C_1, C_2) \to \mcH_{\bar{\bfz}}(C_1, C_3)$ of homological degree $|\mcF|$, put
    \[
        [\mcD_\nu, \mcF](\Psi, \Phi) := \mcD_\nu\big( \mcF(\Psi, \Phi) \big) - (-1)^{|\mcF|}\, \mcF(\mcD_\nu \Psi, \Phi) - (-1)^{|\mcF| + |\Psi|}\, \mcF(\Psi, \mcD_\nu \Phi) ,
    \]
    which is the differential of $\mcF$ regarded as a map from the tensor product. Let $\mu(\Psi \otimes \Phi) := \Psi \Phi$ be the composition, and let $\mcP_\lambda$ act on the tensor product by $\mcP_\lambda \otimes 1 + 1 \otimes \mcP_\lambda$. Then \Cref{lem:P-defect} reads $\mcR_\lambda = [\mcP_\lambda, \mu]$ as in \eqref{eqn:partial}, and \Cref{lem:K} reads $[\mcD_\nu, \mcK_\lambda] = -\mcR_\lambda$. Namely, $\mcR_\lambda$ measures the failure of $\mcP_\lambda$ to be a derivation for the composition, with null-homotopy $-\mcK_\lambda$.
\end{rem}

\subsection{Functoriality up to homotopy}
\label{subsec:quadratic-functoriality}

We now measure how $\Ind_\fra$ fails to respect composition. In the following diagram, 
\[
    \begin{tikzcd}[row sep=large, column sep=large]
        \kos(C_1) \arrow[r, "\Phi"] \arrow[d, "\Ind_\fra"'] & \kos(C_2) \arrow[r, "\Psi"] \arrow[d, "\Ind_\fra"] & \kos(C_3) \arrow[d, "\Ind_\fra"] \\
        \kos_\fra(C_1) \arrow[r, "\Ind_\fra \Phi"] & \kos_\fra(C_2) \arrow[r, "\Ind_\fra \Psi"] & \kos_\fra(C_3)
    \end{tikzcd}
\]
we consider the difference $\Ind_\fra(\Psi \Phi) - (\Ind_\fra \Psi)(\Ind_\fra \Phi)$. Recall that $\Ind_\fra(\Phi) := \fra^\trans_*(\mcT \Phi)$.

\begin{lem}
\label{lem:one-step}
    For $1 \leq \lambda \leq M$,
    \[
    \begin{aligned}
        \mcT_\lambda(\Psi \Phi) - (\mcT_\lambda \Psi)(\mcT_\lambda \Phi)
        &= \bar{z}_\lambda\, \mcR_\lambda(\Psi, \Phi) \\
        &= \mcD_\lambda\big( \bar{z}_\lambda\, \mcK_\lambda(\Psi, \Phi) \big) + \bar{z}_\lambda\, \mcK_\lambda(\mcD_{\lambda-1} \Psi, \Phi) + (-1)^{|\Psi|}\, \bar{z}_\lambda\, \mcK_\lambda(\Psi, \mcD_{\lambda-1} \Phi) .
    \end{aligned}
    \]
\end{lem}

\begin{proof}
    Since $\bar{z}_\lambda^2 = 0$ and $\Psi\, \bar{z}_\lambda = (-1)^{|\Psi|}\, \bar{z}_\lambda\, \Psi$ by the Koszul rule, the left-hand side is $\bar{z}_\lambda \big( \mcP_\lambda(\Psi\Phi) - \mcP_\lambda(\Psi)\, \Phi - (-1)^{|\Psi|}\, \Psi\, \mcP_\lambda(\Phi) \big)$, which is $\bar{z}_\lambda\, \mcR_\lambda(\Psi, \Phi)$ by \Cref{lem:P-defect}. For the second equality, multiply the identity of \Cref{lem:K} with $\nu = \lambda - 1$ by $\bar{z}_\lambda$. Then it remains to see $-\bar{z}_\lambda\, \mcD_{\lambda-1}\big( \mcK_\lambda(\Psi, \Phi) \big) = \mcD_\lambda\big( \bar{z}_\lambda\, \mcK_\lambda(\Psi, \Phi) \big)$. This holds since the odd operator $\mcD_{\lambda-1}$ anticommutes with $\bar{z}_\lambda$, and $\mcD_\lambda - \mcD_{\lambda-1} = \bar{z}_\lambda\, \mcG_\lambda$ vanishes on $\bar{z}_\lambda\, \mcK_\lambda(\Psi, \Phi)$.
\end{proof}

For $0 \leq \lambda \leq M$, put $\widetilde{\Phi}_\lambda := \mcT_\lambda \cdots \mcT_1\, \Phi$ and $\widetilde{\Psi}_\lambda := \mcT_\lambda \cdots \mcT_1\, \Psi$, and define the $B$-bilinear map
\[
    \widetilde{\mcK}\colon \mcH(C_2, C_3) \times \mcH(C_1, C_2) \to \mcH_{\bar{\bfz}}(C_1, C_3)
\]
of homological degree $-1$ by
\[
    \widetilde{\mcK}(\Psi, \Phi) := \sum_{\lambda=1}^M \mcT_M \cdots \mcT_{\lambda+1} \big( \bar{z}_\lambda\, \mcK_\lambda(\widetilde{\Psi}_{\lambda-1}, \widetilde{\Phi}_{\lambda-1}) \big) .
\]

\begin{lem}
\label{lem:telescope}
    We have
    \begin{equation}
    \label{eqn:telescope}
        \mcT(\Psi \Phi) - (\mcT \Psi)(\mcT \Phi)
        = \mcD_M\big( \widetilde{\mcK}(\Psi, \Phi) \big) + \widetilde{\mcK}(\ad_D \Psi, \Phi) + (-1)^{|\Psi|}\, \widetilde{\mcK}(\Psi, \ad_D \Phi) .
    \end{equation}
\end{lem}

\begin{proof}
    Since $\mcT_\lambda \widetilde{\Phi}_{\lambda-1} = \widetilde{\Phi}_\lambda$ and $\mcT_\lambda \widetilde{\Psi}_{\lambda-1} = \widetilde{\Psi}_\lambda$, \Cref{lem:one-step} applied to $\widetilde{\Psi}_{\lambda-1}$ and $\widetilde{\Phi}_{\lambda-1}$ gives
    \[
    \begin{aligned}
        \mcT_\lambda(\widetilde{\Psi}_{\lambda-1} \widetilde{\Phi}_{\lambda-1}) - \widetilde{\Psi}_\lambda \widetilde{\Phi}_\lambda
        &= \mcD_\lambda\big( \bar{z}_\lambda\, \mcK_\lambda(\widetilde{\Psi}_{\lambda-1}, \widetilde{\Phi}_{\lambda-1}) \big) \\
        &\qquad + \bar{z}_\lambda\, \mcK_\lambda\big( \mcD_{\lambda-1} \widetilde{\Psi}_{\lambda-1}, \widetilde{\Phi}_{\lambda-1} \big) + (-1)^{|\Psi|}\, \bar{z}_\lambda\, \mcK_\lambda\big( \widetilde{\Psi}_{\lambda-1}, \mcD_{\lambda-1} \widetilde{\Phi}_{\lambda-1} \big)
    \end{aligned}
    \]
    for $1 \leq \lambda \leq M$. Here, $\mcD_{\lambda-1} \widetilde{\Phi}_{\lambda-1} = \mcT_{\lambda-1} \cdots \mcT_1\, \ad_D \Phi$ by \Cref{lem:DT}, and likewise for $\Psi$. Apply $\mcT_M \cdots \mcT_{\lambda+1}$ to this, which turns $\mcD_\lambda$ into $\mcD_M$ by \Cref{lem:DT}, and sum over $\lambda$. The left-hand sides telescope to $\mcT(\Psi\Phi) - \widetilde{\Psi}_M \widetilde{\Phi}_M$, where $\widetilde{\Phi}_M = \mcT\Phi$ and $\widetilde{\Psi}_M = \mcT\Psi$, and the right-hand sides sum up to the right-hand side of \eqref{eqn:telescope}.
\end{proof}

\begin{rem}
\label{rem:T-mu}
    In the notation of \Cref{rem:R-K}, let $\mcT_\lambda$ and $\mcT$ act on the tensor product by $\mcT_\lambda \otimes \mcT_\lambda$ and $\mcT \otimes \mcT$. Then \Cref{lem:one-step} reads $[\mcT_\lambda, \mu] = [\mcD_\lambda, \bar{z}_\lambda\, \mcK_\lambda]$, where $\mcD_\lambda$ may be replaced by $\mcD_{\lambda-1}$, since $\bar{z}_\lambda^2 = 0$. Similarly, \Cref{lem:telescope} reads $[\mcT, \mu] = [\mcD_M, \widetilde{\mcK}]$, where the bracket on the right is defined as in \Cref{rem:R-K}, with $\ad_D$ in place of $\mcD_M$ on the source of $\widetilde{\mcK}$. Namely, $\widetilde{\mcK}$ is a null-homotopy of the failure of $\mcT$ to respect the composition.
\end{rem}

\begin{proof}[Proof of \Cref{thm:induction}~(2)]
    Let $\Phi$ and $\Psi$ be chain maps, that is, $\ad_D \Phi = \ad_D \Psi = 0$. Then \eqref{eqn:telescope} reads $\mcT(\Psi \Phi) - (\mcT \Psi)(\mcT \Phi) = \mcD_M\big( \widetilde{\mcK}(\Psi, \Phi) \big)$. Since $\fra^\trans_*$ is multiplicative, this, \eqref{eqn:Ind-product} and \eqref{eqn:defect-DM} give
    \begin{align*}
        \Ind_\fra(\Psi \Phi) - (\Ind_\fra \Psi)(\Ind_\fra \Phi)
        &= \fra^\trans_*\big( \mcT(\Psi \Phi) - (\mcT \Psi)(\mcT \Phi) \big) \\
        &= \fra^\trans_*\big( \mcD_M\, \widetilde{\mcK}(\Psi, \Phi) \big) \\
        &= \big[ D_\fra, \fra^\trans_*\big( \widetilde{\mcK}(\Psi, \Phi) \big) \big] . \qedhere
    \end{align*}
\end{proof}

\begin{proof}[Proof of \Cref{thm:induction}~(3)]
    We show (i) that $\kos(C) \mapsto \kos_\fra(C)$, $\Phi \mapsto \Ind_\fra \Phi$ induces a functor, (ii) that the square of (3) commutes, and (iii) that for linear $\fra$ this functor is induced by that of \Cref{prop:induction-functor}.

    For (i), $\Ind_\fra$ is a chain map of Hom-complexes of bidegree $(0, 0)$ by (1). So it sends chain maps to chain maps, and if $f - g = [D, H]$, then $\Ind_\fra f - \Ind_\fra g = [D_\fra, \Ind_\fra H]$. Hence $\Ind_\fra$ is well defined on homotopy classes. It preserves identities since $\Ind_\fra \id = \id$, and it preserves composition by (2).

    For (ii), we observe that $\Ind_\fra \Phi = \fra^\trans_*(\Phi)$ if $\Phi$ is constant over $\kd{A}$. Indeed, then every $\del{k}(\Phi)$ vanishes, so $\mcP_\lambda(\Phi) = 0$ and $\mcT_\lambda \Phi = \Phi$ for every $\lambda$. For an $A$-linear chain map $f$, $\kos(f)$ is constant over $\kd{A}$, so
    \[
        \Ind_\fra \kos(f) = \fra^\trans_*(\kos(f)) = \kos(\fra^* f) ,
    \]
    both being $f \otimes 1$ on $C_1 \otimes_{\bar{B}} \kd{\bar{A}}$. Hence the square commutes.

    For (iii), $\Ind_\fra \Phi = \fra^\trans_*(\Phi)$ for linear $\fra$ by (1).
\end{proof}

\subsection{Explicit description}
\label{subsec:quadratic-explicit}

Finally, we expand the product in \eqref{eqn:Ind-product}, which gives an explicit formula for $\Ind_\fra$. For a set $S = \{\lambda_1 < \cdots < \lambda_r\} \subset \{1, \ldots, M\}$, put $\bar{z}_S := \bar{z}_{\lambda_1} \cdots \bar{z}_{\lambda_r}$ and $\mcP^S := \mcP_{\lambda_r} \cdots \mcP_{\lambda_1}$ (note the reversed order of the factors), with $\bar{z}_\emptyset = 1$ and $\mcP^\emptyset = \id$.

\begin{prop}
\label{prop:Ind-explicit}
    As maps $\mcH \to \mcH_\fra$,
    \begin{equation}
    \label{eqn:induction-explicit}
        \Ind_\fra = \sum_S \bar{z}_S\, \fra^\trans_*\, \mcP^S ,
    \end{equation}
    the sum running over all subsets $S \subset \{1, \ldots, M\}$, including $S = \emptyset$, whose term is $\fra^\trans_*$.
\end{prop}

\begin{proof}
    Expanding the product, $\mcT_M \cdots \mcT_1$ is the sum over all sets $S = \{\lambda_1 < \cdots < \lambda_r\}$ of the terms $(\bar{z}_{\lambda_r} \mcP_{\lambda_r}) \cdots (\bar{z}_{\lambda_1} \mcP_{\lambda_1})$. Moving the factors $\bar{z}_\lambda$ to the left past the odd operators $\mcP_\mu$ gives the sign $(-1)^{r(r-1)/2}$, and so does reordering the product $\bar{z}_{\lambda_r} \cdots \bar{z}_{\lambda_1}$ as $\bar{z}_S$. Hence the term for $S$ is $\bar{z}_S\, \mcP^S$, and the claim follows from \eqref{eqn:Ind-product}, since $\fra^\trans_*$ commutes with the left multiplication by $\bar{z}_S$.
\end{proof}

\begin{ex}
\label{ex:reduce-dga}
    We compute $\Ind_\fra$ explicitly for the morphism $\fra$ underlying the reduction functor of \Cref{ex:reduce-dga-digest}, and recover the results of \cite[Proposition 2.37]{Sano:26}~(1)--(3). For a permutation $w \in \mathfrak{S}_n$ with a cycle decomposition $w = (i_{1, 1}\, \cdots\, i_{1, n_1}) \cdots (i_{l, 1}\, \cdots\, i_{l, n_l})$ of $l$ cycles, the base rings are
    \[
        B = R[x_1, \ldots, x_n],
        \qquad
        \bar{B} = R[\bar{x}_1, \ldots, \bar{x}_l],
    \]
    and the central dgas of \cite[Definition 2.26]{Sano:26} are
    \[
        \begin{alignedat}{3}
            A &= \mcAb^w_n = B[\xi_1, \ldots, \xi_n, u], &\qquad d(\xi_i) &= x_i - x_{w(i)}, &\qquad d(u) &= \sum_i (x_i + x_{w(i)})\, \xi_i, \\
            \bar{A} &= \mcAb_l = \bar{B}[\bar{\xi}_1, \ldots, \bar{\xi}_l, \bar{u}], &\qquad d(\bar{\xi}_k) &= 0, &\qquad d(\bar{u}) &= \sum_k 2 \bar{x}_k\, \bar{\xi}_k .
        \end{alignedat}
    \]
    Writing $x_{k, j} := x_{i_{k, j}}$ and $\xi_{k, j} := \xi_{i_{k, j}}$, the morphism $\fra$ of \cite[Proposition 2.27]{Sano:26} is given by
    \[
        \fri(\bar{x}_k) := x_{k, 1},
        \qquad
        \fra(\bar{\xi}_k) := \sum_j \xi_{k, j},
        \qquad
        \fra(\bar{u}) := u + \sum_k \sum_{j < j'} \xi_{k, j}\, \xi_{k, j'} ,
    \]
    and the reduction functor is the restriction $\fra^*\colon \DGMod^b_{A} \to \DGMod^b_{\bar{A}}$.
    In the notation of \eqref{eqn:fra-quadratic-app}, $p$ is the incidence matrix of the cycles together with $p_{\bar{u} u} = 1$, and $q_{(k, j), (k', j')} = \delta_{k k'}$ for $j < j'$, where we drop the index $\lambda$, since $\bar{u}$ is the only generator of $\bar{A}$ of degree $-2$. Write $y_{k, j}$ and $z$ for the duals of $\xi_{k, j}$ and $u$ in $\kd{A}$, and $\bar{y}_k$ and $\bar{z}$ for those of $\bar{\xi}_k$ and $\bar{u}$ in $\kd{\bar{A}}$. Then the transpose \eqref{eqn:fra-transpose-app} of the linear part of $\fra$ is given by $\fra^\trans(y_{k, j}) = \bar{y}_k$ and $\fra^\trans(z) = \bar{z}$. 
    
    For $A$-modules $C_1, C_2$ and an $\kd{A}$-linear map $\Phi\colon \kos(C_1) \to \kos(C_2)$, \eqref{eqn:P-app} specializes to
    \[
        \mcP(\Phi) = \sum_k \sum_{j < j'} \big( \xi_{k, j}\, \del{(k, j')}(\Phi) + (-1)^{|\Phi| + 1} \del{(k, j)}(\Phi)\, \xi_{k, j'} \big) ,
    \]
    where $\del{(k, j)}$ denotes the partial derivative with respect to $y_{k, j}$. Since $M = 1$, \eqref{eqn:induction-explicit} reads $\Ind_\fra = \fra^\trans_* + \bar{z}\, \fra^\trans_*\, \mcP$. Moving the odd $\bar{z}$ to the right past $\fra^\trans_*(\mcP(\Phi))$, of degree $|\Phi| - 3$, we get
    \[
        \Ind_\fra \Phi = \fra^\trans_*(\Phi) + (-1)^{|\Phi| + 1}\fra^\trans_*\big( \mcP(\Phi) \big)\, \bar{z} .
    \]

    Let $F$ be a chain map of degree $0$ and $H$ a homotopy with no higher components, that is, whose components vanish except at $1$, $y_{k, j}$ and $z$ (they are $1$-truncated in the sense of \cite[Definition 2.21]{Sano:26}). Write $f$, $f_{k, j}$, $f_u$ and $h$, $h_{k, j}$, $h_u$ for these components, respectively. The constant terms of $\mcP(F)$ and $\mcP(H)$ are
    \[
        \tilde{f}_u := \sum_k \sum_{j < j'} \big( \xi_{k, j}\, f_{k, j'} - f_{k, j}\, \xi_{k, j'} \big),\qquad 
        \tilde{h}_u := \sum_k \sum_{j < j'} \big( \xi_{k, j}\, h_{k, j'} + h_{k, j}\, \xi_{k, j'} \big).
    \]
    Hence the components of $\Ind_\fra F$ and $\Ind_\fra H$ at $\bar{y}_k$ are $\sum_j f_{k, j}$ and $\sum_j h_{k, j}$, and those at $\bar{z}$ are $f_u - \tilde{f}_u$ and $h_u + \tilde{h}_u$, recovering \cite[Proposition 2.37]{Sano:26}~(1) and~(2).

    The compatibility with composition up to homotopy, \cite[Proposition 2.37]{Sano:26}~(3), is also recovered. Let $G$ be another $1$-truncated chain map of degree $0$, with components $g$, $g_{k, j}$, $g_u$, such that $GF$ is defined and is also $1$-truncated. The null-homotopy in the proof of \Cref{thm:induction}~(2) is $\fra^\trans_*\big( \widetilde{\mcK}(G, F) \big)$. Since $M = 1$, the sum defining $\widetilde{\mcK}$ consists of the single term for $\lambda = 1$, with $\widetilde{G}_0 = G$ and $\widetilde{F}_0 = F$, so $\widetilde{\mcK}(G, F) = \bar{z}\, \mcK(G, F) = \mcK(G, F)\, \bar{z}$, as $\mcK(G, F)$ is even. Since $G$ and $F$ have no higher components, $\del{(k, j)}(G) = g_{k, j}$ and $\del{(k, j)}(F) = f_{k, j}$. Hence, with the coefficients $q$ above,
    \[
        \fra^\trans_*\big( \widetilde{\mcK}(G, F) \big) = K\, \bar{z} ,
        \qquad
        K := \mcK(G, F) = \sum_k \sum_{j < j'} g_{k, j}\, f_{k, j'} ,
    \]
    so the triple $(0, 0, K)$ of \cite[Proposition 2.37]{Sano:26}~(3) is a homotopy between $\Ind_\fra(G F)$ and $(\Ind_\fra G)(\Ind_\fra F)$, provided that $F$ and $G$ are strongly $1$-truncated.
\end{ex}


\printbibliography
\addresses

\end{document}